\documentclass[11pt]{amsart}

\usepackage{amssymb,amsmath,amsthm,mathtools}
\usepackage[left=3cm,top=2.5cm,right=3cm,bottom=2.5cm]{geometry}
\usepackage[dvipsnames]{xcolor}
\usepackage{enumitem}
\usepackage{amsmath}
\usepackage{amssymb}
\usepackage{amsthm}
\usepackage{mathrsfs}

\providecommand{\cE}{\mathcal{E}}
\providecommand{\cG}{\mathcal{G}}
\providecommand{\cR}{\mathcal{R}}
\providecommand{\cT}{\mathcal{T}}
\providecommand{\cW}{\mathcal{W}}
\providecommand{\QQ}{\mathbf{Q}}
\providecommand{\ZZ}{\mathbf{Z}}
\providecommand{\Qp}{\mathbf{Q}_p}
\providecommand{\Zp}{\mathbf{Z}_p}
\providecommand{\Fp}{\mathbf{F}_p}
\providecommand{\Tr}{\operatorname{Tr}}
\providecommand{\Dist}{\operatorname{Dist}}
\providecommand{\Meas}{\operatorname{Meas}}
\usepackage[colorlinks,linkcolor=Blue,citecolor=Blue,urlcolor=Blue]{hyperref}

\theoremstyle{plain}
\newtheorem{thm}{Theorem}[section]
\newtheorem{lem}[thm]{Lemma}
\newtheorem{prop}[thm]{Proposition}
\newtheorem{cor}[thm]{Corollary}
\newtheorem{question}[thm]{Question}
\newtheorem*{mainthm}{Main Theorem}
\newtheorem*{thmB}{Theorem B}
\newtheorem*{thmC}{Theorem C}
\newtheorem*{thmD}{Theorem D}
\newtheorem*{thmE}{Theorem E}
\newtheorem*{thmF}{Theorem F}
\theoremstyle{definition}
\newtheorem{dfn}[thm]{Definition}
\newtheorem{ex}[thm]{Example}
\theoremstyle{remark}
\newtheorem{rmk}[thm]{Remark}

\newcommand{\Mp}{M_p}
\providecommand{\vac}{\mathbf{1}}
\newcommand{\Shat}{\widehat{S}}
\newcommand{\Sball}{\widehat{S}^{\circ}}
\newcommand{\Lam}{\mathscr L}
\newcommand{\Haf}{\operatorname{Haf}}
\newcommand{\Cont}{\mathcal{C}}
\providecommand{\cR}{\mathcal{R}}
\newcommand{\Gmh}{\widehat{\mathbf G}_m}
\newcommand{\Gah}{\widehat{\mathbf G}_a}
\newcommand{\Gm}{\mathbf G_m}
\providecommand{\Meas}{\operatorname{Meas}}
\providecommand{\Dist}{\operatorname{Dist}}
\newcommand{\Amice}{\mathcal A}
\newcommand{\sgn}{\operatorname{sgn}}

\providecommand{\Ztw}{\mathbf Z_{p^2}}
\providecommand{\Qtw}{\mathbf Q_{p^2}}
\providecommand{\mpair}[2]{(#1\,|\,#2)}
\providecommand{\Ssym}{S^{\mathrm{sym}}}
\providecommand{\Sf}{\mathsf{Sym}}
\providecommand{\Sq}{\mathrm{Sq}}

\begin{document}
\title[Surjectivity of the $p$-adic Heisenberg character map]{Surjectivity of the $p$-adic character map\\ for the Heisenberg vertex operator algebra}
\author{Daniel Barake}
\address{Department of Mathematics and Statistics, McMaster University, Hamilton, Ontario}
\author{Cameron Franc}
\address{Department of Mathematics and Statistics, McMaster University, Hamilton, Ontario}
\email{franc@math.mcmaster.ca}
\author{Geoffrey Mason}
\address{Department of Mathematics, University of California, Santa Cruz}
\email{gem@ucsc.edu}
\author{Brett Nasserden}
\address{Department of Mathematics and Statistics, McMaster University, Hamilton, Ontario}
\date{\today}

\begin{abstract}
The normalized character map of the $p$-adic Heisenberg vertex operator algebra takes values in Serre's ring of $p$-adic modular forms. We prove that it is surjective for every
odd prime $p$, and integrally so. The closed unit ball maps onto the forms with integral $q$-expansion. The proof expands states in the modes $h(-\ell)$, so that characters become
integrals of functions on $\Zp$ against a measure that gives $\ell$ the weight $q^\ell/(1-q^\ell)$, the Bose--Einstein occupation number of the mode. A counting argument shows that
for odd $p$ the image modulo $p$ of the unit ball is a ring, and we show that weight-one Eisenstein series of $p$-power level generate the reduction modulo $p$ of the $p$-adic
modular forms with integral $q$-expansion, at every prime. At $p=2$ the integral statement fails, and we determine the image exactly. Its defect, the quotient of the forms with integral $q$-expansion by the image
of the unit ball, depends on the integral structure. The integral structures we consider are orders, graded lattices closed under all products of the vertex algebra. We show that for two particular
self-dual orders the integral statement holds at every prime, but we leave open the question of whether it holds for all self-dual orders. We also show that maximal orders exist in every simple, finitely strongly generated vertex operator algebra
of CFT type with $L(1)V_1=0$ over a field of characteristic $0$, relative to any Dedekind domain with that fraction field. For odd $p$, every integral form of a given weight is the character of a state of the unit ball that is an eigenvector, of the same weight, for the continuous action of $\Zp^\times$ extending Zhu's grading.
\end{abstract}
\maketitle
\tableofcontents

\section{Introduction}\label{s:intro}

\subsection{Characters of the $p$-adic Heisenberg algebra}
Characters of vertex operator algebras give rise to modular forms. On the irreducible modules of a rational vertex operator algebra satisfying Zhu's finiteness condition $C_2$, the graded
traces of the zero modes of states of weight $k$ for Zhu's grading $L[0]$ are components of vector-valued modular forms of weight $k$, cf. \cite[Theorem~5.3.2 and the remark after it]{Zhu} and \cite{DLM00}.
For the free boson, i.e., the rank one Heisenberg vertex operator algebra, the characters of individual states are quasi-modular forms \cite{DMN,MT}. Completing a vertex operator algebra for the sup-norm of an
integral basis gives a $p$-adic vertex operator algebra \cite{FM23}. For the Heisenberg algebra, characters then extend by continuity to $p$-adic modular forms \cite[Theorem~9.7]{FM23}, \cite{FMinv}.

Let $S$ be the rank-one Heisenberg vertex operator algebra over $\Qp$, graded by $L(0)$ with weight spaces $S_k$. An \emph{order} in $S$ is a $\Zp$-submodule $U$ that contains the vacuum
$\vac$, is closed under all modes $u(n)$ with $u\in U$, and is graded, $U=\bigoplus_k(U\cap S_k)$, with each $U\cap S_k$ a lattice in $S_k$ (\S\ref{ss:ordergeneral}). The span
$S_{\Zp}$ of the monomials $h(-n_1)\cdots h(-n_k)\vac$ is an order, the \emph{Fock order}. Let $\Shat$ be the completion of $S$ for the sup-norm of the monomial basis, which we call
the \emph{Fock norm}, and let $\Sball$ be its closed unit ball. The normalized character map
\[ f(v)=\frac{\Tr_S\,o(v)\,q^{L(0)}}{\Tr_S\,q^{L(0)}}\]
sends $S$ onto the ring $\Qp[E_2,E_4,E_6]$ of quasi-modular forms of level one \cite[Theorem~1(b)]{DMN}, \cite[Theorem~9.6]{FM23}. It extends to a continuous map $f\colon\Shat\to\Mp$ into Serre's ring $\Mp$ of $p$-adic
modular forms \cite{Serre73}. For odd $p$ this is \cite[Theorem~9.7]{FM23}, and Theorem~\ref{t:FM} extends it to $p=2$. The image $f(S)$ consists of quasi-modular forms of level one, so a
non-classical form in the image, for instance one of non-integral weight, can only be the character of a state in $\Shat\smallsetminus S$. For odd $p$, \cite[end of \S10]{FM23} asks
whether every $p$-adic modular form is a character. Later work found large parts of the image. It contains the Eisenstein series $G^*_k$ for $(p-1)\nmid k$ \cite[Theorem~1.1]{BF24}, and the $p$-adic Eisenstein series of every even
$p$-adic weight, as characters of an analytic family of states \cite[Theorem~1.1]{FM25}. For $p=2$ it contains overconvergent forms of weight zero \cite{FM25,BF-MLDE}. In this paper we settle the
question at every prime.

\subsection{Results}
Let $\Mp^\circ=\Mp\cap\Zp[[q]]$ be the $p$-adic modular forms with integral $q$-expansion. It is the closed unit ball of $\Mp$, just as $\Sball$ is the closed unit ball of $\Shat$, and since $f$
does not increase norms, $f(\Sball)\subseteq\Mp^\circ$.

\begin{mainthm}[Theorem~\ref{t:main} and Corollary~\ref{c:main}]
Let $p$ be an odd prime. Then $f(\Sball)=\Mp^\circ$. Consequently $f(\Shat)=\Mp$, and every $F\in\Mp$ is the character of a state of norm $\|F\|$.
\end{mainthm}

In particular the reduction of the character map is onto the ring $\Mp^\circ/p\Mp^\circ$, which Katz embeds in the ring of functions on the Igusa tower modulo $p$. Along the way we
show that the reductions of the Lambert series of $p$-power level, which are weight-one Eisenstein series up to their constant terms, generate $\Mp^\circ/p\Mp^\circ$ at every prime
(Theorem~\ref{t:generation}). Theorem~E(i) below refines the Main Theorem weight by weight.

At $p=2$ the integral statement fails, and we determine the image exactly. Write $a_n(F)$ for the coefficient of $q^n$ in $F$. For $b\in\Zp^\times$ the \emph{weight action} $[b]$
sends a sum $F=\sum_kF_k$ of forms $F_k$ of weight $k$ to $[b]F=\sum_kb^kF_k$, and it extends to $\Mp$ by continuity.

\begin{thmB}[Theorem~\ref{t:p2}]
Let $p=2$. Then $f(\Sball)$ is the set of $F\in M_2^\circ$ with $a_1([b]F)\equiv a_2([b]F)\pmod 2$ for every $b\in\ZZ_2^\times$. It contains $2M_2^\circ$, and the quotient $M_2^\circ/f(\Sball)$ is
isomorphic to the space of locally constant functions $\ZZ_2^\times/\pm1\to\mathbf F_2$. Moreover $f(\Shat)=M_2$, and every $F\in M_2$ is the character of a state of norm at most
$2\|F\|$.
\end{thmB}

The failure at $p=2$ depends on the choice of integral structure. An order is \emph{maximal} if no larger order contains it, and \emph{self-dual} if it equals its dual for the
invariant bilinear form. A self-dual order is also its own dual for a second pairing, the mode pairing, and is therefore maximal (\S\S\ref{ss:ordergeneral}--\ref{ss:existence}). The Fock order is neither maximal nor self-dual, whereas the \emph{symmetric-function order} $\Ssym$ is both. It is the span of the Schur functions, under the identification of $S$ with symmetric functions in which $h(-n)\vac$ corresponds to the power sum of degree $n$, and it is the analogue for $S$ of the integral form $M(1)_\ZZ$ of \cite[\S3]{DG}, see also \cite[(4.33)]{McRae}. A second maximal self-dual
order $S^-$ is attached to the unramified quadratic twist of the formal multiplicative group (\S\ref{ss:fgorders} and Proposition~\ref{p:fgorders}). For an order $U$ let $\widehat U$ be the completion of $S$ for
the norm with unit ball $U$, and $\widehat U^\circ$ its closed unit ball (Definition~\ref{d:ordercompletion}).

\begin{thmC}[Theorem~\ref{t:sym}]
For every prime $p$, including $p=2$, the character map sends $\widehat{\Ssym}{}^\circ$ and $\widehat{S^-}{}^\circ$ onto $\Mp^\circ$.
\end{thmC}

The generation part of our proof, outlined in \S\ref{ss:proofoutline}, also applies to a ring homomorphism attached to the Witten genus. Define states $\cE_{1,k}$ by
$\sum_k\cE_{1,k}w^k=\exp\bigl(\sum_nh(-n)\vac\,w^n/n\bigr)$, the case $a=1$ of Definition~\ref{d:grouplike}. They correspond to the
complete symmetric functions, and with $t=1+w$ their characters are the coefficients of
\[ \sum_kf(\cE_{1,k})\,w^k=\prod_{n\ge1}\frac{(1-q^n)^2}{(1-tq^n)(1-t^{-1}q^n)}=\frac{t^{1/2}-t^{-1/2}}{\sigma_{\mathrm{Tate}}(t)},\]
where $\sigma_{\mathrm{Tate}}$ is the sigma function of the Tate curve. This is the ratio of the characteristic series of the Witten genus and of the $\hat A$-genus, in the
normalization of \cite[\S2.7 and Proposition~2.69]{AHS01}. The \emph{Witten--$\hat A$ homomorphism} $\cW$ is the ring homomorphism from the ring of symmetric functions over $\Zp$
to $\Mp^\circ$ that sends the $k$-th complete symmetric function to $f(\cE_{1,k})$. So $\cW$ is multiplicative, and it agrees with $f$ on the states $\cE_{1,k}$.

\begin{thmD}[Theorem~\ref{t:witten}]
For every prime $p$, $\cW$ maps the $p$-adic completion of the subring generated by the power sums onto $\Mp^\circ$.
\end{thmD}

The Heisenberg algebra also carries Zhu's grading $L[0]$, which is diagonalizable on $S$ with integer eigenvalues. For $a\in\Zp^\times$ the operators $a^{L[0]}$ are isometries of
$S$, so they extend to isometries $\Psi_a$ of $\Shat$ (Proposition~\ref{p:zhuweight}), and the character map intertwines them with the weight action, $f\circ\Psi_a=[a]\circ f$
(Proposition~\ref{p:katzadams}). For a continuous character $\kappa$ of $\Zp^\times$ let $\Shat_\kappa$ be the states with $\Psi_av=\kappa(a)v$ for all $a$, let $\Mp(\kappa)$ be the forms
$F\in\Mp$ with $[a]F=\kappa(a)F$ for all $a$, and put $\Mp^\circ(\kappa)=\Mp(\kappa)\cap\Mp^\circ$. On $S$ the states of weight $a\mapsto a^k$ are exactly Zhu's states of weight $k$.
By Proposition~\ref{p:katzadams}(ii), $f(\Shat_\kappa)\subseteq\Mp(\kappa)$. The Main Theorem lifts each $F\in\Mp^\circ(\kappa)$ to the unit ball, and the next theorem gives
lifts of weight $\kappa$, with no loss of norm except at $p=2$.

\begin{thmE}[Theorems~\ref{t:weightsodd}, \ref{t:weights2}, \ref{t:minus1} and Corollary~\ref{c:optimal2}]
\begin{enumerate}[label=(\roman*)]
\item Let $p$ be odd. Then $f(\Sball\cap\Shat_\kappa)=\Mp^\circ(\kappa)$ for every $\kappa$.
\item Let $p=2$ and $\kappa(-1)=1$. Every $F\in M_2^\circ(\kappa)$ is the character of a state of weight $\kappa$ and Fock norm at most $2$. If $\kappa$ is a weight $s\in2\ZZ_2$ in
Serre's sense, the factor $2$ cannot be removed, for the Fock norm and for the norms with unit balls $\Ssym$ and $S^-$.
\end{enumerate}
\end{thmE}

Part~(ii) refines the inclusion $2M_2^\circ\subseteq f(\Sball)$ of Theorem~B weight by weight. For $\Ssym$ and $S^-$ the factor $2$ in weight zero is forced by the involution $\Psi_{-1}$: every
$\Psi_{-1}$-invariant state in their unit balls has a character with $a_1+a_2$ even. The proof of Theorem~E averages lifts over $\Zp^\times$ without losing integrality, starting from a lift
that is already invariant modulo $p$ (\S\ref{s:weights}).

The lifts in Theorem~E are eigenvectors of the continuous action $\Psi$ on $\Shat$. They are constructed in $\Shat$, not as limits of states of $S$ of single Zhu weights, which was the approach of previous papers in the subject \cite{FM25,FMinv}. This suggests the following question, which we leave open here:

\begin{question}\label{q:algebraic}
Let $p$ be odd and let $\kappa$ be a continuous character of $\Zp^\times$. Is every state of $\Sball\cap\Shat_\kappa$ a limit in $\Shat$ of states $v_i\in S$ that are
eigenvectors of $L[0]$? (If $v\ne0$ and $L[0]v_i=k_iv_i$, the characters $a\mapsto a^{k_i}$ then converge to $\kappa$ uniformly on $\Zp^\times$.)
\end{question}

Conversely, every nonzero limit in $\Shat$ of eigenvectors of $L[0]$ in $S$ lies in $\Shat_\kappa$ for a continuous character $\kappa$. One-particle eigenvectors do not suffice
for the question, since a one-particle state of weight $k$ need not be a limit of them (Remark~\ref{r:limits}). For further discussion of this question, see \cite{FMinv,FM25}.

Theorems~B and~C show that the image of the character map depends on the order, and that for the maximal orders $\Ssym$ and $S^-$ it is as large as possible. We do
not know the image for the other maximal orders of $S$. Orders and maximal orders exist in much greater generality than the
Heisenberg algebra. Let $R$ be a Dedekind domain with fraction field $K$, and let $V=\bigoplus_{k\ge0}V_k$ be a vertex algebra over $K$, graded compatibly with the modes, with
$V_0=K\vac$. An \emph{$R$-order} in $V$ is an $R$-submodule $U$ that contains $\vac$, is closed under all modes, and is graded, $U=\bigoplus_k(U\cap V_k)$, with each $U\cap V_k$ a
lattice in $V_k$. Say that $V$ is \emph{finitely strongly generated} if it is spanned by $\vac$ and the products $g^1(-n_1)\cdots g^k(-n_k)\vac$, $n_i\ge1$, of finitely many
homogeneous elements $g^i$ of positive weight.

\begin{thmF}[Theorems~\ref{t:existence} and~\ref{t:maxexistence}]
Let $R$ be a Dedekind domain with fraction field $K$.
\begin{enumerate}[label=(\roman*)]
\item Every finitely strongly generated graded vertex algebra over $K$ has an $R$-order.
\item Let $K$ have characteristic $0$, and let $V$ be a simple vertex operator algebra of CFT type over $K$ with finite-dimensional weight spaces and $L(1)V_1=0$. Then every
$R$-order in $V$ lies in a maximal one. If $V$ is also finitely strongly generated, then it has a maximal $R$-order.
\end{enumerate}
\end{thmF}

Every $C_2$-cofinite graded vertex algebra with $V_0=K\vac$ is finitely strongly generated (Lemma~\ref{l:c2gen}), as is the Heisenberg algebra. The order in (i) is spanned by iterated products of
derivatives of suitably rescaled strong generators, and (ii) is proved using the mode pairing, which is non-degenerate in each weight and bounds every order containing a given one.
Finite-dimensional weight spaces alone do not give an order (Example~\ref{ex:noorder}). Maximality can be tested one prime at a time (Lemma~\ref{l:maxlocal}), so a maximal
$\ZZ$-order, as in (ii) with $K=\QQ$, stays maximal over $\Zp$ for every prime $p$. For a positive definite even lattice $L$, the standard integral form of $V_L$ is self-dual over
$\Zp$ exactly when $p\nmid\det L$, and it is then maximal (Proposition~\ref{p:latticeorder}).

\subsection{Failure of multiplicativity}\label{ss:notformal}
The main difficulty in the proofs is that the character map is not multiplicative. The character of a monomial in the operators $h(-m)$ is computed by Wick's formula, a sum over all ways of grouping
its factors into pairs. If no factor of one state pairs with a factor of another, the character of their product is the product of their characters. This fails when factors are repeated.
Let $x$ and $y$ be linear combinations of the operators $h(-m)$ such that $x$ pairs with $y$ and neither pairs with itself, as for the class states of \S\ref{ss:proofoutline}. The
$d$ factors $x$ of $(xy)^d\vac$ can be matched with its $d$ factors $y$ in $d!$ ways, so $f\bigl((xy)^d\vac\bigr)=d!\,f(xy\vac)^d$, and for $d\ge p$ this vanishes modulo $p$ because of the factor $d!$.
So knowing that some forms lie in the image does not give their products.

The proof therefore has two parts. First, for odd $p$, the image of $\Sball$ modulo $p$ is closed under multiplication (\S\ref{s:mult}). Second, this image
generates $\Mp^\circ/p\Mp^\circ$ (\S\ref{s:generation}). The Witten--$\hat A$ homomorphism $\cW$ of Theorem~D is a ring homomorphism, so for it the first part is automatic, and Theorem~D needs only the second.

\subsection{Outline of the proof}\label{ss:proofoutline}
We work throughout in momentum space: the mode $h(-\ell)$ of the boson carries momentum $\ell$, and Appendix~\ref{s:physics} explains this and the other physical
vocabulary we use. For a continuous function $w=\sum_ma_mw_m$ on the $p$-adic integers, with
$w_m(x)=\binom{x-1}{m-1}$, we put $h(w)=\sum_ma_mh(-m)$ and call $w$ the \emph{wave function} of the state $h(w)\vac$. The value $w(\ell)$ is the coefficient of the mode
$h(-\ell)$ in the field of $h(w)\vac$ (Theorem~\ref{t:fields}). In general, $h(w)\vac$ is defined only in the completion $\Shat$, as a convergent infinite sum of one-particle states. One of the main ingredients of our proof is an extension of Wick's formula (Proposition~\ref{p:wick}) that can handle general wave functions like this. The flexibility of being able to choose the continuous function $w$ is what enables many of the computations in this paper.

By Mahler's theorem, after completion the wave functions are exactly the continuous functions $\Zp\to\Zp$, so
$h(w)\vac\in\Sball$ is defined for every such $w$. The character of a state $h(-m)h(-m')\vac$ is the integral of a product of wave functions against one $\Zp[[q]]$-valued measure built
from the \emph{Lambert measure}, which gives the momentum $\ell$ the weight $n_\ell=q^\ell/(1-q^\ell)$. This \emph{occupation number} is the mean number of factors $h(-\ell)$ in a
monomial under the normalized weight $q^{L(0)}/\Tr q^{L(0)}$ (Appendix~\ref{s:physics}).
\begin{enumerate}[leftmargin=*]
\item \emph{Factorization over residue classes} (\S\ref{s:heisenberg}). The reduction modulo $p$ of a continuous function $\Zp\to\Zp$ is locally constant, so modulo $p$ it suffices to take indicators $1_{c+N\Zp}$ of residue classes
$c+N\Zp$ of momenta, $N=p^r$. For $c\not\equiv0\pmod N$ we call $h(1_{c+N\Zp})\vac$ a \emph{class state}, and note that in general it is only well-defined in the completion $\widehat{S}$, not in the raw algebraic VOA $S$. The characters of states supported on distinct residue classes multiply. For $p\nmid c$ the character
of a pair of opposite class states is, modulo $p$ and up to a unit, the \emph{Lambert series}
\[ \Lam_N(c)=\sum_{\ell\equiv c\ (N)}n_\ell-\sum_{\ell\equiv-c\ (N)}n_\ell,\]
a weight-one Eisenstein series of level $N$ up to its constant term, and for $p\mid c$ it vanishes modulo $p$. So the image of $\Sball$ modulo $p$ is the span of the monomials in Lambert series with every exponent at most $p-1$ (Proposition~\ref{p:R}).
\item \emph{The chord identity} (\S\S\ref{ss:squares}--\ref{ss:chord}). The occupation numbers satisfy the addition law 
\[n_an_b=n_{a+b}(1+n_a+n_b),\] the identity of detailed balance (Appendix~\ref{s:physics}). Summed over all triples of momenta in three
residue classes with sum zero, and combined with a count of such triples, it gives a quadratic identity relating the Lambert series of three residue classes modulo $N$ to the occupation sums $P_N$ of those classes (Theorem~\ref{t:chord}). On the Tate curve this is the chord
relation of the group law at torsion points (Remark~\ref{r:chordtate}), but we have phrased our proof so that it uses no elliptic functions. The coefficient $\varepsilon$ of the linear term is the sum of the eta
invariants $\eta_N$ of the three classes, twice the constant terms of the corresponding weight-one Eisenstein series (\S\ref{ss:cells}).
\item \emph{The Frobenius chord identity} (\S\ref{ss:frobchord}). Rescaling every momentum by $p$ gives 
\[\Lam_N(a)^p\equiv\Lam_{pN}(pa)\pmod p.\] 
When the chord identity is summed along an orbit
of translations by $pa$, the linear terms in $\Lam_{pN}(pa)$ add up to $(N-2a)\Lam_{pN}(pa)$, and the remaining terms are multiples of $N$ or a polynomial in Lambert series of level $pN$ and higher. For odd $p$ the coefficient $N-2a$ is the
unit $-2a$ modulo $p$. So $\Lam_N(a)^p$ is congruent to a quadratic polynomial in Lambert series of higher level (Corollary~\ref{c:frobquad}), and an induction on the degree shows that
the span of restricted monomials is a ring (Theorem~\ref{t:ring}).
\item \emph{Generation} (\S\ref{s:generation}). The ring $\Mp^\circ/p\Mp^\circ$ embeds in the ring of functions on the Igusa tower modulo $p$ \cite[Theorem~2.1]{Katz75}, and its invariants
under $1+p\Zp$, the base of the tower, are the reductions of level-one forms (Theorem~\ref{t:Katz}). This base is generated by the reductions of the coefficients $\mathsf a_4$, $\mathsf a_6$ of Tate's equation, which are integrals against $\Lam$ of odd polynomials, and at $p=2$ through
the reduction of $\Delta$, which is the reduction of $\Lam_4(1)+\Lam_4(1)^2$ (Lemmas~\ref{l:base} and~\ref{l:base2}).
The weight action permutes the Lambert series up to constants (Lemma~\ref{l:galois2}), and the orbit of one Lambert series of large level gives a basis of each step of the tower
over its base (Theorem~\ref{t:generation}).
\end{enumerate}
Since $\Sball$ is complete, surjectivity modulo $p$ lifts to the integral statement (Lemma~\ref{l:lift}).

Appendix~\ref{s:physics} interprets these objects in terms of the free boson, where the Amice transform is the $p$-adic Fourier transform from momentum space $\Zp$ to position space, the
formal multiplicative group $\Gmh$. There the two-point character is, up to a constant, the Weierstrass function $\wp$ of the Tate curve minus the propagator of the vacuum.

\subsection{Small primes}
The coefficient $-2a$ of the Frobenius chord identity, a unit for odd $p$, vanishes at $p=2$. The factorial obstruction is also stronger at $p=2$, since $2!\equiv0\pmod2$ already annihilates squares of Lambert series. Halving the chord identity reduces every product to square-free products and squares of
single Lambert series (\S\ref{s:p2}). The squares are detected by the functional $a_1+a_2$ and its translates under the weight action, and this leads to the description in Theorem~B. The defect disappears for two
bosons (Corollary~\ref{c:rank2}) and for the orders $\Ssym$ and $S^-$ (Theorem~C). These orders contain the halved squares $\frac12\bigl(h(u)^2-h(\psi^2u)\bigr)\vac$ for every finite $\ZZ_2$-combination $u$ of the wave functions $w_m$, where
$\psi^2$ doubles the index of every mode (Lemma~\ref{l:divsq}), which is why integral surjectivity holds for them at $p=2$. Of the results we use, only Katz's theorem requires a separate argument at $p=2,3$, where we replace his averaging by a colimit argument (Theorem~\ref{t:Katz}).

\subsection{Related work}
Weight-one Eisenstein series at torsion points are classical generators. Over $\mathbf C$ the weight-one Eisenstein series on $\Gamma(\ell)$, $\ell\ge3$, generate a ring containing all
modular forms of weight at least two, by the chord relation of the group law \cite{KM}. On $\Gamma_1(\ell)$, $\ell\ge5$, they generate a Hecke-stable ring of toric forms \cite{BG},
whose cusp forms are determined in \cite{BG2,BG3}. Our Lambert series are Katz's weight-one Eisenstein series of $p$-power level, up to constant terms
(Proposition~\ref{p:lambertseries}), and Theorems~\ref{t:ring} and~\ref{t:generation} are $p$-integral analogues of these statements, at a level that is a power of $p$. Lemma~\ref{l:mixed} and Theorem~\ref{t:chord} are known, and Theorem~\ref{t:cell} has a known analogue at the points $a/N$ \cite[proof of Proposition~3.8]{BG2}. Lemma~\ref{l:mixed} is the Borisov--Gunnells
relation for products of weight-one Eisenstein series \cite{BG2,Brunault,Branchereau}, and the chord identity (Theorem~\ref{t:chord}) is the Frobenius--Stickelberger
relation at torsion points \cite{KM}. We prove all three by a direct count (Remark~\ref{r:chordeis}). Explicit
Artin--Schreier generators of the Igusa tower come from the coordinate of the formal group of the universal elliptic curve \cite[\S5]{Katz75}. A variant corrected by $E_2$, which works
at $p=3$ and whose reduction lies in the reduced image of the character map, is recorded in Proposition~\ref{r:katzcoordinate}. The series in Theorem~D and its relatives are classical in the theory of elliptic genera
\cite{Zagier91,BO}.

\subsection{Effectivity}\label{ss:further}
The proof is constructive. For odd $p$, each Frobenius step raises the level of the Lambert series from $N$ to $\max(pN,p^3)$ (Corollary~\ref{c:frobquad}), and Lambert series of level $p^r$ need modes $h(-m)$ with $m$ up to about
$p^r$, so the $L(0)$-weights of the states grow with the number of $p$-th powers in the target. The argument gives no explicit bound.

\begin{question}\label{q:effective}
Let $p$ be an odd prime, and let $b(p,W)$ be the least weight for the grading $L(0)$ (not Zhu's grading $L[0]$) such that every $F\in\Mp^\circ$ that is congruent modulo $p$ to a modular form of weight at most $W$ is congruent modulo $p$ to the character of a state in
$\Sball$ of $L(0)$-weight at most $b(p,W)$. Determine $b(p,W)$, or bound it explicitly.
\end{question}

At $p=2$ the analogue of $b(2,W)$ does not exist for $W\ge12$. The form $\Delta$ has $a_1(\Delta)+a_2(\Delta)=-23$, which is odd, so by Theorem~B it is not congruent modulo $2$ to the character
of any state of $\Sball$.

\subsection*{Organization}
Section~\ref{s:serre} recalls Serre's $p$-adic modular forms, and Section~\ref{s:measures} fixes our conventions for $p$-adic measures and introduces the Lambert measure. Section~\ref{s:heisenberg}
recalls the Heisenberg algebra and computes its characters through the Lambert measure. Sections~\ref{s:mult}, \ref{s:igusa} and~\ref{s:generation} prove the Main Theorem, through
products of Lambert series, Katz's theory of the Igusa tower, and generation. Section~\ref{s:orders} studies orders, proves Theorem~F (\S\ref{ss:existence}), shows that maximality is local, treats lattice vertex operator
algebras, and constructs the maximal orders $\Ssym$ and $S^-$ of $S$, which come from formal groups. Section~\ref{s:witten} proves Theorem~D, Section~\ref{s:p2} treats the prime $2$ and proves Theorems~B and~C, and Section~\ref{s:weights} proves Theorem~E. Appendix~\ref{s:physics} gives the
physical interpretation, and Appendix~\ref{s:checks} lists numerical checks.

\subsection*{Conventions and notation}
Throughout, $p$ is a prime, and any restriction on $p$ is stated where it is needed. Some standard notations share a letter with ours. The Bernoulli number $B_k$ carries a single
numerical index. The boson form $B(a,b)$ takes two functions as arguments, and its value $B_N(c)$ on the pair of indicators of the residue classes of $c$ and $-c$ modulo $N$
carries the level $N$ as an index (Definition~\ref{d:classstate}). The power sum $p_n$ always carries an index and is never a prime. The letter $w$ denotes a wave function or a
formal variable, as stated in each case, and $w_m$ always denotes the shifted Mahler basis. The vacuum is the bold $\vac$, and $1_\Omega$ is the indicator function of a set $\Omega$.

\subsection*{Acknowledgements}

This paper was completed over the course of several months with the aid of AI. The authors worked with various versions of \emph{Claude} by Anthropic and \emph{ChatGPT} from OpenAI. These tools were essential for quickly formulating results, performing extensive computations in VOA theory that have not yet been implemented in existing computer algebra software, and connecting our work to the extensive literature on VOA theory and $p$-adic modular forms. Over time we slowly refined, improved, and enhanced our results, and made them more accessible to a broader audience. The authors take responsibility for any remaining errors or inaccuracies. We also acknowledge two undergraduate students, Owen Chuchman and Paige de Jong, for assisting us in the summer of 2026 and helping us to understand that orders in vertex operator algebras are an important object of study in their own right. Franc also thanks NSERC for support via a Discovery Grant, and Anthropic for support via a research account.

\section{$p$-adic modular forms}\label{s:serre}

This section recalls Serre's $p$-adic modular forms \cite{Serre73}, the target of the character map.

\subsection{Eisenstein series}\label{ss:eisenstein}
For $k\ge0$ and $n\ge1$ let $\sigma_{k}(n)=\sum_{d\mid n}d^{k}$, the sum over the positive divisors of $n$, and let $B_k$ be the $k$-th Bernoulli number.

\begin{dfn}\label{d:eisenstein}
For even $k\ge2$, the \emph{Eisenstein series} of weight $k$ are
\[ G_k=-\frac{B_k}{2k}+\sum_{n\ge1}\sigma_{k-1}(n)\,q^n,\qquad E_k=-\frac{2k}{B_k}\,G_k=1-\frac{2k}{B_k}\sum_{n\ge1}\sigma_{k-1}(n)\,q^n.\]
\end{dfn}

For $k\ge4$ these are modular forms of weight $k$ for $\mathrm{SL}_2(\ZZ)$, and the ring of modular forms of level one with rational coefficients is $\QQ[E_4,E_6]$. The series $E_2$
is quasi-modular, and $\QQ[E_2,E_4,E_6]$ is the ring of quasi-modular forms of level one.

\subsection{Serre's definition}\label{ss:serredef}
Give $\Qp[[q]]$ the sup-norm of the coefficients, $\|\sum a_nq^n\|=\sup_n|a_n|$, which may be infinite. On the subspace of bounded series this is a Banach algebra norm, and its
unit ball is $\Zp[[q]]$.

\begin{dfn}[{\cite[\S1.4]{Serre73}}]\label{d:serre}
A \emph{$p$-adic modular form} is a series $F\in\Qp[[q]]$ that is the limit, for the sup-norm, of a sequence of modular forms $F_i$ of level one with rational coefficients and of
weights $k_i$.
\end{dfn}

\begin{dfn}[{\cite[\S1.4]{Serre73}}]\label{d:weight}
\emph{Serre's weight group} is
\[ X=\Zp\times\ZZ/(p-1)\ZZ\quad(p\text{ odd}),\qquad X=\ZZ_2\quad(p=2),\]
into which $\ZZ$ embeds diagonally. An element of $X$ is \emph{even} if it lies in $2X$. For odd $p$ this means that its component in $\ZZ/(p-1)\ZZ$ is even, and for $p=2$ that it
lies in $2\ZZ_2$. The \emph{weight} of a nonzero $p$-adic modular form $F=\lim F_i$ as in Definition~\ref{d:serre} is the limit of the weights $k_i$ in $X$.
\end{dfn}

The limit exists and does not depend on the sequence \cite[\S1.4, Th\'eor\`eme~2]{Serre73}, and it is even \cite[\S1.4\,(c)]{Serre73}. A $p$-adic modular form of weight $k$
need not have a classical weight, and a sum of forms of different weights is in general not a $p$-adic modular form in the sense of Definition~\ref{d:serre}. The character map
produces such sums, so we work with the ring they span.

\begin{dfn}\label{d:Mp}
Let $\Mp$ be the closure of $\Qp[E_4,E_6]$ in the Banach algebra of bounded series in $\Qp[[q]]$, and let
\[ \Mp^\circ=\Mp\cap\Zp[[q]]\]
be its closed unit ball.
\end{dfn}

The ring $\Mp$ is the closed span of Serre's $p$-adic modular forms of all weights, since each of them is a limit of elements of $\Qp[E_4,E_6]$ and every element of
$\Qp[E_4,E_6]$ is a sum of modular forms of single weights. In this paper ``$p$-adic modular form'' means an element of $\Mp$, and we call the series of Definition~\ref{d:serre} \emph{forms in Serre's sense}.

\subsection{Examples and operators}\label{ss:serreops}
\begin{dfn}\label{d:Vp}
Let $V_p$ be the operator $F(q)\mapsto F(q^p)$ on $\Qp[[q]]$. For an even element $k\ne0$ of $X$ and $n\ge1$ let
\[ \sigma^*_{k-1}(n)=\sum_{\substack{d\mid n\\ p\nmid d}}d^{k-1},\]
the sum over the positive divisors $d$ of $n$ prime to $p$.
\end{dfn}

The powers $d^{k-1}$ make sense because each such $d$ is a $p$-adic unit.

\begin{prop}[Serre]\label{p:serre}
\begin{enumerate}[label=(\roman*)]
\item If $F$ is a form of weight $k$ in Serre's sense, so is $V_pF$ \cite[\S2.1, Th\'eor\`eme~4]{Serre73}. Hence $V_p$ preserves $\Mp$ and $\Mp^\circ$.
\item For every even $k\ne0$ in $X$ there is a form of weight $k$ in Serre's sense,
\[ G^*_k=\tfrac12\zeta^*(1-k)+\sum_{n\ge1}\sigma^*_{k-1}(n)\,q^n,\]
the \emph{$p$-adic Eisenstein series} of weight $k$. Its constant term defines $\zeta^*$ \cite[\S1.6, Th\'eor\`eme~3]{Serre73}. For even integers $k\ge2$, $G^*_k=(1-p^{k-1}V_p)G_k$ \cite[\S2.1, Exemples]{Serre73}.
\item The series $E_2$ is a form of weight $2$ in Serre's sense \cite[\S2.1, Exemples]{Serre73}. Hence $\Qp[E_2,E_4,E_6]\subseteq\Mp$.
\end{enumerate}
\end{prop}

\begin{rmk}\label{r:zetastar}
For even integers $k\ge2$, the constant terms in (ii) give $\zeta^*(1-k)=(1-p^{k-1})\zeta(1-k)$, since $-B_k/k=\zeta(1-k)$. This is the value at $1-k$ of the
Kubota--Leopoldt $p$-adic $L$-function of the $k$-th power of the Teichm\"uller character \cite[Theorem~5.11]{Washington}.
\end{rmk}

\subsection{Lifting from mod $p$}\label{ss:lift}
\begin{lem}\label{l:lift}
Let $\mathcal X$ be a $p$-adically complete $\Zp$-module, let $\Phi\colon\mathcal X\to\Mp$ be a continuous $\Zp$-linear map, and let $Y\subseteq\Mp^\circ$ be a $\Zp$-submodule with
$Y\subseteq\Phi(\mathcal X)+pY$. Then $Y\subseteq\Phi(\mathcal X)$.
\end{lem}
\begin{proof}
Let $y\in Y$. By hypothesis there are $x_0\in\mathcal X$ and $y_1\in Y$ with $y=\Phi(x_0)+py_1$. Repeating this with $y_1$ in place of $y$, and so on, gives $x_i\in\mathcal X$ and $y_n\in Y$ with
$y=\Phi\bigl(\sum_{i<n}p^ix_i\bigr)+p^ny_n$ for every $n$. The series $\sum_ip^ix_i$ converges in $\mathcal X$, and $\|p^ny_n\|\le p^{-n}$. Since $\Phi$ is continuous, $y=\Phi\bigl(\sum_ip^ix_i\bigr)$.
\end{proof}
\section{$p$-adic measures and the Lambert measure}\label{s:measures}

The characters in this paper are computed by one measure on $\Zp$, the Lambert measure, which assigns to each positive integer $\ell$ the weight $n_\ell=q^\ell/(1-q^\ell)$.
This section fixes our conventions for $p$-adic measures and their Amice transforms, introduces the Lambert measure and the quantities built from it, and records the
elementary identities used later. For background see \cite{Robert} and \cite[Ch.~12]{Washington}. Appendix~\ref{s:physics} explains the physical meaning of these objects.

\subsection{Continuous functions and Mahler's theorem}\label{ss:mahler}
Let $\Cont=\Cont(\Zp,\Zp)$ be the $\Zp$-module of continuous functions $g\colon\Zp\to\Zp$, with the sup-norm $\|g\|$. The binomial
polynomials $\binom xn=x(x-1)\cdots(x-n+1)/n!$ map $\ZZ$, and hence $\Zp$, into $\Zp$.

\begin{thm}[Mahler \cite{Mahler}, {\cite[IV.2.4, Theorem~1]{Robert}}]\label{t:mahler}
Every $g\in\Cont$ has a unique expansion $g=\sum_{n\ge0}b_n\binom xn$ with $b_n\in\Zp$ and $b_n\to0$. The coefficients are
$b_n=(\nabla^ng)(0)$, where $(\nabla g)(x)=g(x+1)-g(x)$, and $\|g\|=\sup_n|b_n|$.
\end{thm}

The norm equality gives $b_n\in\Zp$, and uniqueness holds because the values $g(m)=\sum_{n\le m}\binom mnb_n$ at the integers $m\ge0$
determine the $b_n$ recursively. So the binomial polynomials form an orthonormal basis of the Banach space $\Cont\otimes\Qp$. We mostly use the shifted binomial polynomials,
which are the wave functions of the modes $h(-m)$ of the Heisenberg algebra (\S\ref{ss:wave}).

\begin{dfn}\label{d:wm}
For $m\ge1$ let
\[ w_m(x)=\binom{x-1}{m-1}.\]
\end{dfn}

\begin{cor}\label{c:mahler}
Every $g\in\Cont$ has a unique expansion $g=\sum_{m\ge1}a_mw_m$ with $a_m\in\Zp$ and $a_m\to0$. The coefficients are $a_m=(\nabla^{m-1}g)(1)$, and
$\|g\|=\sup_m|a_m|$.
\end{cor}
\begin{proof}
Apply Theorem~\ref{t:mahler} to $x\mapsto g(x+1)$, which has the same norm, and substitute $x-1$ for $x$.
\end{proof}

For a compact open set $\Omega\subseteq\Zp$ we write $1_\Omega\in\Cont$ for its indicator function. For $c\in\Zp$ and $r\ge1$ the indicator
\begin{equation}\label{e:cell}
1_{c+p^r\Zp}(x)=\begin{cases}1&\text{if }x\in c+p^r\Zp,\\ 0&\text{otherwise}\end{cases}
\end{equation}
of the disc $c+p^r\Zp$ depends only on $c$ modulo $p^r$. We usually write $N=p^r$ and $1_{c+N\Zp}$.

\begin{lem}\label{l:stepfn}
For every $g\in\Cont$ there is an $r\ge1$ such that
\[ g\equiv\sum_{c=0}^{p^r-1}g(c)\,1_{c+p^r\Zp}\pmod{p\Cont}.\]
If $g=w_m$, any $r$ with $p^r\ge m$ will do.
\end{lem}
\begin{proof}
Composing $g$ with the reduction map $\Zp\to\Fp$ on values gives a continuous function from $\Zp$ to the discrete set $\Fp$. It is locally constant, and since $\Zp$ is compact it is
constant on every disc $c+p^r\Zp$ for some $r$. This yields the congruence in the Lemma. For $g=w_m$, Lucas' theorem shows that $\binom{x-1}{m-1}\bmod p$ depends only on the last $r$ base-$p$ digits of $x-1$
once $p^r>m-1$.
\end{proof}

\subsection{Measures and the Amice transform}\label{ss:amice}
Throughout, $\mathcal O$ denotes a $p$-adically complete ring, for us usually $\Zp$ or $\Zp[[q]]$, with the sup-norm of coefficients in the latter case.

\begin{dfn}\label{d:measure}
A \emph{measure} on $\Zp$ with values in $\mathcal O$ is a $\Zp$-linear map $\mu\colon\Cont\to \mathcal O$ that is continuous for the sup-norm on $\Cont$. We write
\[ \int g\,d\mu=\mu(g),\qquad \mu(\Omega)=\mu(1_\Omega)\quad(\Omega\subseteq\Zp\text{ compact open}),\]
and $\Meas(\Zp,\mathcal O)$ for the $\mathcal O$-module of $\mathcal O$-valued measures. The \emph{Mahler coefficients} of $\mu$ are the integrals $\int w_m\,d\mu$, $m\ge1$. The \emph{Dirac measure} at
$a\in\Zp$ is $\delta_a(g)=g(a)$, for $w\in\Cont$ the measure $w\mu$ is $g\mapsto\mu(wg)$, and the \emph{convolution} of $\mu,\nu\in\Meas(\Zp,\mathcal O)$ is the measure
$\mu*\nu\colon g\mapsto\int\bigl(\int g(x+y)\,d\nu(y)\bigr)d\mu(x)$.
\end{dfn}

In the convolution the inner integral is a continuous $\mathcal O$-valued function of $x$. Mahler's theorem and its proof hold for functions with values in any $p$-adically complete and
separated abelian group, such as $\mathcal O$, and $\mu$ extends $\mathcal O$-linearly to such functions through their expansions $\sum_nb_n\binom xn$ with $b_n\in \mathcal O$, $b_n\to0$.

By Corollary~\ref{c:mahler} a measure is the same as the sequence of its Mahler coefficients, which may be arbitrary elements of $\mathcal O$. The
integral of $g=\sum a_mw_m$ is the convergent sum $\sum a_m\int w_m\,d\mu$. By Lemma~\ref{l:stepfn}, a measure is also determined by its values on discs,
through the \emph{Riemann sums}
\[ \int g\,d\mu=\lim_{r\to\infty}\sum_{c=0}^{p^r-1}g(c)\,\mu(c+p^r\Zp),\]
and modulo $p$ every integral is a finite Riemann sum.

\begin{dfn}\label{d:amice}
Let $u$ be a variable, $T=u-1$, and $\theta_u=u\frac{d}{du}$, and similarly $\theta_z=z\frac d{dz}$ for a variable $z$. For $u$ in a $p$-adically complete $\mathcal O$-algebra with $u-1$
topologically nilpotent, or in $\mathcal O[[T]]$, the function $x\mapsto u^x=\sum_n\binom xn(u-1)^n$ is continuous on $\Zp$. The \emph{Amice transform} of $\mu\in\Meas(\Zp,\mathcal O)$ is
\[ \Amice_\mu(u)=\int u^x\,d\mu(x)=\sum_{n\ge0}\Bigl(\int\tbinom xn\,d\mu\Bigr)T^n\ \in \mathcal O[[T]].\]
\end{dfn}

\begin{thm}[Amice \cite{Amice}, {\cite[\S12.2, and Proposition~12.7 for $\theta_u$]{Washington}}]\label{t:amice}
The map $\mu\mapsto\Amice_\mu$ is an isomorphism of $\mathcal O$-modules $\Meas(\Zp,\mathcal O)\to \mathcal O[[T]]$. It carries convolution of measures to multiplication of
power series, the Dirac measure at $a\in\Zp$ to $u^a$, and multiplication of a measure by the function $x$ to $\theta_u$ applied to its transform.
\end{thm}

The first statement is Theorem~\ref{t:mahler} read in the dual basis. The others are immediate from $\int u^x\,d(\mu*\nu)=\int\!\!\int u^{x+y}\,d\mu\,d\nu$ and $\theta_u u^x=xu^x$.

\begin{dfn}\label{d:wtheta}
For $w=\sum b_n\binom xn\in\Cont$ put
\begin{equation}\label{e:wtheta}
w(\theta_u)=\sum_{n\ge0}b_n\binom{\theta_u}{n},\qquad \binom{\theta_u}{n}=u^n\partial_T^{(n)},
\end{equation}
where $\partial_T^{(n)}$ is the $n$-th Hasse derivative in $T=u-1$, the $\mathcal O$-linear operator with $\partial_T^{(n)}T^k=\binom knT^{k-n}$. Over $\Qp$ it is $\frac1{n!}\frac{d^n}{du^n}$.
\end{dfn}

The second formula in \eqref{e:wtheta} follows by induction from $u^{n+1}\frac{d^{n+1}}{du^{n+1}}=u^n\frac{d^n}{du^n}(\theta_u-n)$. Since Hasse derivatives are integral, it shows
that $\binom{\theta_u}n$ maps $\mathcal O[[T]]$ to itself. As $b_n\to0$, the series $w(\theta_u)F$ then converges for every $F\in \mathcal O[[T]]$. Multiplication by a continuous function becomes a
function of $\theta_u$. Indeed, $\binom{\theta_u}nu^x=\binom xnu^x$, so
\begin{equation}\label{e:wthetaeigen}
w(\theta_u)\,u^x=w(x)\,u^x,\qquad w(\theta_u)\Amice_\mu=\Amice_{w\mu}.
\end{equation}

\begin{rmk}[Fourier theory]\label{r:fourier}
Theorem~\ref{t:amice} is the $p$-adic Fourier transform. The Amice transform $\Amice_\mu$ is a function on the open unit disc around $1$, which is
the formal multiplicative group $\Gmh$, and the functions $u\mapsto u^x$, $x\in\Zp$, are exactly its characters. So $\Zp$ and $\Gmh$ are dual to one another, and the
Amice transform takes measures on $\Zp$ to functions on $\Gmh$. Under it, multiplication by a continuous function $w$ becomes the translation-invariant
operator $w(\theta_u)$. The $\Zp$-span of the operators $\binom{\theta_u}n$ is the algebra $\Dist(\Gmh)$ of invariant differential operators on $\Gmh$, and
\eqref{e:wtheta} identifies it with the integer-valued polynomials, and its completion with $\Cont$. The same theory for Lubin--Tate groups in place of $\Gmh$ is
developed in \cite{ST01}.
\end{rmk}

\begin{dfn}\label{d:operations}
We shall use the following two operations on $\Cont$. For $b\in\Zp$ let $\mathsf m_b\colon\Zp\to\Zp$ be multiplication by $b$.
\begin{enumerate}[label=(\roman*)]
\item \emph{Pullback} along $\mathsf m_b$ is $\mathsf m_b^*g=g(b\,\cdot)$. For a unit $b$ it is invertible.
\item \emph{Extension by zero} along $\mathsf m_b$, for $b\ne0$, is $(\mathsf m_b)_!g$, where $\bigl((\mathsf m_b)_!g\bigr)(x)=g(x/b)$ if $x\in b\Zp$ and $0$ otherwise. We write
$\mathsf e=(\mathsf m_p)_!$.
\end{enumerate}
\end{dfn}

\begin{lem}\label{l:extzerodisc}
Let $c\in\Zp$, $r\ge1$ and $b\in\Zp^\times$. Then $\mathsf e$ maps $1_{c+p^r\Zp}$ to $1_{pc+p^{r+1}\Zp}$, and $\mathsf m_b^*$ maps $1_{c+p^r\Zp}$ to $1_{b^{-1}c+p^r\Zp}$.
\end{lem}
\begin{proof}
For $x\in p\Zp$, $x/p\in c+p^r\Zp$ if and only if $x\in pc+p^{r+1}\Zp$, and this disc lies in $p\Zp$. Similarly $bx\in c+p^r\Zp$ if and only if $x\in b^{-1}c+p^r\Zp$.
\end{proof}

\subsection{The Lambert measure}\label{ss:lambert}
\begin{dfn}\label{d:lambert}
For $\ell\ge1$ the \emph{occupation number} of $\ell$ is
\[ n_\ell=\frac{q^\ell}{1-q^\ell}\in\ZZ[[q]].\]
For $k\ge0$ put $s_k=\sum_{n\ge1}\sigma_k(n)\,q^n$, with $\sigma_k$ as in \S\ref{ss:eisenstein}.
The \emph{Lambert measure} $\Lam\in\Meas(\Zp,\Zp[[q]])$ is
\[ \Lam(g)=\sum_{\ell\ge1}g(\ell)\,n_\ell=\sum_{n\ge1}\Bigl(\sum_{d\mid n}g(d)\Bigr)q^n\qquad(g\in\Cont).\]
\end{dfn}

So $\Lam$ is the sum over $\ell\ge1$ of the point masses at $\ell$, weighted by $n_\ell$. For the Heisenberg algebra of \S\ref{s:heisenberg}, $n_\ell$ is the mean number of
factors $h(-\ell)$ in a monomial under the normalized weight $q^{L(0)}/\Tr q^{L(0)}$ (Lemma~\ref{l:osc} with $a=b=1$). In physics this is the Bose--Einstein occupation number
of the mode $h(-\ell)$ at temperature $1/\beta$, with $q=e^{-\beta}$ (\S\ref{ss:thermal}).

\begin{prop}\label{p:lambert}
The Lambert measure $\Lam$ is well defined. Moreover, the following properties hold.
\begin{enumerate}[label=(\roman*)]
\item \emph{Moments.} For $k\ge0$,
\[ \int x^k\,d\Lam=s_k.\]
For odd $k$, $s_k$ is a multiple of $E_{k+1}-1$, and in particular $s_1=(1-E_2)/24$. For odd $k$, $\int x^k1_{\Zp^\times}d\Lam$ is the non-constant part of the $p$-adic Eisenstein series $G^*_{k+1}$ of Proposition~\ref{p:serre}(ii).
\item If $g$ is odd, then $\Lam(g)$ is a $p$-adic modular form with coefficients in $\Zp$.
\item \emph{Distribution relation.} $\Lam(\mathsf eg)=V_p\Lam(g)$.
\end{enumerate}
\end{prop}
\begin{proof}
Each coefficient of $\Lam(g)$ is a finite sum of values of $g$, so $\Lam$ is $\Zp$-linear with $\|\Lam(g)\|\le\|g\|$, hence a measure. 

(i) The formula
$\Lam(g)=\sum_n\bigl(\sum_{d\mid n}g(d)\bigr)q^n$ gives $\int x^k\,d\Lam=s_k$ and $\int x^k1_{\Zp^\times}d\Lam=\sum_n\sigma^*_k(n)q^n$. For odd $k$, Definition~\ref{d:eisenstein}
gives $E_{k+1}=1-\frac{2(k+1)}{B_{k+1}}s_k$, and $B_2=\frac16$ gives $s_1=(1-E_2)/24$. The last statement is Proposition~\ref{p:serre}(ii) for the weight $k+1$.

(ii) Theorem~\ref{t:mahler} gives integer-valued polynomials $Q_s\to g$, and since $g$ is odd, also the odd polynomials
$\frac12(Q_s(x)-Q_s(-x))\to g$ (for $p=2$ the error is at most $2\|Q_s-g\|$). By (i), $\Lam$ maps an odd polynomial to a $\Qp$-combination of the $s_k$ with
$k$ odd, which lie in $\Mp$ by Proposition~\ref{p:serre}(iii) and Definition~\ref{d:eisenstein}. Since $\Lam$ is continuous and $\Mp$ is closed, $\Lam(g)\in\Mp$, and its coefficients lie in $\Zp$.

(iii) $\sum_{d\mid n}(\mathsf eg)(d)=\sum_{d\mid n,\,p\mid d}g(d/p)$, which is $0$ if $p\nmid n$ and $\sum_{d'\mid n/p}g(d')$ if $p\mid n$.
\end{proof}

\begin{rmk}[Relation to Katz's Eisenstein measure]\label{r:katzeis}
For odd $g$, $\Lam(g)$ is the Eisenstein pseudo-distribution $H$ of \cite{Katz77} without its constant term. Here $H$ is defined by $H(x^kf)=G_{k+1,f}$ \cite[(3.3.1)]{Katz77},
and at level one the $q$-expansion of $2H(g)$ is a constant plus $\sum_nq^n\sum_{d\mid n}(g(d)-g(-d))$ \cite[(3.3.6)]{Katz77}. The constant terms make $H$ a pseudo-distribution
only, and its regularizations restricted to units are the Eisenstein measures of \cite[(3.4.1)]{Katz77}. Without the constant terms, $\Lam$ is a measure on all of $\Zp$, and it
computes characters of the Heisenberg algebra (\S\ref{ss:wick}), where constant terms of Eisenstein series come only from multiples of the vacuum.
\end{rmk}

\subsection{The boson measure}\label{ss:bosonmeasure}
The measure that computes characters (Proposition~\ref{p:wick}) is the image of $\Lam$ under $x\mapsto\pm x$, weighted by $x$. The weight $\ell$ is the commutator
$[h(\ell),h(-\ell)]$ of the two modes of the Heisenberg field, the free boson, at momentum $\pm\ell$ (Appendix~\ref{s:physics}).

\begin{dfn}\label{d:boson}
The \emph{boson measure} $\mu_B\in\Meas(\Zp,\Zp[[q]])$ and the \emph{boson form} $B$ on $\Cont$ are
\begin{align}
\int g\,d\mu_B&=\int x\bigl(g(x)+g(-x)\bigr)\,d\Lam(x)=\sum_{\ell\ge1}\ell\,n_\ell\,\bigl(g(\ell)+g(-\ell)\bigr),\notag\\
B(a,b)&=\int a(x)\,b(-x)\,d\mu_B(x)=\sum_{\ell\ge1}\ell\,n_\ell\bigl(a(\ell)b(-\ell)+a(-\ell)b(\ell)\bigr).\label{e:B}
\end{align}
\end{dfn}

The next result shows, among other things, that the Amice transform of $\mu_B$ is a sum of multiplicative translates of the rational function
\begin{equation}\label{e:P}
P(u)=\frac u{(1-u)^2}.
\end{equation}
\begin{prop}\label{p:images}
\begin{enumerate}[label=(\roman*)]
\item The measure $\mu_B$ is even. The form $B$ is symmetric and continuous, and takes values in $\Mp^\circ$.
\item In $\ZZ[u,u^{-1}][[q]]$,
\[ \Amice_{\mu_B}(u)=\sum_{\ell\ge1}\ell\,n_\ell\,(u^\ell+u^{-\ell})=\sum_{n\ge1}\bigl(P(q^nu)+P(q^nu^{-1})\bigr).\]
\item As rational functions, $P(q^nu^{-1})=P(q^{-n}u)$. So, termwise as rational functions,
\[ \Amice_{\mu_B}(u)=\sum_{n\ne0}P(q^nu),\]
and (ii) is the expansion of this sum that converges in $\ZZ[u,u^{-1}][[q]]$.
\end{enumerate}
\end{prop}
\begin{proof}
(i) Evenness and symmetry are clear from the definition, and continuity follows from that of $\Lam$. The integrand $x\bigl(a(x)b(-x)+a(-x)b(x)\bigr)$ is odd, so
Proposition~\ref{p:lambert}(ii) applies. 

(ii) The first equality is the definition. For $n\ge1$, $P(q^nu)=\sum_{k\ge1}k\,q^{nk}u^k$ and $P(q^nu^{-1})=\sum_{k\ge1}k\,q^{nk}u^{-k}$.
Summing over $n\ge1$ gives $\sum_kk\,n_k(u^k+u^{-k})$. 

(iii) Since $P(1/s)=P(s)$, we have $P(q^nu^{-1})=P(q^{-n}u)$.
\end{proof}

\subsection{An addition law for the occupation numbers}\label{ss:detailedbalance}
The occupation numbers satisfy a quadratic identity, the degenerate chord relation of an elliptic curve (Remark~\ref{r:chordtate}), which will be used in \S\ref{s:mult}. In
physics it is the identity of detailed balance (\S\ref{ss:thermal}).

\begin{dfn}\label{d:nbar}
The \emph{odd occupation} $\check n\colon\ZZ\smallsetminus\{0\}\to\ZZ[[q]]$ is the odd extension of $n$, so $\check n(\ell)=n_\ell$ and $\check n(-\ell)=-n_\ell$ for $\ell\ge1$.
\end{dfn}

\begin{lem}[Addition law (detailed balance)]\label{l:db}
For $a,b\ge1$,
\[ n_an_b=n_{a+b}\,(1+n_a+n_b).\]
Equivalently, if $x,y,z$ are nonzero integers with $x+y+z=0$, then
\[ \check n(x)\check n(y)+\check n(y)\check n(z)+\check n(z)\check n(x)=n_{\max(|x|,|y|,|z|)}.\]
\end{lem}
\begin{proof}
A direct computation gives
\[ 1+n_a+n_b=\frac{1-q^{a+b}}{(1-q^a)(1-q^b)},\]
so the right side of the first identity is $q^{a+b}/\bigl((1-q^a)(1-q^b)\bigr)=n_an_b$. 

For the second identity, the
left side is even under $(x,y,z)\mapsto(-x,-y,-z)$, so we may assume two of the three are positive, say $x,y>0$ and $z=-(x+y)$. Then the left side is
$n_xn_y-n_{x+y}(n_x+n_y)$, which is $n_{x+y}$ by the first identity.
\end{proof}

\subsection{Residue classes, Lambert series, and the eta invariant}\label{ss:cells}
\begin{dfn}\label{d:cell}
Let $N\ge2$ be an integer, and let $d$ be an integer with $d\not\equiv0\pmod N$. The \emph{Lambert series} and the \emph{occupation sum} of the residue class $d+N\ZZ$ are
\begin{align*} 
\Lam_N(d)&=\sum_{x\in d+N\ZZ}\check n(x)=\sum_{\substack{\ell\ge1\\ \ell\equiv d\ (N)}}n_\ell-\sum_{\substack{\ell\ge1\\ \ell\equiv -d\ (N)}}n_\ell,\\
P_N(d)&=\sum_{x\in d+N\ZZ}n_{|x|}(1+n_{|x|}).
\end{align*}
We call $N$ the \emph{level} of $\Lam_N(d)$ and $P_N(d)$.
\end{dfn}

The class $d+N\ZZ$ contains nonzero integers of both signs. In a sum over the $\ell\ge1$ with $\ell\equiv\pm d\pmod N$, each $\ell$ is counted twice when $2d\equiv0\pmod N$, in
accordance with the sum over $x\in d+N\ZZ$. Up to their constant terms, the Lambert series are weight-one Eisenstein series.

\begin{dfn}[{\cite[(2.7.17)]{Katz77}}]\label{d:katzG1}
Let $g\colon\ZZ/N\ZZ\to\QQ$ be odd, that is, $g(-a)=-g(a)$. The \emph{weight-one Eisenstein series} attached to $g$ is
\[ G_{1,g}=\tfrac12L(0,g)+\sum_{n\ge1}\Bigl(\sum_{m\mid n}g(m)\Bigr)q^n,\qquad L(0,g)=-\frac1N\sum_{a=1}^{N-1}a\,g(a).\]
\end{dfn}

The constant $L(0,g)$ is the value at $s=0$ of $L(s,g)=\sum_{n\ge1}g(n)n^{-s}$. The series $G_{1,g}$ is a modular form of weight one on $\Gamma_1(N)$ \cite[\S2.7]{Katz77}.

\begin{prop}\label{p:lambertseries}
Let $d$ be an integer with $d\not\equiv0\pmod N$. The sums defining $\Lam_N(d)$ and $P_N(d)$ converge in $\ZZ[[q]]$.
Moreover, the following properties hold.
\begin{enumerate}[label=(\roman*)]
\item The series $\Lam_N(d)$ is odd in $d$, and $P_N(d)$ is even in $d$. Explicitly
\[ P_N(d)=\sum_{\substack{\ell\ge1\\ \ell\equiv\pm d\ (N)}}\frac{q^\ell}{(1-q^\ell)^2}=\sum_{\substack{\ell\ge1\\ \ell\equiv\pm d\ (N)}}P(q^\ell).\]
\item If $N=p^r$, the Lambert series is the integral against $\Lam$ of the odd function $1_{d+N\Zp}-1_{-d+N\Zp}$,
\[ \Lam_N(d)=\Lam(1_{d+N\Zp}-1_{-d+N\Zp}).\]
It is a $p$-adic modular form with coefficients in $\Zp$, and $\Lam_N(d)=G_{1,g}-\frac12L(0,g)$ for $g=1_{d+N\ZZ}-1_{-d+N\ZZ}$ on $\ZZ/N\ZZ$.
\item \emph{Refinement.}
\begin{equation}\label{e:refine}
\Lam_N(d)=\sum_{k=0}^{p-1}\Lam_{pN}(d+kN).
\end{equation}
\end{enumerate}
\end{prop}
\begin{proof}
The terms indexed by $x$ in both sums are divisible by $q^{|x|}$, and only finitely many $x$ in $d+N\ZZ$ have $|x|$ below any given bound, so the sums converge $q$-adically.

Part (i) is immediate from the definition, since $n_{|x|}(1+n_{|x|})=q^{|x|}/(1-q^{|x|})^2$. 

For (ii), Definition~\ref{d:lambert} gives
$\Lam(1_{d+N\Zp}-1_{-d+N\Zp})=\sum_{\ell\equiv d}n_\ell-\sum_{\ell\equiv-d}n_\ell$, which is $\Lam_N(d)$. The function $1_{d+N\Zp}-1_{-d+N\Zp}$ is odd, so the second
statement is Proposition~\ref{p:lambert}(ii), and the third follows by comparing coefficients with Definition~\ref{d:katzG1}. 

For (iii), sort the $\ell\equiv d\pmod N$ by their classes modulo $pN$.
\end{proof}

\begin{dfn}\label{d:eta}
For $0<d<N$, the \emph{eta invariant} of the residue class $d+N\ZZ$ is
\[ \eta_N(d)=1-\frac{2d}N=-2\bar B_1(d/N),\]
where $\bar B_1(x)=x-\lfloor x\rfloor-\frac12$ is the periodic first Bernoulli function.
\end{dfn}

The name is that of the eta invariant, a measure of spectral asymmetry, of an operator whose eigenvalues are the integers $d+N\ZZ$ (\S\ref{ss:eta}).

For $g=1_{d+N\ZZ}-1_{-d+N\ZZ}$, Definition~\ref{d:katzG1} gives $L(0,g)=\eta_N(d)$, so $G_{1,g}=\Lam_N(d)+\frac12\eta_N(d)$. The constant term $\frac12\eta_N(d)$ is the
regularized value of $\sum_{x\in d+N\ZZ}\frac12\sgn(x)$ (\S\ref{ss:eta}). It determines the signs in the chord identity (\S\ref{s:mult}), which is why we have introduced it as an invariant, even though it is a simple linear function of $d$.
\section{The Heisenberg algebra}\label{s:heisenberg}

This section recalls the $p$-adic Heisenberg algebra and its character map (\S\ref{ss:heis}), expresses states through their wave functions (\S\ref{ss:wave}),
computes characters by Wick's formula and reduces them modulo $p$ to products of Lambert series (\S\ref{ss:wick}). Appendix~\ref{s:physics} explains these objects
through the free boson.

\subsection{The algebra and its character map}\label{ss:heis}
Let $S=\Qp[h(-1),h(-2),\dots]\vac$ be the Fock space of the rank-one Heisenberg Lie algebra (the state space of the free boson, Appendix~\ref{s:physics}), $[h(m),h(n)]=m\delta_{m+n,0}$, with $h(n)\vac=0$ for $n\ge0$.
Its vertex operator algebra structure \cite[\S\S3.5 and~4.7]{Kac} has $Y(h(-1)\vac,z)=h(z)=\sum_nh(n)z^{-n-1}$, and the field of $h(-m)\vac$ is $\partial^{(m-1)}h(z)$, where
$\partial^{(k)}=\frac1{k!}\frac{d^k}{dz^k}$. The field of a monomial is the normally ordered product of the fields of its factors. The Virasoro element is
$\omega=\frac12h(-1)^2\vac$, so $L(0)h(-m_1)\cdots h(-m_k)\vac=(m_1+\dots+m_k)h(-m_1)\cdots h(-m_k)\vac$ (in physics $L(0)$ is the energy, \S\ref{ss:fields}), and $L(-1)$ is translation, acting on $S$
as the derivation with $L(-1)h(-m)\vac=m\,h(-m-1)\vac$. Vertex-algebra papers often write $M(1)$ for $S$. We keep the letter $S$ of \cite{FM23}.

\begin{dfn}\label{d:fockorder}
The \emph{Fock order} (an order in the sense of \S\ref{s:orders}) is $S_{\Zp}=\Zp[h(-1),h(-2),\dots]\vac$. We give $S$ the sup-norm of the monomial basis, and write $\Shat$ for the completion and $\Sball$ for its closed unit ball.
\end{dfn}

So $\Shat$ consists of the series $\sum_Ia_Ih_I$ over monomials $h_I$ with $a_I\to0$, and $\Sball$ of those with all $a_I\in\Zp$. All modes of elements of $S_{\Zp}$ preserve
$S_{\Zp}$, since the field of $h(-m)\vac$ has the integer coefficients $\binom{-n-1}{m-1}$ and $h(n)=n\,\partial/\partial h(-n)$ for $n\ge1$. So they extend continuously, and $\Shat$ is a $p$-adic vertex operator algebra \cite[Proposition~9.5 and its proof]{FM23}. Other integral structures on $S$ are the subject of \S\ref{s:orders}.

\begin{dfn}\label{d:character}
For homogeneous $v$ of weight $k$ the \emph{zero mode} is $o(v)=v(k-1)$, extended linearly to $S$. The \emph{normalized character} is
\[ f(v)=\frac{\Tr_S\,o(v)\,q^{L(0)}}{\Tr_S\,q^{L(0)}}.\]
\end{dfn}

Since $h\mapsto-h$ is an automorphism of $S$, $f$ vanishes on monomials with an odd number of factors. Recall the ring $\Mp$ of $p$-adic modular forms and its unit ball
$\Mp^\circ$ from Definition~\ref{d:Mp}.

\begin{thm}[Franc--Mason]\label{t:FM}
For every prime $p$, $f$ extends to a continuous $\Qp$-linear map $f\colon\Shat\to\Mp$, with $f(\Sball)\subseteq\Mp^\circ$.
\end{thm}
\begin{proof}
This is \cite[Theorem~9.7]{FM23}, stated there for odd $p$. The argument works for every $p$. For $v\in S_{\Zp}$, $o(v)$ preserves $S_{\Zp}$, so its graded traces lie in $\Zp$,
and division by $\Tr_Sq^{L(0)}=\prod_n(1-q^n)^{-1}$ preserves $\Zp[[q]]$. So $f$ is continuous and $f(\Sball)\subseteq\Zp[[q]]$. The algebraic image is $\Qp[E_2,E_4,E_6]$
\cite[Theorem~1(b)]{DMN}, and $E_2\in\Mp$ by Proposition~\ref{p:serre}(iii). Since $\Mp$ is closed, $f(\Shat)\subseteq\Mp$.
\end{proof}

\subsection{Wave functions}\label{ss:wave}
We call the closure in $\Shat$ of the span of the states $h(-m)\vac$, $m\ge1$, the \emph{completed one-particle space}, since its elements are linear in the modes $h(-m)$
and a factor $h(-m)$ of a monomial is a particle of the free boson (Appendix~\ref{s:physics}). By Corollary~\ref{c:mahler} the
functions $w_m$ of Definition~\ref{d:wm} form an orthonormal basis of $\Cont$, as the states $h(-m)\vac$ do of the completed one-particle space.

\begin{dfn}\label{d:wave}
For $w=\sum_ma_mw_m\in\Cont$ put
\[ h(w)=\sum_{m\ge1}a_m\,h(-m),\]
and call $w$ the \emph{wave function} of the state $h(w)\vac$.
\end{dfn}

\begin{lem}\label{l:hw}
\begin{enumerate}[label=(\roman*)]
\item The map $w\mapsto h(w)\vac$ is an isometry from $\Cont$ onto the unit ball of the completed one-particle space, and $h(w_m)=h(-m)$.
\item For $w_1,\dots,w_k\in\Cont$ the state $h(w_1)\cdots h(w_k)\vac$ is a convergent series in $\Sball$, multilinear and continuous in the $w_i$.
\item Every element of $\Sball$ is a convergent sum of such states.
\end{enumerate}
\end{lem}
\begin{proof}
Part (i) holds because both families are orthonormal bases. For (ii), expand each $w_i$ in the basis $w_m$. The product is a sum of monomials with coefficients in $\Zp$ that tend to
$0$, and its norm is at most $\prod_i\|w_i\|$. Part (iii) holds because the monomials $h(-m_1)\cdots h(-m_k)\vac$ are such states.
\end{proof}

The next theorem shows that the values of the wave function are the coefficients of the field of the state. Put
\[ \psi(z)=z\,h(z)=\sum_{k\in\ZZ}h(-k)\,z^k,\qquad Y_G(v,u)=Y\bigl(u^{L(0)}v,u-1\bigr),\]
the second being the vertex operator of $v$ in the multiplicative coordinate $u$ \cite[Proposition~5.8]{Li11}. For $v$ of weight $k$,
\begin{equation}\label{e:zeromode}
Y(z^{L(0)}v,z)=\sum_{n\in\ZZ}v(n+k-1)\,z^{-n},\qquad o(v)=[z^0]\,Y(z^{L(0)}v,z),
\end{equation}
and $\psi(z)=Y(z^{L(0)}h(-1)\vac,z)$. In physics $Y(z^{L(0)}v,z)$ is the field of $v$ on the cylinder $\mathbf C^\times$ (\S\ref{ss:fields}).

\begin{thm}[Fields of states]\label{t:fields}
Let $w\in\Cont$. Then
\[ Y\bigl(z^{L(0)}h(w)\vac,z\bigr)=w(\theta_z)\,\psi(z)=\sum_{\ell\in\ZZ}w(\ell)\,h(-\ell)\,z^\ell.\]
In the multiplicative coordinate, with $\Phi(u)=Y_G(h(-1)\vac,u)=u\,h(u-1)$,
\[ Y_G(h(w)\vac,u)=w(\theta_u)\,\Phi(u).\]
\end{thm}
\begin{proof}
For $w=w_m$, the coefficient of $h(n)$ in $Y(z^{L(0)}h(-m)\vac,z)=z^m\partial^{(m-1)}h(z)$ is $\binom{-n-1}{m-1}z^{-n}=w_m(-n)z^{-n}$. This is the first formula for $w_m$, and it
equals $w_m(\theta_z)\psi(z)$ by \eqref{e:wthetaeigen}. The general case follows by linearity and continuity, coefficientwise in $z$. For $Y_G$, let $g$ be an element of a complete
ring with $g-1$ topologically nilpotent, and let
\[ |g\rangle=Y_G(h(-1)\vac,g)\vac=\sum_{\ell\ge1}g(g-1)^{\ell-1}h(-\ell)\vac.\]
Its wave function is $\sum_mg(g-1)^{m-1}\binom{x-1}{m-1}=g\cdot g^{x-1}=g^x$. Moreover $Y_G(|g\rangle,u)=\Phi(gu)$. Indeed, with $a=h(-1)\vac$, since $Y(a,x_0)\vac=e^{x_0L(-1)}a$ and
$u^{L(0)}L(-1)u^{-L(0)}=u\,L(-1)$,
\begin{align*}
Y_G(|g\rangle,u)&=Y\bigl(u^{L(0)}e^{(g-1)L(-1)}g^{L(0)}a,\,u-1\bigr)\\
&=Y\bigl(e^{u(g-1)L(-1)}(gu)^{L(0)}a,\,u-1\bigr)=Y\bigl((gu)^{L(0)}a,\,gu-1\bigr)
\end{align*}
as formal series in $g-1$. Expand both sides in powers of $g-1$. On the left $g^x=\sum_n\binom xn(g-1)^n$, and on the right, by Taylor's theorem,
$\Phi(gu)=\sum_n(g-1)^n\binom{\theta_u}n\Phi(u)$. Comparing coefficients gives $Y_G(h(\binom xn)\vac,u)=\binom{\theta_u}n\Phi(u)$, and linearity and continuity give the claim, coefficientwise in $u-1$.
\end{proof}

So $w(\ell)$ is the coefficient of the mode $h(-\ell)$ in the field of $h(w)\vac$, the variable $x$ of a wave function is the momentum, and multiplication by $x$ comes from a
derivation of $S$.

\begin{lem}[Total momentum]\label{l:Lm1}
Let $L[-1]=L(-1)+L(0)$. Then $L[-1]$ is a derivation of the commutative algebra $S$, and $L[-1]h(w)\vac=h(xw)\vac$.
\end{lem}
\begin{proof}
Both $L(-1)$ and $L(0)$ are derivations of $S$. On one particle, $L[-1]h(-m)\vac=m\,h(-m-1)\vac+m\,h(-m)\vac$, whose wave function is
$m\bigl(\binom{x-1}m+\binom{x-1}{m-1}\bigr)=m\binom xm=x\binom{x-1}{m-1}$.
\end{proof}

The operator $L[-1]$ is the translation operator of Zhu's second vertex operator algebra structure, with $k=1$ in the display before \cite[(4.2.8)]{Zhu}. It is the total
momentum of the free boson (\S\ref{ss:totalmom}).

\subsection{Wick's formula and residue classes}\label{ss:wick}
\begin{dfn}\label{d:hafnian}
For a symmetric array $(b_{ij})_{1\le i,j\le k}$ the \emph{Hafnian} $\Haf(b_{ij})$ is the sum, over all partitions of $\{1,\dots,k\}$ into pairs, of the product of the
entries $b_{ij}$ over the pairs.
\end{dfn}

The Hafnian is $0$ for odd $k$. The space $S$ is the tensor product $\bigotimes_{\ell\ge1}\Qp[h(-\ell)]$, and $q^{L(0)}=\prod_\ell q^{\ell\nu_\ell}$, where $\nu_\ell$ counts the
factors $h(-\ell)$. So traces factor over $\ell$, and each factor is a trace on the polynomial ring $\Qp[h(-\ell)]$. Recall the occupation numbers $n_\ell=q^\ell/(1-q^\ell)$ of
Definition~\ref{d:lambert}.

\begin{lem}[One mode]\label{l:osc}
Let $\ell\ge1$, $a,b\ge0$ and $y=q^\ell$. On $\Qp[h(-\ell)]\vac$,
\[ \frac{\Tr\bigl(h(-\ell)^ah(\ell)^b\,y^{\nu_\ell}\bigr)}{\Tr\,y^{\nu_\ell}}=\delta_{ab}\,a!\,\bigl(\ell\,n_\ell\bigr)^a.\]
\end{lem}
\begin{proof}
Since $h(\ell)=\ell\,\partial/\partial h(-\ell)$, we have $h(\ell)^bh(-\ell)^n\vac=\ell^b\frac{n!}{(n-b)!}h(-\ell)^{n-b}\vac$. So $h(-\ell)^ah(\ell)^b$ shifts the degree by $a-b$, and
has trace zero unless $a=b$. For $a=b$ its diagonal entries are $\ell^aa!\binom na$, and $\sum_n\binom nay^n=y^a/(1-y)^{a+1}$. Dividing by $\Tr\,y^{\nu_\ell}=1/(1-y)$ gives
$a!\,\ell^a\bigl(y/(1-y)\bigr)^a$.
\end{proof}

Recall the form $B$ of \eqref{e:B}.

\begin{prop}[Wick formula]\label{p:wick}
For $w_1,\dots,w_k\in\Cont$, $f\bigl(h(w_1)\cdots h(w_k)\vac\bigr)=\Haf\bigl(B(w_i,w_j)\bigr)$. In particular $f(h(a)h(b)\vac)=B(a,b)$.
\end{prop}
\begin{proof}
By continuity it suffices to take $w_i=w_{m_i}$. The vertex operator of $v=h(-m_1)\cdots h(-m_k)\vac$ is the normally ordered product of the
$\partial^{(m_i-1)}h(z)=\sum_j\binom{-j-1}{m_i-1}h(j)z^{-j-m_i}$, so
\[ o(v)=\sum_{j_1+\dots+j_k=0}\ \prod_iw_{m_i}(-j_i)\ {:}h(j_1)\cdots h(j_k){:}\,.\]
Terms with some $j_i=0$ vanish on $S$. By Lemma~\ref{l:osc}, the normalized trace of a normally ordered monomial is the product over $\ell$ of the one-oscillator traces, and the
factor $a!$ counts the bijections between the $a$ factors $h(-\ell)$ and the $a$ factors $h(\ell)$. Over all $\ell$ these bijections assemble into the perfect matchings of
$\{1,\dots,k\}$ that pair each $i$ having $j_i=-\ell$ with some $i'$ having $j_{i'}=\ell$. A pair $\{i,i'\}$ contributes
$\sum_{\ell\ge1}\ell n_\ell\bigl(w_{m_i}(\ell)w_{m_{i'}}(-\ell)+w_{m_i}(-\ell)w_{m_{i'}}(\ell)\bigr)=B(w_{m_i},w_{m_{i'}})$, and summing over matchings gives the Hafnian.
\end{proof}

Proposition~\ref{p:wick} is Wick's theorem for the thermal state \cite{Gaudin} (\S\ref{ss:thermal}).

\begin{dfn}\label{d:twopoint}
For $a,b\in\Cont\otimes\Qp$ we call $f(h(a)h(b)\vac)=B(a,b)$ a \emph{two-point character}.
\end{dfn}

We extend $f$, $B$ and $h$ coefficientwise to formal power series in a variable $w$ whose coefficients lie in $\Shat$, $\Cont\otimes\Qp$ and $\Cont\otimes\Qp$ respectively.

\begin{prop}[Gaussian identity]\label{p:gaussian}
Let $a=\sum_{j\ge1}a_jw^j$ with $a_j\in\Cont\otimes\Qp$. Then, coefficientwise in $w$,
\begin{equation}\label{e:gaussian}
\sum_{k\ge0}\frac1{k!}\,f\bigl(h(a)^k\vac\bigr)=\exp\Bigl(\frac12B(a,a)\Bigr).
\end{equation}
\end{prop}
\begin{proof}
Expand $h(a)^k\vac$ multilinearly in the $a_j$. Each coefficient of a power of $w$ is a finite sum of states $h(a_{j_1})\cdots h(a_{j_k})\vac$, and the sum over $k$ converges
because $h(a)^k\vac$ is divisible by $w^k$. By Proposition~\ref{p:wick}, extended by multilinearity, $f(h(a)^k\vac)$ is the Hafnian of the $k\times k$ array with all entries
$B(a,a)$. It vanishes for odd $k$, and for $k=2j$ it is $(2j-1)!!\,B(a,a)^j$, since $\{1,\dots,2j\}$ has $(2j-1)!!$ partitions into pairs. As $(2j)!=2^jj!\,(2j-1)!!$, the left side
of \eqref{e:gaussian} is $\sum_j\bigl(\frac12B(a,a)\bigr)^j/j!$.
\end{proof}

From now on $N=p^r$ with $r\ge1$.

\begin{dfn}\label{d:classstate}
For an integer $c\not\equiv0\pmod N$, the \emph{class state} of the residue class $c+N\ZZ$ is $h(1_{c+N\Zp})\vac$. Put
\[ B_N(c)=B(1_{c+N\Zp},1_{-c+N\Zp})=\sum_{\substack{\ell\ge1\\ \ell\equiv\pm c\ (N)}}\ell\,n_\ell.\]
\end{dfn}

By Theorem~\ref{t:fields}, the field of the class state of $c+N\ZZ$ contains exactly the modes $h(-\ell)$ with $\ell\equiv c$ and $h(\ell)$ with $\ell\equiv-c\pmod N$.

\begin{lem}\label{l:classpair}
Let $c,c'$ be integers not divisible by $N$.
\begin{enumerate}[label=(\roman*)]
\item $B(1_{c+N\Zp},1_{c'+N\Zp})=0$ unless $c'\equiv-c\pmod N$.
\item If $p\nmid c$, then $B_N(c)\equiv c\,\Lam_N(c)\pmod p$. If $p\mid c$, then $B_N(c)\equiv0\pmod p$.
\end{enumerate}
\end{lem}
\begin{proof}
(i) By \eqref{e:B}, a term $\ell\ge1$ of $B(1_{c+N\Zp},1_{c'+N\Zp})$ needs $\ell\equiv c$ and $-\ell\equiv c'$, or $-\ell\equiv c$ and $\ell\equiv c'$. (ii) Modulo $N$, hence modulo $p$,
the terms with $\ell\equiv c$ contribute $c\,n_\ell$ and those with $\ell\equiv-c$ contribute $-c\,n_\ell$, which gives $c\,\Lam_N(c)$ by Definition~\ref{d:cell}. If $p\mid c$, every
$\ell\equiv\pm c\pmod N$ is divisible by $p$.
\end{proof}

\begin{dfn}\label{d:cellstate}
A \emph{restricted monomial} of level $N$ is a product $\prod_c\Lam_N(c)^{e_c}$, with $c$ running over the units of $\ZZ/N\ZZ$ modulo $\pm1$ and $0\le e_c\le p-1$. Let $\cR(N)$
be the $\Fp$-span of the reductions of the restricted monomials of level $N$, and put $\cR=\bigcup_r\cR(p^r)$. Let $\bar f$ be $f$ followed by reduction modulo $p$.
\end{dfn}

\begin{lem}\label{l:Rnested}
For every prime $p$, $\cR(N)\subseteq\cR(pN)$, so $\cR$ is an increasing union.
\end{lem}
\begin{proof}
If $N=2$, then $p=2$, and $\Lam_2(1)=\Lam_2(-1)=-\Lam_2(1)$ vanishes, so $\cR(2)=\mathbf F_2\subseteq\cR(4)$. So assume $N\ge3$. By \eqref{e:refine}, $\Lam_N(c)=\sum_{k=0}^{p-1}\Lam_{pN}(c+kN)$.
For a unit $c$ the $p$ classes $c+kN$ are units modulo $pN$, and no two of them are equal or opposite, since $c+kN\equiv-(c+k'N)\pmod{pN}$ would give $2c\equiv0\pmod N$,
which is impossible for a unit $c$ when $N\ge3$. Classes lying over distinct elements of $(\ZZ/N\ZZ)^\times/\pm1$ are likewise distinct up to sign. So by the
multinomial theorem $\prod_c\Lam_N(c)^{e_c}$ is an integral combination of products of distinct Lambert series of level $pN$, up to sign, with exponents at most $\max_ce_c\le p-1$.
\end{proof}

\begin{prop}[Factorization over residue classes]\label{p:R}
For odd $p$, $\bar f(\Sball)=\cR$.
\end{prop}
\begin{proof}
By Lemma~\ref{l:Rnested}, $\cR$ is an increasing union of $\Fp$-subspaces, hence an $\Fp$-subspace.
($\supseteq$) For $v=\prod_c\bigl(h(1_{c+N\Zp})h(1_{-c+N\Zp})\bigr)^{e_c}\vac$, by Lemma~\ref{l:classpair}(i) the only pairings in the Hafnian that survive match each copy of
$1_{c+N\Zp}$ with a copy of $1_{-c+N\Zp}$, and there are $e_c!$ such matchings for each $c$. So $f(v)=\prod_ce_c!\,B_N(c)^{e_c}\equiv\prod_ce_c!\,c^{e_c}\Lam_N(c)^{e_c}$ by
Lemma~\ref{l:classpair}(ii), and $e_c!\,c^{e_c}$ is a unit when $e_c<p$.
($\subseteq$) Modulo $p\Sball$ every element of $\Sball$ is a finite $\Zp$-combination of monomials, since its coefficients tend to $0$. By Lemma~\ref{l:stepfn}, the finitely many $w_m$ involved are
congruent modulo $p$ to combinations of indicators $1_{c+N\Zp}$ of one level $N$, so by Lemma~\ref{l:hw}(ii) a monomial is congruent modulo $p\Sball$ to a combination of
states $h(1_{c_1+N\Zp})\cdots h(1_{c_k+N\Zp})\vac$. By Lemma~\ref{l:classpair}, the reduced character of such a state is zero if some $c_i$ is divisible by $p$ or if some class
occurs a different number of times than its negative. Otherwise it is $\prod_ce_c!\,\overline{B_N(c)}^{\,e_c}$, which vanishes if some $e_c\ge p$ and is otherwise a unit multiple
of a restricted monomial of level $N$. The class $0$ is covered by the first case, since $B(1_{N\Zp},u)=0$ unless $u$ involves the class $0$, and
$B(1_{N\Zp},1_{N\Zp})=2\sum_{N\mid\ell}\ell\,n_\ell\equiv0\pmod p$.
\end{proof}

So surjectivity modulo $p$ is the statement $\cR=\Mp^\circ/p\Mp^\circ$. We show that $\cR$ is a ring (\S\ref{s:mult}) and equals $\Mp^\circ/p\Mp^\circ$
(\S\ref{s:generation}). The exponents are bounded by $p-1$ because of the factor $e_c!$ discussed in \S\ref{ss:notformal}, which vanishes modulo $p$ once $e_c\ge p$.


\section{Products of Lambert series}\label{s:mult}

By Proposition~\ref{p:R}, the reduced image of the unit ball is the span $\cR$ of the restricted monomials in Lambert series. In this section we prove that $\cR$ is a ring.
A product of restricted monomials is a monomial in which some exponent may reach $p$, so it suffices to show that the $p$-th power of a single Lambert series is congruent
modulo $p$ to a quadratic polynomial in Lambert series of higher level.

The proofs are carried out in momentum space (Appendix~\ref{s:physics}). They use the addition law of Lemma~\ref{l:db} for triples of momenta with sum zero, and a count of such triples in
residue classes. Remark~\ref{r:chordtate} interprets the chord identity in position space (Appendix~\ref{s:physics}), on the Tate curve of \S\ref{ss:tate} in the next section. Throughout, $N=p^r$ with $r\ge1$, and sums of series in $\ZZ[[q]]$ are
rearranged freely when only finitely many terms lie below any power of $q$. We write $\langle a\rangle\in[0,N)$ for the residue of an integer $a$ modulo $N$. A bracket around a condition
is $1$ if the condition holds and $0$ otherwise, and $[L\equiv a]$ means $[L\equiv a\pmod N]$.

The square of one Lambert series is computed in \S\ref{ss:squares}, and the sum of the pairwise products of three Lambert series whose classes sum to zero in \S\ref{ss:chord}. Together
they give the chord identity (Theorem~\ref{t:chord}). In \S\ref{ss:singlecell} the series $W_N(d)$, and with it $P_p(c)$, is reduced modulo $p$. In \S\ref{ss:frobchord} the chord
identity is summed along an orbit to express a $p$-th power, and \S\ref{ss:ring} proves that $\cR$ is a ring (Theorem~\ref{t:ring}).

\subsection{Squares of Lambert series}\label{ss:squares}
A product of two Lambert series expands into products of the occupations $\check n$ at two momenta. Lemma~\ref{l:db} turns each such product into the occupation at a single
momentum, the largest in a triple of momenta with sum zero, so the product becomes a count of such triples.

In a triple of nonzero integers with sum zero, two entries have the same sign and the third is minus their sum. So exactly one entry has the largest absolute value $L$, and
its sign $s$ is opposite to that of the other two. Such a triple is determined by its entry $sL$ together with one other entry, which is $-st$ for some $0<t<L$, and every such $t$
occurs. To count the $t$ in a residue class, write $L=mN+\langle L\rangle$. The integers $t$ with $0<t<L$ contain $m$ elements of each class modulo $N$, except that the class of $0$
has only $m-1$ when $N\mid L$, and one more element of a class $a\not\equiv0$ exactly when $\langle a\rangle<\langle L\rangle$.

\begin{dfn}\label{d:W}
For $0<d<N$ let
\[ W_N(d)=\sum_{\substack{L\ge1\\ L\equiv d\ (N)}}\frac{L-d}N\,n_L+\sum_{\substack{L\ge1\\ L\equiv -d\ (N)}}\frac{L+d}N\,n_L.\]
\end{dfn}

\begin{thm}[Single residue class]\label{t:cell}
Let $0<d<N$. Then
\[ P_N(d)=\Lam_N(d)^2+\Lam_N(d)+2\,W_N(d)+2\,s_1(q^N).\]
\end{thm}
\begin{proof}
Write $D=d+N\ZZ$ and expand $\Lam_N(d)^2=\sum_{x,x'\in D}\check n(x)\check n(x')$.

\emph{Products with $x\ne x'$.} Let $x\ne x'$ lie in $D$, and write $x'=x+jN$ with $j\ne0$. The triple $(x,-x',jN)$ has sum zero and nonzero entries, so Lemma~\ref{l:db}
and the oddness of $\check n$ give
\[ \check n(x)\check n(x')=\check n(jN)\bigl(\check n(x)-\check n(x')\bigr)-n_{\max(|x|,|x'|,|jN|)}.\]
For fixed $j$, the sum of $\check n(x)-\check n(x+jN)$ over $x\in D$ is $\Lam_N(d)-\Lam_N(d)=0$, because $D$ is invariant under translation by $jN$. So the sum of
$\check n(x)\check n(x')$ over $x\ne x'$ is $-\sum_Lc_Ln_L$, where $c_L$ is the number of triples $(x,y,z)\in D\times(-D)\times N\ZZ$ with $x+y+z=0$, $xyz\ne0$ and
$\max(|x|,|y|,|z|)=L$.

\emph{The number $c_L$.} Write $L=mN+\langle L\rangle$, and count by the position of the entry $sL$ of largest absolute value, as at the start of \S\ref{ss:squares}. If it is the first entry, then $sL\equiv d$, and
if it is the second, then $sL\equiv-d$. In both cases $N\nmid L$, and the third entry $-st$ must lie in $N\ZZ$, which leaves $m$ choices of $t$ for each such $s$. If it is the
third entry, then $N\mid L$, and the first entry $-st$ must lie in $D$, which leaves $m=L/N$ choices for each sign. So
\[ c_L=2m\bigl([L\equiv d]+[L\equiv-d]\bigr)+2\,\frac LN\,[N\mid L].\]

\emph{Products with $x=x'$.} Since $\check n(x)^2=n_{|x|}(1+n_{|x|})-n_{|x|}$, the sum of $\check n(x)^2$ over $x\in D$ is $P_N(d)-\sum_L([L\equiv d]+[L\equiv-d])\,n_L$.

\emph{Adding the two contributions.} Since $\sum_{k\ge1}k\,n_{kN}=s_1(q^N)$,
\[ \Lam_N(d)^2=P_N(d)-\sum_{L\ge1}(2m+1)\bigl([L\equiv d]+[L\equiv-d]\bigr)n_L-2\,s_1(q^N).\]
If $L\equiv d$, then $\langle L\rangle=d$ and $2m+1=1+2(L-d)/N$. If $L\equiv-d$, then $\langle L\rangle=N-d$ and $2m+1=2(L+d)/N-1$. So the middle sum is $\Lam_N(d)+2W_N(d)$.
\end{proof}

\subsection{The chord identity}\label{ss:chord}
\begin{dfn}\label{d:chorddata}
Let $c_1,c_2$ be integers with $c_1$, $c_2$ and $c_1+c_2$ all nonzero modulo $N$. The \emph{carry} $\mathrm{carry}_N(c_1,c_2)$ is $1$ if the residues of $c_1$ and $c_2$ in $(0,N)$ have
sum greater than $N$, and $0$ otherwise. The \emph{chord sum} and the \emph{chord sign} are
\[ C=\Lam_N(c_1)+\Lam_N(c_2)-\Lam_N(c_1+c_2),\qquad \varepsilon=1-2\,\mathrm{carry}_N(c_1,c_2).\]
\end{dfn}

Let $r_1,r_2,r_3\in(0,N)$ be the residues of $c_1$, $c_2$ and $-(c_1+c_2)$. Then $r_1+r_2+r_3$ is $N$ when the carry is $0$ and $2N$ when it is $1$, so
$\varepsilon=\eta_N(r_1)+\eta_N(r_2)+\eta_N(r_3)$ is the sum of the eta invariants of the three residue classes (Definition~\ref{d:eta} and \S\ref{ss:eta}).

\begin{lem}[Mixed products]\label{l:mixed}
With the notation of Definition~\ref{d:chorddata} and the paragraph after it, put $d_1=c_1$, $d_2=c_2$, $d_3=-(c_1+c_2)$ and $\Lam_i=\Lam_N(d_i)$, and write
$\mathrm{carry}=\mathrm{carry}_N(c_1,c_2)$. Then
\[ \Lam_1\Lam_2+\Lam_2\Lam_3+\Lam_3\Lam_1=W_N(r_1)+W_N(r_2)+W_N(r_3)+\mathrm{carry}\cdot(\Lam_1+\Lam_2+\Lam_3).\]
\end{lem}
\begin{proof}
Let $D_i=d_i+N\ZZ$, and let $\cT$ be the set of triples $(x,y,z)\in D_1\times D_2\times D_3$ with $x+y+z=0$. For $i<j$, projection to the $i$-th and $j$-th entries is a bijection
from $\cT$ to $D_i\times D_j$, because the third entry is determined and lies in the right class. No entry is $0$, since no $d_i$ is divisible by $N$. So, by Lemma~\ref{l:db},
\[ \sum_{i<j}\Lam_i\Lam_j=\sum_{(x,y,z)\in\cT}\bigl(\check n(x)\check n(y)+\check n(y)\check n(z)+\check n(z)\check n(x)\bigr)=\sum_{L\ge1}c_L\,n_L,\]
where $c_L$ is the number of triples in $\cT$ with $\max(|x|,|y|,|z|)=L$.

\emph{The number $c_L$.} Write $L=mN+\langle L\rangle$. If $N\mid L$, no entry $\pm L$ lies in any $D_j$, so $c_L=0$. Otherwise, as at the start of \S\ref{ss:squares}, a triple is fixed
by the position $j$ of its entry $sL$ and by its entry $-st$ at the position $k\equiv j+1\pmod3$, which must lie in $D_k$. The third entry then lies in its class
automatically. Counting the $t$ in the class of $-sd_k$ as there,
\[ c_L=\sum_{j=1}^3\sum_{s=\pm1}[sL\equiv d_j]\bigl(m+[\langle-sd_k\rangle<\langle L\rangle]\bigr).\]

\emph{The bracket is the carry or $1$ minus the carry.} Let $k'$ be the third index. Then $r_j+r_k=(r_1+r_2+r_3)-r_{k'}$ with $0<r_{k'}<N$, so $r_j+r_k>N$ exactly when the
carry is $1$, and $r_j+r_k<N$ exactly when it is $0$. If $s=1$, then $\langle L\rangle=r_j$ and $\langle-d_k\rangle=N-r_k$, so the bracket is $[r_j+r_k>N]=\mathrm{carry}$. If
$s=-1$, then $\langle L\rangle=N-r_j$ and $\langle d_k\rangle=r_k$, so the bracket is $[r_j+r_k<N]=1-\mathrm{carry}$. Hence
\[ c_L=\sum_{j=1}^3\Bigl([L\equiv d_j]\,(m+\mathrm{carry})+[L\equiv-d_j]\,(m+1-\mathrm{carry})\Bigr).\]

\emph{Comparison.} In $W_N(r_j)$ the coefficient of $n_L$ is $m$ if $L\equiv r_j$, since then $\langle L\rangle=r_j$, plus $m+1$ if $L\equiv-r_j$, since then
$\langle L\rangle=N-r_j$. In $\Lam_j$ it is $[L\equiv d_j]-[L\equiv-d_j]$. So $c_L$ is the coefficient of $n_L$ on the right side.
\end{proof}

\begin{thm}[Chord identity]\label{t:chord}
With the notation of Definition~\ref{d:chorddata},
\[ C^2+\varepsilon C=P_N(c_1)+P_N(c_2)+P_N(c_1+c_2)-6\,s_1(q^N).\]
\end{thm}
\begin{proof}
With the notation of Lemma~\ref{l:mixed}, $C=\Lam_1+\Lam_2+\Lam_3$ since $\Lam_N$ is odd, and $P_N(c_1+c_2)=P_N(d_3)$ since $P_N$ is even. The series $\Lam_N(d)$ and $P_N(d)$
depend only on the class of $d$, so Theorem~\ref{t:cell} gives $\Lam_i^2=P_N(d_i)-\Lam_i-2W_N(r_i)-2s_1(q^N)$. With Lemma~\ref{l:mixed},
\[ C^2=\sum_i\Lam_i^2+2\sum_{i<j}\Lam_i\Lam_j=\sum_iP_N(d_i)-C-6\,s_1(q^N)+2\,\mathrm{carry}\cdot C,\]
and $1-2\,\mathrm{carry}=\varepsilon$.
\end{proof}

\begin{rmk}[Position space]\label{r:chordtate}
On the Tate curve $Y^2+XY=X^3+\mathsf a_4X+\mathsf a_6$, three points on a line of slope $s$ have $X$-coordinates with $X_1+X_2+X_3=s^2+s$ \cite[\S III.2, Algorithm~2.3]{SilvermanAEC}. By
Proposition~\ref{p:tate}, Theorem~\ref{t:chord} is this relation for the torsion points $q^{c_1}$, $q^{c_2}$ and $q^{-c_1-c_2}$ of $E_{q^N}$, whose line has slope
$s=C-\mathrm{carry}_N(c_1,c_2)$.
\end{rmk}

\begin{rmk}[Eisenstein series]\label{r:chordeis}
For $0<a<N$ put
\[ G^{(1)}_a=\Lam_N(a)+\tfrac12\eta_N(a),\qquad G^{(2)}_a=W_N(a)+\tfrac aN\Lam_N(a)-\tfrac12B_2\bigl(\tfrac aN\bigr),\qquad B_2(x)=x^2-x+\tfrac16,\]
the Eisenstein series of weights $1$ and $2$ and level $N$ attached to the class of $a$, in the normalization of \cite[Proposition~2.6]{Branchereau}. By the paragraph after Definition~\ref{d:eta},
$G^{(1)}_a$ is Katz's $G_{1,g}$ for $g=1_{a+N\ZZ}-1_{-a+N\ZZ}$. In these terms Lemma~\ref{l:mixed} is the Borisov--Gunnells relation
$G^{(1)}_aG^{(1)}_b+G^{(1)}_bG^{(1)}_c+G^{(1)}_cG^{(1)}_a=G^{(2)}_a+G^{(2)}_b+G^{(2)}_c$ for the residues $a,b,c$ of three classes with sum zero, constant terms included.
Borisov and Gunnells prove a version at the torsion points $a/N$ rather than $a\tau/N$ \cite[Proposition~3.7]{BG2}, derived from \cite{BG}. Brunault proves it for all nonzero
$a,b,c\in(\ZZ/N\ZZ)^2$ with sum zero \cite[(5) with $k=2$]{Brunault}, which contains Lemma~\ref{l:mixed}, and credits this case to H.~Zhang's thesis. Branchereau states it in
the present normalization for $a,b,c$ prime to $N$ \cite[Theorems~1.6 and~4.10]{Branchereau}. Theorem~\ref{t:chord} is the Frobenius--Stickelberger relation
$\bigl(\zeta(u)+\zeta(v)+\zeta(w)\bigr)^2=\wp(u)+\wp(v)+\wp(w)$ for $u+v+w=0$, at torsion points \cite[(3.8) and (3.22)]{KM}. The analogue of Theorem~\ref{t:cell} at the points
$a/N$ appears in the proof of \cite[Proposition~3.8]{BG2}. The proofs above are direct counts, using neither modularity nor elliptic functions, and they do not use that $N$ is
a power of $p$. So Theorem~\ref{t:cell}, Lemma~\ref{l:mixed} and Theorem~\ref{t:chord} hold for every $N\ge2$.
\end{rmk}

\subsection{Single residue classes modulo $p$}\label{ss:singlecell}
Theorem~\ref{t:cell} expresses $P_N(d)$ through $\Lam_N(d)$ and $W_N(d)$. The next lemma writes $W_N(d)$ modulo $p$ through Lambert series of level $pN$, and Corollary~\ref{c:Pp}
then expresses $P_p(c)$ as a quadratic polynomial in Lambert series.

Since $\check n$ is odd, the two sums of Definition~\ref{d:W} combine into one sum over the residue class,
\begin{equation}\label{e:Wone}
W_N(d)=\sum_{x\in d+N\ZZ}\frac{x-d}N\,\check n(x).
\end{equation}
The terms with $x=L>0$ give the first sum, and those with $x=-L<0$ the second, since $\frac{-L-d}N\,\check n(-L)=\frac{L+d}N\,n_L$.

\begin{lem}\label{l:Wmodp}
Let $0<d<N$. Then
\[ W_N(d)\equiv\sum_{j=0}^{p-1}j\,\Lam_{pN}(d+jN)\pmod p.\]
\end{lem}
\begin{proof}
The classes $d+jN+pN\ZZ$, $0\le j<p$, partition $d+N\ZZ$, and $(x-d)/N\equiv j\pmod p$ on the $j$-th of them. So the claim follows from \eqref{e:Wone} and Definition~\ref{d:cell}.
\end{proof}

\begin{cor}\label{c:Pp}
Let $p$ be any prime and $0<c<p$. Then
\[ P_p(c)\equiv\sum_{k=0}^{p-1}\Bigl(\Lam_{p^2}(c+kp)^2+\Lam_{p^2}(c+kp)\Bigr)+2\sum_{k=0}^{p-1}\sum_{j=0}^{p-1}j\,\Lam_{p^3}(c+kp+jp^2)\pmod p.\]
\end{cor}
\begin{proof}
The classes $c+kp$, $0\le k<p$, refine $c$ modulo $p$, and their negatives refine $-c$, so $P_p(c)=\sum_kP_{p^2}(c+kp)$. Apply Theorem~\ref{t:cell} with $N=p^2$ and $d=c+kp$. The terms
$2s_1(q^{p^2})$ add up to $2p\,s_1(q^{p^2})$, which is divisible by $p$. Lemma~\ref{l:Wmodp} with $N=p^2$ gives $W_{p^2}(d)$ modulo $p$.
\end{proof}

We pass to level $p^2$ because at level $p$ itself Theorem~\ref{t:cell} leaves the term $2s_1(q^p)$, which is congruent modulo $p$ to the $p$-th power of a linear form in
Lambert series of level $p$, which is a term of the type we wish to eliminate.

\subsection{The Frobenius chord identity}\label{ss:frobchord}
\begin{lem}\label{l:frob}
For every integer $c\not\equiv0\pmod N$,
\[ V_p\Lam_N(c)=\Lam_{pN}(pc),\qquad \Lam_N(c)^p\equiv\Lam_{pN}(pc)\pmod p.\]
\end{lem}
\begin{proof}
An integer $\ell\ge1$ satisfies $\ell\equiv pc\pmod{pN}$ if and only if $\ell=p\ell'$ with $\ell'\equiv c\pmod N$, and $V_pn_{\ell'}=n_{p\ell'}$. The same holds for $-c$. This gives the first
identity. The second follows because $F(q)^p\equiv F(q^p)\pmod p$ for every $F\in\Zp[[q]]$.
\end{proof}

In momentum space, $V_p$ rescales every momentum by $p$, which is extension by zero (Proposition~\ref{p:lambert}(iii)). The proof of Proposition~\ref{p:frobchord} applies the chord identity at
the level $pN$, with one of the two classes equal to $pa$, and sums over the orbit of a class $c$ under translation by $pa$. After summation, the terms involving
$\Lam_{pN}(pa)\equiv\Lam_N(a)^p$, other than its linear term, either cancel or are divisible by $N$, hence by $p$, and the linear term has a coefficient that is a unit for odd $p$.

\begin{dfn}\label{d:orbit}
Let $0<a<N$ with $p\nmid a$, and let $c$ be an integer with $p\nmid c$. The \emph{orbit data} of $(a,c)$ are, for $t\in\ZZ/N\ZZ$, the residue $c_t\in(0,pN)$ of $c+tpa$, the sign
$\varepsilon_t=1-2\,\mathrm{carry}_{pN}(pa,c_t)$, and
\[ J_t=\Lam_{pN}(c_t)-\Lam_{pN}(c_{t+1}).\]
\end{dfn}

\begin{prop}[Frobenius chord identity]\label{p:frobchord}
With the orbit data of Definition~\ref{d:orbit},
\[ (N-2a)\,\Lam_{pN}(pa)+N\,\Lam_{pN}(pa)^2+\sum_t\varepsilon_tJ_t+\sum_tJ_t^2=N\,P_{pN}(pa)+2\,P_p(c)-6N\,s_1(q^{pN}).\]
\end{prop}
\begin{proof}
Apply Theorem~\ref{t:chord} at level $pN$ with $c_1=pa$ and $c_2=c_t$. This is allowed, since $pa+c_t\equiv c\not\equiv0\pmod p$. Then $C=\Lam_{pN}(pa)+J_t$, and
\[ \bigl(\Lam_{pN}(pa)+J_t\bigr)^2+\varepsilon_t\bigl(\Lam_{pN}(pa)+J_t\bigr)=P_{pN}(pa)+P_{pN}(c_t)+P_{pN}(c_{t+1})-6\,s_1(q^{pN}).\]
Sum over $t$. The element $pa$ has order $N$ in $\ZZ/pN\ZZ$, so the $c_t$ run once through the classes modulo $pN$ that are congruent to $c$ modulo $p$. Hence $\sum_tJ_t=0$, and the cross
terms $2\Lam_{pN}(pa)J_t$ cancel. The number of $t$ with $\varepsilon_t=-1$ is $\sum_t\mathrm{carry}_{pN}(pa,c_t)$, and each summand is $(c_t+pa-c_{t+1})/(pN)$. So this number is
\[ \sum_t\frac{c_t+pa-c_{t+1}}{pN}=\frac{N\,pa}{pN}=a,\]
and $\sum_t\varepsilon_t=N-2a$, which is $N\eta_{pN}(pa)$ in the notation of Definition~\ref{d:eta}. On the right, $\sum_tP_{pN}(c_t)=P_p(c)$, because the residue class $c+p\ZZ$ is the disjoint
union of the classes $c_t+pN\ZZ$.
\end{proof}

Proposition~\ref{p:frobchord} and its proof hold with $p$ replaced by any integer $m\ge2$ and $N$ by any integer $N\ge2$, for $0<a<N$ prime to $N$ and $c$ not divisible by $m$,
since Theorem~\ref{t:chord} holds for every modulus (Remark~\ref{r:chordeis}). Corollary~\ref{c:frobquad} needs $m$ to be an odd prime dividing $N$.

\begin{cor}\label{c:frobquad}
Let $p$ be odd, and take the orbit data of Definition~\ref{d:orbit}. Then
\[ 2a\,\Lam_N(a)^p\equiv\sum_tJ_t^2+\sum_t\varepsilon_tJ_t-2P_p(c)\pmod p.\]
Consequently $\Lam_N(a)^p$ is congruent modulo $p$ to a polynomial of degree at most $2$ in the Lambert series of level $\max(pN,p^3)$.
\end{cor}
\begin{proof}
Reduce the identity of Proposition~\ref{p:frobchord} modulo $p$. The terms with the factor $N$ vanish, and $\Lam_{pN}(pa)\equiv\Lam_N(a)^p$ by Lemma~\ref{l:frob}. The $c_t$ are prime to $p$, so the
$J_t$ are differences of Lambert series of level $pN$. Since $p$ is odd, $2a$ is a unit. Since $P_p(c)$ depends only on $c$ modulo $p$, Corollary~\ref{c:Pp} shows that it is congruent to
a polynomial of degree at most $2$ in Lambert series of levels $p^2$ and $p^3$. Refining every Lambert series to the level $\max(pN,p^3)$ by \eqref{e:refine} keeps the degree.
\end{proof}

\subsection{The reduced image is a ring}\label{ss:ring}
\begin{dfn}\label{d:cA}
Let $\cG\subseteq\Fp[[q]]$ be the $\Fp$-algebra generated by the reductions of all Lambert series $\Lam_N(c)$, with $N=p^r$, $r\ge1$ and $p\nmid c$.
\end{dfn}

\begin{thm}\label{t:ring}
For odd $p$, $\cR=\cG$.
\end{thm}
\begin{proof}
For $k\ge0$ let $\cG_{\le k}$ be the $\Fp$-span of the reductions of products of at most $k$ Lambert series, of any levels. Then $\cG=\bigcup_k\cG_{\le k}$ and $\cR\subseteq\cG$. We show
$\cG_{\le k}\subseteq\cR$ by induction on $k$. For $k=0$ this holds because $1$ is the empty restricted monomial. Since $\cR$ is an increasing union of subspaces
(Lemma~\ref{l:Rnested}), it is a subspace, so it suffices to treat a single product of $k\ge1$ Lambert series. Refine all of them to the largest level $N$ that occurs, using \eqref{e:refine}. This writes it as a sum
of monomials $\prod_c\Lam_N(c)^{e_c}$ with $\sum_ce_c\le k$, where $c$ runs over the units modulo $N$ up to sign, because $\Lam_N(-c)=-\Lam_N(c)$. If every $e_c\le p-1$, the
monomial is restricted, and this covers all $k\le p-1$. Otherwise the monomial is $\Lam_N(a)^p\,\Pi$, with $\Pi$ a product of $k-p$ Lambert series. By Corollary~\ref{c:frobquad},
applied with any $c$ prime to $p$, say $c=1$, it is congruent to a sum of products of at most $k-p+2<k$ Lambert series, which lie in $\cR$ by induction.
\end{proof}

\section{The Igusa tower and divided congruences}\label{s:igusa}

The ring $\Mp^\circ/p\Mp^\circ$ is described by functions on the Igusa tower \cite{Katz75}, and this description is used only in the generation part of the proof
(\S\ref{s:generation}). That part also uses the Tate curve, through its Weierstrass coefficients and discriminant, and through Proposition~\ref{p:tate}, by which the Lambert series
of \S\ref{s:measures} are values of the function $\zeta_{\mathrm{Tate}}$ of the Tate curve. The Tate curve also gives the position-space reading of the chord identity of \S\ref{s:mult}
(Remark~\ref{r:chordtate}).

\subsection{Divided congruences}\label{ss:divided}
\begin{dfn}\label{d:divided}
Let $\mathcal M=\bigoplus_kM_k(\Zp)$ be the ring of modular forms of level one with $q$-expansion coefficients in $\Zp$, graded by weight. The ring of \emph{divided congruences} is
\[ D=\bigl\{F\in\mathcal M[1/p]:\ F\in\Zp[[q]]\bigr\},\]
and we put
\[ A=\Mp^\circ/p\Mp^\circ.\]
We write $\bar{\mathcal M}$ for the image of $\mathcal M$ in $A$, and $\bar F$ for the image of $F\in\Mp^\circ$.
\end{dfn}

\begin{rmk}
An element of $D$ is a finite sum of forms of different weights, with denominators, whose $q$-expansion is nevertheless integral. For $p\ge5$ the simplest example is $(1-E_{p-1})/p$.
For $p\ge5$ the ring $\mathcal M$ is $\Zp[E_4,E_6]$. For $p=2,3$ it is larger, since $\Delta\notin\Zp[E_4,E_6]$, but $\mathcal M[1/p]=\Qp[E_4,E_6]$ at every prime.
\end{rmk}

\begin{prop}\label{p:UD}
The ring $\Mp^\circ$ is the closure of $D$ in $\Zp[[q]]$, and $D\cap p\Zp[[q]]=pD$. Hence the inclusion $D\subseteq\Mp^\circ$ induces an isomorphism $D/pD\cong A$.
\end{prop}
\begin{proof}
Let $F\in\Mp^\circ$, and choose $F_n\in\Qp[E_4,E_6]$ with $F_n\to F$. For large $n$, $\|F_n-F\|<1$, so $F_n$ has integral $q$-expansion and lies in $D$. Hence $\Mp^\circ$ is the
closure of $D$. If $F\in D$ and $F\in p\Zp[[q]]$, then $F/p\in\mathcal M[1/p]\cap\Zp[[q]]=D$. So $D/pD\to A$ is injective, and it is surjective because $D$ is dense in $\Mp^\circ$.
\end{proof}

\subsection{The weight action}\label{ss:weight}
The theory of \cite{Katz75} uses modular forms of an auxiliary level $N_{\mathrm{aux}}$. Throughout, $N_{\mathrm{aux}}=3$ if $p\ne3$ and $N_{\mathrm{aux}}=4$ if $p=3$. These levels are prime to $p$ and satisfy the hypotheses of \cite[(1.0)]{Katz75}.

\begin{dfn}\label{d:weightaction}
For $b\in\Zp^\times$ and $F=\sum_kF_k\in\mathcal M[1/p]$ with $F_k$ of weight $k$, the \emph{weight action} is
\[ [b]F=\sum_kb^kF_k.\]
For odd $p$ let $\gamma=[1+p]$, and for $p=2$ let $\gamma=[5]$. For $k\ge0$ put
\[ A_k=\ker\bigl(\gamma^{p^k}-1\colon A\to A\bigr).\]
\end{dfn}

\begin{prop}\label{p:weightaction}
\begin{enumerate}[label=(\roman*)]
\item The operators $[b]$ form an action of $\Zp^\times$ on $\mathcal M[1/p]$ by ring automorphisms. They preserve $D$ and act on it by isometries for the sup-norm. So they extend
continuously to $\Mp^\circ$ and $\Mp$ and induce an action on $A$.
\item On a $p$-adic modular form of weight $\kappa\in X$ in Serre's sense, $[b]$ is multiplication by $b^\kappa$.
\item The union of the subrings $A_k$ is $A$. For odd $p$ the subring $A_k$ consists of the elements fixed by $1+p^{k+1}\Zp$, and for $p=2$ of those fixed by $1+2^{k+2}\ZZ_2$.
\end{enumerate}
\end{prop}
\begin{proof}
(i) The operators $[b]$ are well defined because the sum $\sum_kM_k(\Qp)$ is direct in $\Qp[[q]]$: each $M_k(\Qp)$ is spanned by the monomials $E_4^iE_6^j$ with $4i+6j=k$,
and $E_4$ and $E_6$ are algebraically independent. The rest of the first statement is clear. By \cite[(2.4.1) and Corollary~1.7]{Katz75}, $[b]$ preserves the divided congruences of level $N_{\mathrm{aux}}$. An element of $D$ is such a divided
congruence, so $[b]$ preserves $D$. Since $D\cap p\Zp[[q]]=pD$ (Proposition~\ref{p:UD}), $[b]$ preserves $D\cap p^n\Zp[[q]]$ for every $n$, so it is an isometry of $D$. (ii) holds for
classical forms by definition and in general by continuity.
(iii) Let $F=\sum_kF_k\in D$ with $p^sF_k\in\mathcal M$ for all $k$. Then $(1+p)^{p^sk}\equiv1\pmod{p^{s+1}}$, and $5^{2^sk}\equiv1\pmod{2^{s+2}}$, so $\gamma^{p^s}$ fixes the class of
$F$ in $A$. More generally every $b\equiv1\pmod{p^{s+1}}$, resp.\ $b\equiv1\pmod{2^{s+2}}$, satisfies $b^k\equiv1$ modulo the same power, and so fixes the class of $F$. By Proposition~\ref{p:UD} every element of $A$ is such a class, so $A=\bigcup_kA_k$. Hence the stabilizer of each element of $A$ is open in $\Zp^\times$. For odd $p$ the element
$(1+p)^{p^k}$ topologically generates $1+p^{k+1}\Zp$, and for $p=2$ the element $5^{2^k}$ topologically generates $1+2^{k+2}\ZZ_2$. This gives the description of $A_k$.
\end{proof}

For example $[b]E_2=b^2E_2$, since $E_2$ is a $p$-adic modular form of weight $2$ (Proposition~\ref{p:serre}(iii)).

The series $s_{2k-1}$ of Proposition~\ref{p:lambert}(i) are modular forms up to constants, and the weight action on them takes the following form.

\begin{lem}\label{l:weightsk}
Let $p$ be any prime and $b\in\Zp^\times$.
\begin{enumerate}[label=(\roman*)]
\item For every $k\ge1$,
\begin{equation}\label{e:weightsk}
[b]s_{2k-1}=b^{2k}s_{2k-1}-\frac{B_{2k}}{4k}\bigl(b^{2k}-1\bigr).
\end{equation}
\item For every odd polynomial $g\in\Qp[x]$ there is a constant $c_b(g)\in\Qp$ with $[b]\Lam(g)=\Lam\bigl(b\,g(b\,\cdot)\bigr)+c_b(g)$. Here $\Lam$ is extended
$\Qp$-linearly to continuous functions $\Zp\to\Qp$.
\end{enumerate}
\end{lem}
\begin{proof}
(i) By Definition~\ref{d:eisenstein} and Proposition~\ref{p:lambert}(i), $s_{2k-1}=G_{2k}+B_{2k}/(4k)$. The series $G_{2k}$ has weight $2k$, by Proposition~\ref{p:weightaction}(ii) and Proposition~\ref{p:serre}(iii)
when $k=1$, and $[b]$ fixes constants. (ii) Write $g=\sum_kg_kx^{2k-1}$. Then $\Lam(g)=\sum_kg_ks_{2k-1}$ and $\Lam\bigl(b\,g(b\,\cdot)\bigr)=\sum_kg_kb^{2k}s_{2k-1}$, so (i) gives the claim with
$c_b(g)=-\sum_kg_k\frac{B_{2k}}{4k}(b^{2k}-1)$.
\end{proof}

\subsection{Katz's theorem at level one}\label{ss:katz}
\begin{dfn}\label{d:katz}
An elliptic curve over a field of characteristic $p$ is \emph{ordinary} if it has $p$ geometric points of order dividing $p$, and \emph{supersingular} otherwise. The \emph{Hasse invariant}
$\mathrm{Ha}$ is the modular form modulo $p$ of weight $p-1$ and $q$-expansion $1$ constructed in \cite[\S2.0]{Katz350}.
\end{dfn}

For $p\ge5$ the Hasse invariant is the reduction of $E_{p-1}$ \cite[\S2.1]{Katz350}. The divided congruences of level $N_{\mathrm{aux}}$ modulo $p^m$ are identified with a ring $V_{m,\infty}$ of
functions on the \emph{Igusa tower} modulo $p^m$ \cite[Theorem~2.1]{Katz75}, see also \cite[\S I.3.6, Proposition~1.3.7 and Lemma~1.3.8]{Gou88}. The $n$-th step of this tower parametrizes ordinary elliptic curves with level-$N_{\mathrm{aux}}$ structure together with an
isomorphism of their connected $p^n$-torsion with $\mu_{p^n}$. The group $(\ZZ/p^n)^\times$ acts by changing the isomorphism, and the inverse limit $\Zp^\times$ of these groups acts
through the weight action. We need only the following consequence at level one.

\begin{thm}[after Katz]\label{t:Katz}
For every prime $p$, $A^{1+p\Zp}=\bar{\mathcal M}$. For $p\ge5$, $\bar{\mathcal M}=\Fp[\bar E_4,\bar E_6]$. For $p=2,3$, $\bar{\mathcal M}=\Fp[\bar\Delta]$.
\end{thm}

Descent to level one by averaging over $\mathrm{SL}_2(\ZZ/(p-1)\ZZ)$ \cite[(4.0) and Lemma~4.1]{Katz75} needs a group order prime to $p$, so $p\ge5$. A colimit argument works at
every prime (Lemma~\ref{l:katzcolimit}).

Let $\mathbf k=\Fp(\zeta_{N_{\mathrm{aux}}})$. Let $\mathcal M^{(N_{\mathrm{aux}})}$ be the graded ring of modular forms over $\mathbf k$ of level $N_{\mathrm{aux}}$ and determinant
$\zeta_{N_{\mathrm{aux}}}$, let $D^{(N_{\mathrm{aux}})}$ be the divided congruences of that level, and put $A^{(N_{\mathrm{aux}})}=D^{(N_{\mathrm{aux}})}/pD^{(N_{\mathrm{aux}})}$, as in \cite[(1.4) and (2.0)]{Katz75}. The rings $D^{(N_{\mathrm{aux}})}$, $A^{(N_{\mathrm{aux}})}$ and $V_{1,\infty}$ embed in power
series rings by $q$-expansion at one cusp, and $\mathcal M^{(N_{\mathrm{aux}})}$ maps to $\mathbf k[[q]]$ \cite[(1.4), Lemma~1.5 and (2.0)]{Katz75}. The $q$-expansion
principle holds on $V_{1,\infty}$: an element is determined by its $q$-expansion at any one level structure of determinant $\zeta_{N_{\mathrm{aux}}}$ on the Tate curve
\cite[(1.2.3), (1.4) and (1.8.1)]{Katz75}. We rescale Katz's expansions on $\mathrm{Tate}(q^{N_{\mathrm{aux}}})$ to $q$. The group $G=\mathrm{SL}_2(\ZZ/N_{\mathrm{aux}})$ acts on
$\mathcal M^{(N_{\mathrm{aux}})}$ through the level structure.

\begin{lem}\label{l:katzdescent}
The modular forms over $\mathbf k$ of level $N_{\mathrm{aux}}$ and determinant $\zeta_{N_{\mathrm{aux}}}$ that are invariant under $G$ are the modular forms of level one over $\mathbf k$
that are holomorphic at $\infty$.
\end{lem}
\begin{proof}
Since $N_{\mathrm{aux}}$ is invertible, a modular form of level one is the same as a form of level $N_{\mathrm{aux}}$ invariant under $\mathrm{GL}_2(\ZZ/N_{\mathrm{aux}})$, by \'etale descent along the naive level-$N_{\mathrm{aux}}$
moduli problem, which over $\ZZ[1/N_{\mathrm{aux}}]$ is a finite \'etale $\mathrm{GL}_2(\ZZ/N_{\mathrm{aux}})$-torsor over the moduli stack of elliptic curves \cite[(4.6)]{KM85}. A $\mathrm{GL}_2(\ZZ/N_{\mathrm{aux}})$-invariant form that is holomorphic at all cusps descends to a level-one form whose $q$-expansion is
its expansion at the standard cusp, so it is holomorphic at $\infty$. With the determinant of the level structure fixed to $\zeta_{N_{\mathrm{aux}}}$, the stabilizer of that choice is $G$.
\end{proof}

\begin{lem}\label{l:katzcolimit}
The group $G$ fixes $\mathrm{Ha}$, and $\bigl(\mathcal M^{(N_{\mathrm{aux}})}/(\mathrm{Ha}-1)\bigr)^G=(\mathcal M^{(N_{\mathrm{aux}})})^G/(\mathrm{Ha}-1)$.
\end{lem}
\begin{proof}
The Hasse invariant has level one, so $G$ fixes it by Lemma~\ref{l:katzdescent}. It is not a zero divisor and has weight $p-1$. So for each of the graded rings $\mathcal M^{(N_{\mathrm{aux}})}$ and $(\mathcal M^{(N_{\mathrm{aux}})})^G$, the
quotient by $\mathrm{Ha}-1$ is the direct sum over $r\in\ZZ/(p-1)$ of the colimits, under multiplication by $\mathrm{Ha}$, of the pieces of that ring of weight congruent to $r$. The group $G$
preserves weights, and invariants under a finite group commute with direct sums and filtered colimits.
\end{proof}

\begin{lem}\label{l:katzlevelone}
The ring $(\mathcal M^{(N_{\mathrm{aux}})})^G$ is $\mathbf k[E_4,E_6]$ for $p\ge5$, and $\mathbf k[\mathrm{Ha},\Delta]$ for $p=2,3$.
\end{lem}
\begin{proof}
By Lemma~\ref{l:katzdescent}, $(\mathcal M^{(N_{\mathrm{aux}})})^G$ is the ring of level-one modular forms over $\mathbf k$ that are holomorphic at $\infty$. Such a form $f$ is a
modular form in the sense of \cite[\S7]{Del75}, defined on all curves given by Weierstrass equations, including singular ones. Indeed, on the Weierstrass curve over
$\mathbf k[a_1,\dots,a_6][1/\Delta]$ with the universal coefficients, $f$ is $P/\Delta^r$ with $P$ a polynomial and $r\ge0$ minimal, and $P(a')=u^{-n-12r}P(a)$ under the changes of
coordinates \cite[(1.6)]{Del75}, $n$ being the weight. Suppose $r\ge1$. On the Tate curve $a_1=1$, $a_2=a_3=0$, $a_4,a_6\in q\ZZ[[q]]$ and $\Delta=q+O(q^2)$, so holomorphy at $\infty$ gives
$P(1,0,0,0,0)=0$. Over an algebraic closure, every Weierstrass cubic with a node is carried to $y^2+xy=x^3$ by a change of coordinates, so $P$ vanishes at all of them. The nodal
cubics are dense in the hypersurface $\Delta=0$, which is irreducible, being the image of the parameters $(a_1,a_2,x_0,y_0)$ under translating $y^2+a_1xy=x^3+a_2x^2$ by $(x_0,y_0)$, and
$\Delta$ is reduced there, since $\partial\Delta/\partial a_6=-1$ at $(1,0,0,0,0)$. So $\Delta$ divides $P$ by the Nullstellensatz, contradicting the minimality of $r$. For $p\ge5$ the ring is $\mathbf k[E_4,E_6]$
\cite[Proposition~7.1]{Del75}, with \cite[Theorem~1.8.2]{Katz350} for the base change. For $p=2$ and $p=3$ it is $\mathbf k[\mathsf a_1,\Delta]$ and $\mathbf k[\mathsf b_2,\Delta]$
respectively \cite[Proposition~7.2]{Del75}, after the flat base change from $\Fp$ to $\mathbf k$. The forms $\mathsf a_1$ and $\mathsf b_2=\mathsf a_1^2+4\mathsf a_2$ have weight $p-1$ and $q$-expansion $1$, since the
Tate curve has $\mathsf a_1=1$ and $\mathsf a_2=0$ \cite[Theorem~V.1.1]{Silverman}. So they are the Hasse invariant by the $q$-expansion principle.
\end{proof}

\begin{proof}[Proof of Theorem~\ref{t:Katz}]
Since $D\subseteq D^{(N_{\mathrm{aux}})}$, we have $A\subseteq A^{(N_{\mathrm{aux}})}$. Indeed, if $F\in D$ and $F\in pD^{(N_{\mathrm{aux}})}$, then $F\in p\Zp[[q]]$, so $F\in pD$ by Proposition~\ref{p:UD}. The map
$A^{(N_{\mathrm{aux}})}\to V_{1,\infty}$ of \cite[Theorem~2.1]{Katz75} is injective and $\Zp^\times$-equivariant \cite[(2.4.1)]{Katz75}. The invariants of $1+p\Zp$ in $V_{1,\infty}$ form the subring
$V_{1,1}$ (\cite[(2.4)]{Katz75}, the paragraph after (2.4.1)), and $\mathcal M^{(N_{\mathrm{aux}})}/(\mathrm{Ha}-1)\cong V_{1,1}$ \cite[Theorem~2.2]{Katz75}.

Let $x\in A^{1+p\Zp}$, the class of some $F\in D$, and let $y\in V_{1,1}$ be its image. Write $y$ as the image of $g\in\mathcal M^{(N_{\mathrm{aux}})}$. Since $F$ has level one,
its $q$-expansion at the Tate curve does not depend on the level structure, so the $q$-expansion of $y$ at every level structure of determinant $\zeta_{N_{\mathrm{aux}}}$ on the
Tate curve is $\bar F$ (\cite[Lemma~1.5]{Katz75}, the formula after \cite[Corollary~1.9]{Katz75}, and \cite[(2.0)]{Katz75}). For $h\in G$, the $q$-expansion of the
image of $h\cdot g$ at such a level structure $\phi$ is that of $g$ at $\phi\circ h$, which is also $\bar F$. By the $q$-expansion principle on $V_{1,\infty}$, $h\cdot g$ and $g$ have the same
image, so $h\cdot g\equiv g$ modulo $\mathrm{Ha}-1$. Hence $A^{1+p\Zp}$ lies in $\bigl(\mathcal M^{(N_{\mathrm{aux}})}/(\mathrm{Ha}-1)\bigr)^G$, which is $(\mathcal M^{(N_{\mathrm{aux}})})^G/(\mathrm{Ha}-1)$ by
Lemma~\ref{l:katzcolimit}. By Lemma~\ref{l:katzlevelone} its image in $\mathbf k[[q]]$ is $\mathbf k[\bar E_4,\bar E_6]$ for $p\ge5$ and $\mathbf k[\bar\Delta]$ for $p=2,3$. Since
$\mathbf k$ is free over $\Fp$, with a basis containing $1$, the ring $A^{1+p\Zp}$ lies in $\mathbf k[\bar E_4,\bar E_6]\cap\Fp[[q]]=\Fp[\bar E_4,\bar E_6]$, or in
$\mathbf k[\bar\Delta]\cap\Fp[[q]]=\Fp[\bar\Delta]$. Both lie in $\bar{\mathcal M}$, and $\bar{\mathcal M}\subseteq A^{1+p\Zp}$.
\end{proof}

\begin{rmk}
For $p=2,3$ the result can be seen directly. The ordinary locus of the $j$-line in characteristic $2$ or $3$ is $j\ne0$, so the ordinary locus of the compactified $j$-line is $\mathbf P^1\smallsetminus\{0\}$, which contains the cusp $\infty$. It has coordinate $1/j$ and ring $\Fp[1/j]$, and $1/j=\Delta/E_4^3\equiv\Delta\pmod p$.
\end{rmk}

\subsection{Bases over the fixed ring}\label{ss:normalbasis}
The steps $A_{k-1}\subseteq A_k$ of the tower are handled by the following lemma, an analogue of the normal basis theorem for an automorphism of $p$-power order in
characteristic $p$.

\begin{lem}[Free over the fixed ring]\label{l:normalbasis}
Let $C$ be a commutative $\Fp$-algebra with an automorphism $\gamma$ of order dividing $m=p^k$, and let $C^\gamma$ be its fixed subring. If $\vartheta\in C$ satisfies
\[ \sum_{i=0}^{m-1}\gamma^i\vartheta=1,\]
then $C$ is a free $C^\gamma$-module with basis $\vartheta,\gamma\vartheta,\dots,\gamma^{m-1}\vartheta$, that is, $C=\bigoplus_{i=0}^{m-1}C^\gamma\,\gamma^i\vartheta$.
\end{lem}
\begin{proof}
Let $\mathsf B$ be the $m\times m$ matrix with entries $\gamma^{i+j}\vartheta$, with indices modulo $m$. Up to a permutation of columns it is the circulant matrix of $(\gamma^j\vartheta)_j$, which is
the matrix of multiplication by $c(Y)=\sum_j\gamma^j\vartheta\,Y^j$ on $C[Y]/(Y^m-1)$. Since $Y^m-1=(Y-1)^m$ in characteristic $p$, this multiplication preserves the filtration by the
ideals generated by the powers of $Y-1$, and acts on each graded piece as multiplication by $c(1)=1$. So $\det\mathsf B=\pm1$. Given $F\in C$, let $\mathbf c\in C^m$ be the unique
solution of $\mathsf B\mathbf c=(\gamma^iF)_i$. Applying $\gamma$ to this system permutes its rows cyclically, so $\gamma(\mathbf c)$ solves the same system, and $\gamma(\mathbf c)=\mathbf c$.
Hence $\mathbf c$ has entries in $C^\gamma$, and the row $i=0$ reads $F=\sum_jc_j\gamma^j\vartheta$. Independence over $C^\gamma$ follows in the same way from the invertibility of $\mathsf B$.
\end{proof}

\subsection{The Tate curve}\label{ss:tate}
\begin{dfn}\label{d:zetatate}
Let $Q\in\mathbf C$ with $0<|Q|<1$. The \emph{$\zeta$-function} $\zeta_{\mathrm{Tate}}$ and the \emph{$X$-coordinate} $X$ of the Tate curve $E_Q=\mathbf C^\times/Q^\ZZ$ are the meromorphic functions of
$u\in\mathbf C^\times$ given by
\begin{align*}
\zeta_{\mathrm{Tate}}(u)&=\frac{u}{1-u}+\sum_{n\ge1}\Bigl(\frac{Q^nu}{1-Q^nu}-\frac{Q^nu^{-1}}{1-Q^nu^{-1}}\Bigr),\\
X(u)&=\sum_{n\in\ZZ}P(Q^nu)-2s_1(Q),
\end{align*}
with $P(u)=u/(1-u)^2$ as in \S\ref{ss:bosonmeasure}.
\end{dfn}

The series $X$ is the $X$-coordinate of Tate's parametrization $\mathbf C^\times/Q^\ZZ\to E_Q$, $Y^2+XY=X^3+\mathsf a_4X+\mathsf a_6$ \cite[Theorem~V.1.1]{Silverman}. It is not
the coordinate $X+\frac1{12}$ of the Weierstrass model, which in the variable $w=\log u$ is the Weierstrass function $\wp$ of the lattice $2\pi i(\ZZ+\ZZ\tau)$, with $Q=e^{2\pi i\tau}$.
So Proposition~\ref{p:tate}(i) gives $\frac{d}{dw}\zeta_{\mathrm{Tate}}=\wp+2s_1(Q)-\frac1{12}$, and $\zeta_{\mathrm{Tate}}$ is minus the Weierstrass $\zeta$-function of this lattice, plus a
linear function of $w$ and a constant. The subscript separates $\zeta_{\mathrm{Tate}}$ from zeta functions and roots of unity.

\begin{prop}\label{p:tate}
\begin{enumerate}[label=(\roman*)]
\item The function $X$ is invariant under $u\mapsto Qu$. The function $\zeta_{\mathrm{Tate}}$ is quasi-periodic, with
\[ \zeta_{\mathrm{Tate}}(Qu)=\zeta_{\mathrm{Tate}}(u)+1,\qquad \theta_u\zeta_{\mathrm{Tate}}(u)=X(u)+2s_1(Q).\]
\item Let $N=p^r$ and $0<d<N$. After the substitution $Q=q^N$ and $u=q^d$, both sides of
\[ \Lam_N(d)=\zeta_{\mathrm{Tate}}(q^d),\qquad P_N(d)=X(q^d)+2s_1(q^N)\]
converge in $\ZZ[[q]]$, and the identities hold as elements of $\ZZ[[q]]$.
\end{enumerate}
\end{prop}
\begin{proof}
(i) Put $z(v)=v/(1-v)$, so that $\zeta_{\mathrm{Tate}}(u)=\sum_{n\ge0}z(Q^nu)-\sum_{n\ge1}z(Q^nu^{-1})$, and $\theta_vz(v)=P(v)=P(v^{-1})$. For $|v|\le\frac12$
we have $|z(v)|\le2|v|$ and $|P(v)|\le4|v|$, so all the series converge absolutely and locally uniformly on $\mathbf C^\times\smallsetminus Q^\ZZ$. Replacing $u$ by $Qu$ shifts
the two sums to $\sum_{n\ge1}z(Q^nu)$ and $\sum_{n\ge0}z(Q^nu^{-1})$, so $\zeta_{\mathrm{Tate}}(Qu)-\zeta_{\mathrm{Tate}}(u)=-z(u)-z(u^{-1})=1$. The sum defining $X$ runs over
$n\in\ZZ$, so $X(Qu)=X(u)$. Finally $\theta_uz(Q^nu)=P(Q^nu)$ and $\theta_u\bigl(-z(Q^nu^{-1})\bigr)=P(Q^nu^{-1})=P(Q^{-n}u)$, and differentiating term by term gives
$\theta_u\zeta_{\mathrm{Tate}}(u)=\sum_{n\in\ZZ}P(Q^nu)=X(u)+2s_1(Q)$. (ii) In $\zeta_{\mathrm{Tate}}(q^d)$, the terms $Q^nq^d/(1-Q^nq^d)$ with $n\ge0$ are the $n_\ell$ with $\ell=d+nN$, and the terms
$Q^nq^{-d}/(1-Q^nq^{-d})$ with $n\ge1$ are the $n_\ell$ with $\ell=nN-d$. The same bookkeeping applies to $X(q^d)+2s_1(q^N)$, the terms with $n<0$ giving $\ell\equiv-d$.
\end{proof}

\section{Generation and the Main Theorem}\label{s:generation}

By Theorem~\ref{t:ring}, for odd $p$ the reduced image of the unit ball is the algebra $\cG$ generated by the Lambert series. We show that $\cG$ is all of $A=\Mp^\circ/p\Mp^\circ$, at
every prime (Theorem~\ref{t:generation}). By Theorem~\ref{t:Katz} the base $A_0$ of the Igusa tower consists of reductions of level-one forms, which are generated by the coefficients of Tate's equation, or at $p=2$ through $\bar\Lam_4(1)$. The
weight action permutes the Lambert series up to constants, and a single orbit of Lambert series gives a normal basis of each $A_k$ over $A_0$.

For $k\ge0$ put $N_k=p^{k+1}$ if $p$ is odd and $N_k=2^{k+2}$ if $p=2$. By Proposition~\ref{p:weightaction}(iii), $A_k$ is the subring of $A$ fixed by $1+N_k\Zp$.

\subsection{The weight action on Lambert series}\label{ss:galois}
\begin{lem}\label{l:oddpoly}
Let $N=p^r$, with $r\ge1$, and $r\ge2$ if $p=2$. Let $c$ be prime to $p$. There is an odd polynomial $\tilde g\in\Qp[x]$ with $\tilde g(\Zp)\subseteq\Zp$ and
\[ \tilde g\equiv1_{c+N\Zp}-1_{-c+N\Zp}\pmod{p\Cont}.\]
\end{lem}
\begin{proof}
Let $p$ be odd. Truncating the Mahler expansion of $1_{c+N\Zp}-1_{-c+N\Zp}$ where its coefficients enter $p\Zp$ (Theorem~\ref{t:mahler}) gives a polynomial $\tilde g_0$ with
$\tilde g_0(\Zp)\subseteq\Zp$ that is congruent to it modulo $p$. Since this function is odd and $2$ is a unit, $\tilde g(x)=\frac12\bigl(\tilde g_0(x)-\tilde g_0(-x)\bigr)$ works.

Let $p=2$. Modulo $2$ the target is $1_{c+N\ZZ_2}+1_{-c+N\ZZ_2}$. For odd $x$, $x\equiv\pm c\pmod N$ if and only if $x^2\equiv c^2\pmod{2N}$, since one of $x\pm c$ is $2$ modulo $4$. So on
units the target is $\iota\bigl((x^2-1)/8\bigr)$, where $\iota$ is the indicator function of the residue class of $(c^2-1)/8$ modulo $N/4$. Truncating the Mahler expansion of $\iota$ gives
$\iota_0=\sum_{j\le J}a_j\binom yj$ with $a_j\in\ZZ_2$ and $\iota\equiv\iota_0\pmod2$. Let $M>4J$ be odd, and put
\[ \tilde g(x)=x^{M}\,\iota_0\Bigl(\frac{x^2-1}8\Bigr).\]
It is odd. If $v_2(y)=-3$, then $v_2(y-i)=-3$ for every integer $i$, and $v_2(j!)<j$, so $v_2\binom yj>-4j$ for $j\ge1$. For $x\in2\ZZ_2$ this applies to $y=(x^2-1)/8$, so
$x^{M}\binom yj\in2\ZZ_2$ for $j\le J$. On units $x^{M}\equiv1\pmod2$ and $(x^2-1)/8\in\ZZ_2$.
\end{proof}

\begin{lem}\label{l:galois2}
Let $N$ and $c$ be as in Lemma~\ref{l:oddpoly}, let $b\in\Zp^\times$, and let $c'$ be an integer with $bc'\equiv c\pmod N$. Then
\[ [b]\bar\Lam_N(c)=\bar b\,\bar\Lam_N(c')+c_b\]
for a constant $c_b\in\Fp$.
\end{lem}
\begin{proof}
Take $\tilde g$ as in Lemma~\ref{l:oddpoly}. By Propositions~\ref{p:lambertseries}(ii) and~\ref{p:lambert}(ii), $\Lam(\tilde g)\in\Mp^\circ$ reduces to $\bar\Lam_N(c)$. By
Lemma~\ref{l:weightsk}(ii),
\[ [b]\Lam(\tilde g)=\Lam\bigl(b\,\tilde g(b\,\cdot)\bigr)+c_b(\tilde g),\]
and $c_b(\tilde g)\in\Zp$, because the other two terms have integral $q$-expansions (Proposition~\ref{p:weightaction}(i)). Let $c_b$ be its reduction. By Lemma~\ref{l:extzerodisc},
$b\,\tilde g(bx)\equiv b\bigl(1_{c'+N\Zp}-1_{-c'+N\Zp}\bigr)\pmod{p\Cont}$.
\end{proof}

\begin{lem}\label{l:shiftconst}
$\gamma\bar\Lam_{N_0}(1)=\bar\Lam_{N_0}(1)-1$.
\end{lem}
\begin{proof}
Let $p$ be odd and $b=1+p$. Modulo $p$, $1_{1+p\Zp}(x)\equiv1-(x-1)^{p-1}$, whose odd part is $\sum_{j\text{ odd}}\binom{p-1}jx^j\equiv-\sum_{j\text{ odd}}x^j$. Since
$1_{1+p\Zp}-1_{-1+p\Zp}$ is twice the odd part of $1_{1+p\Zp}$, the polynomial $g=-2\sum_{k=1}^{(p-1)/2}x^{2k-1}$ is congruent to it modulo $p$. As $b\,g(bx)\equiv g(x)$, the proof of
Lemma~\ref{l:galois2} gives $\gamma\bar\Lam_p(1)=\bar\Lam_p(1)+c_b(g)$, and by Lemma~\ref{l:weightsk}
\[ c_b(g)=\sum_{k=1}^{(p-1)/2}\frac{B_{2k}}{2k}\bigl(b^{2k}-1\bigr).\]
For $2k<p-1$ the summand lies in $p\Zp$, since $2k$ is a unit and $B_{2k}\in\Zp$ by the von Staudt--Clausen theorem. For $2k=p-1$, $pB_{p-1}\equiv-1$ and $(b^{p-1}-1)/p\equiv p-1\equiv-1\pmod p$,
so the summand is congruent to $1/(p-1)\equiv-1$.

Let $p=2$ and $b=5$. Modulo $2$, $1_{1+4\ZZ_2}-1_{3+4\ZZ_2}\equiv x^3$, so $\Lam_4(1)\equiv s_3$, and \eqref{e:weightsk} with $k=2$ and $B_4=-\frac1{30}$ gives $[5]s_3=5^4s_3+\frac{13}5$. Moreover $\Lam_4(1)-s_3=\Lam\bigl(1_{1+4\ZZ_2}-1_{3+4\ZZ_2}-x^3\bigr)$ lies in $2M_2^\circ$, since
$\frac12\bigl(1_{1+4\ZZ_2}-1_{3+4\ZZ_2}-x^3\bigr)$ is odd and continuous (Proposition~\ref{p:lambert}(ii)). So $\gamma\bar\Lam_4(1)=\bar\Lam_4(1)+1$.
\end{proof}

\subsection{Generation}\label{ss:gen}
\begin{lem}\label{l:oddinA}
Let $p$ be odd, and let $g\in\Cont$ be odd. Then the reduction of $\Lam(g)$ lies in $\cG$.
\end{lem}
\begin{proof}
By Lemma~\ref{l:stepfn} and the continuity of $\Lam$, there is an $r$ with
\[ \Lam(g)\equiv\sum_{c=0}^{p^r-1}g(c)\,\Lam(1_{c+p^r\Zp})\equiv\tfrac12\sum_{c=1}^{p^r-1}g(c)\,\Lam(1_{c+p^r\Zp}-1_{-c+p^r\Zp})\pmod p,\]
where the second congruence uses that $g$ is odd and $p$ is odd. For $0<c<p^r$ write $c=p^jc'$ with $p\nmid c'$ and $j<r$. Then $1_{c+p^r\Zp}-1_{-c+p^r\Zp}$ is obtained from
$1_{c'+p^{r-j}\Zp}-1_{-c'+p^{r-j}\Zp}$ by $j$ extensions by zero (Lemma~\ref{l:extzerodisc}). So, by Propositions~\ref{p:lambert}(iii) and~\ref{p:lambertseries}(ii),
$\Lam(1_{c+p^r\Zp}-1_{-c+p^r\Zp})=V_p^j\Lam_{p^{r-j}}(c')$, and by Lemma~\ref{l:frob}, applied $j$ times, this is congruent to $\Lam_{p^{r-j}}(c')^{p^j}$ modulo $p$. This lies in $\cG$.
\end{proof}

\begin{lem}\label{l:base}
Let $p$ be odd. The reductions of $E_4$, $E_6$ and $\Delta$ lie in $\cG$. Hence $\bar{\mathcal M}\subseteq\cG$.
\end{lem}
\begin{proof}
By Proposition~\ref{p:lambert}(i), $s_k=\Lam(x^k)$, and $E_4=1+240\,s_3$, $E_6=1-504\,s_5$. The Tate curve is $Y^2+XY=X^3+\mathsf a_4X+\mathsf a_6$ with
\[ \mathsf a_4=-5s_3=\Lam(-5x^3),\qquad \mathsf a_6=-\frac{5s_3+7s_5}{12}=\Lam\Bigl(-\frac{5x^3+7x^5}{12}\Bigr),\]
and its discriminant is $\Delta=q\prod_n(1-q^n)^{24}$ \cite[Theorem~V.1.1]{Silverman}. The function $(5x^3+7x^5)/12$ is odd, and it maps $\ZZ$, hence $\Zp$, into $\Zp$, because
$x^3(5+7x^2)$ is divisible by $4$ and by $3$ for every integer $x$. So the reductions of $E_4$, $E_6$, $\mathsf a_4$ and $\mathsf a_6$ lie in $\cG$ by Lemma~\ref{l:oddinA}, and so does that of
\[ \Delta=-\mathsf a_6+\mathsf a_4^2+72\,\mathsf a_4\mathsf a_6-64\,\mathsf a_4^3-432\,\mathsf a_6^2,\]
the discriminant of this Weierstrass equation \cite[\S III.1]{SilvermanAEC}. By Theorem~\ref{t:Katz}, $\bar{\mathcal M}$ is generated by $\bar E_4$ and $\bar E_6$, or by $\bar\Delta$.
\end{proof}

\begin{lem}\label{l:base2}
Let $p=2$. Then $\bar\Delta=\bar\Lam_4(1)+\bar\Lam_4(1)^2$. Hence $\bar{\mathcal M}\subseteq\cG$.
\end{lem}
\begin{proof}
Modulo $2$, $\Lam_4(1)\equiv\sum_{\ell\text{ odd}}n_\ell$, and $n_\ell^2\equiv V_2n_\ell=n_{2\ell}$. So
\[ \Lam_4(1)+\Lam_4(1)^2\equiv\sum_{\ell\text{ odd}}(n_\ell+n_{2\ell})\equiv\sum_{\ell,k\text{ odd}}q^{k\ell}=\sum_{n\text{ odd}}\sigma_0(n)\,q^n\equiv\sum_{m\text{ odd}}q^{m^2}\pmod2,\]
where $\sigma_0(n)$, the number of divisors of $n$, is odd exactly when $n$ is a square. On the other hand $(1-x)^8\equiv1-x^8\pmod2$, so
$\Delta\equiv q\prod_n(1-q^{8n})^3=\sum_{k\ge0}(-1)^k(2k+1)q^{(2k+1)^2}$ by Jacobi's triple product identity \cite[Theorem~1.60]{Ono04}. Modulo $2$ this is
$\sum_{m\text{ odd}}q^{m^2}$. By Theorem~\ref{t:Katz}, $\bar{\mathcal M}=\mathbf F_2[\bar\Delta]$.
\end{proof}

\begin{thm}\label{t:generation}
For every prime $p$, $\cG=A$.
\end{thm}
\begin{proof}
Each Lambert series lies in $\Mp^\circ$ (Proposition~\ref{p:lambertseries}(ii)), so $\cG\subseteq A$. Conversely $A=\bigcup_kA_k$ (Proposition~\ref{p:weightaction}(iii)). For odd $p$,
$A_0=A^{1+p\Zp}$. For $p=2$, $A_0=A^{1+4\ZZ_2}$, $1+2\ZZ_2=\pm(1+4\ZZ_2)$, and $[-1]$ acts trivially on $A$ since level-one forms have even weight. So again $A_0=A^{1+2\ZZ_2}$. So
$A_0=\bar{\mathcal M}\subseteq\cG$, by Theorem~\ref{t:Katz} and Lemmas~\ref{l:base} and~\ref{l:base2}.

Let $k\ge1$, write $\gamma=[g_0]$ with $g_0=1+p$ for odd $p$ and $g_0=5$ for $p=2$, and put $\xi=\bar\Lam_{N_k}(1)$ and $\vartheta=(1-\gamma)\xi$. Since $g_0\equiv1\pmod p$, Lemma~\ref{l:galois2} gives
$\gamma^i\xi=\bar\Lam_{N_k}(g_0^{-i})+\epsilon_i$ with $\epsilon_i\in\Fp$. As $g_0^{p^k}\equiv1\pmod{N_k}$, $\gamma^{p^k}\xi-\xi$ is a constant, so $\vartheta\in A_k$. The classes
$g_0^{-i}$ with $0\le i<p^k$ are the classes modulo $N_k$ that are congruent to $1$ modulo $N_0$, so by \eqref{e:refine}
\[ \sum_{i=0}^{p^k-1}\gamma^i\xi=\bar\Lam_{N_0}(1)+\epsilon,\qquad\epsilon\in\Fp.\]
Applying $1-\gamma$ and Lemma~\ref{l:shiftconst} gives $\sum_i\gamma^i\vartheta=1$. On $A_k$ the automorphism $\gamma$ has order dividing $p^k$, with fixed ring $A_0$. So
Lemma~\ref{l:normalbasis} gives $A_k=\bigoplus_{i<p^k}A_0\,\gamma^i\vartheta$. Each $\gamma^i\vartheta=\gamma^i\xi-\gamma^{i+1}\xi$ is a difference of Lambert series plus a constant, so
$A_k\subseteq\cG$.
\end{proof}

\subsection{The Main Theorem}\label{ss:main}
\begin{thm}\label{t:main}
Let $p$ be odd. Then $f(\Sball)=\Mp^\circ$.
\end{thm}
\begin{proof}
By Theorem~\ref{t:FM}, $f(\Sball)\subseteq\Mp^\circ$. By Proposition~\ref{p:R} and Theorems~\ref{t:ring} and~\ref{t:generation}, $\bar f(\Sball)=\cR=\cG=A$, that is,
$\Mp^\circ\subseteq f(\Sball)+p\Mp^\circ$. Lemma~\ref{l:lift}, with $\mathcal X=\Sball$, $\Phi=f$ and $Y=\Mp^\circ$, gives $\Mp^\circ\subseteq f(\Sball)$.
\end{proof}

\begin{cor}\label{c:main}
Let $p$ be odd.
\begin{enumerate}[label=(\roman*)]
\item The image $f(\Shat)$ is $\Mp$, and every $F\in\Mp$ is $f(v)$ for some $v$ with $\|v\|=\|F\|$.
\item Every element of $A$ is the reduced character of a finite combination of states
\[ \prod_c\bigl(h(1_{c+N\Zp})h(1_{-c+N\Zp})\bigr)^{e_c}\vac\qquad\text{with all }e_c\le p-1,\]
for some $N=p^r$, with $c$ running over the units modulo $N$ up to sign.
\end{enumerate}
\end{cor}
\begin{proof}
(i) Every $F\in\Mp$ has bounded coefficients, so $p^nF\in\Mp^\circ$ for suitable $n$. Apply Theorem~\ref{t:main} and rescale. The norm statement holds because $f$ does not increase norms.
(ii) is Proposition~\ref{p:R} with Theorems~\ref{t:ring} and~\ref{t:generation}.
\end{proof}

\subsection{Explicit Artin--Schreier generators}\label{ss:coordinate}
For odd $p$, the steps of the tower also have explicit generators that are integral polynomials in two-point characters.

\begin{dfn}\label{d:mn}
For $n\ge0$ let $m_n=\int\binom xn\,d\mu_B$, so that $\Amice_{\mu_B}(u)=\sum_{n\ge0}m_nT^n$ with $T=u-1$. Put
\[ \mathcal P(u)=P(u)+\Amice_{\mu_B}(u)=\frac{1+T}{T^2}+\sum_{n\ge0}m_nT^n,\qquad\tilde T=\frac{\mathcal P}{\theta_u\mathcal P}.\]
\end{dfn}

By Proposition~\ref{p:wick}, $m_n=B\bigl(\binom xn,1\bigr)=f\bigl(h(\binom xn)h(-1)\vac\bigr)$ is a two-point character. Also $m_n=\Lam(g_n)$ with $g_n(x)=x\bigl(\binom xn+\binom{-x}n\bigr)$ odd, so $m_n\in\Mp^\circ$, and $\bar m_n\in\cG$ for odd $p$ by
Lemma~\ref{l:oddinA}. By
Propositions~\ref{p:images}(iii) and~\ref{p:tate}, $\mathcal P=\theta_u\zeta_{\mathrm{Tate}}$ on the Tate curve $E_q$.

\begin{dfn}\label{d:artinschreier}
Let $p$ be odd and $k\ge1$. An \emph{Artin--Schreier generator} of $A_k$ over $A_{k-1}$ is an element $\alpha\in A_k$ with $\gamma^{p^{k-1}}\alpha=\alpha+1$.
\end{dfn}

\begin{prop}\label{r:katzcoordinate}
Let $p$ be odd and $k\ge1$.
\begin{enumerate}[label=(\roman*)]
\item If $\alpha$ is an Artin--Schreier generator of $A_k$ over $A_{k-1}$, then $\alpha^p-\alpha\in A_{k-1}$ and $A_k=A_{k-1}[\alpha]$.
\item With $m(T)=\sum_nm_nT^n$,
\[ \tilde T=\frac{-T\,g(T)}{2+T-T^3m'(T)},\qquad g(T)=1+\frac{T^2m(T)}{1+T},\]
and $1+T=\mathfrak u(\tilde T)$ for a power series $\mathfrak u(U)=\sum_n\tilde b_nU^n$ with $\tilde b_n\in\ZZ[m_0,m_1,\dots]$, $\tilde b_0=1$ and $\tilde b_1=-2$.
\item For $b\in\Zp^\times$, with $[b]$ acting on coefficients, $[b]\mathfrak u(U)=\mathfrak u(bU)^{1/b}$.
\item The reduction $\alpha_k$ of $\tilde b_{p^k}$ lies in $A_k\cap\cG$, and $\alpha_k/2$ is an Artin--Schreier generator of $A_k$ over $A_{k-1}$. Hence $A_k=A_{k-1}[\alpha_k]$.
\end{enumerate}
\end{prop}
\begin{proof}
(i) Put $\gamma'=\gamma^{p^{k-1}}$. On $A_k$ it has order dividing $p$, with fixed ring $A_{k-1}$. Since $\gamma'(\alpha^p-\alpha)=(\alpha+1)^p-(\alpha+1)=\alpha^p-\alpha$, the first claim
holds. Let $\vartheta=-\alpha^{p-1}$. Since $\sum_{i\in\Fp}i^j$ is $-1$ when $j>0$ and $p-1\mid j$, and $0$ for the other $j\ge0$, the binomial theorem gives
$\sum_{i=0}^{p-1}\gamma'^i\vartheta=-\sum_{i\in\Fp}(\alpha+i)^{p-1}=1$. Lemma~\ref{l:normalbasis} gives $A_k=\bigoplus_{i<p}A_{k-1}\,(\alpha+i)^{p-1}$, which lies in $A_{k-1}[\alpha]$.

(ii) The formula for $\tilde T$ follows from Definition~\ref{d:mn} with $\theta_u=(1+T)\frac d{dT}$. So $\tilde T=-T/2+O(T^2)$, and the formal implicit function theorem over
$\ZZ[m_0,m_1,\dots]$, applied to $T\,g(T)+\tilde T\bigl(2+T-T^3m'(T)\bigr)=0$, inverts it.

(iii) In the coordinate $y=\log u$, $P(e^y)=1/(4\sinh^2(y/2))=y^{-2}-\sum_{j\ge0}\frac{B_{2j+2}}{(2j+2)(2j)!}y^{2j}$ and $\Amice_{\mu_B}(e^y)=\sum_{j\ge0}2s_{2j+1}\frac{y^{2j}}{(2j)!}$ by
Proposition~\ref{p:images}(ii). Since $s_{2j+1}=G_{2j+2}+B_{2j+2}/(4j+4)$ (proof of Lemma~\ref{l:weightsk}(i)), the constants cancel and $\mathcal P=y^{-2}+\sum_{j\ge0}2G_{2j+2}\,y^{2j}/(2j)!$.
Each $m_n$ is a finite $\QQ$-combination of the coefficients in $y$, so $[b]$ acts on them termwise, and Propositions~\ref{p:weightaction}(ii) and~\ref{p:serre}(iii) give
$[b]\mathcal P(u)=b^2\mathcal P(u^b)$, hence $[b]\tilde T(u)=b^{-1}\tilde T(u^b)$. Applying $[b]$ to $u=\mathfrak u(\tilde T(u))$ gives $u=([b]\mathfrak u)\bigl(b^{-1}\tilde T(u^b)\bigr)$. With
$V=\tilde T(u^b)$, so that $u^b=\mathfrak u(V)$, this is $([b]\mathfrak u)(b^{-1}V)=\mathfrak u(V)^{1/b}$, which is the claim.

(iv) The $\bar m_n$ lie in $\cG$, so $\alpha_k\in\cG$. Let $b=1+p^k\beta$ with $\beta\in\Zp$. Modulo $p$, $\mathfrak u(bU)\equiv\mathfrak u(U)$ and $\mathfrak u(bU)^{p^k}\equiv1+\sum_{n\ge1}\tilde b_n^{\,p^k}U^{np^k}$.
Writing $1/b=1-p^k\beta/b$ and comparing coefficients of $U^n$ with $n\le p^k$ in (iii) gives $[b]\tilde b_n\equiv\tilde b_n$ for $n<p^k$ and
$[b]\tilde b_{p^k}\equiv\tilde b_{p^k}-\beta\,\tilde b_1^{\,p^k}$. The first congruence with $k+1$ in place of $k$ gives $\gamma^{p^k}\alpha_k=\alpha_k$, so $\alpha_k\in A_k$. For
$b=(1+p)^{p^{k-1}}$, so that $\beta\equiv1$, the second gives $\gamma^{p^{k-1}}\alpha_k=\alpha_k+2$, since $\tilde b_1^{\,p^k}=(-2)^{p^k}\equiv-2$. Part~(i) applied to $\alpha_k/2$ gives the last statement.
\end{proof}

\begin{rmk}\label{r:katzcoordinatelit}
The series $\mathcal P$ is $\wp-E_2/12$, where $\wp$ is the Weierstrass function of the Tate curve in the parameter $u-1$ of its formal group $\Gmh$. For $p\ge5$, Artin--Schreier
generators of the Igusa tower come from the parameter $X/Y$ of the formal group of the model $Y^2=4X^3-g_2X-g_3$ with $X=\wp$ and $Y=\theta_u\wp$, compared with $\Gmh$
\cite[(5.0), (5.1), Corollary~5.7 and (2.4)]{Katz75}. That construction involves the denominator $12$ in $\wp=\mathcal P+E_2/12$, and so does not apply at $p=3$. The parameter $\tilde T$ is $X/Y$ after $X$ is replaced by
$X-E_2/12$, a model whose coefficients involve the quasi-modular form $E_2$. Proposition~\ref{r:katzcoordinate}(iii) is the analogue of \cite[(5.6.3)]{Katz75}.
\end{rmk}

\section{Orders}\label{s:orders}

The Main Theorem concerns the Fock order $S_{\Zp}$ of Definition~\ref{d:fockorder}. Integral surjectivity of the character map fails for this order at $p=2$ (Theorem~B), and
so one may ask whether a different natural order of $S$ yields surjectivity at every prime. Before addressing this question, we study some generalities on orders in graded
vertex algebras. The mode pairing bounds every order containing a given one (\S\ref{ss:ordergeneral}). Orders exist in every finitely strongly generated graded vertex algebra,
and in a simple vertex operator algebra of CFT type with $L(1)V_1=0$ every order lies in a maximal one (\S\ref{ss:existence}). Maximality is a local property
(Lemma~\ref{l:maxlocal}), and for a lattice vertex operator algebra $V_L$ the standard integral form is self-dual, hence maximal, at the primes not dividing $\det L$
(Proposition~\ref{p:latticeorder}). We then return to $S$, and following Borcherds
(Remark~\ref{r:symorigin}) we write its vertex operators through a product, a coproduct and a bicharacter (\S\ref{ss:bialgebra}). For sub-bialgebras the order condition reduces
to stability under translations and integrality of a bilinear form (\S\ref{ss:hopflattices}). This yields two maximal orders, the symmetric-function order (\S\ref{ss:symorder})
and its unramified twist (\S\ref{ss:fgorders}). For both of them the character map is integrally surjective at every prime, including $p=2$ (Theorem~C, proved in
\S\ref{s:p2}). Finally, both come from formal groups, the formal multiplicative group and its twist by inversion (\S\ref{ss:formalgroups}).

\subsection{Orders and duality}\label{ss:ordergeneral}
In this subsection only, $V$ is any vertex algebra over $\Qp$ with a grading $V=\bigoplus_{k\ge0}V_k$, with finite-dimensional $V_k$ and with $V_0=\Qp\vac$. We assume that the
grading is compatible with the modes. This means that a mode $u(n)$ with $u\in V_i$ maps $V_j$ to $V_{i+j-n-1}$. The definitions below use only this grading and the translation operator
$L(-1)\colon v\mapsto v(-2)\vac$, so $V$ need not have a conformal vector.

\begin{dfn}\label{d:order}
An \emph{order} in $V$ is a $\Zp$-submodule $U\subseteq V$ with the following properties.
\begin{enumerate}[label=(\roman*)]
\item The vacuum $\vac$ lies in $U$, and $u(n)v\in U$ for all $u,v\in U$ and $n\in\ZZ$.
\item The module $U$ is graded, $U=\bigoplus_k(U\cap V_k)$, and each $U\cap V_k$ is a lattice in $V_k$, that is, a finitely generated $\Zp$-module that spans $V_k$.
\end{enumerate}
An order is \emph{maximal} if no order strictly contains it.
\end{dfn}

Orders are the graded integral forms of \cite[\S2, (2.6)]{McRae}, with $\Zp$ in place of $\ZZ$. A maximal order is also maximal among ungraded ones
(Remark~\ref{r:ungraded}). We call them orders because maximality and duality behave as for orders in
finite-dimensional algebras, and an order that is its own dual, for the mode pairing of Definition~\ref{d:modepairing} or for the invariant bilinear form, is maximal
(Proposition~\ref{p:ordergeneral} and Lemma~\ref{l:dpdual}), just as a unimodular lattice is maximal among integral lattices. The integral forms of \cite[Definition~2.3]{DG}
must also contain a multiple of the conformal vector, and the invariant bilinear form must take rational values on them. The first condition holds for every order when $V$
has a conformal vector, since $U\cap V_2$ spans $V_2$. The integral forms of \cite[Definition~2.18]{Car19} must contain the conformal vector itself, which
Definition~\ref{d:order} does not ask. The Fock order is an order \cite[Proposition~9.5]{FM23}. For $p=2$ the conformal vector $\omega=\frac12h(-1)^2\vac$ lies neither in it nor in the maximal order $\Ssym$
of \S\ref{ss:symorder}, whose weight-two part has the basis $h(-1)^2\vac$ and $\frac12\bigl(h(-2)+h(-1)^2\bigr)\vac$.

\begin{dfn}\label{d:modepairing}
For $u\in V_i$ and $v\in V_j$ the vector $u(i+j-1)v$ has weight $0$, so it is a multiple of $\vac$. The \emph{mode pairing} is the bilinear form $\mpair\cdot\cdot$ on $V$
defined on homogeneous $u\in V_i$ and $v\in V_j$ by
\[ u(i+j-1)v=\mpair uv\,\vac.\]
For a $\Zp$-submodule $U\subseteq V$, its \emph{modal dual} is
\[ U^\vee=\{v\in V:\ \mpair uv\in\Zp\text{ for all }u\in U\}.\]
We call $U$ \emph{modally self-dual} if $U^\vee=U$.
\end{dfn}

The mode pairing pairs different weights. Skew-symmetry \cite[Lemma~3.8]{Mason18} gives $\mpair uv=(-1)^{i+j}\mpair vu$ for $u\in V_i$ and $v\in V_j$, since
only the leading term of the skew-symmetry expansion has weight $0$. So the pairing is symmetric between weights of the same parity, in particular on each $V_k$, and antisymmetric between weights of opposite parity. For example $\mpair{h(-1)\vac}{h(-2)\vac}=2=-\mpair{h(-2)\vac}{h(-1)\vac}$ by
Proposition~\ref{p:hopfY}(iii) below, so in $U^\vee$ the module $U$ occupies the first slot.

\begin{prop}\label{p:ordergeneral}
Let $U\subseteq U'$ be orders in $V$.
\begin{enumerate}[label=(\roman*)]
\item The order $U'$ satisfies $U'\cap V_0=\Zp\vac$ and $\mpair{U'}{U'}\subseteq\Zp$. Hence $U'\subseteq U'^\vee\subseteq U^\vee$.
\item If $U$ is modally self-dual, then $U$ is maximal.
\end{enumerate}
\end{prop}
\begin{proof}
(i) If $c\vac\in U'$ with $c\in\Qp$, then all powers $c^n\vac=\bigl((c\vac)(-1)\bigr)^{n-1}(c\vac)$ lie in the finitely generated module $U'\cap V_0$, so $c\in\Zp$. For homogeneous
$u,v\in U'$ the vector $\mpair uv\vac=u(i+j-1)v$ lies in $U'\cap V_0=\Zp\vac$. Since $U'$ is spanned by homogeneous elements, $U'\subseteq U'^\vee$, and $U'^\vee\subseteq U^\vee$
because $U\subseteq U'$.

(ii) By (i), every order $U'$ containing $U$ satisfies $U'\subseteq U^\vee=U$.
\end{proof}

\begin{rmk}\label{r:ungraded}
Orders are graded by definition, but a maximal order is also maximal among ungraded ones. Put $V_{\le k}=\bigoplus_{i\le k}V_i$, and call a $\Zp$-submodule $U'\subseteq V$
that contains $\vac$ and is closed under all modes an \emph{ungraded order} if every $U'\cap V_{\le k}$ is finitely generated. Let $U\subseteq U'$ with $U$ a maximal order and
$U'$ an ungraded order. For $x\in V_{\le k}$ let $\mathrm{lead}_k(x)$ be its component in $V_k$, and put $\operatorname{gr}U'=\bigoplus_k\mathrm{lead}_k(U'\cap V_{\le k})$. For
$x\in U'\cap V_{\le i}$, $y\in U'\cap V_{\le j}$ and $n\in\ZZ$, the product $x(n)y$ lies in $U'\cap V_{\le i+j-n-1}$, and its component in weight $i+j-n-1$ is
$\mathrm{lead}_i(x)(n)\,\mathrm{lead}_j(y)$. So $\operatorname{gr}U'$ is closed under all modes. Its pieces are finitely generated and contain those of $U$, so it is an order
containing $U$, and $\operatorname{gr}U'=U$. Now let $x\in U'\cap V_{\le k}$. Then $\mathrm{lead}_k(x)\in U\subseteq U'$, so $x-\mathrm{lead}_k(x)\in U'\cap V_{\le k-1}$, and by
induction on $k$ every component of $x$ lies in $U$. Hence $U'=U$. The argument works over any Dedekind domain.
\end{rmk}

\subsection{Existence of orders}\label{ss:existence}
For a general vertex algebra there is no explicit construction of orders like those of $S$ in the following subsections. Nevertheless, orders and maximal orders exist for a
large class of vertex algebras. The argument works over any Dedekind domain, and we give it in that generality.

Throughout this subsection $R$ is a Dedekind domain with fraction field $K$, and $V=\bigoplus_{k\ge0}V_k$ is a graded vertex algebra over $K$ with $V_0=K\vac$, graded
compatibly with the modes as in \S\ref{ss:ordergeneral}. We do not assume that the $V_k$ are finite-dimensional. An \emph{$R$-order} in $V$ is defined as in
Definition~\ref{d:order}, with $\Zp$ replaced by $R$, and it is \emph{maximal} if no $R$-order strictly contains it. For $R=\Zp$ and $K=\Qp$ these are the orders of
Definition~\ref{d:order}. If $V$ has an $R$-order, then every $V_k$ is finite-dimensional. Put $V_+=\bigoplus_{k\ge1}V_k$.

For $u\in V$ and $k\ge0$ put $L(-1)^{(k)}u=u(-k-1)\vac$, so that $L(-1)^{(1)}=L(-1)$. These maps form the canonical Hasse--Schmidt derivation of $V$
\cite[Definition~3.7]{Mason18}. They raise weight by $k$, $L(-1)^{(k)}\vac=0$ for $k\ge1$ \cite[Theorem~3.10(a)]{Mason18}, and
\begin{gather}
\bigl(L(-1)^{(k)}u\bigr)(n)=(-1)^k\tbinom nk\,u(n-k),\qquad L(-1)^{(k)}L(-1)^{(j)}=\tbinom{k+j}k\,L(-1)^{(k+j)},\label{e:hs1}\\
\begin{gathered}
L(-1)^{(k)}\bigl(u(n)v\bigr)=\sum_{i=0}^k\bigl(L(-1)^{(i)}u\bigr)(n)\,L(-1)^{(k-i)}v,\\
u(n)\,L(-1)^{(k)}v=\sum_{i=0}^k\tbinom ni\,L(-1)^{(k-i)}\bigl(u(n-i)v\bigr)
\end{gathered}\label{e:hs2}
\end{gather}
for all $u,v\in V$, $n\in\ZZ$ and $j,k\ge0$. The first identity in \eqref{e:hs1} is \cite[Lemma~3.6]{Mason18}, the second identity in \eqref{e:hs1} and the first in
\eqref{e:hs2} are \cite[Theorem~3.5]{Mason18}, and the second in \eqref{e:hs2} follows from \cite[Theorem~3.5]{Mason18}, in the operator form \cite[Theorem~3.10(c)]{Mason18}, by induction on $k$. Over a field of characteristic
$0$, $L(-1)^{(k)}=L(-1)^k/k!$.

\begin{dfn}\label{d:strong}
The space $C_2(V)$ is the $K$-span of the elements $a(-n)b$ with $a,b\in V$ and $n\ge2$, and $V$ is \emph{$C_2$-cofinite} if $V/C_2(V)$ is finite-dimensional. A subset
$G\subseteq V$ \emph{strongly generates} $V$ if $V$ is spanned by $\vac$ and the \emph{$G$-monomials} $g^1(-n_1)\cdots g^k(-n_k)\vac$ with $k\ge1$, $g^i\in G$ and $n_i\ge1$.
\end{dfn}

\begin{lem}[{\cite[Proposition~4.4]{Gri26b}}, after {\cite[Lemma~3.3 and Proposition~3.4]{KL99}}]\label{l:c2gen}
Let $E\subseteq V_+$ be a graded subspace with $V_+=E+C_2(V)$. Then $E$ strongly generates $V$. In particular, if $V$ is $C_2$-cofinite, then a finite set of homogeneous elements of
positive weight strongly generates $V$.
\end{lem}
\begin{proof}
Let $\Sigma$ be the span of $\vac$ and the $E$-monomials, and $\Sigma_s$ the span of $\vac$ and the $E$-monomials with at most $s$ factors. These spaces are graded. By the first identity of
\eqref{e:hs2} together with \eqref{e:hs1}, $L(-1)^{(k)}\bigl(u(-m)w\bigr)$ is a combination of the $u(-m-i)L(-1)^{(k-i)}w$. By induction on the number of factors,
$L(-1)^{(k)}\Sigma\subseteq\Sigma$.

We show $V_n\subseteq\Sigma$ by induction on $n$, the case $n=0$ being clear. Suppose $V_k\subseteq\Sigma$ for $k\le n$. Since $E$ and $C_2(V)$ are graded, $V_{n+1}$ is spanned by
$E_{n+1}\subseteq\Sigma$ and by elements $a(-r)b$ of weight $n+1$ with $a,b$ homogeneous and $r\ge2$. If $a\in V_0$, then $a(-r)b=0$. If $b\in V_0$, then $a(-r)b$ is a multiple of
$L(-1)^{(r-1)}a$, and $a\in V_{n+2-r}\subseteq\Sigma$. Otherwise $a,b\in V_+$ have weight at most $n$, so they lie in $\Sigma$, and it remains to show that $u(-r)v\in\Sigma$ for homogeneous
$u,v\in V_+\cap\Sigma$ with $r\ge1$ and $\mathrm{wt}(u(-r)v)=n+1$. We argue by induction on $s$ with $u\in\Sigma_s$. We may take $u=a(-t)b$ with $a\in E$ homogeneous, $t\ge1$ and
$b\in\Sigma_{s-1}$ a monomial or $\vac$. The associator formula gives
\[ u(-r)v=\sum_{j\ge0}(-1)^j\tbinom{-t}j\Bigl(a(-t-j)\,b(-r+j)v-(-1)^t\,b(-t-r-j)\,a(j)v\Bigr).\]
In the first terms, $b(-r+j)v$ has weight at most $n$, so it lies in $\Sigma$, and $a(-t-j)\Sigma\subseteq\Sigma$. In the second terms, $w=a(j)v$ has weight at most $n$. If $b\in V_0$, then
$b(-t-r-j)=0$. If $w\in V_0$, then $b(-t-r-j)w$ is a multiple of $L(-1)^{(t+r+j-1)}b\in\Sigma$. Otherwise $b(-t-r-j)w\in\Sigma$ by induction on $s$.

For the last statement, $C_2(V)\subseteq V_+$ by the weight count, so $V_+/C_2(V)$ is finite-dimensional and graded. Take for $E$ the span of homogeneous lifts of a basis.
\end{proof}

The same conclusion holds under the weaker condition $V_+=E+C_1(V)$, where $C_1(V)$ is spanned by the $L(-1)^{(k)}a$ with $k\ge1$ and the $a(-1)b$ with $a,b\in V_+$, over
$\mathbf C$ \cite[Lemma~3.3 and Proposition~3.4]{KL99} and over any commutative base ring \cite[Lemma~4.3 and Proposition~4.4]{Gri26b}.

To build an order from strong generators, we first rescale the generators to clear denominators (Lemma~\ref{l:rescale}) and then show (Proposition~\ref{p:closure}) that the span $\Lambda_G$ of words in the
generators is closed under all modes.

\begin{lem}\label{l:rescale}
Let $G$ be a finite set of homogeneous elements of positive weight that strongly generates $V$. There is $d\in R\smallsetminus\{0\}$ such that $G'=\{d^{\,\mathrm{wt}\,g}g:g\in G\}$
strongly generates $V$, and $a(m)b$ lies in the $R$-span of $\vac$ and the $G'$-monomials for all $a,b\in G'$ and $m\ge0$.
\end{lem}
\begin{proof}
A $G$-monomial $g^1(-n_1)\cdots g^k(-n_k)\vac$ has weight $\sum_i(\mathrm{wt}\,g^i+n_i-1)\ge1$, so each $V_\ell$ is spanned by finitely many monomials. For $a,b\in G$ the
product $a(m)b$ has weight $\mathrm{wt}\,a+\mathrm{wt}\,b-m-1$, so only finitely many triples $(a,b,m)$ with $m\ge0$ give a nonzero product. Write each of them as
$c\vac+\sum_Ac_AA$ with $c,c_A\in K$ and $G$-monomials $A$, and let $d\ne0$ be a common denominator of all these coefficients. For a $G$-monomial $A$, the corresponding
$G'$-monomial is $A'=d^{\sum_i\mathrm{wt}\,g^i}A$. Then
\[ \bigl(d^{\,\mathrm{wt}\,a}a\bigr)(m)\bigl(d^{\,\mathrm{wt}\,b}b\bigr)=c\,d^{\,\mathrm{wt}\,a+\mathrm{wt}\,b}\vac+\sum_Ac_A\,d^{\,e_A}A',\]
where, by comparing weights,
\[ e_A=\mathrm{wt}\,a+\mathrm{wt}\,b-\sum_i\mathrm{wt}\,g^i=m+1+\sum_i(n_i-1)\ge1.\]
So all coefficients lie in $R$.
\end{proof}

Let $G\subseteq V$ be a set of homogeneous elements of positive weight. A \emph{letter} is an element $L(-1)^{(k)}g$ with $g\in G$ and $k\ge0$, and a \emph{word} is an iterated
product $u(-1)v$ of letters, in any bracketing. Let $\Lambda_G$ be the $R$-span of $\vac$ and of all words.

\begin{lem}\label{l:words}
\begin{enumerate}[label=(\roman*)]
\item Every $G$-monomial is a word.
\item For all $k\ge0$, $L(-1)^{(k)}\Lambda_G\subseteq\Lambda_G$.
\item For all $u,v\in\Lambda_G$ and $n\le-1$, $u(n)v\in\Lambda_G$.
\end{enumerate}
\end{lem}
\begin{proof}
(i) By \eqref{e:hs1}, $g(-n)=\bigl(L(-1)^{(n-1)}g\bigr)(-1)$. So $g(-n)\vac$ is a letter, and $g(-n)w$ is a word for every word $w$.

(ii) For letters this holds by the second identity of \eqref{e:hs1}. For a word $u_1(-1)u_2$ it follows from the first identity of \eqref{e:hs2} by induction on the number of
letters. Also $L(-1)^{(k)}\vac=0$ for $k\ge1$.

(iii) Since $\vac(n)v=\delta_{n,-1}v$ and $u(n)\vac=L(-1)^{(-n-1)}u$, we may take $u$ and $v$ to be words, by (ii). For $n=-1-k$, \eqref{e:hs1} gives
$u(n)v=\bigl(L(-1)^{(k)}u\bigr)(-1)v$, and $L(-1)^{(k)}u$ is a combination of $\vac$ and words by (ii). So $u(n)v$ is a combination of words.
\end{proof}

\begin{prop}\label{p:closure}
Let $G$ be a finite set of homogeneous elements of positive weight that strongly generates $V$, and suppose that $a(m)b$ lies in the $R$-span of $\vac$ and the $G$-monomials for
all $a,b\in G$ and $m\ge0$. Then $\Lambda_G$ is the smallest $R$-order in $V$ containing $G$.
\end{prop}
\begin{proof}
A word is homogeneous of weight the sum of the weights of its letters, which are positive, so there are finitely many words of each weight. By Lemma~\ref{l:words}(i), $\Lambda_G$
contains every $G$-monomial. Hence $\Lambda_G$ is graded, and $\Lambda_G\cap V_\ell$ is a finitely generated $R$-module spanning $V_\ell$. It contains $\vac$, and any order
containing $G$ contains every letter and every word. By Lemma~\ref{l:words}(iii), and since $u(m)\vac=0$ and $\vac(m)v=0$ for $m\ge0$, it remains to show $u(m)v\in\Lambda_G$ for
words $u,v$ and $m\ge0$. By hypothesis and Lemma~\ref{l:words}(i), $a(m)b\in\Lambda_G$ for $a,b\in G$ and $m\ge0$.

We argue by induction on $\mathsf w=\mathrm{wt}\,u+\mathrm{wt}\,v$. If $u=L(-1)^{(r)}a$ and $v=L(-1)^{(t)}b$ are letters, then by \eqref{e:hs1} and \eqref{e:hs2},
$u(m)v=(-1)^r\binom mr\,a(m-r)L(-1)^{(t)}b$ is a combination of the $L(-1)^{(t-i)}\bigl(a(m-r-i)b\bigr)$ with $m-r-i\ge0$, which lie in $\Lambda_G$ by Lemma~\ref{l:words}(ii).
If $v=v_1(-1)v_2$, the commutator formula gives
\[ u(m)\,v_1(-1)v_2=v_1(-1)\,u(m)v_2+\sum_{j=0}^m\tbinom mj\,\bigl(u(j)v_1\bigr)(m-1-j)\,v_2.\]
Here $u(m)v_2$ and $u(j)v_1$ lie in $\Lambda_G$ by induction, and $u(j)v_1$ is a combination of $\vac$ and words $w$ with $\mathrm{wt}\,w+\mathrm{wt}\,v_2=\mathsf w-j-1<\mathsf w$. So every term lies
in $\Lambda_G$, by induction when $m-1-j\ge0$ and by Lemma~\ref{l:words}(iii) otherwise. Finally, if $u=u_1(-1)u_2$ and $v$ is a letter, skew-symmetry
\cite[Lemma~3.8]{Mason18} gives $u(m)v=(-1)^{m+1}\sum_{i\ge0}(-1)^iL(-1)^{(i)}\bigl(v(m+i)u\bigr)$, a finite sum of terms in $\Lambda_G$ by the previous case at the same $\mathsf w$.
\end{proof}

By Proposition~\ref{p:closure}, if the products $a(m)b$ with $m\ge0$ of the generators are integral, then the order is spanned by iterated negative products of translates of the generators. Without that hypothesis, the vertex subring generated by a
subset $G$ is spanned by the coefficients of the products $Y(u_1,x_1)\cdots Y(u_k,x_k)\vac$ with $u_i\in G$ \cite[Proposition~2.1]{McRae}. The induction in the proof of
Proposition~\ref{p:closure} follows that of \cite[Lemma~3.2]{DSK05}, carried out over $R$.

\begin{thm}[Theorem~F(i)]\label{t:existence}
If $V$ is strongly generated by finitely many homogeneous elements of positive weight, then $V$ has an $R$-order. This holds in particular if $V$ is $C_2$-cofinite.
\end{thm}
\begin{proof}
Let $G$ be the given finite set. Replace it by the set $G'$ of Lemma~\ref{l:rescale}, and apply Proposition~\ref{p:closure} to $G'$. If $V$ is $C_2$-cofinite, such a set
exists by Lemma~\ref{l:c2gen}.
\end{proof}

\begin{ex}\label{ex:noorder}
Finite-dimensional weight spaces do not suffice for Theorem~\ref{t:existence}. Let $\mathfrak h=\QQ e_1\oplus\QQ e_2$ with $\langle e_1,e_1\rangle=\langle e_2,e_2\rangle=0$ and
$\langle e_1,e_2\rangle=1$. Let $H$ be the Heisenberg vertex operator algebra of $\mathfrak h$, with conformal vector $\omega=e_1(-1)e_2(-1)\vac$, and for $\beta\in\mathfrak h$ let
$M(\beta)$ be its Fock module on which $h(0)$ acts by $\langle h,\beta\rangle$. Its $L(0)$-eigenvalues are $\frac12\langle\beta,\beta\rangle+m$ with $m\ge0$, and the
eigenspaces are finite-dimensional \cite[Theorem~6.3.3]{LL}. These constructions are defined over $\QQ$. Put $\beta_n=\frac1ne_1+n^2e_2$, so that
$\frac12\langle\beta_n,\beta_n\rangle=n$, and $M=\bigoplus_{n\ge2}M(\beta_n)$. On $W=H\oplus M$ put
\[ Y\bigl((a,u),x\bigr)(b,v)=\bigl(Y(a,x)b,\ Y(a,x)v+e^{xL(-1)}Y(b,-x)u\bigr)\qquad(a,b\in H,\ u,v\in M).\]
This is a vertex algebra with vacuum $\vac$, in which $M$ is an ideal and $u(n)v=0$ for $u,v\in M$ \cite[Proposition~4.8.1]{LL}. The hypothesis there holds with $d=L(-1)$
on $M$ \cite[Proposition~4.1.5]{LL}, and then $\omega(0)$ is the translation operator of $W$. Grade $W$ by the eigenvalues of $L(0)=\omega(1)$. The commutator formula gives
$[L(0),u(n)]=(k-n-1)u(n)$ for $u\in W_k$, so the grading is compatible with the modes. Each $W_k=H_k\oplus\bigoplus_{2\le n\le k}M(\beta_n)_k$ is finite-dimensional, and
$W_0=\QQ\vac$.

For no prime $p$ does $\Qp\otimes_\QQ W$ have a $\Zp$-order. Suppose $U$ is one, and let $a=e_2(-1)\vac\in W_1$. Some $p^ma$ lies in $U$, and its mode $p^me_2(0)$ preserves
each lattice $U\cap W_k$. So its eigenvalues on $W_k$ are integral over $\Zp$. But $e_2(0)$ acts on $M(\beta_n)$ by $\langle e_2,\beta_n\rangle=1/n$, and $M(\beta_n)_n\ne0$,
so for $n=p^{m+1}$ the mode $p^me_2(0)$ has the eigenvalue $1/p$ on $W_n$. Since $\Zp U$ is a $\Zp$-order for every $\ZZ$-order $U$, $W$ has no $\ZZ$-order either. By
Theorem~\ref{t:existence}, $W$ is not finitely strongly generated. Here $W$ is a vertex operator algebra of CFT type with central charge $2$ that is not simple,
$W_0=\QQ\vac$, and $L(1)W_1=0$ because $W_1=H_1$ is spanned by the $e_i(-1)\vac$. So strong generation is needed in Theorem~F(i) even for vertex operator algebras.
\end{ex}

For maximal orders we need the mode pairing of Definition~\ref{d:modepairing} to be non-degenerate, and for this we use a conformal vector. Suppose now that $K$ has
characteristic $0$ and that $V$ is a vertex operator algebra of CFT type, that is, $V$ has a conformal vector $\omega$ whose $L(0)$ is the grading, the $V_k$ are
finite-dimensional, and $V_0=K\vac$. Suppose also that $L(1)V_1=0$. Then $V$ carries a unique invariant bilinear form $\langle\cdot,\cdot\rangle$ with
$\langle\vac,\vac\rangle=1$, and it is symmetric. Over $\mathbf C$ this is \cite[Theorem~3.1 and Proposition~2.6]{Li94}. Over any field of characteristic $0$, invariant forms
correspond to linear functionals on $V_0/L(1)V_1$, and all of them are symmetric \cite[Theorem~1]{Roi04}. Invariance means that for $a\in V_i$,
\begin{equation}\label{e:adjoint}
\langle a(n)v,w\rangle=\langle v,a(n)^\dagger w\rangle,\qquad a(n)^\dagger=(-1)^i\sum_{r\ge0}\bigl(L(1)^{(r)}a\bigr)(2i-n-2-r),
\end{equation}
where $L(1)^{(r)}=L(1)^r/r!$. This is the coefficient form of \cite[(5.3.7)]{FHL}, see also \cite[(2.20)]{Li94} and \cite[(10)]{Roi04}. For $a=\omega$, which satisfies
$L(1)\omega=0$, it gives $\langle L(n)v,w\rangle=\langle v,L(-n)w\rangle$ \cite[(5.2.10)]{FHL}, so distinct weight spaces are orthogonal.

\begin{lem}\label{l:modepairing}
For $u,v\in V_k$,
\[ \mpair uv=(-1)^k\sum_{r\ge0}\bigl\langle L(1)^{(r)}u,\,L(1)^{(r)}v\bigr\rangle.\]
\end{lem}
\begin{proof}
By \eqref{e:adjoint} with $a=u$ and $n=2k-1$,
\[ \mpair uv=\langle u(2k-1)v,\vac\rangle=(-1)^k\sum_{r\ge0}\bigl\langle v,\bigl(L(1)^{(r)}u\bigr)(-1-r)\vac\bigr\rangle=(-1)^k\sum_{r\ge0}\bigl\langle v,L(-1)^{(r)}L(1)^{(r)}u\bigr\rangle,\]
which is the formula, since $L(-1)^{(r)}$ is adjoint to $L(1)^{(r)}$ and the form is symmetric.
\end{proof}

For $k\ge1$ let $P_k=\ker(L(1)|_{V_k})$.

\begin{lem}\label{l:quasiprimary}
For $M\ge1$ we have $V_M=P_M\oplus L(-1)V_{M-1}$, and this decomposition is orthogonal for $\langle\cdot,\cdot\rangle$. For $M\ge2$, $L(-1)$ is injective on $V_{M-1}$.
\end{lem}
\begin{proof}
From $[L(1),L(-1)]=2L(0)$ one gets $L(1)L(-1)^{s+1}x=(s+1)(2k+s)L(-1)^sx$ for $x\in P_k$ and $s\ge0$. We show by induction on $M$ that
$V_M=\bigoplus_{k=1}^ML(-1)^{M-k}P_k$ and that $L(1)L(-1)$ is invertible on $V_M$. For $M=1$, $V_1=P_1$ because $L(1)V_1=0$, and $L(1)L(-1)$ acts on it by $2$. Let $M\ge2$ and
$v\in V_M$. Since $L(1)L(-1)$ is invertible on $V_{M-1}$, there is $y\in V_{M-1}$ with $L(1)v=L(1)L(-1)y$, and then $v-L(-1)y\in P_M$. If $x+L(-1)y=0$ with $x\in P_M$, then
$L(1)L(-1)y=0$, so $y=0$. Hence $V_M=P_M\oplus L(-1)V_{M-1}$, and $L(-1)$ is injective on $V_{M-1}$. By the first formula with $s=M-k$, $L(1)L(-1)$ acts on
$L(-1)^{M-k}P_k$ by $(M-k+1)(M+k)\ne0$, so it is invertible on $V_M$. For $M=1$ the summand $L(-1)V_0$ is zero, since $L(-1)\vac=0$. Finally, for $x\in P_M$ and $y\in V_{M-1}$,
$\langle x,L(-1)y\rangle=\langle L(1)x,y\rangle=0$.
\end{proof}

\begin{lem}\label{l:nondeg}
If $V$ is simple, then $\langle\cdot,\cdot\rangle$ and the mode pairing are non-degenerate on each $V_k$.
\end{lem}
\begin{proof}
The radical of $\langle\cdot,\cdot\rangle$ is stable under all modes by \eqref{e:adjoint}, including $L(-1)=\omega(0)$, so it is an ideal by skew-symmetry \cite[Lemma~3.8]{Mason18}. It
does not contain $\vac$, so it is zero, and $\langle\cdot,\cdot\rangle$ is non-degenerate on each $V_k$. By Lemma~\ref{l:quasiprimary} it is non-degenerate on each $P_M$.

For $x,x'\in P_M$ only the term $r=0$ of Lemma~\ref{l:modepairing} survives, so $\mpair x{x'}=(-1)^M\langle x,x'\rangle$. For $y\in V_{M-1}$ the same lemma and
Lemma~\ref{l:quasiprimary} give $\mpair x{L(-1)y}=(-1)^M\langle x,L(-1)y\rangle=0$. By \eqref{e:hs1} and \eqref{e:hs2}, for $a,b\in V_{M-1}$,
\[ \bigl(L(-1)a\bigr)(2M-1)\,L(-1)b=-(2M-1)\Bigl(L(-1)\bigl(a(2M-2)b\bigr)+(2M-2)\,a(2M-3)b\Bigr).\]
Here $a(2M-2)b$ has weight $-1$, so it vanishes, and $\mpair{L(-1)a}{L(-1)b}=-(2M-2)(2M-1)\mpair ab$. So on $V_M=P_M\oplus L(-1)V_{M-1}$ the mode pairing is the orthogonal sum of
$(-1)^M\langle\cdot,\cdot\rangle$ on $P_M$ and, for $M\ge2$, a nonzero multiple of the mode pairing of $V_{M-1}$ transported by the injective map $L(-1)$. By induction on $M$,
starting from $\mpair\vac\vac=1$, it is non-degenerate on every $V_M$.
\end{proof}

\begin{thm}[Theorem~F(ii)]\label{t:maxexistence}
Let $K$ have characteristic $0$, and let $V$ be a simple vertex operator algebra of CFT type over $K$ with $L(1)V_1=0$. Then every $R$-order in $V$ is contained in a maximal one. If
$V$ is moreover strongly generated by finitely many homogeneous elements of positive weight, for instance $C_2$-cofinite, then $V$ has a maximal $R$-order.
\end{thm}
\begin{proof}
Let $U$ be an $R$-order, and put $Y_k=\{v\in V_k:\mpair uv\in R\text{ for all }u\in U\cap V_k\}$. Since $U\cap V_k$ spans $V_k$ and the mode pairing is non-degenerate on $V_k$
(Lemma~\ref{l:nondeg}), $Y_k$ lies in the $R$-span of a dual basis, so it is a finitely generated $R$-module. The argument of Proposition~\ref{p:ordergeneral}(i) works over
$R$, because an element of $K$ whose powers lie in a finitely generated $R$-module is integral over $R$, hence lies in $R$. It shows that every order $U'\supseteq U$ satisfies
$\mpair{U'\cap V_k}{U'\cap V_k}\subseteq R$, so $U'\cap V_k\subseteq Y_k$. Given a chain of orders containing $U$, in each weight their pieces form a chain of submodules of the
Noetherian module $Y_k$, which has a largest member. So the union of the chain is graded with finitely generated pieces, and it is closed under all modes, since any two of its
elements lie in a common member. It is an order, and Zorn's lemma gives a maximal order containing $U$. The last statement follows from Theorem~\ref{t:existence}.
\end{proof}

Maximality can be tested one prime at a time. Suppose $R\ne K$. For a maximal ideal $\mathfrak p$ of $R$ let $\hat R_{\mathfrak p}$ and $\hat K_{\mathfrak p}$ be the
completions, and $V_{\hat K_{\mathfrak p}}=\hat K_{\mathfrak p}\otimes_KV$. For an $R$-order $\Lambda$ put $\Lambda_k=\Lambda\cap V_k$.

\begin{lem}\label{l:maxlocal}
An $R$-order $\Lambda$ in $V$ is maximal if and only if $\hat R_{\mathfrak p}\Lambda$ is a maximal $\hat R_{\mathfrak p}$-order in $V_{\hat K_{\mathfrak p}}$ for every maximal
ideal $\mathfrak p$ of $R$.
\end{lem}
\begin{proof}
For an $R$-order $\Lambda'$, the module $\hat R_{\mathfrak p}\Lambda'$ contains $\vac$, is closed under the modes, which extend $\hat K_{\mathfrak p}$-bilinearly, and is the
direct sum of the full $\hat R_{\mathfrak p}$-lattices $\hat R_{\mathfrak p}\Lambda'_k$ \cite[Theorem~(5.2)]{Reiner}, applied to $R_{\mathfrak p}$. So it is an $\hat R_{\mathfrak p}$-order. In each weight
we use the local--global principle for lattices \cite[Theorem~(5.3)]{Reiner}. It says that $\Lambda'_k=V_k\cap\bigcap_{\mathfrak p}\hat R_{\mathfrak p}\Lambda'_k$, and that
if $Y_{\mathfrak p}$ is a full $\hat R_{\mathfrak p}$-lattice in $\hat K_{\mathfrak p}\otimes_KV_k$ for each $\mathfrak p$, equal to $\hat R_{\mathfrak p}\Lambda_k$ for all but
finitely many $\mathfrak p$, then $N=V_k\cap\bigcap_{\mathfrak p}Y_{\mathfrak p}$ is a full $R$-lattice in $V_k$ with $\hat R_{\mathfrak p}N=Y_{\mathfrak p}$ for every
$\mathfrak p$.

Suppose that every $\hat R_{\mathfrak p}\Lambda$ is maximal, and let $\Lambda'\supseteq\Lambda$ be an $R$-order. Then $\hat R_{\mathfrak p}\Lambda'=\hat R_{\mathfrak p}\Lambda$
for every $\mathfrak p$, so $\Lambda'_k=\Lambda_k$ for every $k$, and $\Lambda'=\Lambda$. Conversely, let $\Lambda$ be maximal, fix $\mathfrak p$, and let
$T\supseteq\hat R_{\mathfrak p}\Lambda$ be an $\hat R_{\mathfrak p}$-order. Let $\Lambda'$ be the set of $v\in V$ with $v\in T$ and $v\in\hat R_{\mathfrak q}\Lambda$ for every
$\mathfrak q\ne\mathfrak p$. It contains $\Lambda$, it is closed under all modes, and it is graded, because $T$ and the $\hat R_{\mathfrak q}\Lambda$ are. By the second statement
above, each $\Lambda'\cap V_k$ is a full $R$-lattice in $V_k$ with $\hat R_{\mathfrak p}(\Lambda'\cap V_k)=T\cap(V_{\hat K_{\mathfrak p}})_k$. So $\Lambda'$ is an order, hence
$\Lambda'=\Lambda$, and $T=\hat R_{\mathfrak p}\Lambda'=\hat R_{\mathfrak p}\Lambda$.
\end{proof}

The invariant bilinear form gives a second dual. For an $R$-order $U$ put
\[ U^\#=\{v\in V:\ \langle u,v\rangle\in R\text{ for all }u\in U\},\]
and let $U^\vee$ be its modal dual, defined as in Definition~\ref{d:modepairing} with $R$ in place of $\Zp$. We call $U$ \emph{self-dual} if $U^\#=U$, and a \emph{DP order}, for divided powers, if
$L(1)^{(r)}U\subseteq U$ for all $r\ge0$.

\begin{lem}\label{l:dpdual}
Let $K$ have characteristic $0$, let $V$ be a vertex operator algebra of CFT type over $K$ with $L(1)V_1=0$, and let $U$ be an $R$-order in $V$.
\begin{enumerate}[label=(\roman*)]
\item The module $U^\#$ is graded and stable under every $L(1)^{(r)}$.
\item For all $u,v\in V$, $\mpair uv=\bigl\langle e^{L(1)}(-1)^{L(0)}u,\,e^{L(1)}v\bigr\rangle$.
\item If $U$ is a DP order, then $U^\vee=U^\#$.
\item The order $U$ is self-dual if and only if it is a DP order and modally self-dual. A self-dual order is maximal.
\end{enumerate}
\end{lem}
\begin{proof}
(i) Distinct weight spaces are orthogonal and $U$ is graded, so $U^\#$ is graded. For $u\in U$ and $v\in U^\#$, $\langle u,L(1)^{(r)}v\rangle=\langle L(-1)^{(r)}u,v\rangle$ lies in $R$,
since $L(-1)^{(r)}u=u(-r-1)\vac$ lies in $U$.

(ii) Let $u\in V_i$ and $v\in V_j$. By \eqref{e:adjoint} with $a=u$ and $n=i+j-1$, and since $x(-m-1)\vac=L(-1)^{(m)}x$ for $m\ge0$ and $x(n)\vac=0$ for $n\ge0$,
\[ \mpair uv=\langle u(i+j-1)v,\vac\rangle=(-1)^i\sum_{r\ge0}\bigl\langle v,L(-1)^{(j-i+r)}L(1)^{(r)}u\bigr\rangle=(-1)^i\sum_{r\ge0}\bigl\langle L(1)^{(r)}u,L(1)^{(j-i+r)}v\bigr\rangle,\]
where terms with $j-i+r<0$ are zero. Since distinct weight spaces are orthogonal, this is the right side of (ii). Both sides are bilinear, and all sums are finite.

(iii) Since $L(1)$ lowers the weight by $1$, $e^{L(1)}(-1)^{L(0)}=(-1)^{L(0)}e^{-L(1)}$, so this operator is an involution. It preserves $U$, since $U$ is graded and a DP order. So by (ii), $v\in U^\vee$ if and
only if $\langle x,e^{L(1)}v\rangle\in R$ for all $x\in U$, that is, $e^{L(1)}v\in U^\#$. By (i), $e^{L(1)}$ and $e^{-L(1)}$ preserve $U^\#$, so this holds if and only if $v\in U^\#$.

(iv) If $U=U^\#$, then $U$ is a DP order by (i), and $U^\vee=U^\#=U$ by (iii). The converse is (iii). A modally self-dual order is maximal by the proof of
Proposition~\ref{p:ordergeneral}, which works over $R$ as in the proof of Theorem~\ref{t:maxexistence}.
\end{proof}

For $u,v\in V_k$, Lemma~\ref{l:dpdual}(ii) is Lemma~\ref{l:modepairing}. Lemma~\ref{l:dpdual}(iv) says that for DP orders the two
notions of self-duality agree, and in Proposition~\ref{p:symorder} and Theorem~\ref{t:twisted} both hold.

To apply Theorem~\ref{t:maxexistence} to vertex operator algebras known over $\mathbf C$, we compare simplicity over different fields. Recall that an \emph{ideal} of $V$ is
a subspace $I$ with $u(n)v,v(n)u\in I$ for all $u\in I$, $v\in V$ and $n\in\ZZ$, and that $V$ is \emph{simple} if $V\ne0$ and its only ideals are $0$ and $V$.

\begin{lem}\label{l:simplebasechange}
Let $F\subseteq K$ be fields of characteristic $0$, and let $V$ be a vertex operator algebra over $F$ with $V_0=F\vac$. Then $V$ is simple if and only if $V_K=K\otimes_FV$ is
simple. Moreover $C_2(V_K)=K\otimes_FC_2(V)$, so $V$ is $C_2$-cofinite if and only if $V_K$ is.
\end{lem}
\begin{proof}
Let $\mathfrak A$ be the algebra of $F$-linear maps of $V$ generated by all modes. It contains $\vac(-1)=\mathrm{id}$. A subspace stable under $\mathfrak A$ is stable under $L(-1)=\omega(0)$,
so it is an ideal by skew-symmetry \cite[Lemma~3.8]{Mason18}, and conversely. So the ideals of $V$ are its $\mathfrak A$-submodules, and likewise the ideals of $V_K$ are its $K$-subspaces stable under the
$1\otimes a(n)$. Every $\mathfrak A$-linear map $\psi\colon V\to V$ is a scalar. Indeed $\psi(\vac)$ is killed by $L(0)$, so $\psi(\vac)=c\vac$ with $c\in F$, and then
$\psi(v)=v(-1)\psi(\vac)=cv$.

Suppose that $V$ is simple, and let $I\ne0$ be an ideal of $V_K$. Fix an $F$-basis of $K$, and choose $x\in I\smallsetminus\{0\}$ of the form $x=\sum_{j=1}^ne_j\otimes v_j$
with distinct basis vectors $e_j$, nonzero $v_j$ and $n$ minimal. For $a\in\mathfrak A$, $(1\otimes a)x\in I$ is shorter if $av_1=0$, so then $av_j=0$ for all $j$. Since $\mathfrak Av_1$ is a
nonzero ideal, $\mathfrak Av_1=V$, and $av_1\mapsto av_j$ is a well-defined $\mathfrak A$-linear map, hence a scalar $c_j$. So $x=\alpha\otimes v_1$ with $\alpha=\sum_jc_je_j\ne0$, and
$I\supseteq(1\otimes\mathfrak A)x=\alpha\otimes V$. As $I$ is a $K$-subspace, $1\otimes V\subseteq I$, so $I=V_K$. Conversely, if $J$ is a proper nonzero ideal of $V$, then $K\otimes_FJ$ is a
proper nonzero ideal of $V_K$.

The last statement holds because $C_2(V_K)$ is $K$-spanned by the $1\otimes a(-n)b$ with $a,b\in V$ and $n\ge2$, see also \cite[Lemma~4.38]{Gri26a}.
\end{proof}

\begin{ex}\label{ex:maxorders}
Let $V$ be one of the following vertex operator algebras over $\mathbf C$.
\begin{enumerate}[label=(\alph*)]
\item The lattice vertex operator algebra $V_L$ of a positive definite even lattice $L$. It is simple \cite[Theorem~6.5.20]{LL}, $C_2$-cofinite \cite[Proposition~12.5]{DLM00},
and has the $\QQ$-form $\QQ\otimes V_{L,\ZZ}$ \cite[Theorem~4.3]{McRae}, which contains $\omega$ \cite[Proposition~5.5]{McRae}. Its weight-one space is spanned by the $h(-1)\vac$ and the $e^\alpha$ with $\langle\alpha,\alpha\rangle=2$, all
killed by $L(1)$.
\item The simple Virasoro vertex operator algebra $L(c_{r,s},0)$ with $r,s\ge2$ coprime and $c_{r,s}=1-6(r-s)^2/rs$. It is $C_2$-cofinite \cite[Lemma~12.3]{DLM00}. The
$\QQ$-span of the vectors $L(-n_1)\cdots L(-n_k)\vac$ is a $\QQ$-form \cite[Proposition~5.2.1]{McR14}. By the argument of \cite[Proposition~2.2.4]{McR14} over $\QQ$, it is
the vertex $\QQ$-subalgebra generated by $\omega=L(-2)\vac$. The weight-one space is zero.
\item The Moonshine module $V^\natural$. It is holomorphic \cite[Theorem~13]{Don94}. That is, it is completely reducible and $V^\natural$ is its only irreducible module. Since
$\dim V^\natural_0=1$, it is irreducible as a module over itself, hence simple. It is $C_2$-cofinite \cite[Proposition~12.4]{DLM00}, has a $\ZZ$-form containing $\omega$ \cite[Definition~2.18 and Theorem~3.22]{Car19}, hence a $\QQ$-form,
and its weight-one space is zero.
\end{enumerate}
Each is of CFT type. Let $V_{\QQ}$ be the given $\QQ$-form, a vertex operator algebra over $\QQ$ with $V_{\QQ}\otimes_{\QQ}\mathbf C=V$. Since $V_{\QQ}$ is graded and contains
$\omega$, the properties of being of CFT type and of satisfying $L(1)V_1=0$ pass to $V_{\QQ}$ and to $K\otimes_{\QQ}V_{\QQ}$. By Lemma~\ref{l:simplebasechange}, applied to $\QQ\subseteq\mathbf C$ and then to $\QQ\subseteq K$, the vertex operator
algebra $K\otimes_{\QQ}V_{\QQ}$ is simple and $C_2$-cofinite for every field $K$ of characteristic $0$. By Theorem~\ref{t:maxexistence}, $V_{\QQ}$ has a maximal $\ZZ$-order
$\Lambda$, and by Lemma~\ref{l:maxlocal}, $\Zp\Lambda$ is a maximal $\Zp$-order in $\Qp\otimes_{\QQ}V_{\QQ}$ for every prime $p$.
\end{ex}

\begin{rmk}\label{r:existence}
The Heisenberg algebra $S$ is simple, since the $h(n)$ with $n>0$ lower any nonzero vector to a nonzero multiple of $\vac$. It is strongly generated by
$h(-1)\vac$, and $h(m)h(-1)\vac\in\ZZ\vac$ for $m\ge0$. So Proposition~\ref{p:closure} applies to $G=\{h(-1)\vac\}$ over $\Zp$. The order it produces contains every monomial
$h(-n_1)\cdots h(-n_k)\vac$, and it lies in the Fock order, which is an order containing $h(-1)\vac$. So it is the Fock order. With $\omega=\frac12h(-1)^2\vac$, $S$ also satisfies
the hypotheses of the first statement of Theorem~\ref{t:maxexistence}, so every order in $S$ lies in a maximal one. From \S\ref{ss:bialgebra} on, this section constructs maximal orders of $S$
explicitly.

The non-degeneracy in Lemma~\ref{l:nondeg} uses characteristic $0$. On the reduction of the Fock order modulo $p$ the mode pairing is degenerate, since
$\mpair{h(-p)\vac}{h(-p)\vac}=\pm p\binom{2p-1}{p-1}$.

\emph{Literature.} Vertex algebras over arbitrary commutative rings are developed in \cite{Mason18,Gri26a,Gri26b}. Integral forms of vertex operator algebras have been
constructed family by family. Examples are lattice vertex operator algebras \cite[\S3]{DG}, \cite[Theorem~4.3]{McRae}, affine vertex operator algebras \cite{McRae}, vertex
operator algebras generated by a conformal vector lying in a $\QQ$-form \cite[Proposition~2.3.5]{McR14}, the discrete-series Virasoro vertex operator algebras over
$\ZZ[\frac12,c_{r,s},h_{m,n}]$, which are $C_2$-cofinite \cite[Definition~5.11 and Proposition~5.16]{Gri26a}, and the Moonshine module \cite{DG,Car19}. The broadest class we
know of is that of framed vertex operator algebras over $\mathbf C$, which have $\ZZ[\frac12]$-forms \cite[Theorem~13.2]{DLR}. Theorems~\ref{t:existence}
and~\ref{t:maxexistence} assume that $V$ is defined over $K$. Whether a complex vertex operator algebra has a form over a smaller field, for instance a real form, is a different
question \cite[Problem~1]{Mas18five}.

Integral forms that are self-dual for the invariant bilinear form are known for unimodular lattices \cite[Remark~3.7]{DG} and for the Moonshine module \cite{Car19}. For lattice vertex operator algebras see also
Proposition~\ref{p:latticeorder} below. For
$\mathrm{Aut}$-invariant lattices closed under the product of the Griess algebra $V_2$, maximal ones are constructed in \cite{Sim16}, where uniqueness is left open. Whether every
integral form is integral for the invariant bilinear form up to a bounded denominator is asked in \cite[\S3, OQ1]{DG17}, and it is settled there for finitely generated forms up to
commensurability \cite[Lemmas~2.4 and~2.11]{DG17}. A bilinear form that is integral on every integral form, the trace form of the $(m-1)$-th product on $V_m$, appears in
\cite[Remark~6.5]{DG}. The proof of Theorem~\ref{t:maxexistence} uses the mode pairing instead. It is integral on every order, and Lemma~\ref{l:nondeg} bounds, in each
weight, all orders containing a given one, whether or not they are finitely generated. Over rings and in positive characteristic, contragredient modules and invariant forms need
the divided powers $L(1)^n/n!$ to act \cite{LM18}, \cite[\S3]{Gri26a}, while the mode pairing is defined over any ring.
\end{rmk}

For the lattice vertex operator algebras of Example~\ref{ex:maxorders}(a) the maximal orders are explicit away from the primes dividing $\det L$, the determinant of the Gram matrix of $L$.
The integral form $V_{L,\ZZ}$ of \cite[Theorem~4.3]{McRae} is $(V_L)_\ZZ$ of \cite[Theorem~3.3]{DG}, and we use the construction of $V_L$ there. Let $\mathfrak h=\QQ\otimes L$. For $h\in\Qp\otimes L$ define commuting operators $\cE_{h,k}$ on $\Qp\otimes_\QQ V_{L,\QQ}$
by $\sum_{k\ge0}\cE_{h,k}w^k=\exp\bigl(\sum_{n\ge1}h(-n)\,w^n/n\bigr)$. On $S$, with $h$ the generator, the same formula gives the states $\cE_{a,k}$ of Definition~\ref{d:grouplike} below as $\cE_{ah,k}\vac$. Then $V_{L,\ZZ}$ is the $\ZZ$-span of the vectors $\cE_{\alpha_1,n_1}\cdots\cE_{\alpha_r,n_r}e^\gamma$ with $\alpha_i,\gamma\in L$ \cite[Theorem~3.3]{DG},
\cite[(4.33)]{McRae}.

\begin{prop}\label{p:latticeorder}
Let $L$ be a positive definite even lattice and $p$ a prime. The $\Zp$-order $U=\Zp V_{L,\ZZ}$ in $\Qp\otimes_\QQ V_{L,\QQ}$ is self-dual if and only if $p\nmid\det L$.
It is then a DP order, modally self-dual, and maximal.
\end{prop}
\begin{proof}
Let $\gamma_1,\dots,\gamma_d$ be a basis of $L$ and $\beta_1,\dots,\beta_d$ the dual basis of $\mathfrak h$, with $\langle\beta_i,\gamma_j\rangle=\delta_{ij}$. For a partition
$\lambda$ put $s_\lambda(h)=\det(\cE_{h,\lambda_a+b-a})_{a,b}$. The invariant form of \cite{DG} is $\langle\cdot,\cdot\rangle$, by uniqueness. It is integral on $V_{L,\ZZ}$,
and in each weight the vectors $s_{\lambda^{(1)}}(-\beta_1)\cdots s_{\lambda^{(d)}}(-\beta_d)e^{-\gamma}$, with partitions $\lambda^{(1)},\dots,\lambda^{(d)}$, form the basis dual to a $\ZZ$-basis of $V_{L,\ZZ}$
\cite[Proposition~3.6(i),(iii)]{DG}. A dual basis stays dual after extending scalars to $\Zp$, so these vectors span $U^\#$ over $\Zp$.

Suppose $p\nmid\det L$. Then the inverse of the Gram matrix of $L$ has entries in $\Zp$, so $-\beta_i=\sum_jc_{ij}\gamma_j$ with $c_{ij}\in\Zp$. By the definition,
$\sum_k\cE_{h+h',k}w^k=\sum_k\cE_{h,k}w^k\cdot\sum_k\cE_{h',k}w^k$, and for $c\in\Zp$,
\[ \sum_k\cE_{ch,k}w^k=\Bigl(\sum_k\cE_{h,k}w^k\Bigr)^c=\sum_{r\ge0}\binom cr\Bigl(\sum_{k\ge1}\cE_{h,k}w^k\Bigr)^r,\]
with $\binom cr\in\Zp$. So each $\cE_{-\beta_i,m}$ is a polynomial with coefficients in $\Zp$ in the $\cE_{\gamma_j,n}$, every spanning vector of $U^\#$ lies in $U$, and $U^\#=U$.

Suppose $p\mid\det L$. Then there is $x\in\Qp\otimes L$ with $\langle x,L\rangle\subseteq\Zp$ and $x\notin\Zp\otimes L$. The weight-one piece of $U$ is spanned by the
$h(-1)\vac$ with $h\in L$ and the $e^\alpha$ with $\langle\alpha,\alpha\rangle=2$. For $h'\in\mathfrak h$, the vector $h'(-1)\vac$ is killed by $L(1)$, so
\eqref{e:adjoint} gives $h'(n)^\dagger=-h'(-n)$. With $n=-1$ this gives $\langle h(-1)\vac,x(-1)\vac\rangle=-\langle h,x\rangle\in\Zp$. With $n=0$ and $h'=\alpha$ it gives
$2\langle e^\alpha,x(-1)\vac\rangle=\langle\alpha(0)e^\alpha,x(-1)\vac\rangle=-\langle e^\alpha,\alpha(0)x(-1)\vac\rangle=0$. Distinct weight spaces are
orthogonal, so $x(-1)\vac\in U^\#$. It is not in $U$. Indeed $U$ is the direct sum over $\gamma\in L$ of its intersections with the
subspaces spanned by the vectors $\cE_{\alpha_1,n_1}\cdots\cE_{\alpha_r,n_r}e^\gamma$, and for $\gamma=0$, where $e^0=\vac$, the weight-one part is
$\{h(-1)\vac:h\in\Zp\otimes L\}$.

The last statement is Lemma~\ref{l:dpdual}(iv).
\end{proof}

In Example~\ref{ex:maxorders}(a), let $\Lambda$ be a maximal $\ZZ$-order containing $V_{L,\ZZ}$ (Theorem~\ref{t:maxexistence}). By Lemma~\ref{l:maxlocal}, every $\Zp\Lambda$ is
maximal, and $\Zp\Lambda=\Zp V_{L,\ZZ}$ for $p\nmid\det L$ by Proposition~\ref{p:latticeorder}. So $\Lambda$ and $V_{L,\ZZ}$ differ only at the primes dividing $\det L$,
and $V_{L,\ZZ}$ is a maximal $\ZZ$-order when $L$ is unimodular.

\subsection{The Heisenberg algebra as a bialgebra}\label{ss:bialgebra}
From now on $V=S$. Besides its vertex operators, the polynomial ring $S$ carries a coproduct.

\begin{dfn}\label{d:bialgebra}
The \emph{coproduct} $\Delta\colon S\to S\otimes S$ is the $\Qp$-algebra homomorphism with
\[ \Delta\bigl(h(-n)\vac\bigr)=h(-n)\vac\otimes\vac+\vac\otimes h(-n)\vac\qquad(n\ge1).\]
We write $\Delta u=\sum u'\otimes u''$. The \emph{counit} $\mathsf c\colon S\to\Qp$ sends $v$ to its coefficient of $\vac$.
\end{dfn}

The ring $S$ is the symmetric algebra of the span of the $h(-n)\vac$, and $\Delta$ is its usual coproduct. So $S$ is a commutative and cocommutative graded bialgebra, and
$\Delta(S_{\Zp})\subseteq S_{\Zp}\otimes S_{\Zp}$, because on a monomial $\Delta$ distributes the factors between the two tensor factors in all ways, with coefficients $1$.

\begin{dfn}\label{d:bicharacter}
Let $\mathcal B$ be a commutative $\Qp$-algebra. A \emph{bicharacter} of $S$ with values in $\mathcal B$ is a bilinear map $\chi\colon S\times S\to\mathcal B$ such that $\chi(\vac,v)=\chi(v,\vac)=\mathsf c(v)$ and,
for all $u,u_1,u_2,v,v_1,v_2\in S$,
\[ \chi(u,v_1v_2)=\sum_{(u)}\chi(u',v_1)\,\chi(u'',v_2),\qquad \chi(u_1u_2,v)=\sum_{(v)}\chi(u_1,v')\,\chi(u_2,v'').\]
For a formal variable $z$, put
\[ \rho_z(u,v)=\mathsf c\bigl(Y(u,z)v\bigr)\in\Qp[z,z^{-1}].\]
\end{dfn}

For $u\in S_i$ and $v\in S_j$ the only mode of $u$ that maps $v$ to a multiple of $\vac$ is $u(i+j-1)$, so
\begin{equation}\label{e:rhomode}
\rho_z(u,v)=\mpair uv\,z^{-i-j},\qquad \rho_1(u,v)=\mpair uv\quad\text{for all }u,v\in S.
\end{equation}

Let $h_-(z)$ and $h_+(z)$ collect the terms $h(n)z^{-n-1}$ of $h(z)$ with $n<0$ and with $n>0$. Since $h(0)$ acts by $0$, $h(z)=h_-(z)+h_+(z)$ on $S$. The modes $h(n)$ with
$n<0$ commute, and so do those with $n>0$. So there are algebra homomorphisms $C_z$ and $D_z$ from $S$ to operators on $S$ with $C_z(h(-m)\vac)=\partial^{(m-1)}h_-(z)$ and
$D_z(h(-m)\vac)=\partial^{(m-1)}h_+(z)$, with $\partial^{(k)}$ as in \S\ref{ss:heis}. So $C_z(g)$ involves only the creation modes $h(n)$ with $n<0$, and $D_z(g)$ only the annihilation modes $h(n)$ with $n>0$, which kill $\vac$.

\begin{lem}\label{l:CD}
Let $g,v\in S$.
\begin{enumerate}[label=(\roman*)]
\item The vertex operator is $Y(g,z)=\sum_{(g)}C_z(g')\,D_z(g'')$.
\item The operator $C_z(g)$ is multiplication by $e^{zL(-1)}g$.
\item The operator $D_z(g)$ satisfies $D_z(g)v=\sum_{(v)}\rho_z(g,v')\,v''$.
\end{enumerate}
\end{lem}
\begin{proof}
(i) The field of a monomial is the normally ordered product of the fields $\partial^{(m-1)}h(z)$ of its factors. Split each factor into its two parts and move the $h_-$ parts to the
left. Since the $h(-m)\vac$ are primitive, this gives (i).

(ii) Since $D_z(g)\vac=\mathsf c(g)\vac$, applying (i) to $\vac$ gives $C_z(g)\vac=Y(g,z)\vac$, which is $e^{zL(-1)}g$ by \cite[Lemma~3.1.3]{FBZ}. As $C_z(g)$ is a product of
multiplication operators, it is multiplication by $e^{zL(-1)}g$.

(iii) For every product $Q$ of operators $h(n)$ with $n\ge1$,
\begin{equation}\label{e:Dcoproduct}
Qv=\sum_{(v)}\mathsf c(Qv')\,v''.
\end{equation}
For $Q=1$ this is the counit property. The maps $\Delta\circ h(n)$ and $(h(n)\otimes1)\circ\Delta$ are derivations along $\Delta$ that agree on the primitive generators, so they are
equal, and \eqref{e:Dcoproduct} passes from $Q$ to $Q\,h(n)$. The coefficients of $D_z(g)$ are combinations of such $Q$. By (i) and (ii), and since $\mathsf c$ is multiplicative,
$\mathsf c(e^{zL(-1)}g')=\mathsf c(g')$ and $\sum\mathsf c(g')g''=g$, we get $\rho_z(g,v)=\mathsf c\bigl(D_z(g)v\bigr)$. Now \eqref{e:Dcoproduct} gives (iii).
\end{proof}

\begin{prop}[Normal ordering]\label{p:hopfY}
Let $u,v\in S$.
\begin{enumerate}[label=(\roman*)]
\item The vertex operator is the twisted product
\[ Y(u,z)v=\sum_{(u),(v)}\rho_z(u'',v')\,\bigl(e^{zL(-1)}u'\bigr)\cdot v''.\]
\item The form $\rho_z$ is a bicharacter with values in $\Qp[z,z^{-1}]$.
\item For $m,n\ge1$ we have $\rho_z\bigl(h(-m)\vac,h(-n)\vac\bigr)=n\binom{-n-1}{m-1}z^{-m-n}$.
\end{enumerate}
\end{prop}
\begin{proof}
(i) Combine the three parts of Lemma~\ref{l:CD}.

(ii) The values at $\vac$ follow from $Y(\vac,z)=1$ and $Y(v,z)\vac=e^{zL(-1)}v$. By Lemma~\ref{l:CD}(iii), $\rho_z(u,v)=\mathsf c(D_z(u)v)$. For the first identity,
$D_z(u)(v_1v_2)=\sum D_z(u')v_1\cdot D_z(u'')v_2$ because each $D_z(h(-m)\vac)$ is a derivation, and the counit is multiplicative. For the second,
$\rho_z(u_1u_2,v)=\mathsf c(D_z(u_1)D_z(u_2)v)$, and Lemma~\ref{l:CD}(iii) for $D_z(u_2)$ and cocommutativity give the claim.

(iii) The field $\partial^{(m-1)}h(z)$ is $\sum_k\binom{-k-1}{m-1}h(k)z^{-k-m}$, and $h(k)h(-n)\vac$ is $n\vac$ for $k=n$ and has no vacuum component otherwise.
\end{proof}

\subsection{Hopf lattices}\label{ss:hopflattices}

\begin{dfn}\label{d:hopflattice}
A \emph{Hopf lattice} is a $\Zp$-subalgebra $U\subseteq S$ such that $U=\bigoplus_k(U\cap S_k)$, each $U\cap S_k$ is a lattice in $S_k$, and $\Delta(U)\subseteq U\otimes U$.
Recall from \S\ref{ss:existence} that $L(-1)^{(r)}u=u(-r-1)\vac$, which on $S$ is $L(-1)^ru/r!$.
A Hopf lattice $U$ is \emph{translation-stable} if $L(-1)^{(r)}U\subseteq U$ for all $r\ge0$.
\end{dfn}

Here $U\otimes_{\Zp}U$ is a submodule of $S\otimes S$, since $U$ is free. A Hopf lattice is a Hopf algebra over $\Zp$, which justifies the name. Indeed $U\cap S_0=\Zp\vac$, as
in Proposition~\ref{p:ordergeneral}(i), and the antipode $s$ of $S$, the ring automorphism with $s(h(-n)\vac)=-h(-n)\vac$, satisfies $s(u)=-u-\sum s(u')u''$ for $u\in U\cap S_k$
with $k\ge1$, the sum running over the terms of $\Delta u-u\otimes\vac-\vac\otimes u$, whose first factors have weight less than $k$. So $s(U)\subseteq U$ by induction on the weight.

The Fock order is a Hopf lattice by the remarks after Definition~\ref{d:bialgebra}. It is translation-stable, because $L(-1)^{(r)}h(-m)\vac=\binom{m+r-1}r\,h(-m-r)\vac$ and because
$L(-1)$ is a derivation of $S$, so that the divided-power Leibniz rule
\[ L(-1)^{(r)}(ab)=\sum_{i=0}^rL(-1)^{(i)}a\cdot L(-1)^{(r-i)}b\]
extends this to products.

\begin{thm}\label{t:char}
A Hopf lattice $U$ is an order if and only if it is translation-stable and $\mpair UU\subseteq\Zp$.
\end{thm}
\begin{proof}
Let $U$ be an order. For $u\in U$, $L(-1)^{(r)}u=u(-r-1)\vac$ lies in $U$. And $\mpair UU\subseteq\Zp$ by
Proposition~\ref{p:ordergeneral}(i).

Conversely, let $u\in U_i$ and $v\in U_j$. Since $\Delta$ is graded and $U\otimes U=\bigoplus_{a,b}U_a\otimes U_b$, we can write $\Delta u=\sum_su'_s\otimes u''_s$ and
$\Delta v=\sum_tv'_t\otimes v''_t$ with homogeneous $u'_s,u''_s,v'_t,v''_t\in U$. By Proposition~\ref{p:hopfY}(i) and \eqref{e:rhomode}, the coefficient of $z^{-n-1}$ is
\[ u(n)v=\sum_{s,t}\mpair{u''_s}{v'_t}\,\bigl(L(-1)^{(k)}u'_s\bigr)\cdot v''_t,\qquad k=\operatorname{wt}u''_s+\operatorname{wt}v'_t-n-1,\]
where the terms with $k<0$ are omitted. Each coefficient $\mpair{u''_s}{v'_t}$ lies in $\Zp$, each $L(-1)^{(k)}u'_s$ lies in $U$ by translation-stability, and $U$ is closed under
products. So $u(n)v\in U$.
\end{proof}

Translation-stable Hopf lattices need not be orders.

\begin{ex}\label{p:Ga}
The ring $\Zp[h(-n)\vac/n:\ n\ge1]$ is a translation-stable Hopf lattice that strictly contains the Fock order. Indeed, the generators are primitive, and
\[ L(-1)^{(r)}\bigl(h(-m)\vac/m\bigr)=\binom{m+r}r\,h(-m-r)\vac/(m+r).\]
It is not an order, because Proposition~\ref{p:hopfY}(iii) with $m=n=p$ and \eqref{e:rhomode} give
\[ \mpair{h(-p)\vac/p}{h(-p)\vac/p}=\frac{(-1)^{p-1}}p\binom{2p-1}{p-1},\]
which is not in $\Zp$, since $\binom{2p-1}{p-1}\equiv1\pmod p$ by Lucas' theorem.
\end{ex}

\subsection{Grouplike states and the symmetric-function order}\label{ss:symorder}
The Fock order is generated by the \emph{current} $h(-1)\vac$, the state whose field is $h(z)$, and its translates $L(-1)^{(r)}h(-1)\vac=h(-1-r)\vac$. Other orders come from
exponentials of the potential of Definition~\ref{d:grouplike}. Let $\Sf$ be the ring of symmetric functions with integer coefficients in infinitely many variables
\cite[I.2]{Macdonald}, with power sums $p_n$, complete symmetric functions $h_k$ and Schur functions $s_\lambda$, indexed by partitions $\lambda$. The letter $h$ now has two meanings.
Under the map $\iota$ of Definition~\ref{d:iota}, the power sum $p_k$ goes to the Heisenberg state $h(-k)\vac$, and the complete symmetric function $h_k$ goes to $\cE_{1,k}$.

\begin{dfn}\label{d:grouplike}
Let $w$ be a formal variable. The \emph{potential} is
\[ \phi(w)=\sum_{n\ge1}h(-n)\vac\,\frac{w^n}n\in S[[w]],\]
so called because its derivative $\phi'(w)=\sum_nh(-n)\vac\,w^{n-1}=Y(h(-1)\vac,w)\vac$ is the field of the current applied to the vacuum. For an element $a$ of a commutative
$\Qp$-algebra $\mathcal B$, define $\cE_{a,k}\in S\otimes\mathcal B$ by
\[ \cE_a(w)=\exp\bigl(a\,\phi(w)\bigr)=\sum_{k\ge0}\cE_{a,k}\,w^k,\]
the exponential being taken in $(S\otimes\mathcal B)[[w]]$. For a subring $O\subseteq\mathcal B$ let $O[\cE_a]$ be the $O$-subalgebra of $S\otimes\mathcal B$ generated by the $\cE_{a,k}$.
\end{dfn}

\begin{dfn}\label{d:iota}
For $\mathcal B$ and $a$ as in Definition~\ref{d:grouplike}, let
\[ \iota_a\colon\Sf\otimes\mathcal B\to S\otimes\mathcal B,\qquad \iota_a(p_n)=a\,h(-n)\vac,\]
be the ring homomorphism determined by these values. Put $\iota=\iota_1$ and $\Ssym=\iota(\Sf\otimes\Zp)$.
\end{dfn}

Since the $p_n$ are algebraically independent generators of $\Sf\otimes\QQ$ \cite[I, (2.12)]{Macdonald}, $\iota\colon\Sf\otimes\Qp\to S$ is an isomorphism of graded
rings, with $p_n$ in degree $n$. By \cite[I, (2.14)]{Macdonald} and its proof, $\sum_kh_kw^k=\exp\bigl(\sum_np_nw^n/n\bigr)$. So $\iota_a(h_k)=\cE_{a,k}$, and $\Ssym=\Zp[\cE_1]$ has the $\Zp$-basis
$\iota(s_\lambda)$ \cite[I, (2.8) and (3.3)]{Macdonald}. The Cauchy identity
\cite[I, (4.3)]{Macdonald} reads, in variables $w_1,w_2,\dots$,
\begin{equation}\label{e:cauchy}
\prod_i\cE_a(w_i)=\sum_\lambda s_\lambda(w)\,\iota_a(s_\lambda).
\end{equation}

\begin{lem}\label{l:grouplike}
Let $a,b$ be elements of a commutative $\Qp$-algebra $\mathcal B$.
\begin{enumerate}[label=(\roman*)]
\item The series $\cE_a(w)$ is grouplike, $\Delta \cE_a(w)=\cE_a(w)\otimes \cE_a(w)$. Also $\cE_a(w)\cE_b(w)=\cE_{a+b}(w)$ and $\cE_0(w)=\vac$.
\item For a formal variable $s$, $e^{sL(-1)}\cE_a(w)=\cE_a(w+s)\,\cE_a(s)^{-1}$ and $e^{sL(1)}\cE_a(w)=\cE_a\bigl(w/(1-sw)\bigr)$. Hence, for $k\ge1$ and $r\ge0$,
\[ L(1)^{(r)}\cE_{a,k}=\binom{k-1}r\cE_{a,k-r}.\]
\item Put
\[ \Omega(w,w')=1+\frac{ww'}{(1+w)(1-w')}\in\ZZ[[w,w']].\]
Extend the mode pairing coefficientwise to series. Then for variables $w_1,\dots,w_r$ and $w'_1,\dots,w'_{r'}$,
\[ \Bigl(\prod_i\cE_a(w_i)\,\Big|\,\prod_j\cE_b(w'_j)\Bigr)=\prod_{i,j}\Omega(w_i,w'_j)^{ab}.\]
\end{enumerate}
\end{lem}
\begin{proof}
(i) The coefficients of $\phi(w)$ are primitive, and $\Delta$ is a continuous ring homomorphism. The other two statements are properties of the exponential.

(ii) We have $L(-1)\phi(w)=\sum_nh(-n-1)\vac\,w^n=\phi'(w)-h(-1)\vac$. The series $\phi(w+s)-\phi(s)$ equals $\phi(w)$ at $s=0$, and its derivative in $s$ is
$\phi'(w+s)-\phi'(s)$, which is $L(-1)$ applied to it coefficientwise. The series $e^{sL(-1)}\phi(w)$ satisfies the same differential equation with the same initial value. So
$e^{sL(-1)}\phi(w)=\phi(w+s)-\phi(s)$. Since $L(-1)$ is a derivation, $e^{sL(-1)}$ is a ring homomorphism, and exponentiating gives the first identity. On $S$,
$L(1)=\sum_{n\ge1}h(-n)h(n+1)$, since $h(0)$ acts by $0$. So $L(1)$ is a derivation of $S$ with $L(1)h(-n-1)\vac=(n+1)h(-n)\vac$, and $L(1)\phi(w)=\sum_{n\ge1}h(-n)\vac\,w^{n+1}=w^2\phi'(w)$.
The series $\phi(w/(1-sw))$ equals $\phi(w)$ at $s=0$, and its derivative in $s$ is $\frac{w^2}{(1-sw)^2}\phi'\bigl(\frac w{1-sw}\bigr)$, which is $L(1)$ applied to it coefficientwise. So
$e^{sL(1)}\phi(w)=\phi(w/(1-sw))$, and exponentiating gives the second identity. The coefficient of $s^rw^k$ in $\cE_a(w/(1-sw))=\sum_j\cE_{a,j}w^j(1-sw)^{-j}$ is
$\binom{k-1}r\cE_{a,k-r}$.

(iii) By \eqref{e:rhomode} the left side is $\rho_1$ of the two products, which are grouplike by (i). For grouplike $g$ the identities of
Proposition~\ref{p:hopfY}(ii) become $\rho_1(g,v_1v_2)=\rho_1(g,v_1)\,\rho_1(g,v_2)$, and similarly in the first slot. So it suffices to take $r=r'=1$, and we may treat $a$ and $b$ as indeterminates. Put
$\Psi(a,b)=\rho_1(\cE_a(w),\cE_b(w'))$, a series in $w,w'$ whose coefficients are polynomials in $a$ and $b$, with constant term $1$. By (i) and Proposition~\ref{p:hopfY}(ii),
$\Psi(a+a',b)=\Psi(a,b)\Psi(a',b)$ and $\Psi(a,b+b')=\Psi(a,b)\Psi(a,b')$. So $\log\Psi$ is additive in each of $a$ and $b$, and hence it is $ab$ times the coefficient of $ab$ in $\Psi$. Since
$\cE_a(w)=\vac+a\phi(w)+O(a^2)$ and $\rho_1(\phi(w),\vac)=0$, this coefficient is $\rho_1(\phi(w),\phi(w'))$. By
Proposition~\ref{p:hopfY}(iii) and the identity $\sum_{m\ge1}\binom{-n-1}{m-1}\frac{w^m}m=\int_0^w(1+t)^{-n-1}dt=\frac1n\bigl(1-(1+w)^{-n}\bigr)$,
\[ \rho_1\bigl(\phi(w),\phi(w')\bigr)=\sum_{n\ge1}\frac{w'^n}n\Bigl(1-(1+w)^{-n}\Bigr)=\log\frac{1-w'/(1+w)}{1-w'}=\log \Omega(w,w').\qedhere\]
\end{proof}

The form $\Omega$ simplifies after two substitutions. Put
\begin{equation}\label{e:yy}
y=\frac w{1+w},\qquad y'=\frac{w'}{1-w'},\qquad \Omega(w,w')=1+yy'.
\end{equation}
Both substitutions have integral inverses, $w=y/(1-y)$ and $w'=y'/(1+y')$. So for any subring $O$ of a $\Qp$-algebra, a series in $w,w'$ has coefficients in $O$ if and only if
it does as a series in $y,y'$.

\begin{lem}\label{l:duality}
Let $E$ be a finite extension of $\Qp$ with ring of integers $O$, and let $a\in O^\times$. Then $O[\cE_a]$ is the $O$-span of the $\iota_a(s_\mu)$, and
\[ \{v\in S\otimes E:\ \mpair uv\in O\text{ for all }u\in O[\cE_a]\}=O[\cE_{a^{-1}}].\]
\end{lem}
\begin{proof}
The first statement is the image under $\iota_a$ of $\Sf\otimes O=O[h_1,h_2,\dots]$. For the second, put $b=a^{-1}$, $y_i=w_i/(1+w_i)$ and $y'_j=w'_j/(1-w'_j)$, and
write $s_\lambda(y)=\sum_\mu\alpha_{\lambda\mu}s_\mu(w)$ and $s_\lambda(y')=\sum_\nu\alpha'_{\lambda\nu}s_\nu(w')$. The coefficients are integers \cite[I, (3.3)]{Macdonald}. Since
$y_i\equiv w_i$ and $y'_j\equiv w'_j$ modulo terms of higher degree, $\alpha_{\lambda\mu}$ vanishes unless $|\mu|\ge|\lambda|$, it equals $\delta_{\lambda\mu}$ when $|\mu|=|\lambda|$,
and likewise for $\alpha'$. So both matrices are unitriangular for the size of partitions. By Lemma~\ref{l:grouplike}(iii), \eqref{e:yy}, the dual Cauchy identity
\cite[I, (4.3$'$)]{Macdonald} and \eqref{e:cauchy},
\[ \sum_{\mu,\nu}s_\mu(w)s_\nu(w')\,\mpair{\iota_a(s_\mu)}{\iota_b(s_\nu)}=\prod_{i,j}(1+y_iy'_j)=\sum_\lambda s_\lambda(y)\,s_{\lambda'}(y'),\]
where $\lambda'$ is the conjugate partition. So $\mpair{\iota_a(s_\mu)}{\iota_b(s_\nu)}=\sum_\lambda\alpha_{\lambda\mu}\alpha'_{\lambda'\nu}$. Let $v=\sum_\nu c_\nu\iota_b(s_\nu)$ with $c_\nu\in E$, and put $d_\lambda=\sum_\nu\alpha'_{\lambda'\nu}c_\nu$.
Then $\mpair{\iota_a(s_\mu)}v=d_\mu+\sum_{|\lambda|<|\mu|}\alpha_{\lambda\mu}d_\lambda$. By induction on $|\mu|$, all these pairings lie in $O$ if and only if all $d_\lambda$ do.
Since $d_\lambda=c_{\lambda'}+\sum_{|\nu|>|\lambda|}\alpha'_{\lambda'\nu}c_\nu$ and only finitely many $c_\nu$ are nonzero, descending induction on $|\lambda|$ shows that all
$d_\lambda$ lie in $O$ if and only if all $c_\nu$ do, that is, if and only if $v\in O[\cE_b]$.
\end{proof}

\begin{prop}\label{p:symorder}
The module $\Ssym$ is a self-dual order. It is therefore a DP order, modally self-dual, and maximal. It strictly contains the Fock order, for every prime $p$. We call it the
\emph{symmetric-function order}.
\end{prop}
\begin{proof}
The lattice $\Ssym=\Zp[\cE_1]$ is graded with $\Zp$-basis the $\iota(s_\lambda)$. It is a Hopf lattice by Lemma~\ref{l:grouplike}(i). It is translation-stable by
Lemma~\ref{l:grouplike}(ii), because $(w+s)^k$ has integer coefficients and $\cE_1(s)^{-1}=\cE_{-1}(s)$ has coefficients in $\Ssym$, and by the divided-power Leibniz rule for products. Lemma~\ref{l:duality} with $E=\Qp$ and $a=1$ shows
that $(\Ssym)^\vee=\Ssym$. In particular $\mpair\Ssym\Ssym\subseteq\Zp$, so $\Ssym$ is an order by Theorem~\ref{t:char}. It is maximal by Proposition~\ref{p:ordergeneral}(ii).
By Lemma~\ref{l:grouplike}(ii), each $L(1)^{(r)}$ maps the generators $\cE_{1,k}$ into $\Ssym$, and since $L(1)$ is a derivation, the divided-power Leibniz rule extends this to
products. So $\Ssym$ is a DP order, and it is self-dual by Lemma~\ref{l:dpdual}(iii), which applies to $S$ by Remark~\ref{r:existence}. It
contains the Fock order because $h(-n)\vac$ is the coefficient of $w^{n-1}$ in the logarithmic derivative $\phi'(w)=\cE_1'(w)\cE_1(w)^{-1}$. The containment is strict, and no
multiple $p^m\Ssym$ lies in the Fock order, because the coefficient of $h(-1)^n\vac$ in $\cE_{1,n}$ is $1/n!$.
\end{proof}

\begin{rmk}\label{r:symlit}
The coefficients of $\exp\bigl(\sum_{n\ge1}X_n\zeta^n/n\bigr)$, with $X_n=t^{rn}\otimes H$ for a coroot $H$ and $r\ne0$, are among the generators of Garland's $\ZZ$-form of the
enveloping algebra of an untwisted affine Lie algebra \cite[(5.5), (5.6), Theorem~5.8 and Remark~(ii)]{Gar78}. Garland defines them by a recursion. The exponential generating
function is \cite[(4.1.12) and Remark~4.1.15(i)]{Mit85}. Let $L$ be a positive definite even lattice. The coefficients of the series
\[ \exp\Bigl(\sum_{n\ge1}\gamma(-n)\vac\,\frac{z^n}n\Bigr),\qquad \gamma\in L,\]
generate the integral form $M(1)_\ZZ$ of the Heisenberg subalgebra of the lattice vertex operator algebra $V_L$, which has a basis of Schur functions \cite[Propositions~4.3.5--4.3.7]{Pre92},
\cite[\S3, Lemma~3.2 and Proposition~3.6(i)]{DG}, see also \cite[(4.33)--(4.35)]{McRae}. Together with the $\iota(a)$ it generates Borcherds' integral form of $V_L$ \cite[Theorem~4.4.1]{Pre92}. The order $\Ssym$ is the analogue for $S$, whose generator $h$ has norm $1$. For $\Ssym$ and the invariant bilinear form, self-duality
is the orthonormality of the Schur functions \cite[I, (4.8)]{Macdonald}, since $\langle\iota(p_\lambda),\iota(p_\mu)\rangle=(-1)^{\ell(\lambda)}z_\lambda\delta_{\lambda\mu}$, with $z_\lambda$ as in \cite[I.2]{Macdonald} and $\ell(\lambda)$ the number of parts, is the Hall inner
product twisted by the automorphism $p_n\mapsto-p_n$ of $\Sf$, as in the proof of \cite[Proposition~3.6]{DG}. We have not found the order $S^-$ of \S\ref{ss:fgorders}, or the
self-duality of $\Ssym$ for the mode pairing, in the literature.
\end{rmk}

\subsection{The twisted order}\label{ss:fgorders}
The symmetric-function order is generated by the coefficients of $\cE_1(w)$. Replacing $1$ by a unit $a$ of an unramified quadratic extension gives a second maximal order.

\begin{dfn}\label{d:twisted}
Let $\Ztw$ be the ring of integers of the unramified quadratic extension $\Qtw$ of $\Qp$, and let $\sigma$ be its nontrivial automorphism, which reduces to the Frobenius of the
residue field. It acts on $S\otimes\Ztw$ through the scalars, and $\Ztw^{\sigma=1}=\Zp$. For $a\in\Ztw^\times$ with $\sigma(a)=\pm a$, put
\[ S^{(a)}=S\cap\Ztw[\cE_a],\]
the intersection taken in $S\otimes\Qtw$.
\end{dfn}

\begin{lem}\label{l:descent}
Let $W$ be a finite-dimensional $\Qp$-vector space, and let $\Lambda\subseteq W$ be a $\Zp$-lattice.
\begin{enumerate}[label=(\roman*)]
\item If $\widetilde\Lambda\subseteq W\otimes_{\Qp}\Qtw$ is a $\Ztw$-lattice with $\sigma(\widetilde\Lambda)=\widetilde\Lambda$, then $\widetilde\Lambda\cap W$ is a $\Zp$-lattice in $W$, and $(\widetilde\Lambda\cap W)\otimes_{\Zp}\Ztw=\widetilde\Lambda$.
\item We have $(\Lambda\otimes\Ztw)\cap W=\Lambda$. Hence two $\Zp$-lattices in $W$ with the same $\Ztw$-span are equal.
\item Let $\beta\colon W\times W'\to\Qp$ be bilinear, with $W'$ a $\Qp$-vector space, and let $v\in W'$. Then $\beta(\Lambda,v)\subseteq\Zp$ if and only if $\beta(\Lambda\otimes\Ztw,v)\subseteq\Ztw$,
where $\beta$ is extended $\Ztw$-linearly.
\end{enumerate}
\end{lem}
\begin{proof}
(i) Choose $\vartheta\in\Ztw$ with reduction not in $\Fp$. Then $\vartheta-\sigma(\vartheta)$ is a unit, and each $v\in\widetilde\Lambda$ is $v_0+\vartheta v_1$ with
$v_1=(v-\sigma v)/(\vartheta-\sigma\vartheta)$ and $v_0=v-\vartheta v_1$ in $\widetilde\Lambda\cap W$. Since $W\otimes_{\Qp}\Qtw=W\oplus\vartheta W$, both claims follow.

(ii) and (iii) A $\Zp$-basis $(y_i)$ of $\Lambda$ is a $\Ztw$-basis of $\Lambda\otimes\Ztw$, and $\Ztw\cap\Qp=\Zp$. So $\sum o_iy_i$ lies in $W$ only if all $o_i$ lie in $\Zp$, and
$\beta(\sum_io_iy_i,v)=\sum_io_i\beta(y_i,v)$ lies in $\Ztw$ for all $o_i\in\Ztw$ if and only if all $\beta(y_i,v)$ lie in $\Zp$.
\end{proof}

\begin{thm}\label{t:twisted}
Let $a\in\Ztw^\times$ with $\sigma(a)=\pm a$.
\begin{enumerate}[label=(\roman*)]
\item The lattice $S^{(a)}$ is a translation-stable Hopf lattice containing the Fock order, it is stable under every $L(1)^{(r)}$, and $S^{(a)}\otimes\Ztw=\Ztw[\cE_a]$.
\item The lattice $S^{(a)}$ is a self-dual order, and it is modally self-dual. In particular it is maximal.
\item If $\sigma(a)=a$, then $S^{(a)}=\Ssym$. Elements $a$ with $\sigma(a)=-a$ exist, and for all of them $S^{(a)}$ is the same order, which we denote by $S^-$.
\end{enumerate}
\end{thm}
\begin{proof}
By Lemma~\ref{l:duality}, $\Ztw[\cE_a]$ is graded and its weight-$k$ part is a $\Ztw$-lattice in $S_k\otimes\Qtw$.

(i) The automorphism $\sigma$ maps $\cE_a(w)$ to $\cE_{\sigma(a)}(w)$, which is $\cE_a(w)$ or $\cE_{-a}(w)=\cE_a(w)^{-1}$. The coefficients of $\cE_a(w)^{-1}$ are integral polynomials in those
of $\cE_a(w)$, so $\sigma$ preserves $\Ztw[\cE_a]$. By Lemma~\ref{l:descent}(i) in each weight, $S^{(a)}$ is a graded lattice with $S^{(a)}\otimes\Ztw=\Ztw[\cE_a]$. It is a ring. By
Lemma~\ref{l:grouplike}(i), $\Delta$ maps $\Ztw[\cE_a]$ into $\Ztw[\cE_a]\otimes\Ztw[\cE_a]$, and by Lemma~\ref{l:grouplike}(ii) and the Leibniz rule, $L(-1)^{(r)}$ preserves $\Ztw[\cE_a]$,
as in the proof of Proposition~\ref{p:symorder}. Both maps are defined over $\Qp$, and $(\Ztw[\cE_a]\otimes\Ztw[\cE_a])\cap(S\otimes S)=S^{(a)}\otimes S^{(a)}$, so $S^{(a)}$ is a
translation-stable Hopf lattice. In the same way, Lemma~\ref{l:grouplike}(ii) and the Leibniz rule show that $L(1)^{(r)}$ preserves $\Ztw[\cE_a]$, and it is defined over
$\Qp$, so it preserves $S^{(a)}$. The coefficients of $\phi'(w)=a^{-1}\cE_a'(w)\cE_a(w)^{-1}$ lie in $\Ztw[\cE_a]\cap S$, so $S_{\Zp}\subseteq S^{(a)}$.

(ii) Since $\sigma(a^2)=\sigma(a)^2=a^2$, we have $a^2\in\Zp^\times$. Put $b=a^{-1}=a\cdot a^{-2}$. Then $\cE_b(w)=\cE_a(w)^{a^{-2}}=\sum_i\binom{a^{-2}}i\bigl(\cE_a(w)-\vac\bigr)^i$,
and the binomial coefficients lie in $\Zp$, so $\Ztw[\cE_b]\subseteq\Ztw[\cE_a]$, and symmetrically $\Ztw[\cE_a]\subseteq\Ztw[\cE_b]$. So Lemma~\ref{l:duality} says that $\Ztw[\cE_a]$ is
its own dual in $S\otimes\Qtw$ for the mode pairing. Let $v\in S$. By Lemma~\ref{l:descent}(iii) in each weight, $\mpair{S^{(a)}}v\subseteq\Zp$ if and only if $\mpair{\Ztw[\cE_a]}v\subseteq\Ztw$, that is,
if and only if $v\in\Ztw[\cE_a]\cap S=S^{(a)}$. So $S^{(a)}$ is modally self-dual. In particular $\mpair{S^{(a)}}{S^{(a)}}\subseteq\Zp$, so $S^{(a)}$ is an order by Theorem~\ref{t:char}, and it
is maximal by Proposition~\ref{p:ordergeneral}(ii). By (i) it is a DP order, so it is self-dual by Lemma~\ref{l:dpdual}(iii).

(iii) If $\sigma(a)=a$, then $a\in\Zp^\times$. The identities $\cE_a=\cE_1^a$ and $\cE_1=\cE_a^{1/a}$, expanded as in (ii), show that $\Ztw[\cE_a]=\Ssym\otimes\Ztw$, so $S^{(a)}=\Ssym$. If
$\vartheta\in\Ztw$ has reduction not in $\Fp$, then $a=\vartheta-\sigma(\vartheta)$ is a unit with $\sigma(a)=-a$. For $p=2$ and $\vartheta=\zeta_3$ this gives $a=1+2\zeta_3$, a square
root of $-3$. If also $\sigma(a')=-a'$, then $a'/a\in\Zp^\times$, and the same expansion shows that $a$ and $a'$ give the same $\Ztw[\cE_a]$, hence the same $S^{(a)}$.
\end{proof}

\begin{prop}\label{p:twistdiffer}\label{r:twistdiffer}
The orders $S^-$ and $\Ssym$ agree in weights below $k_0$ and differ in weight $k_0$, where $k_0=p$ if $p$ is odd and $k_0=4$ if $p=2$.
\end{prop}
\begin{proof}
By Theorem~\ref{t:twisted}(iii) we may choose
$a$. For odd $p$ take any $a$ with $\sigma(a)=-a$. Its reduction $\bar a$ is nonzero with $\sigma(\bar a)=-\bar a\ne\bar a$, so $\bar a\notin\Fp$, every $a-i$ with $i\in\ZZ$ is a unit,
and $v_p\binom ap=-1$. For $p=2$ take $a=1+2\zeta_3$. Then $a(a-1)(a-2)(a-3)=(a^2-3a)(a^2-3a+2)=3(1+a)(1+3a)$, where $1+a=2(1+\zeta_3)$ and $1+3a=2(2+3\zeta_3)$ with units
$1+\zeta_3$ and $2+3\zeta_3$ (of norms $1$ and $7$). So $v_2\binom a4=2-3=-1$. In both cases $\binom ai$ and $\binom{a^{-1}}i$ lie in $\Ztw$ for $i<k_0$. For odd $p$ this holds
because $i!$ is a unit. For $p=2$ it holds because $a\equiv a^{-1}\equiv1\pmod 2$, so $x(x-1)$ is even for $x\in\{a,a^{-1}\}$. Expand
\[ \cE_a(w)=\sum_{i\ge0}\binom ai\bigl(\cE_1(w)-\vac\bigr)^i.\]
Only the terms with $i\le k$ contribute to $\cE_{a,k}$. So for $k<k_0$ the state $\cE_{a,k}$ lies in $\Ssym\otimes\Ztw$, and by the same argument with $\cE_1=\cE_a^{a^{-1}}$, the
algebras $\Ztw[\cE_a]$ and $\Ssym\otimes\Ztw$ agree in weights below $k_0$. In weight $k_0$, write $\cE_{a,k_0}$ in the basis of $\Ssym\otimes\Qtw$ formed by the monomials in the
$\cE_{1,k}$. The monomial $\cE_{1,1}^{k_0}$ has $k_0$ factors, so it occurs only in the term $i=k_0$, with coefficient $\binom a{k_0}\notin\Ztw$. So $\cE_{a,k_0}\notin\Ssym\otimes\Ztw$,
and the weight-$k_0$ parts differ. Lemma~\ref{l:descent}(ii) transfers both statements from $\Ztw$ to $\Zp$.
\end{proof}

\subsection{Orders and characters}\label{ss:orderchar}
\begin{dfn}\label{d:ordercompletion}
Let $U$ be an order in $S$. Give $S$ the norm whose unit ball is $U$, and write $\widehat U$ for the completion of $S$ and $\widehat U^\circ$ for its closed unit ball.
\end{dfn}

For the Fock order we recover $\Shat$ and $\Sball$. The norm with unit ball $\Ssym$ is not equivalent to the Fock norm, since no multiple $p^m\Ssym$ lies in the Fock order (proof
of Proposition~\ref{p:symorder}). If $U$ contains $S_{\Zp}$, its norm is at most the Fock norm, so the identity of $S$ extends to a map
$\Shat\to\widehat U$ of norm at most $1$, which sends $\Sball$ into $\widehat U^\circ$.

\begin{lem}\label{l:orderimage}
Let $U\subseteq U'$ be orders in $S$.
\begin{enumerate}[label=(\roman*)]
\item The character map sends $U$ into $\Mp^\circ$. So $f$ extends continuously to $\widehat U$, with $f(\widehat U^\circ)\subseteq\Mp^\circ$.
\item The image $f(\widehat U^\circ)$ is contained in $f(\widehat{U'}^\circ)$.
\item The image $f(\widehat U^\circ)$ is $\Mp^\circ$ if and only if the reductions of the elements of $f(U)$ span $\Mp^\circ/p\Mp^\circ$.
\end{enumerate}
\end{lem}
\begin{proof}
(i) Let $v\in U$. Since $U$ is graded, the homogeneous components $v_k$ of $v$ lie in $U$, and $o(v)=\sum_kv_k(k-1)$. Each $v_k(k-1)$ preserves $U$, which is
closed under modes, and each $S_j$. So $o(v)$ preserves each lattice $U\cap S_j$, and its graded traces lie in $\Zp$. Since division by $\Tr_Sq^{L(0)}=\prod_n(1-q^n)^{-1}$
preserves $\Zp[[q]]$, $f(U)\subseteq\Zp[[q]]$. As in the proof of Theorem~\ref{t:FM}, $f(S)\subseteq\Qp[E_2,E_4,E_6]\subseteq\Mp$, so $f(U)\subseteq\Mp^\circ$. If
$v\in p^nU$, then $f(v)\in p^n\Mp^\circ$, so $\|f(v)\|\le\|v\|$ for the norm of $U$. Hence $f$ extends to a map $\widehat U\to\Mp$ of norm at most $1$, since $\Mp$ is
closed, and so $f(\widehat U^\circ)\subseteq\Mp\cap\Zp[[q]]=\Mp^\circ$.

(ii) The norm of $U'$ is at most that of $U$. So the identity of $S$ extends to a norm-decreasing map $r_{U,U'}\colon\widehat U\to\widehat{U'}$, which maps $\widehat U^\circ$ into
$\widehat{U'}^\circ$. The maps $f\circ r_{U,U'}$ (with $f$ extended to $\widehat{U'}$) and $f$ on $\widehat U$ are continuous and agree on the dense subspace $S$, so they are equal. Hence
$f(\widehat U^\circ)=f(r_{U,U'}(\widehat U^\circ))\subseteq f(\widehat{U'}^\circ)$.

(iii) Since $\widehat U^\circ=U+p\widehat U^\circ$, the reductions of $f(\widehat U^\circ)$ and of $f(U)$ agree, and Lemma~\ref{l:lift} with $\mathcal X=\widehat U^\circ$ and
$Y=\Mp^\circ$ gives the converse.
\end{proof}

By (ii), enlarging the order can only enlarge the image. For example $f(\widehat{\Ssym}{}^\circ)\supseteq f(\Sball)$.

\subsection{Formal groups}\label{ss:formalgroups}
The orders $\Ssym$ and $S^-$ come from formal groups. A one-dimensional commutative formal group law $G$ over $\Zp$ has a unique \emph{logarithm} $\log_G\in\Qp[[x]]$ with
$\log_G(x)\equiv x$ modulo $x^2$ and $\log_G(G(x,y))=\log_G(x)+\log_G(y)$ \cite[\S5.4]{Haz78}. Let $\exp_G\in\Qp[[y]]$ be its inverse series.

\begin{dfn}\label{d:fglattice}
For a one-dimensional commutative formal group law $G$ over $\Zp$, define $\gamma_{G,k}\in S$ by
\[ \gamma_G(w)=\exp_G\bigl(\phi(w)\bigr)=\sum_{k\ge1}\gamma_{G,k}\,w^k,\]
with $\phi$ the potential of Definition~\ref{d:grouplike}, and put $S_G=\Zp[\gamma_{G,1},\gamma_{G,2},\dots]$.
\end{dfn}

Since $\exp_G(y)\equiv y$ modulo $y^2$, the state $\gamma_{G,k}$ is $h(-k)\vac/k$ plus a polynomial in the $h(-j)\vac$ with $j<k$. So the weight-$k$ part of $S_G$, which is
spanned by the finitely many monomials of weight $k$ in the $\gamma_{G,j}$, is a lattice in $S_k$. A strict isomorphism $\psi\colon G\to G'$ over $\Zp$ satisfies
$\log_{G'}\circ\psi=\log_G$ by the uniqueness of logarithms, so $\exp_{G'}=\psi\circ\exp_G$ and $S_{G'}=S_G$. For the formal multiplicative group $\Gmh$, with group law
$x+y+xy$, we have $\exp_{\Gmh}(y)=e^y-1$. So $\gamma_{\Gmh}(w)=\cE_1(w)-\vac$ and $S_{\Gmh}=\Ssym$. For the formal additive group, $S_{\Gah}=\Zp[h(-n)\vac/n:\ n\ge1]$ is the
lattice of Example~\ref{p:Ga}, which is not an order.

Both belong to the following family. For $\mathsf s,\mathsf n\in\Zp$ put
\[ \mathsf P=X^2-\mathsf sX+\mathsf n,\qquad A_{\mathsf P}=\Zp[X]/(\mathsf P),\qquad G_{\mathsf P}(x,y)=\frac{x+y+\mathsf sxy}{1-\mathsf nxy}\in\Zp[[x,y]].\]
Since $X^2=\mathsf sX-\mathsf n$ in $A_{\mathsf P}$,
\begin{equation}\label{e:GP}
(1+Xx)(1+Xy)=(1-\mathsf nxy)\bigl(1+X\,G_{\mathsf P}(x,y)\bigr)\qquad\text{in }A_{\mathsf P}[[x,y]].
\end{equation}
As $1$ and $X$ form a $\Zp$-basis of $A_{\mathsf P}$, a product $v\cdot(1+Xg)$ with $v,g\in\Zp[[x,y,z]]$ has components $v$ and $vg$. If $v$ has constant term $1$, as in
both expansions below, then $v$ is a unit, so the product determines $v$ and $g$. Expanding $(1+Xx)(1+Xy)(1+Xz)$ by \eqref{e:GP} in the
two possible ways therefore gives $G_{\mathsf P}(G_{\mathsf P}(x,y),z)=G_{\mathsf P}(x,G_{\mathsf P}(y,z))$. So $G_{\mathsf P}$ is a commutative formal group law, the group law of $A_{\mathsf P}^\times/\Zp^\times$ in the coordinate
$x\mapsto1+Xx$. It is $\Gmh$ for $\mathsf P=X^2-X$ and $\Gah$ for $\mathsf P=X^2$.

\begin{lem}\label{l:GPlog}
Define $c_m,c'_m\in\Zp$ by $X^m=c_mX+c'_m$ in $A_{\mathsf P}$. Then
\[ \log_{G_{\mathsf P}}(x)=\sum_{m\ge1}(-1)^{m-1}c_m\,\frac{x^m}m.\]
\end{lem}
\begin{proof}
Call the right side $\vartheta(x)$. It is the $X$-component of $\log(1+Xx)=\sum_m(-1)^{m-1}X^mx^m/m$ in $(A_{\mathsf P}\otimes\QQ)[[x]]=\Qp[[x]]\oplus X\,\Qp[[x]]$. Taking logarithms in
\eqref{e:GP} and comparing $X$-components gives $\vartheta(G_{\mathsf P}(x,y))=\vartheta(x)+\vartheta(y)$, since $\log(1-\mathsf nxy)\in\Qp[[x,y]]$. Also $\vartheta(x)\equiv x$ modulo $x^2$, since $c_1=1$.
\end{proof}

\begin{prop}\label{p:fgorders}
Let $\mathsf P=X^2-\mathsf sX+\mathsf n$ with $\mathsf s,\mathsf n\in\Zp$.
\begin{enumerate}[label=(\roman*)]
\item If $\mathsf P$ has two distinct roots modulo $p$, then $S_{G_{\mathsf P}}=\Ssym$.
\item If $\mathsf P$ is irreducible modulo $p$, then $S_{G_{\mathsf P}}=S^-$.
\item If $\mathsf P$ has a double root modulo $p$, then $S_{G_{\mathsf P}}$ is not an order.
\end{enumerate}
\end{prop}
\begin{proof}
(i) and (ii). Write $G=G_{\mathsf P}$. Hensel's lemma gives roots $\xi_1,\xi_2\in\Ztw$ of $\mathsf P$ with distinct reductions. In case (i) they lie in $\Zp$. In case (ii) they do not, and
$\sigma$ permutes them, so $\xi_2=\sigma(\xi_1)$. Put $a=\xi_2-\xi_1\in\Ztw^\times$. Then $\sigma(a)=a$ in case (i) and $\sigma(a)=-a$ in case (ii). The two homomorphisms
$A_{\mathsf P}\to\Ztw$ sending $X$ to $\xi_1$ and to $\xi_2$, applied to the proof of Lemma~\ref{l:GPlog}, give $\log(1+\xi_2x)-\log(1+\xi_1x)=a\,\log_G(x)$. Substituting
$x=\exp_G(\phi(w))$ and exponentiating gives
\[ \cE_a(w)=\bigl(\vac+\xi_2\gamma_G(w)\bigr)\bigl(\vac+\xi_1\gamma_G(w)\bigr)^{-1},\qquad \gamma_G(w)=\bigl(\cE_a(w)-\vac\bigr)\bigl(\xi_2\vac-\xi_1\cE_a(w)\bigr)^{-1}.\]
The inverted series have constant terms $\vac$ and $a\vac$. So the coefficients of $\cE_a(w)$ lie in the $\Ztw$-span of $S_G$, and the $\gamma_{G,k}$ lie in $\Ztw[\cE_a]$. Hence
$S_G\subseteq S\cap\Ztw[\cE_a]=S^{(a)}$, and by Theorem~\ref{t:twisted}(i) both are $\Zp$-lattices in each weight with $\Ztw$-span $\Ztw[\cE_a]$. They are equal by
Lemma~\ref{l:descent}(ii), and $S^{(a)}$ is $\Ssym$ in case (i) and $S^-$ in case (ii) by Theorem~\ref{t:twisted}(iii).

(iii) Let $r\in\Zp$ reduce to the double root. In $A_{\mathsf P}/pA_{\mathsf P}$ we have $(X-r)^2=0$, so $X^p=(X-r)^p+r^p=r^p$, and $p$ divides $c_p$. By Lemma~\ref{l:GPlog} the coefficients of
$\log_G$ in degrees at most $p$ lie in $\Zp$. Inverting the series, $\exp_G(y)=\sum_ke_ky^k$ with $e_1=1$ and $e_k\in\Zp$ for $k\le p$. So
\[ \gamma_{G,p}=h(-p)\vac/p+\mathsf o,\]
where $\mathsf o$, the coefficient of $w^p$ in $\sum_{k=2}^pe_k\phi(w)^k$, is a $\Zp$-combination of products of at least two of the states $h(-j)\vac/j$ with $j<p$. In particular $\mathsf o$ lies
in the Fock order, which is an order, so $\mpair{\mathsf o}{\mathsf o}\in\Zp$ by Proposition~\ref{p:ordergeneral}(i). The state $h(-p)\vac$ is primitive, so by Proposition~\ref{p:hopfY}(ii) and
\eqref{e:rhomode} it pairs to $0$, in either slot, with every product of two states of positive weight. Hence $\mpair{\gamma_{G,p}}{\gamma_{G,p}}$ is congruent modulo $\Zp$ to
$\mpair{h(-p)\vac/p}{h(-p)\vac/p}$, which is not in $\Zp$ by Example~\ref{p:Ga}. So $S_G$ is not an order, by Proposition~\ref{p:ordergeneral}(i).
\end{proof}

\begin{rmk}\label{r:twistGm}
In case (ii) of Proposition~\ref{p:fgorders}, put $\jmath(x)=(1+\xi_2x)/(1+\xi_1x)-1\in\Ztw[[x]]$. Applying $X\mapsto\xi_1$ and $X\mapsto\xi_2$ to \eqref{e:GP} shows that $\jmath$ is a
homomorphism $G_{\mathsf P}\to\Gmh$ over $\Ztw$, and it is an isomorphism because its linear coefficient is the unit $a$. Since $1+\sigma(\jmath)=(1+\jmath)^{-1}$, applying $\sigma$ to the
coefficients of $\jmath$ composes it with the inversion of $\Gmh$. So $G_{\mathsf P}$ is the twist of $\Gmh$ by inversion along $\Qtw/\Qp$, and $z=1+\jmath(x)$, which satisfies
$z\,\sigma(z)=1$, identifies $G_{\mathsf P}$ with the formal group of the norm-one torus of $\Qtw$. In $S$ the twist appears as $\sigma(\cE_a(w))=\cE_a(w)^{-1}$. For $p=2$ one may take
$\mathsf P=X^2-X+1$, with $G_{\mathsf P}(x,y)=(x+y+xy)/(1-xy)$. For $p\equiv3\pmod4$ one may take $\mathsf P=X^2+1$, and $G_{\mathsf P}(x,y)=(x+y)/(1-xy)$ is the addition law of the tangent.
\end{rmk}

\begin{rmk}[Borcherds' description]\label{r:symorigin}
Proposition~\ref{p:hopfY} is a case of Borcherds' twisted products \cite[Lemma/Definition~2.6]{Bor01}, combined with the translations of \cite[Theorem~4.3]{Bor01}, for the
free field of \cite[Examples~2.8 and~4.6]{Bor01}. The \emph{if} half of Theorem~\ref{t:char} is an integral form of \cite[Theorem~4.2]{Bor01}, which makes such twisted products into vertex
algebras, and the \emph{only if} half is a converse. The states of such a vertex algebra are functions on a group of maps from the translations to a
group scheme, the target \cite[\S2, after Lemma/Definition~2.10]{Bor01}. Heuristically, a Hopf lattice corresponds to a choice of integral model of the target. For $\Ssym$ and $S^-$ the targets are $\Gm$ and the norm-one torus of $\Qtw$, by Proposition~\ref{p:fgorders} and Remark~\ref{r:twistGm}.
The Fock order is not of the form $S_G$, since the coefficient of $h(-p)\vac$ in $\gamma_{G,p}$ is $1/p$. In the same heuristic it has target $\mathbf G_a$, through the current
$\phi'(w)$ in place of the potential.
\end{rmk}

\section{The Witten--$\hat A$ homomorphism}\label{s:witten}
This section proves Theorem~D. The Witten--$\hat A$ homomorphism $\cW$ of Definition~\ref{d:genus} is a ring homomorphism on symmetric functions that agrees with the character
map $f$ on the states $\cE_{1,k}$ of Definition~\ref{d:grouplike}. Since $\cW$ is multiplicative, the generation part of the proof of the Main Theorem (\S\ref{s:generation})
suffices to show that it maps the $p$-adic completion of the subring generated by the power sums onto $\Mp^\circ$.

\begin{dfn}\label{d:genus}
Let $t=1+w$, and let
\[ \mathfrak F(w)=\prod_{n\ge1}\frac{(1-q^n)^2}{(1-tq^n)(1-t^{-1}q^n)}\in\ZZ[[q,w]].\]
Let $h_k$ and $p_k$ be the complete symmetric functions and the power sums in $\Sf$. The \emph{Witten--$\hat A$ homomorphism} is the ring homomorphism
\[ \cW\colon\Sf\otimes\Zp\to\Zp[[q]],\qquad \sum_{k\ge0}\cW(h_k)\,w^k=\mathfrak F(w).\]
Let $\Sf^{\mathrm{pow}}=\Zp[p_1,p_2,\dots]\subseteq\Sf\otimes\Zp$ be the subring generated by the power sums, and $\widehat{\Sf}{}^{\mathrm{pow}}$ its $p$-adic completion. Finally let
\[ \varphi_w(x)=\sum_{n\ge1}\frac{w^n}n\,w_n(x)=\frac{t^x-1}x\quad(x\ne0),\]
where $w$ is the formal variable and $w_n$ is the shifted binomial polynomial of Definition~\ref{d:wm}. It is the wave function of the potential, $h(\varphi_w)\vac=\phi(w)$.
\end{dfn}

The homomorphism $\cW$ is well defined because $\Sf\otimes\Zp$ is the polynomial ring in the $h_k$, and $\mathfrak F(w)$ has constant term $1$ in $w$. The formula for $\varphi_w(x)$ follows from the binomial
theorem, since $\binom{x-1}{n-1}/n=\binom xn/x$ for $x\ne0$.

\begin{rmk}\label{r:witten}
In terms of the sigma function $\sigma_{\mathrm{Tate}}(t)=(t^{1/2}-t^{-1/2})\prod_{n\ge1}(1-tq^n)(1-t^{-1}q^n)(1-q^n)^{-2}$ of the Tate curve,
$\mathfrak F(w)=(t^{1/2}-t^{-1/2})/\sigma_{\mathrm{Tate}}(t)$. With $t$ the class of a line bundle $\mathcal L$, this is the value on $1-\mathcal L$ of the stable exponential
characteristic class $\theta'$ of \cite[\S2.7]{AHS01}, a class of virtual bundles of rank zero that takes sums to products. It turns the pushforward in $K$-theory, whose value on a
closed spin manifold is its $\hat A$-genus, into the Witten genus \cite[Proposition~2.69]{AHS01}. So $\mathfrak F$ is the ratio of the
characteristic series of the Witten genus and of the $\hat A$-genus, in the normalization of \cite{AHS01}, and $\cW$ is the ring homomorphism with characteristic series $\mathfrak F$.
\end{rmk}

\begin{prop}\label{p:genus}
\begin{enumerate}[label=(\roman*)]
\item Let $R$ be a commutative $\Qp$-algebra, let $a\in R$, and extend $f$ to $S\otimes R$ by $R$-linearity. Then
\[ \sum_{k\ge0}f(\cE_{a,k})\,w^k=\mathfrak F(w)^{a^2}=\exp\bigl(a^2\log\mathfrak F(w)\bigr).\]
In particular $\cW(h_k)=f(\cE_{1,k})$ for every $k\ge0$.
\item For every $n\ge1$,
\[ \cW(p_n)=\Lam\bigl(w_n(x)-w_n(-x)\bigr).\]
In particular $\cW$ maps $\Sf^{\mathrm{pow}}$ into $\Mp^\circ$, and extends continuously to $\widehat{\Sf}{}^{\mathrm{pow}}$.
\end{enumerate}
\end{prop}
\begin{proof}
(i) By Definition~\ref{d:grouplike}, $\cE_a(w)=\exp\bigl(a\,h(\varphi_w)\bigr)\vac=\sum_k\frac{a^k}{k!}h(\varphi_w)^k\vac$, and $h(\varphi_w)^k\vac$ is divisible by $w^k$. By
Proposition~\ref{p:gaussian} and its proof, coefficientwise in $w$, $f(h(\varphi_w)^k\vac)$ vanishes for odd $k$ and equals $(2j-1)!!\,B(\varphi_w,\varphi_w)^j$ for $k=2j$. Multiplying by
$a^k/k!$ and summing over $k$ gives
\[ \sum_kf(\cE_{a,k})\,w^k=\exp\bigl(\tfrac{a^2}2B(\varphi_w,\varphi_w)\bigr).\]
By \eqref{e:B},
\[ \tfrac12B(\varphi_w,\varphi_w)=\sum_{\ell\ge1}\ell\,n_\ell\,\varphi_w(\ell)\,\varphi_w(-\ell)=\sum_{\ell\ge1}\frac{n_\ell}\ell\bigl(t^\ell+t^{-\ell}-2\bigr).\]
Expanding $n_\ell=\sum_{m\ge1}q^{\ell m}$ and summing over $\ell$ gives $\sum_{m\ge1}\bigl(2\log(1-q^m)-\log(1-tq^m)-\log(1-t^{-1}q^m)\bigr)$, which is $\log\mathfrak F(w)$. For $a=1$, comparison
with Definition~\ref{d:genus} gives the last statement.

(ii) Since $\sum_kh_kw^k=\exp\bigl(\sum_np_nw^n/n\bigr)$ and $\cW$ is a ring homomorphism, $\sum_n\cW(p_n)w^n/n=\log\mathfrak F(w)$. By the computation in (i), the coefficient of $w^n$ in
$\log\mathfrak F(w)$ is
\[ \sum_{\ell\ge1}\frac{n_\ell}\ell\Bigl(\binom\ell n+\binom{-\ell}n\Bigr).\]
Now $\frac n\ell\binom\ell n=w_n(\ell)$ and $\frac n\ell\binom{-\ell}n=-w_n(-\ell)$, so $\cW(p_n)=\sum_\ell n_\ell\bigl(w_n(\ell)-w_n(-\ell)\bigr)$, which is the stated integral. The function
$w_n(x)-w_n(-x)$ is odd and integer-valued, so $\cW(p_n)\in\Mp^\circ$ by Proposition~\ref{p:lambert}(ii). Since $\Mp^\circ$ is a ring and is $p$-adically complete, the last
statement follows.
\end{proof}

\begin{thm}[Theorem D]\label{t:witten}
For every prime $p$, $\cW\bigl(\widehat{\Sf}{}^{\mathrm{pow}}\bigr)=\Mp^\circ$.
\end{thm}
\begin{proof}
Let $C$ be the image of $\Sf^{\mathrm{pow}}$ in $A=\Mp^\circ/p\Mp^\circ$. It is a subring, because $\cW$ is a ring homomorphism. We claim that $C$ contains the reduction of
$\Lam\bigl(g(x)-g(-x)\bigr)$ for every $g\in\Cont$. By Corollary~\ref{c:mahler} we may write $g=\sum_na_nw_n$ with $a_n\to0$. Choose $n_1$ with $a_n\in p\Zp$ for $n>n_1$. Then
\[ g(x)-g(-x)\equiv\sum_{n\le n_1}a_n\bigl(w_n(x)-w_n(-x)\bigr)\pmod{p\Cont},\]
so $\Lam(g(x)-g(-x))\equiv\sum_{n\le n_1}a_n\,\cW(p_n)\pmod p$ by Proposition~\ref{p:genus}(ii). This proves the claim. Taking $g=1_{c+p^r\Zp}$ shows that $C$ contains every Lambert
series (Proposition~\ref{p:lambertseries}(ii)). So $C\supseteq\cG=A$ by Theorem~\ref{t:generation}. So $\Mp^\circ\subseteq\cW(\Sf^{\mathrm{pow}})+p\Mp^\circ$, and Lemma~\ref{l:lift}, with $\mathcal X=\widehat{\Sf}{}^{\mathrm{pow}}$, $\Phi=\cW$ and
$Y=\Mp^\circ$, gives the theorem.
\end{proof}

\section{The prime $2$}\label{s:p2}

In this section $p=2$. We determine the image of the Fock order (Theorem~\ref{t:p2}) and prove Theorem~C (Theorem~\ref{t:sym}).

We shall show that $A=\cR_2\oplus\Sq$, where $\cR_2$ is the reduced image of the Fock order and $\Sq$ is spanned by the squares of Lambert series. The
functional $a_1+a_2$ and its translates under the weight action assemble to a map $\mathcal J$ that vanishes on $\cR_2$ and maps $\Sq$ isomorphically onto the locally constant functions
on $\ZZ_2^\times/\pm1$.

Throughout, $N=2^r$ with $r\ge2$. For odd $c$, the classes $c$ and $-c$ modulo $N$ are distinct. Since $\Lam_N(-c)=-\Lam_N(c)$, the reduction modulo $2$ of $\Lam_N(c)$ depends only on the pair $\pm c$.

\subsection{The image modulo $2$}\label{ss:image2}
\begin{dfn}\label{d:R2}
Let $\cR_2(N)\subseteq A$ be the $\mathbf F_2$-span of the reductions of the products $\prod_{c\in I}\Lam_N(c)$, where $I$ runs over the finite sets of odd classes modulo $N$ up to sign.
Put $\cR_2=\bigcup_N\cR_2(N)$. Let $\Sq\subseteq A$ be the span of the reductions of the squares $\Lam_N(c)^2$ with $c$ odd. For $n\ge0$ let $a_n\colon A\to\mathbf F_2$ be the coefficient of $q^n$,
and put $\lambda=a_1+a_2$.
\end{dfn}

Refining by \eqref{e:refine}, $\Lam_N(c)=\Lam_{2N}(c)+\Lam_{2N}(c+N)$, and the classes $c$ and $c+N$ are distinct up to sign at level $2N$. So $\cR_2(N)\subseteq\cR_2(2N)$. Since $\cR_2(N)=\cR(N)$ for $p=2$, this is Lemma~\ref{l:Rnested}.

\begin{lem}\label{l:image2}
The reduced image of the unit ball of the Fock order is $\bar f(\Sball)=\cR_2$.
\end{lem}
\begin{proof}
The proof of Proposition~\ref{p:R} applies with two changes. First, $e!\equiv0\pmod2$ for $e\ge2$, which leaves the square-free products. Second, for an even class $c$, every $\ell\equiv\pm c$ is even and so every term of $B(1_{c+N\ZZ_2},1_{-c+N\ZZ_2})$ in \eqref{e:B} is even. This covers the classes $0$ and $N/2$, which are even since $N\ge4$. For odd $c$, $B(1_{c+N\ZZ_2},1_{-c+N\ZZ_2})\equiv\Lam_N(c)\pmod2$.
\end{proof}

\subsection{The halved chord identity}\label{ss:halfchord}
At $p=2$ the Frobenius chord identity gives no information, because its coefficient $N-2a$ vanishes modulo $2$. Instead we use Lemma~\ref{l:mixed}, which is half the difference between the chord
identity and the three identities of Theorem~\ref{t:cell}. In terms of the residue $c_+$ of $c_1+c_2$ it reads as follows.

\begin{lem}[Halved chord identity]\label{l:halfchord}
Let $c_1,c_2$ be as in Definition~\ref{d:chorddata}, take their residues in $(0,N)$, and let $c_+\in(0,N)$ be the residue of $c_1+c_2$. Write $\Lam_i=\Lam_N(c_i)$ and $W_i=W_N(c_i)$
for $i\in\{1,2,+\}$. Then
\[ \Lam_1\Lam_2-\Lam_1\Lam_+-\Lam_2\Lam_+=W_1+W_2+W_++\begin{cases}\Lam_+&\text{if }\varepsilon=1,\\ \Lam_1+\Lam_2&\text{if }\varepsilon=-1.\end{cases}\]
\end{lem}
\begin{proof}
This is Lemma~\ref{l:mixed}. There $\Lam_N(d_3)=-\Lam_+$ and $r_3=N-c_+$, and $W_N(N-c_+)=W_N(c_+)+\Lam_+$ by Definition~\ref{d:W}. The carry is $0$ if $\varepsilon=1$ and $1$
if $\varepsilon=-1$.
\end{proof}

\begin{lem}\label{l:shift}
Let $M=2N$, and let $c$ and $d$ be odd. Then $\Lam_M(2c)\bigl(\Lam_M(d)+\Lam_M(d+2c)\bigr)$ is congruent modulo $2$ to a sum of products of at most two Lambert series, of levels
at most $2M$.
\end{lem}
\begin{proof}
Apply Lemma~\ref{l:halfchord} at level $M$ to the residues of $2c$ and $d$, and reduce modulo $2$. The left side becomes $\Lam_M(2c)\bigl(\Lam_M(d)+\Lam_M(d+2c)\bigr)+\Lam_M(d)\Lam_M(d+2c)$.
By Lemma~\ref{l:frob}, $\Lam_M(2c)\equiv\Lam_N(c)^2$. So the linear terms on the right, and the term $\Lam_M(d)\Lam_M(d+2c)$, are products of at most two Lambert series. By
Lemma~\ref{l:Wmodp} with $p=2$, $W_M(e)\equiv\Lam_{2M}(e+M)\pmod2$ for $0<e<M$. So the two values of $W_M$ at odd classes are Lambert series of level $2M$, and
if $r_1$ is the residue of $2c$ modulo $M$, then $e_1=(r_1+M)/2$ is odd, since $r_1\equiv2\pmod4$ and $4\mid M$, and
$W_M(2c)=W_M(r_1)\equiv\Lam_{2M}(2e_1)\equiv\Lam_M(e_1)^2$ by Lemma~\ref{l:frob}.
\end{proof}

\begin{prop}\label{p:cubic}
Let $c$ and $d$ be odd. Then $\Lam_N(c)^2\Lam_N(d)$ is congruent modulo $2$ to a sum of products of at most two Lambert series, of levels at most $4N$.
\end{prop}
\begin{proof}
For odd $e$ put $\Pi(e)=\Lam_{2N}(2c)\Lam_{2N}(e)$. By Lemma~\ref{l:shift}, $\Pi(e)$ and $\Pi(e+2c)$ differ modulo $2$ by such a sum. Since $c$ is odd, $\frac N2\cdot2c\equiv N\pmod{2N}$, so
$\Pi(d)$ and $\Pi(d+N)$ also differ by such a sum. By Lemma~\ref{l:frob} and \eqref{e:refine},
\[ \Lam_N(c)^2\Lam_N(d)\equiv\Lam_{2N}(2c)\bigl(\Lam_{2N}(d)+\Lam_{2N}(d+N)\bigr)=\Pi(d)+\Pi(d+N)\pmod 2,\]
and modulo $2$ and such sums, $\Pi(d)+\Pi(d+N)\equiv2\,\Pi(d)\equiv0$.
\end{proof}

For $N=4,8,16$ the level $4N$ in Proposition~\ref{p:cubic} cannot be lowered to $2N$ (Appendix~\ref{s:checks}).

\begin{prop}\label{p:cellalg2}
The algebra $\cG$ generated by the reductions of the Lambert series is $\cR_2+\Sq$.
\end{prop}
\begin{proof}
We induct on the degree, as in Theorem~\ref{t:ring}. Refine a product of $k$ Lambert series to a common level. Each resulting monomial is either square-free, or a single square, or of the form
$\Lam_N(c)^2\Lam_N(d)\,\Pi$ with $\Pi$ a product of $k-3$ Lambert series. In the last case Proposition~\ref{p:cubic} rewrites it as a sum of products of at most $k-1$ Lambert series.
\end{proof}

\subsection{The weight action and the cokernel}\label{ss:cokernel}
At level one, every weight is even, so $[-1]$ acts trivially, and $\gamma=[5]$ topologically generates the action of $\ZZ_2^\times$. By Lemma~\ref{l:galois2}, $[b]\bar\Lam_N(c)=\bar\Lam_N(c')+c_b$
with $bc'\equiv c\pmod N$ and $c_b\in\mathbf F_2$.

\begin{dfn}\label{d:Psi}
For $b\in\ZZ_2^\times$ let $a_{n,b}=a_n\circ[b]$ and $\lambda_b=\lambda\circ[b]$, as functionals on $A$. Define
\[ \mathcal J\colon A\to\{\text{functions }\ZZ_2^\times\to\mathbf F_2\},\qquad \mathcal J(F)(b)=\lambda_b(F).\]
\end{dfn}

\begin{dfn}\label{d:LC}
Let $\mathrm{LC}$ be the space of locally constant functions $\ZZ_2^\times/\pm1\to\mathbf F_2$.
\end{dfn}

\begin{lem}[Second-order product rule]\label{l:productrule}
Let $b\in\ZZ_2^\times$. Then $a_{0,b}$ is a ring homomorphism, $a_{1,b}$ is an $a_{0,b}$-derivation, and for $F,G\in A$
\[ \lambda_b(FG)=\lambda_b(F)\,a_{0,b}(G)+a_{0,b}(F)\,\lambda_b(G)+a_{1,b}(F)\,a_{1,b}(G).\]
In particular $\lambda_b(G^2)=a_{1,b}(G)$.
\end{lem}
\begin{proof}
Since $[b]$ is a ring automorphism, it suffices to take $b=1$. The first two statements are the coefficients of $q^0$ and $q^1$ in $FG$. The coefficient of $q^2$ is
$a_0(F)a_2(G)+a_1(F)a_1(G)+a_2(F)a_0(G)$, and adding the coefficient of $q^1$ gives the formula. For $F=G$ the first two terms cancel in characteristic $2$, and $x^2=x$ in $\mathbf F_2$.
\end{proof}

\begin{lem}\label{l:jets}
Let $b\in\ZZ_2^\times$. Then $\lambda_b$ vanishes on $\cR_2$, and $\lambda_b(\Lam_N(c)^2)=1$ if and only if $b\equiv\pm c\pmod N$.
\end{lem}
\begin{proof}
For a Lambert series the coefficients of $q$ and $q^2$ are equal, since $1$ is the only odd divisor of $1$ and of $2$. Constants are also killed by $\lambda$. So by Lemma~\ref{l:galois2},
$\lambda_b$ vanishes on every Lambert series, and $a_{1,b}(\Lam_N(c))=a_1(\Lam_N(b^{-1}c))$, which is $1$ exactly when $b\equiv\pm c\pmod N$. Hence no two Lambert series of level $N$ with
classes distinct up to sign have $a_{1,b}=1$ for the same $b$. Now expand $\lambda_b$ of a product of such Lambert series by Lemma~\ref{l:productrule}. Every term contains $\lambda_b$ of a Lambert
series, or a product $a_{1,b}(\Lam_N(c))\,a_{1,b}(\Lam_N(c'))$ with $c\not\equiv\pm c'$, so it vanishes. The last statement is $\lambda_b(\Lam_N(c)^2)=a_{1,b}(\Lam_N(c))$.
\end{proof}

\begin{prop}\label{p:cokernel2}
The map $\mathcal J$ vanishes on $\cR_2$, and maps $\Sq$ isomorphically onto $\mathrm{LC}$. In particular $\cR_2\cap\Sq=0$, and $A=\cR_2\oplus\Sq$.
\end{prop}
\begin{proof}
By Lemma~\ref{l:jets}, $\mathcal J$ vanishes on $\cR_2$, and $\mathcal J(\Lam_N(c)^2)$ is the indicator function of $\pm c+N\ZZ_2$. These indicators span $\mathrm{LC}$, and they refine as the squares
do, since $\Lam_N(c)^2\equiv\Lam_{2N}(c)^2+\Lam_{2N}(c+N)^2$. So every element of $\Sq$ is a sum of squares $\Lam_N(c)^2$ of distinct classes up to sign at one
level $N$, and $\mathcal J$ maps it to a sum of indicators of disjoint sets, which is nonzero unless the sum is empty. Hence $\mathcal J$ is injective on $\Sq$. Finally
$A=\cG=\cR_2+\Sq$ by Theorem~\ref{t:generation} and Proposition~\ref{p:cellalg2}.
\end{proof}

Products of Lambert series of different levels need not lie in $\cR_2$. For example $\Lam_4(1)\Lam_8(1)\equiv\Lam_8(1)^2+\Lam_8(1)\Lam_8(5)$, which is not in $\cR_2$, since
$\Lam_8(1)\Lam_8(5)\in\cR_2$ and $\Lam_8(1)^2\notin\cR_2$.

\subsection{The Fock order}\label{ss:fock2}
\begin{lem}\label{l:extzero}
Let $\mathsf e$ be extension by zero (Definition~\ref{d:operations}). For $a,b\in\Cont$,
\[ B(\mathsf ea,\mathsf eb)=2\,V_2B(a,b).\]
\end{lem}
\begin{proof}
In \eqref{e:B} only the terms with $\ell=2t$ contribute to $B(\mathsf ea,\mathsf eb)$, and the term for $\ell=2t$ is $2t\,\bigl(a(t)b(-t)+a(-t)b(t)\bigr)\,n_{2t}$, with $n_{2t}=V_2n_t$.
\end{proof}

\begin{thm}[Theorem B]\label{t:p2}
Let $p=2$. Then
\[ f(\Sball)=\bigl\{F\in M_2^\circ:\ a_1([b]F)\equiv a_2([b]F)\pmod2\ \text{for all }b\in\ZZ_2^\times\bigr\}.\]
It contains $2M_2^\circ$, and $M_2^\circ/f(\Sball)$ is isomorphic to $\mathrm{LC}$. Moreover $f(\Shat)=M_2$, and every $F\in M_2$ is the character of a state of norm at most $2\|F\|$.
\end{thm}
\begin{proof}
By Proposition~\ref{p:cokernel2}, $A=\cR_2\oplus\Sq$ and $\cR_2=\ker\mathcal J$. By Lemma~\ref{l:image2}, the reduction of $f(\Sball)$ is $\cR_2$, the subspace
described in the theorem, and $A/\cR_2\cong\Sq\cong\mathrm{LC}$.

It remains to show that $2M_2^\circ\subseteq f(\Sball)$. Let $G\in M_2^\circ$ and write $\bar G=r+s$ with $r\in\cR_2$ and $s=\sum_i\Lam_{N_i}(c_i)^2$. Choose $v\in\Sball$ with $\bar f(v)=r$, and put
\[ v'=\sum_ih\bigl(\mathsf e(1_{c_i+N_i\ZZ_2})\bigr)\,h\bigl(\mathsf e(1_{-c_i+N_i\ZZ_2})\bigr)\vac\in\Sball.\]
By Lemma~\ref{l:extzero}, $f(v')=2\sum_iV_2B_{N_i}(c_i)$, and $V_2B_N(c)\equiv V_2\Lam_N(c)\equiv\Lam_N(c)^2\pmod2$ for odd $c$. So
$f(v')\equiv2\sum_i\Lam_{N_i}(c_i)^2\pmod4$. Since $G-f(v)\equiv\sum_i\Lam_{N_i}(c_i)^2\pmod2$, this gives $2G-f(2v+v')\in4M_2^\circ$, that is, $2M_2^\circ\subseteq f(\Sball)+2\cdot2M_2^\circ$.
Lemma~\ref{l:lift}, with $\mathcal X=\Sball$, $\Phi=f$ and $Y=2M_2^\circ$, gives $2M_2^\circ\subseteq f(\Sball)$. Hence $f(\Sball)$ is the full preimage of $\cR_2$. The statements about $M_2$
follow by rescaling, as in the proof of Corollary~\ref{c:main}(i), with the factor $2$ coming from $2M_2^\circ\subseteq f(\Sball)$.
\end{proof}

For example $\lambda(\Delta)=1-24\equiv1$, so $\Delta\notin f(\Sball)$, although $2\Delta\in f(\Sball)$.

\begin{cor}\label{c:rank2}
Let $p=2$ and $n\ge2$. Let $S^{\otimes n}$ be the rank-$n$ Heisenberg algebra with the order $U=S_{\ZZ_2}^{\otimes n}$, and define $\widehat U$ and $\widehat U^\circ$ as in
Definition~\ref{d:ordercompletion}. Then the character map sends $\widehat U^\circ$ onto $M_2^\circ$.
\end{cor}
\begin{proof}
For homogeneous $v_1,v_2$, the zero mode $o(v_1\otimes v_2)$ is a sum of terms $v_1(\mathrm{wt}\,v_1-1+k)\otimes v_2(\mathrm{wt}\,v_2-1-k)$. Only the term $k=0$ preserves the grading of each factor, so
only it contributes to the graded trace. Hence the normalized character is multiplicative on pure tensors, $f(v_1\otimes\cdots\otimes v_n)=\prod_if(v_i)$. In particular it maps $S_{\ZZ_2}^{\otimes n}$, which is spanned by pure tensors of Fock
monomials, into $M_2^\circ$, and so it extends continuously to $\widehat U$. So the reduced image of $\widehat U^\circ$
contains $\cR_2\cdot\cR_2$, which contains $\cR_2$ and every square $\Lam_N(c)^2$, hence $\cR_2+\Sq=A$. Lemma~\ref{l:lift}, with $\mathcal X=\widehat U^\circ$ and $Y=M_2^\circ$,
finishes the proof.
\end{proof}

\subsection{The symmetric-function order}\label{ss:sym2}
\begin{thm}[Theorem C]\label{t:sym}
Let $p$ be any prime, and let $U$ be $\Ssym$ or $S^-$ (Theorem~\ref{t:twisted}). Then $f(\widehat U^\circ)=\Mp^\circ$.
\end{thm}

For odd $p$ this follows from the Main Theorem, since $U$ contains the Fock order (Proposition~\ref{p:symorder} for $\Ssym$, Theorem~\ref{t:twisted}(i) for $S^-$, and
Lemma~\ref{l:orderimage}(ii)). For the rest of this section $p=2$. The Adams operation $\psi^2$ of $\Sf$, $p_n\mapsto p_{2n}$, is $h(-n)\vac\mapsto h(-2n)\vac$ under $\iota$. For a
finite $\ZZ_2$-combination $u=\sum_ma_mw_m$ put $\psi^2u=\sum_ma_mw_{2m}$, so that $h(\psi^2u)\vac=\psi^2(h(u)\vac)$.

\begin{lem}\label{l:divsq}
Let $U$ be $\Ssym$ or $S^-$, and let $u$ be a finite $\ZZ_2$-combination of the $w_m$. Then $\frac12\bigl(h(u)^2-h(\psi^2u)\bigr)\vac\in U$.
\end{lem}
\begin{proof}
Let $a=1$ if $U=\Ssym$, and $a=1+2\zeta_3$ if $U=S^-$, which satisfies $\sigma(a)=-a$ (proof of Theorem~\ref{t:twisted}(iii)). Then $U=S^{(a)}$ by
Theorem~\ref{t:twisted}(iii). Write $u=\sum_ma_mw_m$. Since $\frac12(p_m^2-p_{2m})$ is the
monomial symmetric function $m_{(m,m)}$ and $a_m^2-a_m$ is even,
\[ \tfrac12\Bigl(\bigl(\textstyle\sum_ma_mp_m\bigr)^2-\sum_ma_mp_{2m}\Bigr)=\sum_ma_m^2\,m_{(m,m)}+\sum_{m<m'}a_ma_{m'}\,p_mp_{m'}+\sum_m\tfrac{a_m^2-a_m}2\,p_{2m}\]
lies in $\Sf\otimes\ZZ_2$. Its image under $\iota_a$ is $y=\frac12\bigl(a^2h(u)^2-a\,h(\psi^2u)\bigr)\vac$, which lies in $\Ztw[\cE_a]$ by Lemma~\ref{l:duality}. Since
$a\equiv1\pmod2$,
\[ \tfrac12\bigl(h(u)^2-h(\psi^2u)\bigr)\vac=a^{-2}y+\tfrac{a^{-1}-1}2\,h(\psi^2u)\vac\]
lies in $\Ztw[\cE_a]$, because $h(\psi^2u)\vac\in S_{\ZZ_2}\subseteq\Ztw[\cE_a]$ (Theorem~\ref{t:twisted}(i)). It also lies in $S$, hence in $S^{(a)}=U$.
\end{proof}

\begin{proof}[Proof of Theorem~\ref{t:sym} for $p=2$]
By Lemma~\ref{l:orderimage}(iii) it suffices to show that the reductions of $f(U)$ span $A$. Since $U$ contains the Fock order, they contain $\cR_2$ (Lemma~\ref{l:image2}). By
Proposition~\ref{p:cokernel2}, $A=\cR_2\oplus\Sq$, so it remains to find, for $N=2^r$ with $r\ge2$ and odd $c$, a state $\mathsf Z\in U$ with $f(\mathsf Z)\equiv\Lam_N(c)^2\pmod2$. Truncating
Mahler expansions (Corollary~\ref{c:mahler}) gives finite $\ZZ_2$-combinations $u$ and $v$ of the $w_m$ with $u\equiv1_{c+N\ZZ_2}$ and $v\equiv1_{-c+N\ZZ_2}$ modulo $2\Cont$. Put
\[ \mathsf Z=\tfrac12\,h(u)^2\bigl(h(v)^2-h(\psi^2v)\bigr)\vac.\]
It lies in $U$, since $U=S\cap\Ztw[\cE_a]$, with $a$ as in the proof of Lemma~\ref{l:divsq}, is a ring containing $S_{\ZZ_2}$ (Definition~\ref{d:twisted}, Theorem~\ref{t:twisted}(i)) and $\frac12\bigl(h(v)^2-h(\psi^2v)\bigr)\vac\in U$ (Lemma~\ref{l:divsq}). By
Proposition~\ref{p:wick}, $h(u)^2h(\psi^2v)\vac$ has character $0$, and
\[ f(\mathsf Z)=B(u,v)^2+\tfrac12B(u,u)\,B(v,v).\]
By \eqref{e:B}, $B(u,u)=2\sum_{\ell\ge1}\ell\,n_\ell\,u(\ell)u(-\ell)$ and $B(v,v)$ are even. Since $B$ is bilinear with values in $\ZZ_2[[q]]$, Lemma~\ref{l:classpair}(ii) gives
$B(u,v)\equiv B_N(c)\equiv\Lam_N(c)\pmod2$. So $f(\mathsf Z)\equiv\Lam_N(c)^2\pmod2$.
\end{proof}
\section{Exact weights}\label{s:weights}

The Fock space carries a second grading, Zhu's weight $L[0]$, and the character map intertwines it with the weight action on modular forms. This section shows that the Main Theorem holds weight by
weight, with no loss of norm (Theorem~\ref{t:weightsodd}), and at $p=2$ gives the constant $2$, which is optimal in weight zero (Theorems~\ref{t:weights2} and~\ref{t:minus1}). This proves Theorem~E. The proofs reuse the factorization over residue classes, the Frobenius chord identity and the normal basis, now applied to states instead of characters.

For odd $p$ the proof of Theorem~\ref{t:weightsodd} has seven steps. Let $G$ be a form of weight $\kappa$ in the unit ball.
\begin{enumerate}[label=(\arabic*)]
\item \emph{Lift.} Corollary~\ref{c:main}(ii) lifts $G$ modulo $p$ to a polynomial in the class variables $\beta_c$, one for each pair $\pm c$ of units modulo a power of $p$
(\S\ref{ss:cellvars}). Such polynomials are the balanced states of Definition~\ref{d:balanced}.
\item \emph{Invariance modulo $p$.} Theorem~\ref{t:modpinv} (\S\ref{ss:modplifts}) replaces this lift by one that $\Gamma_1=1+p\Zp$ fixes modulo $p$. It takes a trace against a normal-basis element
(Lemma~\ref{l:nbtrace}) and removes $p$-th powers with an equivariant Frobenius lift (Proposition~\ref{p:eqfrob} and Lemma~\ref{l:frobsub}).
\item \emph{Shift invariance.} Corollary~\ref{c:harmonic} (\S\ref{ss:harmonic}) corrects the lift so that the deep subgroup $\Gamma_F=1+p^F\Zp$ fixes it, for some $F\ge2$.
\item \emph{Deep plane wave.} Multiplying by the exponential $\mathsf E_1=\exp(\xi\beta_1)$ of a class variable, the plane wave of \S\ref{ss:planewaves}, gives an eigenvector of $\Gamma_F$ with eigenvalue $\kappa$
(Lemma~\ref{l:planewave}).
\item \emph{Twisted trace.} A trace over $\Gamma_1/\Gamma_F$ twisted by $\kappa$ gives weight $\kappa$ on $\Gamma_1$, without loss of norm (Lemmas~\ref{l:normbound} and~\ref{l:twisted}).
\item \emph{Average.} An average over $\mu_{p-1}$ gives weight $\kappa$ on all of $\Zp^\times$ (Lemma~\ref{l:teich}).
\item \emph{Lifting.} Lemma~\ref{l:lift} removes the error modulo $p$.
\end{enumerate}
At $p=2$ (\S\ref{ss:weights2}) steps (1), (3), (4), (5) and (7) suffice, at the cost of the factor $2$. Step (2) is not needed because, once norm $2$ is allowed, the twisted trace
needs no invariance of the lift. Step (6) is not needed because $\ZZ_2^\times=\{\pm1\}\times\Gamma_2$ and $\Psi_{-1}$ fixes every balanced state.

\subsection{Katz--Adams operators}\label{ss:katzadams}
For $a\in\Zp^\times$ let $\mathsf D_a$ be the operator $(\mathsf D_au)(x)=a\,u(ax)$ on $\Cont$. It is an isometry, $\mathsf D_a\mathsf D_b=\mathsf D_{ab}$, and $\mathsf D_aw$ is the wave
function whose momentum-$\ell$ amplitude is $a$ times that of $u$ at momentum $a\ell$.

\begin{lem}\label{l:ca}
For $u,v\in\Cont$ and $a\in\Zp^\times$, the series
\[ c_a(u,v)=[a]B(u,v)-B(\mathsf D_au,\mathsf D_av) \]
is a constant in $\Zp$. The form $c_a$ is symmetric, bilinear, satisfies $|c_a(u,v)|\le\|u\|\,\|v\|$, and
\begin{equation}\label{e:cocycle}
c_{ab}(u,v)=c_a(\mathsf D_bu,\mathsf D_bv)+c_b(u,v).
\end{equation}
\end{lem}
\begin{proof}
For polynomials $u,v$ put $g(x)=x\bigl(u(x)v(-x)+u(-x)v(x)\bigr)$, an odd polynomial with $B(u,v)=\Lam(g)$ by \eqref{e:B}. The same formula for $\mathsf D_au,\mathsf D_av$ gives the odd function
\[ a^2x\bigl(u(ax)v(-ax)+u(-ax)v(ax)\bigr)=a\,g(a\,\cdot). \]
So $c_a(u,v)=c_a(g)$ is a constant by Lemma~\ref{l:weightsk}(ii). For general $u,v$, both terms are continuous in $(u,v)$, by
Propositions~\ref{p:lambert}(ii) and~\ref{p:weightaction}(i), and constants form a closed subspace. Both terms lie in $\Mp^\circ$ when $\|u\|,\|v\|\le1$, and $B(u,v)$ has no constant term, so
$c_a(u,v)$ is the constant term of $[a]B(u,v)$, which lies in $\Zp$. This gives the bound. For \eqref{e:cocycle}, write $[ab]B(u,v)-B(\mathsf D_{ab}u,\mathsf D_{ab}v)$ as
$[a]\bigl([b]B(u,v)-B(\mathsf D_bu,\mathsf D_bv)\bigr)+[a]B(\mathsf D_bu,\mathsf D_bv)-B(\mathsf D_a\mathsf D_bu,\mathsf D_a\mathsf D_bv)$, and use that $[a]$ fixes constants.
\end{proof}

\begin{dfn}\label{d:katzadams}
For $a\in\Zp^\times$ the \emph{Katz--Adams operator} $\Psi_a$ on $\Shat$ is
\begin{equation}\label{e:katzadams}
\Psi_a\,h(u_1)\cdots h(u_k)\vac=\sum_{\mathfrak m}\ \prod_{\{i,j\}\in\mathfrak m}c_a(u_i,u_j)\prod_{m\notin\cup\mathfrak m}h(\mathsf D_au_m)\vac,
\end{equation}
the sum over all partial matchings $\mathfrak m$ of $\{1,\dots,k\}$, including the empty one.
\end{dfn}

The name records that $\Psi_a$ lifts Katz's weight action $[a]$ (Proposition~\ref{p:katzadams}(ii)) and that, as the Adams operation $\psi^a$ does on the $n$-th graded piece of
rational $K$-theory, it multiplies the wave function $x^{n-1}$ by $a^n$.

\begin{prop}\label{p:katzadams}
\begin{enumerate}[label=(\roman*)]
\item The operators $\Psi_a$ are well defined, preserve $S_{\Zp}$, and form a strongly continuous action of $\Zp^\times$ on $\Shat$ by isometries.
\item For every $v\in\Shat$, $f(\Psi_av)=[a]f(v)$.
\item $\Psi_{-1}$ is the linear extension of $\mathsf D_{-1}$, that is,
\[ \Psi_{-1}\,h(u_1)\cdots h(u_k)\vac=h(\mathsf D_{-1}u_1)\cdots h(\mathsf D_{-1}u_k)\vac. \]
\end{enumerate}
\end{prop}
\begin{proof}
(i) Let $\Gamma(\mathsf D_a)$ be the algebra automorphism $h(u)\mapsto h(\mathsf D_au)$ of $\Shat$, the second quantization of $\mathsf D_a$, that is, its extension to products of
one-particle states. Let $\mathsf K_c$ remove one pair of factors $h(u_i),h(u_j)$ and multiply by $c(u_i,u_j)$, summed over the pairs. Then $\Psi_a=\Gamma(\mathsf D_a)\circ\exp(\mathsf K_{c_a})$. The right side
of \eqref{e:katzadams} is multilinear and continuous in the $u_i$, with integral coefficients when the $u_i$ are integral, by Lemma~\ref{l:ca}. So by Lemma~\ref{l:hw} it defines a map
$\Shat\to\Shat$ of norm at most $1$ that preserves $S_{\Zp}$. Contraction operators for different forms commute, and $\mathsf K_c\circ\Gamma(\mathsf D_b)=\Gamma(\mathsf D_b)\circ\mathsf K_{c(\mathsf D_b\cdot,\mathsf D_b\cdot)}$.
Hence, by \eqref{e:cocycle}, $\Psi_a\Psi_b=\Gamma(\mathsf D_{ab})\exp(\mathsf K_{c_a(\mathsf D_b\cdot,\mathsf D_b\cdot)+c_b})=\Psi_{ab}$. Also $c_1=0$, so $\Psi_1=1$. Each $\Psi_a$ has the inverse
$\Psi_{a^{-1}}$ of norm at most $1$, so it is an isometry. For polynomial $u_i$, $\mathsf D_au_i$ and, by the formula for $c_a(g)$ in Lemma~\ref{l:weightsk}(ii), $c_a(u_i,u_j)$ depend
continuously on $a$, so $a\mapsto\Psi_av$ is continuous on a dense subspace. Since the $\Psi_a$ are isometries, the action is strongly continuous.

(ii) By continuity it suffices to take $v=h(u_1)\cdots h(u_k)\vac$. By Proposition~\ref{p:wick}, $f$ of the right side of \eqref{e:katzadams} is $\sum_{\mathfrak m}\prod_{\mathfrak m}c_a(u_i,u_j)$
times the Hafnian of $B(\mathsf D_au_m,\mathsf D_au_{m'})$ on the complement. This is the Hafnian of the array $B(\mathsf D_au_i,\mathsf D_au_j)+c_a(u_i,u_j)=[a]B(u_i,u_j)$, which is
$[a]$ of the Hafnian of $B(u_i,u_j)$, since $[a]$ is a ring automorphism.

(iii) Substituting $\ell\mapsto-\ell$ in \eqref{e:B} shows $B(\mathsf D_{-1}u,\mathsf D_{-1}v)=B(u,v)$, and $[-1]$ is trivial on $\Mp$, since all weights at level one are even. So $c_{-1}=0$.
\end{proof}

The square-bracket vertex operators $Y[v,y]=Y(e^{yL(0)}v,e^y-1)=\sum_nv[n]y^{-n-1}$ make $S$ a second vertex operator algebra, with Virasoro element
$\omega-\frac1{24}\vac$ and grading operator
\begin{equation}\label{e:Lzero}
L[0]=\sum_{n\ge0}\mathsf l_nL(n),\qquad\sum_{n\ge0}\mathsf l_nz^{n+1}=(1+z)\log(1+z)=z+\sum_{n\ge1}\frac{(-1)^{n-1}}{n(n+1)}z^{n+1}
\end{equation}
\cite[Theorem~4.2.1]{Zhu}, with the coefficients as in \cite[(2.19)]{DLM00}. Its translation operator is $L[-1]$ (Lemma~\ref{l:Lm1}). Let $S_{[k]}$ be the $L[0]$-eigenspace of
eigenvalue $k$, and put $S_{\le n}=\bigoplus_{k\le n}S_k$. By Proposition~\ref{p:zhuweight}(i) below, $L[0]$ is diagonalizable on $S$, and for $a\in\Zp^\times$ we let
$a^{L[0]}$ act by $a^k$ on $S_{[k]}$.

The series $(1+z)\log(1+z)$ is the derivative at $a=1$ of $z^{\langle a\rangle}=(1+z)^a-1$, so $L[0]$ is an infinitesimal change of coordinate. Changes of coordinate act on
$S$ as follows. Let $\eta(z)=\eta_1z+\eta_2z^2+\cdots\in z\Qp[[z]]$ with $\eta_1\ne0$. There are unique $\mathsf v_1,\mathsf v_2,\ldots\in\Qp$ with
$\eta(z)=\exp\bigl(\sum_{j\ge1}\mathsf v_jz^{j+1}\frac d{dz}\bigr)(\eta_1z)$, and $\mathsf v_j$ is a polynomial over $\QQ$ in $\eta_1^{-1},\eta_2,\dots,\eta_{j+1}$
\cite[\S6.3.1]{FBZ}. Put
\[ \mathsf R(\eta)=\eta_1^{L(0)}\exp\Bigl(\sum_{j\ge1}\mathsf v_jL(j)\Bigr).\]
On each state the exponential is a finite sum, and $\mathsf R(\eta)$ preserves every $S_{\le n}$. It is the inverse of the operator $R(\eta)$ of \cite[(6.3.3)]{FBZ}, and
\cite[Lemma~6.3.2]{FBZ}, in which the product of $\eta$ and $\nu$ is $\nu\circ\eta$, gives
\begin{equation}\label{e:Rhom}
\mathsf R(\eta\circ\nu)=\mathsf R(\eta)\,\mathsf R(\nu).
\end{equation}
That lemma is stated over $\mathbf C$. The $\QQ$-span of the monomial basis is a $\QQ$-form of $S$ preserved by every $L(j)$, whose complexification is the Heisenberg vertex
operator algebra over $\mathbf C$. In this basis the entries of both sides of \eqref{e:Rhom} on $S_{\le n}$ are polynomials over $\QQ$ in $\eta_1^{\pm1}$, $\nu_1^{\pm1}$ and finitely
many coefficients of $\eta$ and $\nu$. By the lemma they agree at all complex arguments with $\eta_1\nu_1\ne0$, so they are equal as polynomials, and \eqref{e:Rhom} holds over $\Qp$. For instance $\mathsf R(az)=a^{L(0)}$.

\begin{prop}[Zhu's weight]\label{p:zhuweight}
\begin{enumerate}[label=(\roman*)]
\item The operator $L[0]$ is diagonalizable on $S$ with eigenvalues in $\ZZ_{\ge0}$, and $S_{[k]}$ is a subspace of $S_{\le k}$ of dimension $\dim S_k$.
\item For every $a\in\Zp^\times$, $\Psi_a=a^{L[0]}=\mathsf R\bigl(z^{\langle a\rangle}\bigr)$ on $S$.
\item Each $a^{L[0]}$, $a\in\Zp^\times$, is an isometry of $S$, and $\Psi_a$ is its unique continuous extension to $\Shat$. If $0\ne v\in S$ and $\Psi_av=\kappa(a)v$ for all $a\in\Zp^\times$,
then $\kappa(a)=a^k$ for some $k\ge0$ and $v\in S_{[k]}$.
\end{enumerate}
\end{prop}

\begin{proof}
Fix $n$. Let $T(a)=\sum_ka^k\Pi_k$ be a Laurent polynomial in $a$ with coefficients $\Pi_k\in\operatorname{End}S_{\le n}$, such that $T(1)=1$ and $T(ab)=T(a)T(b)$ for all
$a,b\in\Zp^\times$. Comparing coefficients of $a^ib^j$ gives $\Pi_i\Pi_j=\delta_{ij}\Pi_i$, so $T(a)=a^{\mathsf L}$ with $\mathsf L=\sum_kk\Pi_k=T'(1)$ diagonalizable. This applies to
$T(a)=\Psi_a$. Indeed $\Psi_a=\Gamma(\mathsf D_a)\exp(\mathsf K_{c_a})$ and $\Psi_{ab}=\Psi_a\Psi_b$ (Proposition~\ref{p:katzadams} and its proof), and for polynomials $u,v$,
$\mathsf D_au=a\,u(a\,\cdot)$ and
\begin{equation}\label{e:caformula}
c_a(u,v)=-\sum_{k\ge1}g_k\frac{B_{2k}}{4k}\bigl(a^{2k}-1\bigr),\qquad x\bigl(u(x)v(-x)+u(-x)v(x)\bigr)=\sum_kg_kx^{2k-1}
\end{equation}
(proof of Lemma~\ref{l:weightsk}(ii)) are polynomials in $a$. It also applies to $T(a)=\mathsf R(z^{\langle a\rangle})$, by \eqref{e:Rhom} and $z^{\langle ab\rangle}=z^{\langle a\rangle}\circ z^{\langle b\rangle}$, since the
coefficients $\binom ai$ of $z^{\langle a\rangle}$ are polynomials in $a$.

The derivatives at $a=1$ are as follows. Since $c_1=0$, that of $\Psi_a$ is $\Theta+\mathsf K_{\dot c}$, where $\Theta$ is the derivation $h(u)\mapsto h\bigl((xu)'\bigr)$ of $S$ and
$\dot c(u,v)=-\frac12\sum_kg_kB_{2k}$ is the derivative of \eqref{e:caformula}. At $a=1$ all $\mathsf v_j$ vanish, so the derivative of $\mathsf R(z^{\langle a\rangle})$ is
$L(0)+\sum_j\mathsf v_j'(1)L(j)$, and differentiating $(1+z)^a-1=\exp\bigl(\sum_j\mathsf v_jz^{j+1}\frac d{dz}\bigr)(az)$ gives $(1+z)\log(1+z)=z+\sum_j\mathsf v_j'(1)z^{j+1}$.
So by \eqref{e:Lzero} the derivative of $\mathsf R(z^{\langle a\rangle})$ is $L[0]$, and it remains to show that $L[0]=\Theta+\mathsf K_{\dot c}$ on $S$.

In the coordinates $t_m=h(-m)\vac$, $S=\Qp[t_1,t_2,\dots]$ and $h(i)=i\,\partial/\partial t_i$ for $i\ge1$. As $h(0)=0$ on $S$, for $r\ge0$
\[ L(r)=\sum_{m\ge1}h(-m)h(m+r)+\frac12\sum_{\substack{i+j=r\\ i,j\ge1}}h(i)h(j).\]
The first sum is a derivation that maps one-particle states to one-particle states, and the second is a second-order operator with constant coefficients. The operator
$\Theta+\mathsf K_{\dot c}$ has the same form. Two operators of this form are equal if they agree on the $t_m$ and give the same vacuum components on the $t_it_j$, since the
derivation contributes no vacuum component there. We test this on the potential $\phi(w)=h(\varphi_w)\vac$ of Definitions~\ref{d:grouplike} and~\ref{d:genus}, whose coefficients
are the $t_m/m$. Since $L(r)h(-m)\vac=m\,h(r-m)\vac$, $L(r)\phi(w)=w^{r+1}\phi'(w)$, so $L[0]\phi(w)=(1+w)\log(1+w)\,\phi'(w)$. On the other side
$(x\varphi_w)'=(1+w)^x\log(1+w)=(1+w)\log(1+w)\,\partial_w\varphi_w$. Put $y=\log(1+w)$ and $y'=\log(1+w')$. The vacuum component of $L[0]h(\varphi_w)h(\varphi_{w'})\vac$ is
\[ \mathsf V=\sum_{r\ge2}\mathsf l_r\sum_{\substack{i+j=r\\ i,j\ge1}}w^iw'^j.\]
Since $(w-w')\sum_{i+j=r,\,i,j\ge1}w^iw'^j=ww'(w^{r-1}-w'^{r-1})$ and $\sum_{r\ge1}\mathsf l_rz^{r+1}=(1+z)\log(1+z)-z$ by \eqref{e:Lzero},
\begin{equation}\label{e:Vclear}
ww'(w-w')\,\mathsf V=w'^2\bigl((1+w)y-w\bigr)-w^2\bigl((1+w')y'-w'\bigr).
\end{equation}
On the other side,
\begin{equation}\label{e:coshmoment}
x\bigl(\varphi_w(x)\varphi_{w'}(-x)+\varphi_w(-x)\varphi_{w'}(x)\bigr)=-\frac2x\bigl(\cosh((y-y')x)-\cosh(yx)-\cosh(y'x)+1\bigr),
\end{equation}
so $\dot c(\varphi_w,\varphi_{w'})=\mathsf Q(y-y')-\mathsf Q(y)-\mathsf Q(y')$, coefficientwise, with
\[ \mathsf Q(s)=\sum_{k\ge1}\frac{B_{2k}}{(2k)!}\,s^{2k}=\frac s{e^s-1}+\frac s2-1=\frac s2\coth\frac s2-1.\]
From $(e^s-1)\bigl(\mathsf Q(s)+1-\frac s2\bigr)=s$, with $e^y-1=w$, $e^{y'}-1=w'$ and $e^{y-y'}-1=(w-w')/(1+w')$, we get
\[ w\bigl(\mathsf Q(y)+1-\tfrac y2\bigr)=y,\quad w'\bigl(\mathsf Q(y')+1-\tfrac{y'}2\bigr)=y',\quad (w-w')\bigl(\mathsf Q(y-y')+1-\tfrac{y-y'}2\bigr)=(1+w')(y-y').\]
Since $\mathsf Q(y-y')-\mathsf Q(y)-\mathsf Q(y')$ is the third bracket minus the first two, plus $1-y'$, multiplying it by $ww'(w-w')$ and using these three identities
gives the right side of \eqref{e:Vclear}. As $\Qp[[w,w']]$ is a
domain, the two vacuum components are equal.

Proof of (i) and (ii). By the above, $\Psi_a$ and $\mathsf R(z^{\langle a\rangle})$ are both $a^{L[0]}$ on $S_{\le n}$, and $L[0]$ is diagonalizable there. Its eigenvalues are nonnegative, because $\Psi_a$
is a polynomial in $a$. In a basis adapted to the weights, $\Psi_a$ is block triangular with diagonal blocks $a^k$ on $S_k$, since $\mathsf D_aw_m-a^mw_m$ has degree less than $m-1$
and $\mathsf K_{c_a}$ lowers the weight. So the coefficient $\Pi_k$ of $a^k$, the projection onto $S_{[k]}\cap S_{\le n}$, has rank $\operatorname{tr}\Pi_k=\dim S_k$ for every
$n\ge k$, and $S_{[k]}=\Pi_kS_{\le k}\subseteq S_{\le k}$.

(iii) The first statement follows from (ii) and Proposition~\ref{p:katzadams}(i), since $S$ is dense in $\Shat$. Write $v=\sum_jv_j$ with $v_j\in S_{[j]}$, a finite sum.
Then $\sum_ja^jv_j=\kappa(a)\sum_jv_j$ for all $a$, so $a^j=\kappa(a)$ for every $j$ with $v_j\ne0$. Taking $a=1+p$, which has infinite order, exactly one $j$ occurs.
\end{proof}

\emph{Literature.} That the square-bracket monomials $h[-n_1]\cdots h[-n_k]\vac$, $n_1\ge\dots\ge n_k\ge1$, where the $h[n]$ are the modes of $Y[h(-1)\vac,y]$, form a basis of
eigenvectors of $L[0]$ with eigenvalues $n_1+\dots+n_k$ is \cite[Example~2.35]{MT}. The isomorphism between the two vertex operator algebra structures given by the coordinate $e^z-1$
is \cite[Theorem~4.2.2]{Zhu}, proved there for vertex operator algebras spanned by Virasoro descendants of primary vectors. On $S$ it follows from Remark~\ref{r:zhuweight}.

\begin{dfn}\label{d:weightkappa}
Let $\kappa\colon\Zp^\times\to\Qp^\times$ be a continuous character. Put
\[ \Shat_\kappa=\{v\in\Shat:\Psi_av=\kappa(a)v\text{ for all }a\},\qquad \Mp(\kappa)=\{F\in\Mp:[a]F=\kappa(a)F\text{ for all }a\},\]
and $\Mp^\circ(\kappa)=\Mp(\kappa)\cap\Mp^\circ$. We say that \emph{$f$ is surjective in weight $\kappa$ with constant $C$} if every $F\in\Mp^\circ(\kappa)$ is $f(v)$ for some $v\in\Shat_\kappa$ with
$\|v\|\le C$. For another order $U$ we use the same phrase with the norm $\|\cdot\|_U$ of $U$ in place of the Fock norm.
\end{dfn}

By Proposition~\ref{p:katzadams}(ii), $f(\Shat_\kappa)\subseteq\Mp(\kappa)$. A form of weight $k$ in Serre's sense lies in $\Mp(\kappa)$ with $\kappa(a)=a^k$
(Proposition~\ref{p:weightaction}(ii)). Weight zero is the trivial character, and $\Shat_0$ is the space of states fixed by every $\Psi_a$. The operator $\Psi_a$ moves the class $c$ to $\pm a^{-1}c$, so the states
$h(1_{c+N\Zp})h(1_{-c+N\Zp})\vac$ of Proposition~\ref{p:R} are not eigenvectors of the $\Psi_a$, and averaging them over $\Zp^\times$ introduces denominators.

\begin{rmk}[Zhu's weight on the completion]\label{r:zhuweight}
By Proposition~\ref{p:zhuweight}, $\Psi_a$ is $a^{L[0]}$, and the states of weight $\kappa$ extend Zhu's grading to $\Shat$. Indeed, by
Proposition~\ref{p:zhuweight}(iii), $S\cap\Shat_\kappa$ is $S_{[k]}$ if $\kappa(a)=a^k$ with $k\ge0$, and $0$ otherwise. On $\Shat$ there are more of them, as there are more $p$-adic
modular forms than classical ones. For instance, for odd $p$, $\Delta^{p-1}E_{p-1}^{-12}$ is a nonconstant element of $\Mp^\circ(0)$, so by Theorem~\ref{t:weightsodd}
$\Shat_0\ne S_{[0]}=\Qp\vac$. The operator $L[0]$ itself is unbounded on $S$, since the coefficient of $h(-1)\vac$ in $L[0]h(-m)\vac$ is $\pm1/(m-1)$, whereas the operators
$a^{L[0]}$ are isometries of $S$, continuous in $a$. The weights of states of $\Shat$ in the sense of \cite[\S1]{FM25} are the eigenvalues of the $\Psi_a$.
Since $(1+z)^a-1$ is the composite of $\log(1+z)$, $y\mapsto ay$ and $e^y-1$,
\eqref{e:Rhom} and Proposition~\ref{p:zhuweight}(ii) give $a^{L[0]}=\mathsf R(e^z-1)\,a^{L(0)}\,\mathsf R(e^z-1)^{-1}$. So $\mathsf R(e^z-1)$, the operator of the coordinate in
the definition of $Y[v,y]$, maps $S_k$ onto $S_{[k]}$.
Infinitesimally, $L[0]=\Theta+\mathsf K_{\dot c}$, where $\dot c$ is the derivative of $c_a$ at $a=1$ (proof of Proposition~\ref{p:zhuweight}): the derivation $\Theta$ induced by dilation of momentum space, plus a contraction that
comes from constant terms of Eisenstein series. By Lemma~\ref{l:weightsk}(i), with $g_k$ as in \eqref{e:caformula}, $B(u,v)-\sum_kg_kB_{2k}/(4k)=\sum_kg_kG_{2k}$ is the Eisenstein series with the same odd moment
polynomial, constant term included, and $\dot c(u,v)$ is the constant term of $\sum_k2k\,g_kG_{2k}$, in which each term is multiplied by its weight. In this language
Proposition~\ref{p:katzadams}(ii) says that the character of a state of $L[0]$-weight $k$ has weight $k$.
\end{rmk}

\begin{rmk}\label{r:psiminusone}
On $S$, $\Psi_{-1}=(-1)^{L(0)}e^{-L(1)}$. Indeed $z^{\langle-1\rangle}=-z/(1+z)=\exp\bigl(-z^2\frac d{dz}\bigr)(-z)$, so this is Proposition~\ref{p:zhuweight}(ii). Consequently an
order $U$ of $S$ is stable under $\Psi_{-1}$ if and only if it is a DP order: if $\Psi_{-1}U\subseteq U$, then $e^{-L(1)}U\subseteq U$, and the component of $e^{-L(1)}u$ of
weight $k-r$, for $u\in U\cap S_k$, is $(-1)^rL(1)^{(r)}u$, which lies in $U$ because $U$ is graded. The converse is clear. In particular every self-dual order of $S$ is stable
under $\Psi_{-1}$, by Lemma~\ref{l:dpdual}(iv).
\end{rmk}

\begin{rmk}[Mazur's measure]\label{r:mazur}
Let $\alpha\ne1$ be an integer prime to $p$. Mazur's regularized Bernoulli measure $\mu_{1,\alpha}$ on $\Zp$ is given on discs by
\[ \mu_{1,\alpha}(b+p^n\Zp)=\bar B_1\bigl(b/p^n\bigr)-\alpha^{-1}\,\bar B_1\bigl(\alpha b/p^n\bigr)\qquad(b\in\ZZ,\ n\ge0),\]
with $\bar B_1$ as in Definition~\ref{d:eta}. It takes values in $\Zp$, and $\int_{\Zp}x^{k-1}\,d\mu_{1,\alpha}=(1-\alpha^{-k})B_k/k$ for $k\ge1$
\cite[Chapter~II, \S5, Corollary and Exercise~5, and \S6]{Koblitz}. Let $u,v$ be polynomials that map $\Zp$ to $\Zp$, and $g(x)=x\bigl(u(x)v(-x)+u(-x)v(x)\bigr)=\sum_kg_kx^{2k-1}$ as in
\eqref{e:caformula}. For $a=\alpha^{-1}$, \eqref{e:caformula} and these moments give
\[ c_a(u,v)=\frac12\int_{\Zp}g\,d\mu_{1,\alpha}.\]
For odd $p$ this gives $c_a(u,v)\in\Zp$. For $p=2$ the integral is even. In a Riemann sum at level $2^n$, $n\ge2$, sample the discs $\Omega$ and $-\Omega$ at points $x$ and $-x$. If
$\Omega\ne-\Omega$, then $0\notin\Omega$, and $\mu_{1,\alpha}(-\Omega)=-\mu_{1,\alpha}(\Omega)$. Since $g$ is odd, the two terms are equal, and they sum to an even number. The discs with $\Omega=-\Omega$ are the
disc $2^n\ZZ_2$ of $0$, which contributes $g(0)=0$, and $2^{n-1}+2^n\ZZ_2$, which does not contain $0$, so its measure is $0$ by oddness. The set of these $a=\alpha^{-1}$ is dense
in $\Zp^\times$, and $c_a(u,v)$ is a polynomial in $a$, so $c_a(u,v)\in\Zp$ for every $a\in\Zp^\times$. By Proposition~\ref{p:zhuweight}(ii) and the proof of
Proposition~\ref{p:katzadams}, $a^{L[0]}=\Psi_a=\Gamma(\mathsf D_a)\exp(\mathsf K_{c_a})$ on $S$, with $c_a$ given through Bernoulli numbers alone by \eqref{e:caformula}. The
identity $\Psi_{ab}=\Psi_a\Psi_b$ used there rests on the cocycle identity \eqref{e:cocycle}, which for polynomials $u,v$ is immediate from
\eqref{e:caformula}, since $\mathsf D_b$ multiplies $g_k$ by $b^{2k}$. So the stability of $S_{\Zp}$ under
$a^{L[0]}$ follows from the integrality of Mazur's measure, without the weight action on $\Mp$.
\end{rmk}

\begin{rmk}[Limits of eigenstates]\label{r:limits}
Every nonzero limit of eigenvectors of $L[0]$ lies in $\Shat_\kappa$ for some continuous character $\kappa$. Let $v_i\in S_{[k_i]}$ converge in $\Shat$ to $v\ne0$. Let $\theta(u)$
be the coefficient in $u$ of a monomial $h(-m_1)\cdots h(-m_j)\vac$, chosen with $\theta(v)\ne0$, so that $|\theta(u)|\le\|u\|$, and put $\kappa(a)=\theta(\Psi_av)/\theta(v)$. By
Proposition~\ref{p:zhuweight}(ii), $\theta(\Psi_av_i)=a^{k_i}\theta(v_i)$. Since $\Psi_a$ is an isometry, $a^{k_i}\to\kappa(a)$ for every $a\in\Zp^\times$, and
$\Psi_av=\lim_ia^{k_i}v_i=\kappa(a)v$. So $\kappa$ is a character, continuous because $a\mapsto\Psi_av$ is (Proposition~\ref{p:katzadams}(i)), $v\in\Shat_\kappa$, and
$f(v)\in\Mp(\kappa)$ by Proposition~\ref{p:katzadams}(ii). When $f(v)\ne0$, the existence of $\kappa$ is \cite[Theorem~17]{FMinv}, where the weight of $v$ is called its $X$-weight. The
proof there uses Serre's theorem on the weights of limits of modular forms, and the argument above does not.

Question~\ref{q:algebraic} asks for the converse, and one-particle eigenvectors do not suffice for it. Let $k\ge1$ and $g=1_{p\Zp^\times}(x)\,(x/p)^{k-1}$, so that $\mathsf D_ag=a^kg$.
Since $\Psi_a$ acts on one-particle states through $\mathsf D_a$, $h(g)\vac$ lies in $\Shat_\kappa$ with $\kappa(a)=a^k$, and it has norm $1$, since the norm of $h(u)\vac$ is the sup
norm of $u$ (Lemma~\ref{l:hw}). By Proposition~\ref{p:zhuweight}(ii), a one-particle state $h(u)\vac$ of $S$ lies in $S_{[n]}$ if and only if $\mathsf D_au=a^nu$ for all $a$. So the one-particle states in $S_{[n]}$
are the multiples of $h(x^{n-1})\vac$. If $c_ix^{n_i-1}$ converged to $g$
uniformly on $\Zp$, then $g(1)=0$ would give $c_i\to0$, and $g(p)=1$ would give $c_ip^{n_i-1}\to1$, which is impossible. The units are avoided because $1_{\Zp^\times}(x)\,x^{k-1}$ is
the uniform limit of the $x^{k-1+(p-1)p^i}$. Whether $h(g)\vac$ is a limit of eigenvectors of $L[0]$ with more particles is open.
\end{rmk}

The two maximal orders of \S\ref{ss:fgorders} are stable under the Katz--Adams operators. For $\Psi_{-1}$ this is used in Theorem~\ref{t:minus1}. In the next proposition, $b$ denotes
the unit of the Katz--Adams operator, since $a$ is the unit of Definition~\ref{d:twisted}, and $\Psi_b$ is extended $\Qtw$-linearly to $S\otimes\Qtw$.

\begin{prop}[Katz--Adams operators on grouplike states]\label{p:psiorders}
Let $a\in\Ztw^\times$ with $\sigma(a)=\pm a$, as in Definition~\ref{d:twisted}, and put $\mathsf d=a^2\in\Zp^\times$. Let $b\in\Zp^\times$. For a formal variable $w$ put
$w^{\langle b\rangle}=(1+w)^b-1$, and
\[ \mathsf A_b(w)=(1+w)^{(b-1)/2}\,\frac{b\,w}{w^{\langle b\rangle}},\qquad \mathsf X_b(w,w')=\frac{w^{\langle b\rangle}-w'^{\langle b\rangle}}{b\,(w-w')}\cdot\frac{b\,w}{w^{\langle b\rangle}}\cdot\frac{b\,w'}{w'^{\langle b\rangle}}.\]
\begin{enumerate}[label=(\roman*)]
\item For formal variables $w_1,\dots,w_r$, coefficientwise,
\[ \Psi_b\prod_i\cE_a(w_i)=\prod_i\mathsf A_b(w_i)^{\mathsf d}\prod_{i<j}\mathsf X_b(w_i,w_j)^{\mathsf d}\prod_i\cE_a\bigl(w_i^{\langle b\rangle}\bigr).\]
\item The series $\mathsf A_b$ lies in $1+w\Zp[[w]]$, and $\mathsf X_b$ lies in $1+ww'\Zp[[w,w']]$. Hence $\Psi_b$ preserves $\Ztw[\cE_a]$ and $U=S^{(a)}$, and it extends to an
isometry of $\widehat U$ (Definition~\ref{d:ordercompletion}). In particular every $\Psi_b$ preserves $\Ssym$ and $S^-$, also for $p=2$.
\end{enumerate}
\end{prop}
\begin{proof}
(i) By Definitions~\ref{d:grouplike} and~\ref{d:genus}, $\prod_i\cE_a(w_i)=\exp(a\,h(\Phi))\vac$ with $\Phi=\sum_i\varphi_{w_i}$. Coefficientwise in the $w_i$, \eqref{e:katzadams} gives
$\Psi_bh(\Phi)^k\vac=\sum_j\frac{k!}{2^jj!\,(k-2j)!}c_b(\Phi,\Phi)^jh(\mathsf D_b\Phi)^{k-2j}\vac$, since that is the number of matchings with $j$ pairs. Multiplying by $a^k/k!$ and summing,
\[ \Psi_b\prod_i\cE_a(w_i)=\exp\bigl(\tfrac{\mathsf d}2c_b(\Phi,\Phi)\bigr)\exp\bigl(a\,h(\mathsf D_b\Phi)\bigr)\vac.\]
Since $\mathsf D_b\varphi_w(x)=b\,\varphi_w(bx)=((1+w)^{bx}-1)/x=\varphi_{w^{\langle b\rangle}}(x)$, the second factor is $\prod_i\cE_a(w_i^{\langle b\rangle})$. It remains to show
$\exp(c_b(\varphi_w,\varphi_{w'}))=\mathsf X_b(w,w')$ and $\exp(\frac12c_b(\varphi_w,\varphi_w))=\mathsf A_b(w)$. Put $y=\log(1+w)$ and $y'=\log(1+w')$. Formula
\eqref{e:caformula}, applied coefficientwise to the moment polynomial \eqref{e:coshmoment}, gives $c_b(\varphi_w,\varphi_{w'})=\mathsf H(y-y')-\mathsf H(y)-\mathsf H(y')$ with
\[ \mathsf H(s)=\sum_{k\ge1}\frac{B_{2k}\,(b^{2k}-1)}{2k\,(2k)!}\,s^{2k}=\log\frac{\sinh(bs/2)}{b\,\sinh(s/2)},\]
because both sides vanish at $s=0$ and have derivative $(\mathsf Q(bs)-\mathsf Q(s))/s$, with $\mathsf Q$ as in the proof of Proposition~\ref{p:zhuweight}.
With $t=1+w$ and $t'=1+w'$, $e^{\mathsf H(y)}=t^{(1-b)/2}\,w^{\langle b\rangle}/(bw)=\mathsf A_b(w)^{-1}$ and $e^{\mathsf H(y-y')}=(tt')^{(1-b)/2}(w^{\langle b\rangle}-w'^{\langle b\rangle})/(b(w-w'))$.
This gives the first identity, and the second follows from $\mathsf H(0)=0$.

(ii) Since $w^{\langle b\rangle}=\sum_{n\ge1}\binom bnw^n$ with $\binom bn\in\Zp$ and $\binom b1=b$ a unit, $bw/w^{\langle b\rangle}$ lies in $1+w\Zp[[w]]$. Also $(b-1)/2\in\Zp$, since $b$ is
odd if $p=2$, so $\mathsf A_b\in1+w\Zp[[w]]$. The series $(w^{\langle b\rangle}-w'^{\langle b\rangle})/(b(w-w'))=b^{-1}\sum_n\binom bn(w^n-w'^n)/(w-w')$ has coefficients in $\Zp$, so the
displayed product shows $\mathsf X_b\in\Zp[[w,w']]$. Since $\mathsf X_b(w,0)=\mathsf X_b(0,w')=1$, $\mathsf X_b-1$ is divisible by $ww'$. If a series $\mathsf y$ lies in $1+w\Zp[[w]]$ or
$1+ww'\Zp[[w,w']]$, then $\mathsf y^{\mathsf d}=\sum_i\binom{\mathsf d}i(\mathsf y-1)^i$ has coefficients in $\Zp$. The coefficients of $\prod_i\cE_a(w_i)$, for all $r$, are the monomials in
the $\cE_{a,k}$, and by (i) $\Psi_b$ maps each of them to a $\Zp$-linear combination of such monomials. So $\Psi_b$ preserves $\Ztw[\cE_a]$. It preserves $S$ by
Proposition~\ref{p:zhuweight}(ii), so it preserves $U=S\cap\Ztw[\cE_a]$. The same holds for $\Psi_{b^{-1}}=\Psi_b^{-1}$, so $\Psi_bU=U$, and $\Psi_b$ is an isometry for the norm with
unit ball $U$. The last statement is Theorem~\ref{t:twisted}(iii).
\end{proof}

With $y=\log(1+w)$, $\mathsf A_b(w)=e^{-\mathsf H(y)}=\hat A(by)/\hat A(y)$, where $\hat A(y)=(y/2)/\sinh(y/2)$ is the characteristic series of the $\hat A$-genus. So on the products
$\prod_i\cE_a(w_i)$, $\Psi_b$ acts through the automorphism $w\mapsto w^{\langle b\rangle}$ of $\Gmh$ in each variable, up to the scalar factors $\mathsf A_b^{\mathsf d}$ and $\mathsf X_b^{\mathsf d}$.
For $b=-1$ both factors are $1$, in accordance with Proposition~\ref{p:katzadams}(iii).

Write $\Gamma_j=1+p^j\Zp$ for $j\ge1$. Let $g_0=1+p$ for odd $p$ and $g_0=5$ for $p=2$. It topologically generates $\Gamma_1$ for odd $p$ and $\Gamma_2$ for $p=2$.

\subsection{Class variables}\label{ss:cellvars}
Fix a level $N=p^r$, with $r\ge1$ for odd $p$ and $r\ge2$ for $p=2$. For a unit $c$ modulo $N$ put
\[ \chi_c=1_{c+N\Zp}/x\in\Cont,\qquad \pi_c=h(\chi_c)\,h(\chi_{-c})\vac,\qquad \mathsf b_c=f(\pi_c)=B(\chi_c,\chi_{-c})=-\sum_{\substack{\ell\ge1\\ \ell\equiv\pm c\ (N)}}\frac{n_\ell}\ell.\]
The function $\chi_c$ is continuous with values in $\Zp^\times\cup\{0\}$, since $c$ is a unit. The classes $c$ and $-c$ are distinct, also for $p=2$ since $N\ge4$, and $\pi_c$ depends only on the pair
$\pm c$. On $c+N\Zp$, $1/x\equiv c^{-1}$ modulo $N$, so
\begin{equation}\label{e:bc}
\mathsf b_c\equiv-c^{-1}\Lam_N(c)\pmod p.
\end{equation}

The product of states below is taken in $\Shat$, a Banach algebra since the sup-norm is submultiplicative on monomials.

\begin{lem}\label{l:pcindep}
The states $\prod_c\pi_c^{\,e_c}$, for $e=(e_c)$ running over the families of non-negative integers indexed by the pairs $\pm c$ of units modulo $N$, are linearly independent.
\end{lem}
\begin{proof}
Each of these states is a monomial in the $h(\chi_c)$, $c$ a unit modulo $N$, and distinct $e$ give distinct monomials. The functions $\chi_c$ have disjoint nonempty supports, so they
are linearly independent, and so are the $h(\chi_c)\vac$ by Lemma~\ref{l:hw}(i). Hence their coefficient vectors in the basis $h(-m)\vac$ have an invertible $r\times r$ minor, on modes
$h(-m_1),\dots,h(-m_r)$, with $r$ the number of units modulo $N$. The substitution $h(-m)\mapsto0$ for $m\notin\{m_i\}$ does not increase norms, so it extends to a ring homomorphism
$\Shat\to\Qp[h(-m_1),\dots,h(-m_r)]$. It maps the $h(\chi_c)$ to linearly independent linear forms, which are algebraically independent.
\end{proof}

\begin{dfn}\label{d:balanced}
The \emph{class ring} modulo $N$ is the polynomial ring $\mathfrak B_N=\Qp[\beta_c]$, with one variable for each pair $\pm c$ of units modulo $N$. Write $\beta^e=\prod_c\beta_c^{e_c}$ and
$e!=\prod_ce_c!$. We identify $\mathfrak B_N$ with a subspace of $\Shat$ by the linear map
\[ \beta^e\longmapsto\prod_c\frac{\pi_c^{\,e_c}}{e_c!}, \]
which is injective by Lemma~\ref{l:pcindep}. The elements of $\mathfrak B_N$ are \emph{balanced states}. The \emph{integral} balanced states $\mathfrak B_N^\circ$ are the $\Zp$-span of
the $e!\,\beta^e$. A balanced state is \emph{restricted} if all its exponents are at most $p-1$.
\end{dfn}

Balanced states are so called because each class $c$ occurs paired with $-c$. We write $\ast$ for the product of $\mathfrak B_N$, and juxtaposition or a dot for the product of $S$. Monomials $\beta^e$, powers $\beta_c^m$ and polynomials in the $\beta_c$ are always
formed with $\ast$. In terms of $\pi^{[m]}=\pi^m/m!$, the product $\ast$ is the divided-power product $\pi_c^{[m]}\ast\pi_c^{[n]}=\pi_c^{[m+n]}$, and it is the product for which the
character is multiplicative (Lemma~\ref{l:classring}). It is not continuous for the norm of $\Shat$, so we check convergence of series in each case. Integral restricted states are the
same as restricted elements of $\Zp[\beta_c]$, since $e!$ is a unit for restricted $e$.

\begin{dfn}\label{d:refine}
\emph{Refinement} is the ring homomorphism $\rho\colon\mathfrak B_N\to\mathfrak B_{pN}$, $\beta_c\mapsto\sum_{c'}\beta_{c'}$, the sum over the $p$ pairs at level $pN$ above $\pm c$. Let
$\partial=\sum_c\partial/\partial\beta_c$. A balanced state $v$ is \emph{shift-invariant} if $\partial v=0$, that is, if $v$ is fixed by the common shifts $\beta_c\mapsto\beta_c+t$ of all
variables.
\end{dfn}

A family $(x_i)_{i\in I}$ in a $p$-adic Banach space, with $I$ countable, \emph{tends to $0$} if for every $\epsilon>0$ only finitely many $\|x_i\|$ exceed $\epsilon$. Its sum then
converges, independently of order and grouping, and its norm is at most $\sup_i\|x_i\|$.

\begin{lem}\label{l:classring}
\begin{enumerate}[label=(\roman*)]
\item $f(\beta^e)=\prod_c\mathsf b_c^{e_c}$. So $f$ restricts to the ring homomorphism $(\mathfrak B_N,\ast)\to\Mp$, $\beta_c\mapsto\mathsf b_c$, and it maps $\Zp[\beta_c]$ into $\Mp^\circ$.
\item $\|\beta^e\|\le p^{v_p(e!)}$. So restricted elements of $\Zp[\beta_c]$ lie in $\Sball$, and for odd $p$ so do the elements of $\Zp[\beta_c]$ of degree at most $2$.
\item $f\circ\rho=f$, and $\rho$ maps square-free monomials to sums of square-free monomials.
\item Let $(x_i)_{i\in I}$ and $(y_j)_{j\in J}$ be countable families in $\mathfrak B_N$ such that $(x_i)$, $(y_j)$ and $(x_i\ast y_j)_{(i,j)}$ tend to $0$ in $\Shat$. Then
\[ f\Bigl(\sum_{i,j}x_i\ast y_j\Bigr)=f\Bigl(\sum_ix_i\Bigr)\,f\Bigl(\sum_jy_j\Bigr). \]
\end{enumerate}
\end{lem}
\begin{proof}
(i) Since $B(\chi_c,\chi_d)=0$ unless $d\equiv-c$, the Hafnian of Proposition~\ref{p:wick} for $\prod_c\pi_c^{e_c}$ counts $e!$ matchings, each contributing
$\prod_c\mathsf b_c^{e_c}$, as in the proof of Proposition~\ref{p:R}. The formula for $\mathsf b_c$ shows $\mathsf b_c\in\Mp^\circ$.

(ii) The state $\prod_c\pi_c^{e_c}$ is a product of states $h(\chi)$ with $\|\chi\|\le1$, so it has norm at most $1$ by Lemma~\ref{l:hw}(ii).

(iii) Both sides are ring homomorphisms by (i), so it suffices that $\sum_{c'}\mathsf b_{c'}=\mathsf b_c$. This holds because the integers $\ell\equiv\pm c\pmod N$ are the disjoint union, over
the pairs $\pm c'$ above $\pm c$, of the integers $\ell\equiv\pm c'\pmod{pN}$. Distinct pairs at level $N$ have disjoint sets of pairs above them, which gives the second statement.

(iv) By Theorem~\ref{t:FM}, $f$ is continuous and linear, so by (i) the left side is the sum of the family $f(x_i)f(y_j)$. Since $\|FG\|\le\|F\|\,\|G\|$ in $\Mp$ and the families
$f(x_i)$ and $f(y_j)$ tend to $0$, this sum is the product of $\sum_if(x_i)$ and $\sum_jf(y_j)$.
\end{proof}

\begin{lem}\label{l:affine}
For $g\in\Zp^\times$ there are $\mathsf t_g(c)\in\Zp$ such that $\Psi_g$ acts on $\mathfrak B_N$ as the ring automorphism
\[ \beta_c\longmapsto\beta_{g^{-1}c}+\mathsf t_g(c). \]
The map $f\colon\mathfrak B_N\to\Mp$ is equivariant, and $\mathsf t_g(c)=\sum_{c'}\mathsf t_g(c')$, the sum over the pairs at level $pN$ above $\pm c$. Hence $\rho\circ\Psi_g=\Psi_g\circ\rho$.
\end{lem}
\begin{proof}
We have $\mathsf D_g\chi_c=\chi_{g^{-1}c}$, by Lemma~\ref{l:extzerodisc}. Put $\mathsf t_g(c)=c_g(\chi_c,\chi_{-c})$. The other contractions vanish, since $B(\chi_c,\chi_d)$ and
$B(\chi_{g^{-1}c},\chi_{g^{-1}d})$ are both $0$ for $d\not\equiv-c$. So \eqref{e:katzadams} applied to $\pi_c^m$ gives $\sum_j\mathsf t^j\binom mj\frac{m!}{(m-j)!}\pi_{g^{-1}c}^{m-j}$ with
$\mathsf t=\mathsf t_g(c)$, that is, $\beta_c^m\mapsto(\beta_{g^{-1}c}+\mathsf t)^m$. Distinct pairs have no contractions, so this is multiplicative. Additivity of $\mathsf t_g$ follows from
$\chi_c=\sum_{c'}\chi_{c'}$ and bilinearity, since the cross terms vanish.
\end{proof}

\begin{lem}\label{l:indep}
The series $1$ and $\Lam_N(c)$, for $c$ running over the units modulo $N$ up to sign, are linearly independent modulo $p$. Hence an element of $\Zp[\beta_c]$ of degree at most $1$ whose
character is $\equiv0\pmod p$ is itself $\equiv0\pmod p$.
\end{lem}
\begin{proof}
Represent each pair by its element $c\in(0,N/2)$, and suppose $a_0+\sum_ca_c\Lam_N(c)\equiv0$. The constant term gives $a_0\equiv0$. The coefficient of $q^n$ in $\Lam_N(c)$ is
$\sum_{d\mid n}\bigl(1_{c+N\ZZ}(d)-1_{-c+N\ZZ}(d)\bigr)$. Every divisor $d$ of a representative $c$ is itself a representative, so the coefficient of $q^c$ is
$\sum_{d\mid c}a_d$. By induction on $c$, every $a_c\equiv0$. The second statement follows from \eqref{e:bc}.
\end{proof}

\begin{lem}[Deep translations]\label{l:deep}
For $g\in1+N\Zp$ and every unit $c$, $\mathsf t_g(c)=\log_p(g)/N$. So $1+N\Zp$ acts on $\mathfrak B_N$ by the translations $\exp\bigl((\log_p(g)/N)\,\partial\bigr)$. It fixes shift-invariant states, and
$g_0^{N/p}$ (for odd $p$) or $g_0^{N/4}$ (for $p=2$) translates every $\beta_c$ by a unit.
\end{lem}
\begin{proof}
Since $\Zp^\times$ is abelian, Lemma~\ref{l:affine} applied to $\Psi_g\Psi_h=\Psi_h\Psi_g$ gives $\mathsf t_g(h^{-1}c)+\mathsf t_h(c)=\mathsf t_h(g^{-1}c)+\mathsf t_g(c)$. For $h\in1+N\Zp$, $h^{-1}c=c$,
so $\mathsf t_h(c)=\mathsf t_h(g^{-1}c)$ for all $g$, and $\mathsf t_h(c)=\mathsf t_h$ does not depend on $c$. Summing $[h]\mathsf b_c=\mathsf b_c+\mathsf t_h$ over the $\frac N2(1-\frac1p)$ pairs gives
$[h]Z=Z-\frac N2(1-\frac1p)\mathsf t_h$ with $Z=\sum_{p\nmid\ell}n_\ell/\ell$. Let $k$ run through the positive integers divisible by $p-1$ for odd $p$, and even for $p=2$, with $k\to0$ in
$\Zp$. Then $x^{k-1}1_{\Zp^\times}\to x^{-1}1_{\Zp^\times}$ uniformly, so by Proposition~\ref{p:lambert}(i) and Proposition~\ref{p:serre}(ii), $Z$ is the limit of
$G^*_k-\frac12\zeta^*(1-k)$. Since $G^*_k$ has weight $k$,
\[ [h]Z-Z=\lim_k(h^k-1)\,G^*_k=\lim_k\tfrac12(h^k-1)\,\zeta^*(1-k)=-\tfrac12\Bigl(1-\frac1p\Bigr)\log_ph, \]
since the non-constant parts of the $G^*_k$ converge to $Z$ and $h^k\to1$.
For the last step, $(h^k-1)/k\to\log_ph$, and $\zeta^*(1-k)=L_p(1-k,\mathbf 1)$ for these $k$, which by \cite[Theorem~5.11]{Washington} has a simple pole at $k=0$, in the variable $s=1-k$, with
residue $1-\frac1p$. So $\mathsf t_h=\log_p(h)/N$. The last statement holds because $\log_p(g_0)$ is $p$ times a unit for odd $p$, and $\log_2(5)$ is $4$ times a
unit.
\end{proof}

\subsection{Shift-invariant lifts}\label{ss:harmonic}
\begin{lem}[Fresh variables]\label{l:fresh}
Let $\mathcal R_{\mathrm{res}}$ be the restricted integral balanced states of some level. Let $v\in\mathcal R_{\mathrm{res}}$ have degree at most $\delta$, and let
$s=\lfloor\log_p(\delta+1)\rfloor$, so that $p^{s+1}$ is the least power of $p$ that is at least $\delta+2$. Suppose there are at least $\delta+p^{s+1}-1$ pairs at this level. Then
$p^sv\in\partial(\mathcal R_{\mathrm{res}})$.
\end{lem}
\begin{proof}
We may take $v=\beta^{e}$, a restricted monomial. Choose a set $\mathcal V$ of $m=p^{s+1}-1$ pairs outside its support, let $\mathrm{el}_k$ be the $k$-th elementary symmetric polynomial in the
$\beta_d$, $d\in\mathcal V$, and put $\tilde{\mathrm{el}}_k=\mathrm{el}_k/(m(m-1)\cdots(m-k+1))$. Then $\partial\tilde{\mathrm{el}}_k=\tilde{\mathrm{el}}_{k-1}$, since each $(k-1)$-subset of
$\mathcal V$ extends in $m-k+1$ ways. Moreover $\partial^j\beta^{e}$ involves only the support of $\beta^{e}$, and $\partial^{\delta+1}\beta^{e}=0$. So
\[ I=\sum_{j=0}^{\delta}(-1)^j\,\tilde{\mathrm{el}}_{j+1}\,\partial^j\beta^{e} \]
telescopes to $\partial I=\beta^{e}$. It is restricted, since the variables of $\mathcal V$ occur to the power at most $1$ and $\partial^j$ does not raise exponents. Write $\partial^j=j!\,\partial^{(j)}$
with $\partial^{(j)}=\sum_{|b|=j}\prod_c\partial_c^{b_c}/b_c!$, which preserves integral states. The coefficient of $\mathrm{el}_{j+1}\partial^{(j)}\beta^{e}$ in $I$ is
$\pm1/\bigl((j+1)\binom m{j+1}\bigr)$. By Lucas' theorem $\binom{p^{s+1}-1}i\equiv(-1)^i\pmod p$, so the only denominators are the $j+1\le\delta+1$, and $p^sI\in\mathcal R_{\mathrm{res}}$.
\end{proof}

\begin{cor}[Shift-invariant correction]\label{c:harmonic}
Let $v\in\Zp[\beta_c]$ be a balanced state of level $p^m$. Suppose that $v$ is restricted, or that $p=2$ and every monomial of $v$ is square-free or a pure square $\beta_c^2$. Then there are $k\ge2$
and a restricted integral $u$ of level $p^{m+k}$ such that $x=\rho^k(v)-pu$ is shift-invariant. In the second case every monomial of $x$ is square-free or a pure square.
\end{cor}
\begin{proof}
Since $\partial\circ\rho=p\,\rho\circ\partial$, $\partial\rho^k(v)=p^k\rho^k(\partial v)$. In the second case $\partial(\beta_c^2)=2\beta_c$, and $\partial$ of a square-free monomial is square-free, so
$\partial v$ is restricted in both cases. Let $\delta=\deg\partial v$ and
choose $k$ with $p^{k-1}\ge\delta+2$, so $k\ge2$. Level $p^{m+k}$ has at least $p^k\ge\delta+p^{k-1}$ pairs, so Lemma~\ref{l:fresh} gives a restricted integral $u$ with $\partial u=p^{k-1}\rho^k(\partial v)$.
Refinement maps $\beta_c^2$ to a sum of pure squares and twice square-free terms, and square-free monomials to square-free ones, and $u$ is square-free when $p=2$.
\end{proof}

\subsection{Lifts invariant modulo $p$}\label{ss:modplifts}
In this subsection $p$ is odd. Lift $\Lam_N(c)$ to the linear balanced state $\mathsf L_c=-c\,\beta_c$. By \eqref{e:bc}, $f(\mathsf L_c)\equiv\Lam_N(c)$. Modulo $p$, refinement and the group $\Gamma_1$ act on
the $\mathsf L_c$ as they do on Lambert series, that is, $\rho(\mathsf L_c)\equiv\sum_{c'}\mathsf L_{c'}$, since $c'\equiv c\pmod p$, and $\Psi_g\mathsf L_c\equiv\mathsf L_{g^{-1}c}+\mathrm{const}$ for $g\in\Gamma_1$.

\begin{prop}[Equivariant Frobenius lift]\label{p:eqfrob}
Let $0<a<N$ and $0<c<p$ with $p\nmid a$, take the orbit data of Definition~\ref{d:orbit}, and let $M=\max(pN,p^3)$. Let $\mathsf F_a$ be the balanced state obtained from
Corollary~\ref{c:frobquad} by replacing each Lambert series by its lift $\mathsf L$, refined to level $M$:
\[ \mathsf F_a=(2a)^{-1}\Bigl(\sum_t\tilde J_t^{\,2}+\sum_t\varepsilon_t\tilde J_t-2\tilde P_p(c)\Bigr), \]
where $\tilde J_t=\mathsf L_{c_t}-\mathsf L_{c_{t+1}}$ and $\tilde P_p(c)$ lifts the right side of Corollary~\ref{c:Pp}. Then
\begin{enumerate}[label=(\roman*)]
\item $\mathsf F_a$ is an integral balanced state of degree $2$ at level $M$.
\item $f(\mathsf F_a)\equiv\Lam_N(a)^p\pmod p$.
\item For every $g\in1+N\Zp$, $\Psi_g\mathsf F_a\equiv\mathsf F_a+\bigl(-a\,\mathsf t_g(a)\bigr)^p\pmod p$.
\end{enumerate}
\end{prop}
\begin{proof}
(i) holds because $p$ is odd and $2a$ is a unit. (ii) is Corollary~\ref{c:frobquad}, since $f$ is a ring homomorphism on $\mathfrak B_M$ (Lemma~\ref{l:classring}(i)).

(iii) Let $\sigma_g$ be the substitution $\beta_d\mapsto\beta_{g^{-1}d}$. For a balanced state $z$ of degree $1$, $\Psi_gz=\sigma_gz+k$ with $k$ constant, so $\Psi_g(z^2)=\sigma_g(z^2)+2k\,\sigma_gz+k^2$.
Hence $\Psi_g\mathsf F_a-\mathsf F_a=(\sigma_g-1)Q+(\text{degree}\le1)$, where $Q$ is the quadratic part of $\mathsf F_a$. We claim $\sigma_gQ\equiv Q$. Since $g\equiv1\pmod p$,
$\sigma_g\mathsf L_d\equiv\mathsf L_{g^{-1}d}$.
\begin{itemize}
\item Write $g=1+Nu$. Then $g^{-1}c_t\equiv c_t-Nuc\pmod{pN}$, since $N^2$ and $N(c_t-c)$ are divisible by $pN$. As $pa$ generates $p\ZZ/pN\ZZ$, there is an $s$ with $-Nuc\equiv s\,pa$, so
$g^{-1}c_t\equiv c_{t+s}$, and $\sigma_g$ permutes the $\tilde J_t^{\,2}$.
\item The quadratic part of $\tilde P_p(c)$ is the sum of the squares of the lifts of $\Lam_{p^2}(c+kp)$, refined. Multiplication by $g^{-1}$ permutes the classes $c+kp$ modulo $p^2$, and
$\sigma_g$ commutes with refinement.
\end{itemize}
So $\Psi_g\mathsf F_a-\mathsf F_a$ is congruent to a state of degree at most $1$. Its character is $[g]f(\mathsf F_a)-f(\mathsf F_a)\equiv([g]\Lam_N(a))^p-\Lam_N(a)^p$. By
\eqref{e:bc} and Lemma~\ref{l:affine}, $[g]\Lam_N(a)\equiv\Lam_N(a)-a\,\mathsf t_g(a)$, since $g^{-1}a\equiv a\pmod N$. Lemma~\ref{l:indep} finishes the proof.
\end{proof}

\begin{lem}[Lifts on orbits]\label{l:orbits}
Let $O$ be a $\Gamma_1$-orbit of pairs of units at level $N$, and fix $a\in O$ and $c$ as in Proposition~\ref{p:eqfrob}. Put $\mathsf G_a=(-a^{-1})^p\mathsf F_a$ and, for $g\in\Gamma_1$,
$\mathsf G_{g^{-1}a}=\Psi_g\mathsf G_a-\mathsf t_g(a)^p$. Modulo $p$ this depends only on the pair of $g^{-1}a$, and for all $d\in O$ and $g\in\Gamma_1$,
\[ f(\mathsf G_d)\equiv\mathsf b_d^{\,p},\qquad \Psi_g\mathsf G_d\equiv\mathsf G_{g^{-1}d}+\mathsf t_g(d)^p\pmod p. \]
\end{lem}
\begin{proof}
All congruences are modulo $p\,\Zp[\beta_c]$.
\begin{itemize}
\item \emph{Cocycle.} Since $g\mapsto\Psi_g$ is an action, $\mathsf t_{gg'}(d)=\mathsf t_g(g'^{-1}d)+\mathsf t_{g'}(d)$, and the $p$-th powers satisfy the same identity modulo $p$.
\item \emph{Stabilizer.} If $h\in \Gamma_1$ fixes the pair $\pm a$, then $ha\equiv a\pmod N$, since $h\equiv1\pmod p$ and $p$ is odd. So $h\in1+N\Zp$, and Proposition~\ref{p:eqfrob}(iii) gives
$\Psi_h\mathsf G_a\equiv\mathsf G_a+\mathsf t_h(a)^p$.
\item \emph{Well defined.} If $g'=gh$ with $h$ in the stabilizer, then $\Psi_{g'}\mathsf G_a-\mathsf t_{g'}(a)^p\equiv\Psi_g(\mathsf G_a+\mathsf t_h(a)^p)-(\mathsf t_g(a)+\mathsf t_h(a))^p=\Psi_g\mathsf G_a-\mathsf t_g(a)^p$.
\item \emph{Law.} For $d=g'^{-1}a$, $\Psi_g\mathsf G_d=\Psi_{gg'}\mathsf G_a-\mathsf t_{g'}(a)^p\equiv\mathsf G_{(gg')^{-1}a}+\mathsf t_{gg'}(a)^p-\mathsf t_{g'}(a)^p=\mathsf G_{g^{-1}d}+\mathsf t_g(d)^p$.
\item \emph{Character.} $f(\mathsf G_a)\equiv(-a^{-1}\Lam_N(a))^p\equiv\mathsf b_a^{\,p}$, and $f(\Psi_g\mathsf G_a)=[g]f(\mathsf G_a)\equiv(\mathsf b_{g^{-1}a}+\mathsf t_g(a))^p$.\qedhere
\end{itemize}
\end{proof}

The ring $\Zp[\beta_c]$ is stable under the $\Psi_g$, which act on it by the substitutions of Lemma~\ref{l:affine}, and so is its submodule of restricted elements, since these substitutions
do not raise exponents. Let $\bar{\mathfrak B}=\varinjlim_N\Fp[\beta_c]$ along refinement, with the reduced action of $\Zp^\times$, and let $\bar f\colon\bar{\mathfrak B}\to A$ be the reduction
of $f$, an equivariant ring homomorphism. A restricted element of $\bar{\mathfrak B}$ fixed by $\Gamma_1$ lifts to a restricted integral state $v$ with $\Psi_gv\equiv v\pmod p$ for $g\in\Gamma_1$.

\begin{lem}[Normal-basis trace]\label{l:nbtrace}
Let $N\ge p$ be a power of $p$, $M=pN$, and $\varpi=\beta_1-\Psi_{g_0}\beta_1$ at level $M$. Then $\varpi$ is fixed by $1+M\Zp$, and
\[ \sum_{i<N}\Psi_{g_0}^{\,i}\varpi=\tau,\qquad \tau=-\log_p(1+p)/p\equiv-1\pmod p. \]
If $y\in\Fp[\beta_c]$ has level $N$ and $\bar f(y)$ is fixed by $\Gamma_1$, then $u=\sum_{i<N}\Psi_{g_0}^{\,i}\bigl(\rho(y)\ast\varpi\bigr)$ is fixed by $\Gamma_1$, and $\bar f(u)=-\bar f(y)$.
\end{lem}
\begin{proof}
By Lemma~\ref{l:deep}, $h\in1+M\Zp$ translates all variables of level $M$ by the same constant, so it fixes $\varpi$, which is a difference of two variables plus a constant. The sum telescopes to
$\beta_1-\Psi_{g_0}^{\,N}\beta_1=-\log_p(g_0^N)/M=\tau$, again by Lemma~\ref{l:deep}. The element $h$ translates the variables of level $N$ by $\log_p(h)/N\in p\Zp$, so it fixes $y$, and
$\rho(y)$ since $\rho$ commutes with $\Psi_h$. So $z=\rho(y)\ast\varpi$ is fixed by $1+M\Zp$, and $\Psi_{g_0}u-u=\Psi_{g_0}^{\,N}z-z=0$. Since $g_0$ generates $\Gamma_1/(1+M\Zp)$, $u$ is fixed by
$\Gamma_1$. Finally $\bar f(u)=\sum_i[g_0^i]\bigl(\bar f(y)\bar f(\varpi)\bigr)=\bar f(y)\,\bar f\bigl(\sum_i\Psi_{g_0}^{\,i}\varpi\bigr)=\bar\tau\bar f(y)=-\bar f(y)$.
\end{proof}
The name refers to Lemma~\ref{l:normalbasis}, whose input is likewise an element with unit trace.

\begin{lem}[Frobenius substitution]\label{l:frobsub}
Let $M\ge p^2$ be a power of $p$. For $y\in\Fp[\beta_c]$ of level $M$ let $\delta(y)$ be the largest degree of a monomial of $y$ that is not restricted. There is an $\Fp$-linear map
$\mathcal S$ from $\Fp[\beta_c]$ at level $M$ to $\Fp[\beta_c]$ at level $pM$ such that
\begin{enumerate}[label=(\roman*)]
\item $\bar f\circ\mathcal S=\bar f$,
\item $\mathcal S\circ\Psi_g=\Psi_g\circ\mathcal S$ for $g\in\Gamma_1$,
\item $\mathcal S=\rho$ on restricted elements, and $\delta(\mathcal S(y))\le\delta(y)-(p-2)$ whenever $y$ is not restricted.
\end{enumerate}
\end{lem}
\begin{proof}
By Lemma~\ref{l:orbits}, applied to each $\Gamma_1$-orbit of pairs at level $M$, every pair $d$ has a lift $\mathsf G_d$ of level $\max(pM,p^3)=pM$ and degree at most $2$, with
$\bar f(\mathsf G_d)=\bar{\mathsf b}_d^{\,p}$ and $\Psi_g\mathsf G_d=\mathsf G_{g^{-1}d}+\mathsf t_g(d)^p$ in $\bar{\mathfrak B}$ for $g\in\Gamma_1$. The ring $\Fp[\beta_d]$ is free over $\Fp[\beta_d^p]$ on the restricted
monomials. Let $\mathcal S(y'\Phi(\beta^p))=\rho(y')\Phi(\mathsf G)$ for restricted $y'$ and polynomials $\Phi$ in variables $X_d$, where $\Phi(\beta^p)$ and $\Phi(\mathsf G)$ substitute $\beta_d^p$ and $\mathsf G_d$
for $X_d$.

(i) Both sides send $y'\Phi(\beta^p)$ to $\bar f(y')\Phi(\bar{\mathsf b}^p)$, since $\bar f\circ\rho=\bar f$.

(ii) In characteristic $p$, $\Psi_g(\beta_d^p)=\beta_{g^{-1}d}^p+\mathsf t_g(d)^p$, and $\Psi_g(y')$ is restricted. So $\Psi_g(y'\Phi(\beta^p))=\Psi_g(y')\Phi^g(\beta^p)$, where $\Phi^g$ is $\Phi$ with
each variable $X_d$ replaced by $X_{g^{-1}d}+\mathsf t_g(d)^p$. Its image under $\mathcal S$ is $\rho(\Psi_gy')\Phi^g(\mathsf G)=\Psi_g\bigl(\rho(y')\Phi(\mathsf G)\bigr)$, by Lemma~\ref{l:affine}
and the transformation law of the $\mathsf G_d$.

(iii) Refinement preserves restricted elements. A monomial $y'\prod_d\beta_d^{pn_d}$ of degree $D$ with $n=\sum_dn_d\ge1$ goes to terms of degree at most $D-(p-2)n$, since each $\mathsf G_d$ has
degree at most $2$.
\end{proof}

\begin{thm}[Invariant lifts modulo $p$]\label{t:modpinv}
Let $p$ be odd and $G\in\Mp^\circ$ with $[g]G\equiv G\pmod p$ for all $g\in\Gamma_1$. Then there is a restricted integral balanced state $v$ with $f(v)\equiv G$ and $\Psi_gv\equiv v\pmod p$ for all
$g\in\Gamma_1$.
\end{thm}
\begin{proof}
By Corollary~\ref{c:main}(ii), $\bar G$ is a polynomial in the $\bar\Lam_N(d)$ with exponents at most $p-1$, for some $N\ge p$. Replacing $\bar\Lam_N(d)$ by $\mathsf L_d$ gives a
restricted $y\in\Fp[\beta_c]$ of level $N$ with $\bar f(y)=\bar G$. Lemma~\ref{l:nbtrace} gives $u$ of level $pN\ge p^2$, fixed by $\Gamma_1$, with $\bar f(u)=-\bar G$. Applying the maps
$\mathcal S$ of Lemma~\ref{l:frobsub} repeatedly lowers $\delta$ by at least $p-2\ge1$ each time, so it reaches a restricted $z$, fixed by $\Gamma_1$, with $\bar f(z)=-\bar G$. Let $v$ be a
restricted integral lift of $-z$.
\end{proof}

\subsection{Plane waves}\label{ss:planewaves}
The states $\mathsf E_d=\exp(\xi\beta_d)$ of this subsection are eigenvectors of every shift of the class variables, as the plane wave $e^{ikx}$ is of every translation of the line.
Whenever the states $\mathsf E_d$ below appear, $N=p^F$ with $F\ge2$ for odd $p$ and $F\ge3$ for $p=2$, $\varsigma\in\Zp$ is fixed, and $\xi=\varsigma N$. For $x\in\mathfrak B_N$ and a unit $d$ put
\[ x\ast\mathsf E_d=\sum_{m\ge0}\frac{\xi^m}{m!}\,x\ast\beta_d^m,\qquad \mathsf E_d=1\ast\mathsf E_d. \]

\begin{lem}\label{l:planewave}
Let $x\in\mathfrak B_N$ and let $d$ be a unit.
\begin{enumerate}[label=(\roman*)]
\item The terms of $x\ast\mathsf E_d$ tend to $0$ in $\Shat$. Moreover $f(x\ast\mathsf E_d)=f(x)\,f(\mathsf E_d)$ and $f(\mathsf E_d)\in1+p\Mp^\circ$.
\item For $g\in\Zp^\times$, $\Psi_g(x\ast\mathsf E_d)=e^{\xi\mathsf t_g(d)}\,(\Psi_gx)\ast\mathsf E_{g^{-1}d}$, and $e^{\xi\mathsf t_g(d)}\in1+p\Zp$.
\item If $x$ is shift-invariant and $g\in\Gamma_F$, then $\Psi_g(x\ast\mathsf E_d)=\kappa(g)\,x\ast\mathsf E_d$, where $\kappa(g)=\exp(\varsigma\log_pg)$.
\end{enumerate}
\end{lem}
\begin{proof}
(i) For a monomial $\beta^e$ of $x$, Lemma~\ref{l:classring}(ii) and $v_p(j!)\le j/(p-1)$ bound $\log_p\|\xi^m\beta^e\ast\beta_d^m/m!\|$ by $C_e-m\bigl(F-2/(p-1)\bigr)$, with $C_e$ independent
of $m$. Since $F>2/(p-1)$, the terms tend to $0$. Lemma~\ref{l:classring}(iv), with the families $\{x\}$ and $(\xi^m\beta_d^m/m!)_m$, gives the product formula. Finally
$f(\mathsf E_d)=\sum_m\xi^m\mathsf b_d^m/m!$, and $v_p(\xi^m/m!)\ge mF-(m-1)/(p-1)\ge1$ for $m\ge1$.

(ii) Since $\Psi_g$ is continuous and acts on $\mathfrak B_N$ as the substitution $\beta_d\mapsto\beta_{d'}+\mathsf t$, with $d'=g^{-1}d$ and $\mathsf t=\mathsf t_g(d)\in\Zp$,
\[ \Psi_g(x\ast\mathsf E_d)=\sum_{j,k\ge0}\frac{\xi^j}{j!}\,(\Psi_gx)\ast\beta_{d'}^j\cdot\frac{(\xi\mathsf t)^k}{k!}. \]
By (i) the first factors tend to $0$ with $j$. Since $v_p(\xi\mathsf t)\ge F$, the second factors have absolute value at most $1$ and tend to $0$ with $k$. So the double family tends to $0$, and summing
over $k$ first gives the claim.

(iii) By Lemma~\ref{l:deep}, $g\in1+N\Zp$ fixes $x$ and $d$, and $\mathsf t_g(d)=\log_p(g)/N$. So $\xi\mathsf t_g(d)=\varsigma\log_pg$, and (ii) applies.
\end{proof}

\begin{lem}\label{l:normbound}
Let $m\ge1$, let $d$ be a unit and let $\beta^e$ be a monomial.
\begin{enumerate}[label=(\roman*)]
\item If $p$ is odd and all exponents of $\beta^e$ are at most $p-1$, except at most one equal to $p$, then $\|\xi^m\beta^e\ast\beta_d^m/m!\|\le p^{1-m(F-1)}\le1$.
\item If $p=2$ and at most one exponent of $\beta^e$ exceeds $1$, and it is at most $3$, then $\|\xi^m\beta^e\ast\beta_d^m/m!\|\le2^{1-m(F-2)}\le1$.
\end{enumerate}
\end{lem}
\begin{proof}
By Lemma~\ref{l:classring}(ii) the norm is at most $p^{-\nu_m}$, where
\[ \nu_m=mF-v_p(m!)-v_p\bigl((e_d+m)!\bigr)-\sum_{c\ne d}v_p(e_c!). \]
We use $v_p(j!)\le(j-1)/(p-1)$ for $j\ge1$. (i) The last sum is at most $1$, and it is $1$ only if $e_d\le p-1$. So the last two terms of $\nu_m$ together are at most
$2+(m-1)/(p-1)$, and $\nu_m\ge mF-2(m-1)/(p-1)-2\ge m(F-1)-1$. (ii) If $e_d\le1$, the last two terms are at most $m+1$. Otherwise the last sum is $0$ and $v_2((e_d+m)!)\le m+2$. So
$\nu_m\ge mF-(m-1)-(m+2)=m(F-2)-1$.
\end{proof}

\subsection{Odd primes}\label{ss:weightsodd}
In this subsection, $p$ is odd and $\tau=-\log_p(1+p)/p$ is the unit of Lemma~\ref{l:nbtrace}.

\begin{lem}[Twisted trace]\label{l:twisted}
Let $y$ be a restricted integral shift-invariant balanced state of level $N=p^F$, $F\ge2$, with $\Psi_gy\equiv y\pmod p$ for $g\in\Gamma_1$. Let $\kappa(g)=\exp(\varsigma\log_pg)$ for
$g\in\Gamma_1$, let $\varpi=\beta_1-\Psi_{g_0}\beta_1$ at level $N$, let $H=(y\ast\varpi)\ast\mathsf E_1$, and let $n=p^{F-1}$. Then
\[ v_0=\sum_{i<n}\kappa(g_0)^{-i}\,\Psi_{g_0}^{\,i}H \]
lies in $\Sball$, satisfies $\Psi_gv_0=\kappa(g)v_0$ for $g\in\Gamma_1$, and $f(v_0)\equiv\tau f(y)\pmod p$.
\end{lem}
\begin{proof}
\emph{Weight.} The state $y\ast\varpi$ is shift-invariant, since $\partial$ is a derivation and $\partial\varpi=0$. By Lemma~\ref{l:planewave}(iii), $\Psi_{g_0}^{\,n}H=\kappa(g_0)^nH$, since
$g_0^n\in \Gamma_F$. Hence $\Psi_{g_0}v_0=\kappa(g_0)v_0$. Since $g_0$ generates $\Gamma_1$ topologically, the action is strongly continuous and $\kappa$ is continuous, $\Psi_gv_0=\kappa(g)v_0$ for
$g\in\Gamma_1$.

\emph{Character.} Write $\Psi_{g_0}^{\,i}y=y+p\,y_i$, with $y_i$ restricted and integral. By Proposition~\ref{p:katzadams}(ii) and Lemma~\ref{l:planewave}(i),
\[ f(\Psi_{g_0}^{\,i}H)=[g_0^i]\bigl(f(y)\,f(\varpi)\,f(\mathsf E_1)\bigr)\equiv f(y)\,[g_0^i]f(\varpi)\pmod p, \]
since $f(\Psi_{g_0}^{\,i}y)\equiv f(y)$ and $f(\mathsf E_1)\equiv1$. As $\kappa(g_0)\equiv1$, $f(v_0)\equiv f(y)\,f\bigl(\sum_{i<n}\Psi_{g_0}^{\,i}\varpi\bigr)=\tau f(y)$, the sum being
$\beta_1-\Psi_{g_0}^{\,n}\beta_1=-\log_p(g_0^n)/N=\tau$ by Lemma~\ref{l:deep}.

\emph{Norm.} Put $\varpi_i=\Psi_{g_0}^{\,i}\varpi$, an integral linear state, and $d_i=g_0^{-i}$. By Lemma~\ref{l:planewave}(ii), $\Psi_{g_0}^{\,i}H=u_i\,(\Psi_{g_0}^{\,i}y\ast\varpi_i)\ast\mathsf E_{d_i}$
with $u_i\in1+p\Zp$. With $k_i=\kappa(g_0)^{-i}u_i\in1+p\Zp$,
\[ v_0=\underbrace{y\ast\sum_ik_i\varpi_i}_{\Sigma_1}+\underbrace{\sum_ik_i\bigl((y\ast\varpi_i)\ast\mathsf E_{d_i}-y\ast\varpi_i\bigr)}_{\Sigma_2}
+\underbrace{p\sum_ik_i\,(y_i\ast\varpi_i)\ast\mathsf E_{d_i}}_{\Sigma_3}. \]
Since $\sum_i\varpi_i=\tau$ and $k_i\equiv1$, $\sum_ik_i\varpi_i=\tau+p\varpi'$ with $\varpi'$ linear and integral. A monomial of $y\ast\varpi'$, $y\ast\varpi_i$ or $y_i\ast\varpi_i$ has all exponents at
most $p-1$ except at most one equal to $p$, so by Lemma~\ref{l:classring}(ii) its norm is at most $p$. Hence $\|\Sigma_1\|\le1$, and the terms of $\Sigma_3$ with $m=0$ have norm at most $1$.
The other terms of $\Sigma_2$ and $\Sigma_3$ are $\Zp$-multiples of $\xi^m\beta^e\ast\beta_{d_i}^m/m!$ with $m\ge1$ and $\beta^e$ such a monomial, so Lemma~\ref{l:normbound}(i) bounds them by $1$.
So $\|v_0\|\le1$.
\end{proof}

\begin{lem}[Average over $\mu_{p-1}$]\label{l:teich}
Let $\kappa$ be a continuous character of $\Zp^\times$, $G\in\Mp^\circ(\kappa)$, and $v\in\Sball$ with $\Psi_gv=\kappa(g)v$ for $g\in\Gamma_1$ and $f(v)\equiv\tau G\pmod p$. Then
\[ v_1=\frac1{p-1}\sum_{\zeta\in\mu_{p-1}}\kappa(\zeta)^{-1}\Psi_\zeta(\tau^{-1}v) \]
lies in $\Sball\cap\Shat_\kappa$, and $f(v_1)\equiv G\pmod p$.
\end{lem}
\begin{proof}
Since $\Zp^\times=\mu_{p-1}\times \Gamma_1$ and the $\Psi$ commute, $v_1\in\Shat_\kappa$. Since $\Psi_\zeta$ is an isometry and $\kappa(\zeta)$, $\tau$ and $p-1$ are units, $\|v_1\|\le1$. Finally
$f(\Psi_\zeta\tau^{-1}v)=[\zeta]\tau^{-1}f(v)\equiv[\zeta]G=\kappa(\zeta)G$.
\end{proof}

\begin{thm}\label{t:weightsodd}
Let $p$ be odd and $\kappa$ a continuous character of $\Zp^\times$. Then $f$ is surjective in weight $\kappa$ with constant $1$, that is, $f(\Sball\cap\Shat_\kappa)=\Mp^\circ(\kappa)$.
\end{thm}
\begin{proof}
Since $\Gamma_1$ is pro-$p$, $\kappa(\Gamma_1)\subseteq1+p\Zp$. Put $\varsigma=\log_p\kappa(g_0)/\log_p(g_0)\in\Zp$. Since $\log_p$ is an isomorphism from $\Gamma_1$ onto $p\Zp$,
$\kappa(g)=\exp(\varsigma\log_pg)$ for $g\in\Gamma_1$. Let $G\in\Mp^\circ(\kappa)$. Then $[g]G=\kappa(g)G\equiv G\pmod p$ for $g\in\Gamma_1$.

Theorem~\ref{t:modpinv} gives a restricted integral balanced state $x$ of some level $p^m$ with $f(x)\equiv G$ and $\Psi_gx\equiv x\pmod p$ for $g\in\Gamma_1$. Let $y=\rho^k(x)-pu$ be the
shift-invariant state of Corollary~\ref{c:harmonic}, of level $p^F$ with $F=m+k\ge2$. It is restricted and integral, $f(y)\equiv G$ by Lemma~\ref{l:classring}(iii), and
$\Psi_gy\equiv y\pmod p$ for $g\in\Gamma_1$, since $\rho$ commutes with $\Psi_g$ and $\Psi_g$ preserves restricted integral states. Lemma~\ref{l:twisted} gives $v_0$, and Lemma~\ref{l:teich}, applied to $v=v_0$,
gives $v_1\in\Sball\cap\Shat_\kappa$ with $f(v_1)\equiv G\pmod p$. Now $f(v_1)-G\in\Mp(\kappa)\cap p\Mp^\circ=p\Mp^\circ(\kappa)$. So $\Mp^\circ(\kappa)\subseteq f(\Sball\cap\Shat_\kappa)+p\Mp^\circ(\kappa)$, and
Lemma~\ref{l:lift}, with $\mathcal X=\Sball\cap\Shat_\kappa$, which is closed, and $Y=\Mp^\circ(\kappa)$, finishes the proof.
\end{proof}

\begin{rmk}[Plane waves]\label{r:planewave}
By Lemma~\ref{l:deep}, the deep group $\Gamma_F$ acts on $\mathfrak B_N$ by the shifts $\exp(t\,\partial)$, and the twisted trace projects onto the $\kappa$-eigenspace, as a Fourier
coefficient does. Shifts act unipotently on polynomials in the $\beta_c$, so the weights of balanced polynomial states are characters trivial on some $\Gamma_F$, which for $\Qp$-valued
$\kappa$ are the powers of the Teichm\"uller character.
\end{rmk}

\subsection{The prime $2$}\label{ss:weights2}
Let $p=2$. Since $[-1]$ is trivial on $M_2$, $M_2(\kappa)=0$ unless $\kappa(-1)=1$, and by Proposition~\ref{p:katzadams}(iii), $\Psi_{-1}$ fixes every balanced state. Write
$\lambda=a_1+a_2\bmod2$ as in Definition~\ref{d:R2}.

\begin{lem}[Twisted trace at $p=2$]\label{l:trace2}
Let $p=2$, let $\kappa$ be continuous with $\kappa(-1)=1$, and let $G\in M_2^\circ(\kappa)$. There is $v_0\in\Shat_\kappa$ with $\|v_0\|\le2$ and $f(v_0)\equiv G\pmod2$. If $\kappa=1$,
then $v_0$ can be taken in $\ZZ_2[\beta_c]$, with at most one exponent larger than $1$ in each monomial, and that exponent at most $3$.
\end{lem}
\begin{proof}
\emph{Lift.} By Propositions~\ref{p:cellalg2} and~\ref{p:cokernel2} and~\eqref{e:bc}, $G\equiv f(x_0)\pmod2$ for some $x_0\in\ZZ_2[\beta_c]$ of level $2^r$, $r\ge2$, whose
monomials are square-free or pure squares $\beta_c^2$. Corollary~\ref{c:harmonic} gives a shift-invariant $x=\rho^k(x_0)-2u$ whose monomials are square-free or pure squares, with
$f(x)\equiv G$. Its level is $2^F$ with $F=r+k\ge4$, since $r\ge2$ and $k\ge2$.

\emph{Plane wave.} The group $\Gamma_3$ consists of the squares of $\Gamma_2$, so $\kappa(\Gamma_3)$ consists of squares of $\ZZ_2^\times$ (the image of the compact group $\ZZ_2^\times$ under $\kappa$ is compact, hence lies in $\ZZ_2^\times$) and lies in $\Gamma_3$. Hence $\kappa=\exp(\varsigma\log_2)$ on
$\Gamma_3$, with $\varsigma=\log_2\kappa(9)/\log_2(9)\in\ZZ_2$. Let $\varpi=\beta_1-\Psi_5\beta_1$ at level $2^F$, and $H=(x\ast\varpi)\ast\mathsf E_1$ as in \S\ref{ss:planewaves}. A
monomial of $x\ast\varpi$ is $\beta_c^2\beta_d$, $\beta_c^3$, a square-free monomial times a variable, or a monomial of $x$. So at most one exponent exceeds $1$, it is at most $3$, and the monomial has norm at
most $2$, since $v_2(3!)=1$. By Lemma~\ref{l:normbound}(ii) the terms of $H$ with $m\ge1$ have norm at most $1$, so $\|H\|\le2$. By Lemma~\ref{l:planewave}(iii), $H$ is a $\kappa$-eigenvector of
$\Gamma_F$; it applies since $\partial$ is a derivation and $\partial\varpi=0$, so $x\ast\varpi$ is shift-invariant.

\emph{Trace.} Put $v_0=\sum_{i<2^{F-2}}\kappa(5)^{-i}\Psi_5^{\,i}H$. As in Lemma~\ref{l:twisted}, it has weight $\kappa$ on $\Gamma_2$. The operator $\Psi_{-1}$ fixes every balanced
state, hence every partial sum of the series $H$, hence $H$ by continuity. It commutes with $\Psi_5$, so it fixes $v_0$. As $\kappa(-1)=1$ and $\ZZ_2^\times=\{\pm1\}\times\Gamma_2$,
$v_0\in\Shat_\kappa$. Each $\Psi_5^{\,i}$ is an isometry and $\kappa(5)$ is a unit, so $\|v_0\|\le2$.

\emph{Character.} By Proposition~\ref{p:katzadams}(ii) and Lemma~\ref{l:planewave}(i),
\[ f(\Psi_5^{\,i}H)=[5^i]\bigl(f(x)\,f(\varpi)\,f(\mathsf E_1)\bigr). \]
Modulo $2$, $f(\mathsf E_1)\equiv1$, $f(x)\equiv G$, $[5^i]G=\kappa(5)^iG\equiv G$ and $\kappa(5)\equiv1$. So $f(v_0)\equiv G\,f\bigl(\sum_i\Psi_5^{\,i}\varpi\bigr)$, and by Lemma~\ref{l:deep}
the sum is $\beta_1-\Psi_5^{\,2^{F-2}}\beta_1=-\log_2(5^{2^{F-2}})/2^F=-\log_2(5)/4$, a unit, hence $\equiv1\pmod2$. So $f(v_0)\equiv G\pmod 2$.

\emph{Weight zero.} If $\kappa=1$, then $\varsigma=0$, so $\mathsf E_1=1$ and $H=x\ast\varpi$ lies in $\ZZ_2[\beta_c]$, with monomials of the stated shape. The $\Psi_5^{\,i}$ preserve
$\ZZ_2[\beta_c]$ and do not raise exponents (Lemma~\ref{l:affine}), so $v_0$ has the same property.
\end{proof}

\begin{thm}\label{t:weights2}
Let $p=2$ and $\kappa$ continuous with $\kappa(-1)=1$. Then $f$ is surjective in weight $\kappa$ with constant $2$. In weight zero the constant $2$ is optimal.
\end{thm}
\begin{proof}
By Lemma~\ref{l:trace2}, $M_2^\circ(\kappa)\subseteq f(\mathcal X)+2M_2^\circ(\kappa)$ with $\mathcal X=\{v\in\Shat_\kappa:\|v\|\le2\}$, since $f(v_0)-G\in M_2(\kappa)\cap2M_2^\circ$. Lemma~\ref{l:lift},
with this $\mathcal X$ and $Y=M_2^\circ(\kappa)$, gives the first statement. For optimality, the form $1/j=\Delta/E_4^3=q-744q^2+\cdots$ lies in $M_2^\circ(0)$ and has $\lambda(1/j)=1$, while
by Theorem~\ref{t:p2} no state of $\Sball$ has a character with $\lambda$ odd. Since norms lie in $2^{\ZZ}$, no constant smaller than $2$ works.
\end{proof}

For the Fock order, Theorem~\ref{t:p2} shows that the parity $\lambda$ prevents surjectivity, with or without weights. The image of the symmetric-function order contains forms with $\lambda$ odd
(Theorem~\ref{t:sym}). In weight zero, $\Psi_{-1}$-invariance forces $\lambda=0$ on the unit ball of $\Ssym$ (Theorem~\ref{t:minus1}), whereas under invariance by $\Gamma_2$ alone the constant for $\Ssym$ in weight zero is $1$
(Proposition~\ref{p:schur2}(i)). To prove this we replace squares and cubes of class variables by states of $\Ssym$. Let $\mathsf e$ be extension by zero, and let $u$ be a finite
$\ZZ_2$-combination of the $w_m$. Then $\frac12\bigl(h(u)^2-h(\psi^2u)\bigr)\vac\in\Ssym$ by Lemma~\ref{l:divsq}. By Lucas' theorem $w_{2m}\equiv\mathsf ew_m\pmod2$, so $\psi^2u\equiv\mathsf eu\pmod2$, and
$\frac12\bigl(h(\psi^2u)-h(\mathsf eu)\bigr)\vac\in\Sball$ by Lemma~\ref{l:hw}. Hence $\frac12\bigl(h(u)^2-h(\mathsf eu)\bigr)\vac$ lies in $\Ssym+\Sball$, which maps into
$\widehat{\Ssym}{}^\circ$ (Definition~\ref{d:ordercompletion} and the remark after it). Finite combinations are dense in $\Cont$ (Corollary~\ref{c:mahler}), the state $\frac12\bigl(h(u)^2-h(\mathsf eu)\bigr)\vac$ depends continuously on $u$ (Lemma~\ref{l:hw}(ii)), and $\widehat{\Ssym}{}^\circ$ is closed, so
the same holds for every $u\in\Cont$. Orient each pair by its representative $c\equiv1\pmod4$, which $\Gamma_2$ preserves, and put
\[ \mathsf z_c=\tfrac12\,h(\chi_c)^2\,h(\mathsf e\chi_{-c})\vac,\qquad \mathsf q_2(c)=\beta_c^2-\mathsf z_c,\qquad \mathsf q_3(c)=\beta_c^3-\beta_c\cdot\mathsf z_c, \]
with the product of $S$ in $\beta_c\cdot\mathsf z_c$. In this product $\beta_c\cdot\beta_c^2=3\beta_c^3$.

\begin{lem}\label{l:schursq}
\begin{enumerate}[label=(\roman*)]
\item The images of $\mathsf q_2(c)$ and $\mathsf q_3(c)$ in $\widehat{\Ssym}$ lie in $\widehat{\Ssym}{}^\circ$, and $f(\mathsf q_m(c))=\mathsf b_c^m$.
\item Let $\mathcal Q$ be the linear map on the balanced states whose monomials have at most one exponent larger than $1$, and that exponent at most $3$, that replaces each $\beta_c^m$,
$m=2,3$, by $\mathsf q_m(c)$, products being taken in $\Shat$. Then $\mathcal Q\circ\Psi_g=\Psi_g\circ\mathcal Q$ for $g\in\Gamma_2$, and $f\circ\mathcal Q=f$.
\end{enumerate}
\end{lem}
\begin{proof}
On monomials with disjoint pairs the product of $\Shat$ agrees with $\ast$, so $\mathcal Q$ fixes square-free monomials.

(i) $\mathsf q_2(c)=h(\chi_c)^2\cdot\frac12\bigl(h(\chi_{-c})^2-h(\mathsf e\chi_{-c})\bigr)\vac$ is the product of an element of $\Sball$ and an element that maps into
$\widehat{\Ssym}{}^\circ$ (the paragraph before the lemma). The first factor maps into $\widehat{\Ssym}{}^\circ$ as well (the remark after Definition~\ref{d:ordercompletion}).
The norm of $\widehat{\Ssym}$ is submultiplicative, because $\Ssym$ is closed under the product of $S$, so $\mathsf q_2(c)$ maps into $\widehat{\Ssym}{}^\circ$. Next
$\mathsf q_3(c)=\beta_c\cdot(\mathsf q_2(c)-2\mathsf z_c)/3$, where $\beta_c$ and $2\mathsf z_c$ lie in $\Sball$ and $3$ is a unit, so $\mathsf q_3(c)$ maps into $\widehat{\Ssym}{}^\circ$ as well. By Proposition~\ref{p:wick}, $\mathsf z_c$ and $\beta_c\cdot\mathsf z_c$ have character $0$, since
$B(\chi_d,\mathsf e\chi_{d'})=0$ for units $d,d'$, and no complete pairing of the remaining factors exists.

(ii) In \eqref{e:katzadams} the only nonzero constants among these factors are $c_g(\chi_c,\chi_{-c})=\mathsf t_g(c)$, and $\mathsf D_g$ commutes with $\mathsf e$. So $\Psi_g\mathsf z_c=\mathsf z_{c'}$ and
$\Psi_g(\beta_c\cdot\mathsf z_c)=\beta_{c'}\cdot\mathsf z_{c'}+3\mathsf t\,\mathsf z_{c'}$, with $c'=g^{-1}c$ and $\mathsf t=\mathsf t_g(c)$. Hence $\Psi_g\mathsf q_2(c)=\mathcal Q\bigl((\beta_{c'}+\mathsf t)^2\bigr)$ and
$\Psi_g\mathsf q_3(c)=\mathcal Q\bigl((\beta_{c'}+\mathsf t)^3\bigr)$. Factors in different pairs have no contractions, so this extends multiplicatively.
\end{proof}

\begin{prop}\label{p:schur2}
Let $p=2$ and $G\in M_2^\circ(0)$.
\begin{enumerate}[label=(\roman*)]
\item $G=f(v)$ for some $v\in\Shat$ with $\|v\|\le2$ that is fixed by $\Gamma_2$ and whose image in $\widehat{\Ssym}$ lies in $\widehat{\Ssym}{}^\circ$.
\item $G=f(v')$ for some $v'\in\Shat$ fixed by $\ZZ_2^\times$ whose norm in $\widehat{\Ssym}$ is at most $2$.
\end{enumerate}
\end{prop}
\begin{proof}
(i) Let $v_0\in\ZZ_2[\beta_c]$ be the state of Lemma~\ref{l:trace2} for $\kappa=1$, so $f(v_0)\equiv G\pmod2$ and each monomial of $v_0$ has at most one exponent larger than
$1$, and that exponent at most $3$. Let $\mathcal X$ be the set of $x\in\Shat$ such that $\|x\|\le2$, $\Psi_gx=x$ for all $g\in\Gamma_2$, and the image of $x$ in $\widehat{\Ssym}$ lies in $\widehat{\Ssym}{}^\circ$. It is a
$\ZZ_2$-submodule of $\Shat$, and it is closed, since the $\Psi_g$ and the map $\Shat\to\widehat{\Ssym}$ are continuous. So it is complete. By Lemma~\ref{l:schursq}, $\mathcal Q(v_0)$
maps into $\widehat{\Ssym}{}^\circ$, is fixed by $\Gamma_2$, and has the character of $v_0$. It has norm at most $2$ in $\Shat$, since $\beta_c^2$, $\beta_c^3$, $\mathsf z_c$ and
$\beta_c\cdot\mathsf z_c$ all have norm at most $2$. So $\mathcal Q(v_0)\in\mathcal X$. Since $f(\mathcal Q(v_0))-G\in M_2(0)\cap2M_2^\circ$, Lemma~\ref{l:lift} with this $\mathcal X$ and
$Y=M_2^\circ(0)$ gives $v$.

(ii) Take the state given by Theorem~\ref{t:weights2} in weight zero. Its norm in $\widehat{\Ssym}$ is at most its Fock norm.
\end{proof}

\begin{lem}\label{l:lambdaseries}
Let $r\ge0$, and on $\ZZ_2[[w_1,\dots,w_r]]$ let $\bar{\phantom w}$ be the substitution $w_i\mapsto\bar w_i$, where $1+\bar w_i=(1+w_i)^{-1}$. Put
\[ \mathsf p_1=\sum_iw_i,\qquad \mathsf p_2=\sum_iw_i^2,\qquad \mathsf m=\sum_{i<j}w_iw_j,\qquad \mathsf r=\sum_i\bigl((1+w_i)^2-1\bigr)=2\mathsf p_1+\mathsf p_2, \]
and, for $\mathsf d\in\ZZ_2$,
\[ \mathsf s_{\mathsf d}=-2\mathsf d\,\mathsf p_1\bar{\mathsf p}_1-\tfrac12\mathsf d\,\mathsf r\bar{\mathsf r}+\tfrac12\mathsf d^2\mathsf p_1^2\bar{\mathsf p}_1^2. \]
If $\mathsf d\equiv1\pmod4$, then $\mathsf s_{\mathsf d}\in\ZZ_2[[w_1,\dots,w_r]]$ and $\mathsf s_{\mathsf d}\equiv\mathsf k+\bar{\mathsf k}\pmod2$, where
$\mathsf k=\mathsf d\,(\mathsf m-\mathsf p_1)\,\bar{\mathsf p}_2$.
\end{lem}
\begin{proof}
The series $\bar w_i=-w_i+w_i^2-\cdots$ are integral. Expanding $\mathsf r\bar{\mathsf r}$ gives
\[ \mathsf s_1=-4\mathsf p_1\bar{\mathsf p}_1-(\mathsf p_1\bar{\mathsf p}_2+\bar{\mathsf p}_1\mathsf p_2)+\tfrac12\bigl(\mathsf p_1^2\bar{\mathsf p}_1^2-\mathsf p_2\bar{\mathsf p}_2\bigr). \]
With $\mathsf p_1^2=\mathsf p_2+2\mathsf m$, $\frac12(\mathsf p_1^2\bar{\mathsf p}_1^2-\mathsf p_2\bar{\mathsf p}_2)=\mathsf m\bar{\mathsf p}_2+\bar{\mathsf m}\mathsf p_2+2\mathsf m\bar{\mathsf m}$. So
$\mathsf s_1$ is integral and $\mathsf s_1\equiv\mathsf k_1+\bar{\mathsf k}_1\pmod2$ with $\mathsf k_1=(\mathsf m-\mathsf p_1)\bar{\mathsf p}_2$. In general
$\mathsf s_{\mathsf d}=\mathsf d\,\mathsf s_1+\frac{\mathsf d(\mathsf d-1)}2\mathsf p_1^2\bar{\mathsf p}_1^2$, and $\frac{\mathsf d(\mathsf d-1)}2$ is even, so
$\mathsf s_{\mathsf d}\equiv\mathsf d(\mathsf k_1+\bar{\mathsf k}_1)=\mathsf k+\bar{\mathsf k}$.
\end{proof}

\begin{thm}\label{t:minus1}
Let $p=2$ and let $U$ be $\Ssym$ or $S^-$. Then $\Psi_{-1}$ preserves $U$ and extends to an isometric involution of $\widehat U$. There is a continuous $\ZZ_2$-linear functional
$\mathsf k$ on $\widehat U$, with values in $\QQ_2(\zeta_3)$, that maps $\widehat U^\circ$ into $\Ztw=\ZZ_2[\zeta_3]$ and satisfies
\[ \lambda(f(v))\equiv\mathsf k(v)+\mathsf k(\Psi_{-1}v)\pmod2\qquad\text{for }v\in\widehat U^\circ. \]
Hence every $v\in\widehat U^\circ$ with $\Psi_{-1}v=v$ has $\lambda(f(v))=0$. This applies to the images of the states of $\Shat$ fixed by $\Psi_{-1}$ whose images lie in $\widehat U^\circ$,
among them the images of all states of $\Sball$ of a weight $\kappa$ with $\kappa(-1)=1$. In weight zero the optimal constant for $U$ is $2$.
\end{thm}
\begin{proof}
Let $a$ be as in Definition~\ref{d:twisted}, with $U=S^{(a)}$, and $\mathsf d=a^2\in\ZZ_2^\times$. Then $\mathsf d\equiv1\pmod4$. Indeed, if $\sigma(a)=a$ then $a\in\ZZ_2^\times$, and if
$\sigma(a)=-a$ then $a$ is a unit multiple of $1+2\zeta_3$ by Theorem~\ref{t:twisted}(iii) and its proof, so $\mathsf d\in-3(\ZZ_2^\times)^2$. By Theorem~\ref{t:twisted}(i) and
Definition~\ref{d:iota}, $U\otimes\Ztw=\Ztw[\cE_a]$ has the basis $\iota_a(s_\nu)$, and by the Cauchy identity \eqref{e:cauchy} a $\Ztw$-linear functional on it is the same as a family
of symmetric series $\mathsf k_r\in\Ztw[[w_1,\dots,w_r]]$, its values on $\prod_{i\le r}\cE_a(w_i)$, that is compatible, in the sense that $w_r=0$ in $\mathsf k_r$ gives
$\mathsf k_{r-1}$. The functional takes integral values on the basis $\iota_a(s_\nu)$ if all $\mathsf k_r$ are integral, since the Schur polynomials form a $\ZZ$-basis of the symmetric polynomials.

By Proposition~\ref{p:psiorders}(i) with $b=-1$, where $\mathsf A_{-1}=\mathsf X_{-1}=1$, $\Psi_{-1}\prod_i\cE_a(w_i)=\prod_i\cE_a(\bar w_i)$ with $\bar w=w^{\langle-1\rangle}$, that is,
$1+\bar w=(1+w)^{-1}$. So $\Psi_{-1}$ acts on the series $\mathsf k_r$ by the substitution $\bar{\phantom w}$ of Lemma~\ref{l:lambdaseries}. By Proposition~\ref{p:psiorders}(ii),
$\Psi_{-1}$ preserves $U$ and is an isometry for the norm with unit ball $U$. As $\Psi_{-1}^2=1$, it extends to an isometric involution of $\widehat U$.

By the proof of Proposition~\ref{p:genus}(i), $\log f\bigl(\prod_i\cE_a(w_i)\bigr)=\mathsf d\sum_\ell\mathsf g(\ell)\,n_\ell$ with $\mathsf g(\ell)=\ell\,\mathsf U(\ell)\,\mathsf U(-\ell)$ and
$\mathsf U(x)=\sum_i\varphi_{w_i}(x)$. Since $n_\ell\equiv q^\ell+q^{2\ell}\pmod{q^3}$, $\lambda(\exp(\mathsf d\sum_\ell\mathsf g(\ell)n_\ell))=\mathsf d(2\mathsf g(1)+\mathsf g(2))+\mathsf d^2\mathsf g(1)^2/2$.
With the notation of Lemma~\ref{l:lambdaseries}, $\mathsf g(1)=-\mathsf p_1\bar{\mathsf p}_1$ and $\mathsf g(2)=-\frac12\mathsf r\bar{\mathsf r}$, so this is $\mathsf s_{\mathsf d}$. By the lemma,
$\mathsf s_{\mathsf d}\equiv\mathsf k+\bar{\mathsf k}\pmod2$, and $\mathsf k$ is symmetric, compatible and integral. So it defines a functional on $U\otimes\Ztw$, bounded on the unit ball for the
sup-norm of the basis $\iota_a(s_\nu)$. Restrict it to $U$. It maps $U$ into $\Ztw$, so it extends uniquely to a continuous $\ZZ_2$-linear functional on $\widehat U$ with values
in $\QQ_2(\zeta_3)$ that maps $\widehat U^\circ$ into $\Ztw$. By Lemma~\ref{l:orderimage}(i), $f$ extends continuously to the completion of $U$ and maps its unit ball into $M_2^\circ$, so
$\lambda\circ f$ is locally constant there, and the identity extends to the completed unit ball. If $\Psi_{-1}v=v$, then $\lambda(f(v))\equiv2\,\mathsf k(v)\equiv0$ modulo $2\Ztw$,
and $\lambda(f(v))\in\mathbf F_2$.

For the optimal constant, states of $\Shat$ of weight zero are fixed by $\Psi_{-1}$, and so are their images in $\widehat U$, since the two operators $\Psi_{-1}$ on $\Shat$ and on
$\widehat U$ both extend $\Psi_{-1}$ on $S$ continuously. So none of these images in $\widehat U^\circ$ has character $1/j$, for which $\lambda=1$. Since norms lie in $2^{\ZZ}$, the constant is
at least $2$. It is at most $2$ by Theorem~\ref{t:weights2}, since $U$ contains the Fock order.
\end{proof}

\begin{cor}\label{c:optimal2}
Let $p=2$, let $s\in2\ZZ_2$, and let $\kappa_s(a)=(a^2)^{s/2}$, the weight $s$ in Serre's sense. For the Fock order, for $\Ssym$ and for $S^-$, $f$ is surjective in weight $\kappa_s$ with
constant $2$, and with no smaller constant.
\end{cor}
\begin{proof}
For the Fock order the constant $2$ is Theorem~\ref{t:weights2}. The other two orders contain the Fock order, so their norms are at most the Fock norm and the same states work. It
remains to find $F\in M_2^\circ(\kappa_s)$ with $\lambda(F)=1$. Then by Theorem~\ref{t:p2}, and by Theorem~\ref{t:minus1} since states of weight $\kappa_s$ are fixed by $\Psi_{-1}$, no state of
weight $\kappa_s$ in the unit ball has character $F$, and the claim follows by scaling, since norms lie in $2^{\ZZ}$. Since $E_4\equiv1\pmod{16}$, $E_4$ is a unit of $M_2^\circ$, so $H=E_6/E_4$ is a $2$-adic modular form of weight $2$. Since moreover $E_6\equiv1\pmod8$,
$H\in1+8\ZZ_2[[q]]$. For $t\in\ZZ_2$ the series $H^t=\sum_n\binom tn(H-1)^n$ converges, since $\binom tn\in\ZZ_2$ and $(H-1)^n\in8^n\ZZ_2[[q]]$, and approximating $t$ by positive integers gives $[a]H^t=(a^2)^tH^t$. So $F=H^{s/2}/j$ lies in
$M_2^\circ(\kappa_s)$, and $F\equiv1/j\pmod8$. Since $1/j=q-744q^2+\cdots$, $\lambda(F)=1$.
\end{proof}

The proof of Theorem~\ref{t:minus1} treats both orders at once. Beyond the description $U\otimes\Ztw=\Ztw[\cE_a]$, it uses only $\mathsf d=a^2\equiv1\pmod4$. By
Proposition~\ref{p:psiorders}, $\Ssym$ and $S^-$ are stable under every $\Psi_b$ with $b\in\ZZ_2^\times$, so Theorem~\ref{t:minus1} answers the following question affirmatively for $U=\Ssym$
and $U=S^-$. The question assumes stability only under $\Gamma_2$, since $\ZZ_2^\times=\{\pm1\}\times\Gamma_2$ and every self-dual order is stable under $\Psi_{-1}$
(Remark~\ref{r:psiminusone}).

\begin{question}\label{q:psistable}
Let $p=2$, and let $U$ be a self-dual order of $S$ stable under $\Psi_a$ for every $a\in\Gamma_2$. Is $\lambda(f(v))=0$ for every $\Psi_{-1}$-invariant $v\in\widehat U^\circ$?
\end{question}

\appendix
\section{Physical interpretation}\label{s:physics}

This appendix explains, in the language of physics, where the objects of the paper come from (wave functions on $\Zp$, the measures $\Lam$ and $\mu_B$, Lambert series, the factor $e!$,
the eta invariants) by reading the Heisenberg algebra as the free boson on a cylinder and the character as a thermal trace. The proofs do not use it.

\subsection{Momentum and position}\label{ss:posmom}
A quantum field theory is \emph{free} when its energy operator is quadratic in the fields. Its state space is then a tensor product of harmonic oscillators, one for each
momentum (each \emph{mode}), and correlation functions can be computed mode by mode. For the Heisenberg algebra the oscillator of momentum $\ell$ is the polynomial ring $\Qp[h(-\ell)]$, on
which $L(0)$ acts by $\ell$ times the degree, and $S=\bigotimes_{\ell\ge1}\Qp[h(-\ell)]$. Translations
act diagonally on the characters of the space on which the field is defined, so a free field is best described in momentum space, the Fourier dual of that space.

By Remark~\ref{r:fourier}, the characters of $\Zp$ are the functions $x\mapsto u^x$ with $u$ a point of $\Gmh$. We therefore call $\Zp$ \emph{momentum space}, $\Gmh$
\emph{position space}, the Amice transform the Fourier transform between them, and $\theta_u$, which generates the translations $u\mapsto gu$ and acts on $u^x$ by the eigenvalue $x$,
the \emph{momentum operator}. Position space is multiplicative because $u^x$ is defined for every $u\in\Gmh$, while the additive characters $x\mapsto e^{yx}$ converge only for
$|y|<p^{-1/(p-1)}$. Writing $u=e^y$ makes $u$ the coordinate of a cylinder.

\subsection{The cylinder and fields}\label{ss:fields}
In radial quantization \cite[Ch.~2]{Polchinski} the vertex operator $Y(v,z)$ places the state $v$ at the point $z$ of the cylinder $\mathbf C^\times$. The circles $|z|=\mathrm{const}$ are
space, and $\log|z|$ is \emph{Euclidean time}, the time $\tau$ in which evolution is $e^{-\tau H}$ in place of the unitary $e^{-itH}$. The energy $L(0)$ generates the dilations of $z$,
the time translations. A trace is taken over the states on one circle, so the character is computed from the \emph{cylinder field} $Y(z^{L(0)}v,z)$, and by \eqref{e:zeromode} the zero
mode $o(v)$ is its average over a circle. In the coordinate $u=z_1/z_2$ of relative position, the operator product of cylinder fields is described by
$Y_G(v,u)=Y(u^{L(0)}v,u-1)$ \cite[Proposition~5.8]{Li11}, and Zhu's operators $Y[v,y]=Y_G(v,e^y)$ \cite[Theorem~4.2.1]{Zhu} are the same structure in the additive coordinate $y=\log u$.

A \emph{particle} of momentum $k\ge1$ is a factor $h(-k)$ of a monomial in $S$. The mode $h(-k)$ \emph{creates} one, acting by multiplication, and $h(k)=k\,\partial/\partial h(-k)$
\emph{annihilates} one (Fock's representation \cite{Fock}). The cylinder field of the boson is $\psi(z)=z\,h(z)=\sum_{k\in\ZZ}h(-k)\,z^k$, so the mode of momentum $k$ is carried by
the \emph{plane wave} $z^k$, an eigenfunction of all translations $z\mapsto gz$ of the cylinder.

By Theorem~\ref{t:fields}, the wave function of a state lists the Fourier coefficients of its field. The state $|g\rangle=Y_G(h(-1)\vac,g)\vac$ of its proof is the boson placed at
the point $g$ of position space, and its wave function is the plane wave $g^x$, an eigenfunction of all translations $x\mapsto x+y$ of momentum space. The \emph{propagator}, the
vacuum two-point function $\langle\vac,\Phi(u_1)\Phi(u_2)\vac\rangle$ measuring the correlation of the field at two points, is $u_1u_2/(u_1-u_2)^2=P(u_1/u_2)$, with $P$ as in \eqref{e:P}.

\subsection{Momentum conservation}\label{ss:totalmom}
The field of a product of states is the normally ordered product of their fields, so by \eqref{e:zeromode} and Theorem~\ref{t:fields} the zero mode of $h(w_1)\cdots h(w_k)\vac$ is
its part of total momentum zero,
\[ o\bigl(h(w_1)\cdots h(w_k)\vac\bigr)=\sum_{\ell_1+\dots+\ell_k=0}w_1(\ell_1)\cdots w_k(\ell_k)\,{:}h(-\ell_1)\cdots h(-\ell_k){:}\,.\]
By Lemma~\ref{l:Lm1}, $L[-1]$ multiplies each wave function by $x$, the coordinate on $\Zp$, and is a derivation, so it is the total momentum, and $o(L[-1]v)=0$. Extension by zero $\mathsf e$ rescales all
momenta by $p$, and on characters it becomes $V_p$ (Proposition~\ref{p:lambert}(iii)).

\subsection{The trace is thermal}\label{ss:thermal}
A quantum system with energy operator $H$ in equilibrium at temperature $1/\beta$ is described by the \emph{thermal state}, the linear functional
$A\mapsto\Tr(A\,e^{-\beta H})/\Tr(e^{-\beta H})$ on operators $A$. With $q=e^{-\beta}$ and $H=L(0)$, the normalized character $f(v)$ is the thermal expectation of $o(v)$.

\emph{Occupation numbers.} In the thermal state the oscillator of momentum $\ell$ holds $n\ge0$ particles with probability $(1-q^\ell)q^{\ell n}$, the Bose--Einstein distribution
(any number of particles may share a mode). Its mean is $n_\ell=q^\ell/(1-q^\ell)$, so $\Lam$ is the mean number of particles as a measure on momentum space, and $\mu_B$
weights it by $\ell=[h(\ell),h(-\ell)]$. Written as $n_an_b\,(1+n_{a+b})=n_{a+b}\,(1+n_a)(1+n_b)$, Lemma~\ref{l:db} is \emph{detailed balance}, the equality of the rates at which
particles of momenta $a$ and $b$ merge into one of momentum $a+b$ and at which it splits. In the shifted occupations $\hat n(x)=\check n(x)+\frac12\sgn(x)$, with
$\hat n(\ell)=\frac12\coth(\beta\ell/2)$ for $\ell>0$, it reads
\[ \hat n(x)\hat n(y)+\hat n(y)\hat n(z)+\hat n(z)\hat n(x)=-\tfrac14\qquad(x+y+z=0),\]
the addition law of $\coth$, which is the group law of $\Gm$ in that coordinate and the degenerate case of the chord relation of an elliptic curve (\S\ref{s:mult}).

\emph{Wick's theorem as a Gaussian.} Because the energy is quadratic, every thermal correlation is a sum over pairings of two-point functions (Proposition~\ref{p:wick}). This is
the formula for the moments of a centered Gaussian, and Proposition~\ref{p:gaussian} states it as one identity. The operators $h(1_{c+N\Zp})$ and $h(1_{-c+N\Zp})$ behave as a
complex Gaussian pair $Z,\bar Z$, and the factor $e!$ in Proposition~\ref{p:R} is the moment $\mathbb E|Z|^{2e}=e!\,(\mathbb E|Z|^2)^e$.

\emph{The Tate curve.} The weight $q^{L(0)}=e^{-\beta L(0)}$ is evolution by the Euclidean time $\beta$, the dilation $z\mapsto qz$. By cyclicity of the trace a thermal correlation
is unchanged when one insertion moves from $z$ to $qz$, so it defines a function on the torus $\mathbf C^\times/q^\ZZ$, algebraically the Tate curve, whose formal group is $\Gmh$. On a quotient
the propagator is the sum of the propagators to all translates of the source point (the \emph{method of images}). Indeed, by Lemma~\ref{l:osc} and $[h(k),h(-k)]=k$ the thermal
expectations of $h(k)h(-k)$ and $h(-k)h(k)$ are $k(1+n_k)$ and $k\,n_k$, and those of all other products of two modes vanish. So by Proposition~\ref{p:images}(ii), with
$u=z_1/z_2$ and as formal series in $q$, $u^{-1}$ and $qu$,
\begin{equation}\label{e:thermal}
\frac{\Tr\,\psi(z_1)\psi(z_2)\,q^{L(0)}}{\Tr\,q^{L(0)}}=\sum_{k\ge1}k\bigl((1+n_k)u^{-k}+n_ku^k\bigr)=\sum_{n\in\ZZ}P(q^nu).
\end{equation}
The term $n=0$ is the vacuum propagator, and normal ordering removes it. So the two-point character $f(h(a)h(b)\vac)=B(a,b)$ is the remaining sum $\Amice_{\mu_B}(u)$ with the wave
functions inserted. Let $\wp=X+\frac1{12}$, with $X$ Tate's $X$-coordinate (Definition~\ref{d:zetatate}), the Weierstrass function of the Tate curve in the coordinate $u$ without
the factor $(2\pi i)^2$. Since $E_2/12=\frac1{12}-2s_1$, Proposition~\ref{p:images}(iii) gives
\[ \Amice_{\mu_B}(u)=\wp(u)-P(u)-\tfrac1{12}E_2.\]
So the covariance of the Gaussian is $\wp$ minus the vacuum propagator, up to a constant.

\subsection{The eta invariant}\label{ss:eta}
The eta invariant of a self-adjoint operator with discrete spectrum is the value at $s=0$ of $\sum_\lambda\sgn(\lambda)|\lambda|^{-s}$, summed over the nonzero eigenvalues and
continued analytically \cite{APS1}. It is a regularized count of positive minus negative eigenvalues, a measure of the asymmetry of the spectrum. The operator
$-iN\frac{d}{d\sigma}+d$ on $2\pi$-periodic functions has as eigenvalues the momenta $d+N\ZZ$ of a residue class. For $0<d<N$ its eta series is
$N^{-s}\bigl(\zeta(s,\tfrac dN)-\zeta(s,1-\tfrac dN)\bigr)$, with $\zeta(s,v)$ the Hurwitz zeta function, and $\zeta(0,v)=\frac12-v$ gives $\eta_N(d)$. So $\frac12\eta_N(d)$ is the
regularized value of $\sum_{x\in d+N\ZZ}\frac12\sgn(x)$, and summing the shifted occupations $\hat n(x)$ over the class gives $\Lam_N(d)+\frac12\eta_N(d)=G_{1,g}$
(\S\ref{ss:cells}). When $d$ increases through $N$ the eigenvalue $d-N$ crosses zero and the eta invariant jumps by $2$ (spectral flow \cite{APS3}). This jump accounts for the carry in
$\varepsilon=\eta_N(r_1)+\eta_N(r_2)+\eta_N(r_3)=1-2\,\mathrm{carry}_N(c_1,c_2)$, where $r_1,r_2,r_3\in(0,N)$ are the residues of $c_1$, $c_2$ and $-(c_1+c_2)$ (Definition~\ref{d:chorddata} and the
paragraph after it). Thus the sign $\varepsilon$ in the chord identity (Theorem~\ref{t:chord}) records whether an eigenvalue crosses zero.
\section{Numerical checks}\label{s:checks}

The identities listed below were checked by exact computation, independently of their proofs. The computations use exact integer or rational arithmetic on truncated $q$-series. ``Exactly'' means as an identity of truncated $q$-series.
The tables list the checks by section, with the ranges covered.

\newcommand{\checkrow}[3]{#1 & #2 & #3\\[2pt]}
\newenvironment{checks}{\leavevmode\par\smallskip\noindent\small\begin{tabular}{@{}p{0.2\textwidth}p{0.47\textwidth}p{0.27\textwidth}@{}}
\textbf{Result} & \textbf{Check} & \textbf{Range}\\\hline\noalign{\smallskip}}{\end{tabular}\par\smallskip}

\subsection*{Measures and the Heisenberg algebra}
\begin{checks}
\checkrow{Proposition~\ref{p:images}}{The Amice transform of $\mu_B$ as a sum of images.}{To $q^{13}$.}
\checkrow{Proposition~\ref{p:wick}}{Against direct traces on the Fock space.}{$f(h(-m)h(-n)\vac)$ with $m,n\le4$, and one four-point Hafnian, to $q^7$.}
\end{checks}

\subsection*{Orders}
\begin{checks}
\checkrow{Proposition~\ref{p:hopfY}}{Against direct mode computations.}{$1442$ pairs of monomials, of weights at most $4$ each.}
\checkrow{Lemma~\ref{l:grouplike}}{The grouplike pairing (iii), coefficient by coefficient, as the pairings of $\cE_{a,k}$ with $\cE_{b,l}$, symbolically in $a$ and $b$.}{$k,l\le4$.}
\checkrow{Proposition~\ref{p:symorder}}{The Gram matrix of the mode pairing on $\Ssym$ in the Schur basis is integral with determinant $1$.}{Weights $0$ to $6$, a $30\times30$ matrix.}
\checkrow{Proposition~\ref{p:symorder} and Theorem~\ref{t:twisted}}{Closure of $\Ssym$ and of $S^-$ under all modes.}{$1089$ cases for $\Ssym$, and $145$ at $p=3$ and $173$ at $p=2$ for $S^-$.}
\checkrow{Example~\ref{p:Ga}}{The first non-integral pairing.}{$p=2,3,5,7$.}
\checkrow{\S\ref{ss:fgorders}}{The first weight where $S^-$ and $\Ssym$ differ (Proposition~\ref{p:twistdiffer}).}{Weight $3$ at $p=3$ and weight $4$ at $p=2$, and $p=5,7$.}
\checkrow{Proposition~\ref{p:latticeorder}}{Gram matrices of $\langle\cdot,\cdot\rangle$ on the charge-zero part of $V_{L,\ZZ}$, computed from $\langle h(-n)u,v\rangle=-\langle u,h(n)v\rangle$: integral, determinant a power of $\det L$, and the dual basis of \cite[Proposition~3.6(iii)]{DG}.}{Lattices with Gram matrix $(2),(6)$ to weight $8$, $A_2$ and $\left(\begin{smallmatrix}2&1\\1&8\end{smallmatrix}\right)$ to weight $6$, $p=2,3,5$.}
\checkrow{Proposition~\ref{p:fgorders}}{$S_{G_{\mathsf P}}$ against $\Ssym$ and against $S^-$, the latter computed from one fixed $a$, and $\mpair{\gamma_{G_{\mathsf P},p}}{\gamma_{G_{\mathsf P},p}}$ for double roots.}{Weights $1$ to $6$, $p=2,3,5$, with $16$, $15$ and $9$ polynomials $\mathsf P$.}
\end{checks}

\subsection*{Products of Lambert series}
\begin{checks}
\checkrow{Lemma~\ref{l:mixed}}{Exactly, for all admissible ordered pairs of classes.}{To $q^{400}$, $N\in\{3,\dots,10,12\}$, $350$ pairs.}
\checkrow{Theorem~\ref{t:chord}}{Exactly, for all admissible pairs of classes, including classes with $2d\equiv0\pmod N$.}{To $q^{159}$, $N\in\{2,3,4,5,7,8,9,16,25,27\}$.}
\checkrow{Theorem~\ref{t:cell}}{Exactly, for all $0<d<N$, including $2d=N$.}{To $q^{159}$, $N\in\{2,3,4,5,7,8,9,16,25,27\}$.}
\checkrow{Lemma~\ref{l:Wmodp}}{Modulo $p$, for all $0<d<N$, and \eqref{e:Wone} exactly.}{To $q^{300}$, $p=2,3,5,7$ and $N=p,p^2,p^3$ with $N\le125$.}
\checkrow{Corollary~\ref{c:Pp}}{Modulo $p$, for all $c$.}{To $q^{159}$, $p=2,3,5,7$.}
\checkrow{Lemma~\ref{l:frob} and Proposition~\ref{p:frobchord}}{Exactly. Proposition~\ref{p:frobchord} also with $p$ replaced by an integer $m$, for all $a$ prime to $N$ and all $c$ modulo $mN$ not divisible by $m$.}{$(p,N)$ in $\{(2,2)$, $(2,4)$, $(2,8)$, $(3,3)$, $(3,9)$, $(5,5)$, $(7,7)\}$. For $m$: $2\le m\le6$, $2\le N\le10$, $3240$ cases, to $q^{100}$.}
\checkrow{Corollary~\ref{c:frobquad}}{Modulo $p$.}{$p=3,5,7$.}
\checkrow{Proposition~\ref{p:tate}(ii)}{Exactly.}{To $q^{159}$, $N\in\{2,3,4,5,8,9\}$.}
\checkrow{Remark~\ref{r:chordtate}}{The slope of the line through the three torsion points on the Tate curve.}{$N\in\{5,7,8,9\}$.}
\end{checks}

\subsection*{Generation and Theorem D}
\begin{checks}
\checkrow{Proposition~\ref{r:katzcoordinate}}{The $\tilde b_n$ are integral polynomials in the $m_n$. Their weight action, and the shift $+2$ in $[b]\tilde b_{p^k}$.}{Integrality symbolically for $n\le7$ and at random integer values for $n\le11$. The shift for $p=3$ with $k=1,2$ and $p=5$ with $k=1$.}
\checkrow{Lemma~\ref{l:base}}{$\mathsf a_4$, $\mathsf a_6$, $E_6$ and the discriminant.}{To $q^{39}$.}
\checkrow{Proposition~\ref{p:genus}(ii)}{Exactly.}{$n\le7$, to $q^{13}$.}
\end{checks}

\subsection*{The prime $2$}
\begin{checks}
\checkrow{Lemma~\ref{l:base2}}{$\Delta\equiv\Lam_4(1)+\Lam_4(1)^2\pmod2$.}{To $q^{6000}$.}
\checkrow{Lemma~\ref{l:halfchord}}{Exactly, for all admissible pairs.}{To $q^{600}$, $N=4,8,16$.}
\checkrow{Lemma~\ref{l:shift}}{Modulo $2$.}{$168$ cases.}
\checkrow{Proposition~\ref{p:cubic}}{By linear algebra over $\mathbf F_2$.}{To $q^{6000}$, $N=4,8,16$.}
\checkrow{Paragraph after Proposition~\ref{p:cubic}}{Level $2N$ does not suffice, by linear algebra over $\mathbf F_2$, for all odd $c,d$.}{$N=4,8,16$, failing first at $q^5$, $q^{18}$, $q^{45}$.}
\checkrow{Lemma~\ref{l:galois2}}{The statement modulo $2$.}{$N\le32$, every odd $c$, $b\in\{-1,3,5,7,13\}$.}
\checkrow{Lemma~\ref{l:oddpoly}, $p=2$}{The polynomial $\tilde g$ with $n_0=4J+1$ is $2$-integral on $\ZZ_2$ and congruent to $1_{c+2^r\ZZ_2}+1_{-c+2^r\ZZ_2}$ modulo $2$, on $\ZZ/2^{12}$. With $n_0=4J-1$ it fails, at $N=8$ and $x=2$.}{$N\le64$, every odd $c$.}
\checkrow{Lemma~\ref{l:jets}}{Directly.}{$672$ cases, $N=8,16,32$.}
\checkrow{Theorem~\ref{t:p2}}{$\lambda([b]f(v))\equiv0\pmod2$ for every even Fock monomial $v$ with at most six factors.}{Weight at most $13$, $1566$ tests.}
\checkrow{Lemma~\ref{l:divsq} and Theorem~\ref{t:sym}}{Membership of $\frac12\bigl(h(u)^2-h(\psi^2u)\bigr)\vac$ in $\Ssym$ and in $S^-$, in the Schur basis, and of the state $\mathsf Z$ of the proof at $N=4$. The congruence $f(\mathsf Z)\equiv\Lam_N(c)^2\pmod2$, with $u,v$ the Mahler truncations at $m\le N$, also monomial by monomial for $N\le8$.}{$60$ random $u$ with $m\le6$. $N=4,8,16,32$ and every odd $c$, to $q^{300}$.}
\end{checks}

\subsection*{Exact weights}
\begin{checks}
\checkrow{Propositions~\ref{p:katzadams} and~\ref{p:zhuweight}}{$\Psi_a$ of \eqref{e:katzadams} equals $a^{L[0]}$ and $\mathsf R(z^{\langle a\rangle})$ as matrices, with $L[0]$
computed from its formula in terms of the $L(n)$ and $\mathsf R$ from its definition. Also $L[0]=\Theta+\mathsf K_{\dot c}$, \eqref{e:Rhom} for three pairs $\eta,\nu$, and
$S_{[k]}\subseteq S_{\le k}$ with $\dim S_{[k]}=\dim S_k$.}{All states of weight at most $7$, and at most $6$ for $\mathsf R$, with $a$ symbolic and $a\in\{2,3,-1,1/3,5\}$.}
\checkrow{Lemma~\ref{l:deep}}{$\mathsf t_h(c)=\log_p(h)/N$, from Lemma~\ref{l:weightsk}(ii) applied to polynomial approximations of $-x^{-1}1_{\pm c+N\Zp}$.}{To $p^5$ and $2^{10}$, for
$(p,N,c,h)$ in $\{(3,3,1,4)$, $(3,9,1,10)$, $(3,9,2,10)$, $(3,9,4,19)$, $(5,5,1,6)$, $(5,5,2,6)$, $(2,4,1,5)$, $(2,8,1,9)$, $(2,8,3,17)\}$.}
\checkrow{Lemma~\ref{l:deep}}{$\mathsf t_h(c)=\log_p(h)/N$, from Riemann sums for the contraction constant.}{To $3^{12}$, $5^8$ and $2^{15}$, for $(N,h)$ in $\{(3,4)$, $(9,10)$,
$(9,19)$, $(27,28)$, $(5,6)$, $(25,26)$, $(4,5)$, $(8,9)$, $(8,17)$, $(16,17)$, $(16,49)\}$.}
\checkrow{Lemma~\ref{l:fresh}}{The antiderivative $I$, symbolically.}{$(p,\delta)$ in $\{(3,2)$, $(3,5)$, $(3,7)$, $(5,4)$, $(5,6)\}$.}
\checkrow{Proposition~\ref{p:eqfrob}}{Degree, character, and $(\Psi_g-1)\mathsf F_a$ constant modulo $p$.}{$p=3$ and $(N,a,c)$ in $\{(3,1,1)$, $(9,1,1)$, $(9,2,1)$, $(9,4,2)$,
$(27,1,1)$, $(27,5,2)\}$.}
\checkrow{Theorem~\ref{t:modpinv} and Lemmas~\ref{l:nbtrace} and~\ref{l:frobsub}}{The whole procedure, for $\bar G=\bar\Delta$ and $\bar\Delta^{4}$.}{$p=3$, levels up to $243$.}
\checkrow{Theorem~\ref{t:weightsodd} and Lemma~\ref{l:twisted}}{Norm, exact eigenvalue and character of $v_0$, from inputs invariant only modulo $3$, and a non-invariant control.}{$p=3$, weight zero at levels $9$ and $27$, and $\kappa(g)=g$ on $\Gamma_1$ at level $27$ with $g=4,7,10,28$.}
\checkrow{Lemma~\ref{l:trace2} and Theorem~\ref{t:weights2}}{Norm $2$ of $v_0$ over all lift shapes, and the full construction for $G=\bar\Delta$.}{All $31$ shapes at level $8$ and $7$ at level $16$, with norm at most $2$ in each. For $\bar\Delta$, weights $0$, $\kappa=\exp(\log_2)$ and $\exp(3\log_2)$.}
\checkrow{Lemma~\ref{l:schursq}}{A truncation of $\mathsf q_2$ in the basis of monomials in the $\cE_{1,k}$ of $\Ssym$, and the equivariance.}{Level $4$, weights $\le18$.}
\checkrow{Theorem~\ref{t:minus1}}{The identity $\lambda\circ f\equiv\mathsf k+\mathsf k\circ\Psi_{-1}$ on products of generating series.}{$r\le3$ to degree $12$, $r=4$ to degree $9$, and $\mathsf d\in\{1,5,-3,-7\}$.}
\end{checks}


\begin{thebibliography}{99}
\bibitem{Amice} Y.~Amice, \emph{Interpolation $p$-adique}, Bull. Soc. Math. France \textbf{92} (1964), 117--180.
\bibitem{AHS01} M.~Ando, M.~J.~Hopkins and N.~P.~Strickland, \emph{Elliptic spectra, the Witten genus and the theorem of the cube}, Invent. Math. \textbf{146} (2001), 595--687.
\bibitem{APS1} M.~F.~Atiyah, V.~K.~Patodi and I.~M.~Singer, \emph{Spectral asymmetry and Riemannian geometry.~I}, Math. Proc. Cambridge Philos. Soc. \textbf{77} (1975), 43--69.
\bibitem{APS3} M.~F.~Atiyah, V.~K.~Patodi and I.~M.~Singer, \emph{Spectral asymmetry and Riemannian geometry.~III}, Math. Proc. Cambridge Philos. Soc. \textbf{79} (1976), 71--99.
\bibitem{BF24} D.~Barake and C.~Franc, \emph{Characters in $p$-adic Heisenberg and lattice vertex operator algebras},
Comm. Algebra \textbf{52} (2024), no.~7, 2903--2916.
\bibitem{BF-MLDE} D.~Barake and C.~Franc, \emph{An improved lower bound on the image of the $2$-adic character map for the Heisenberg algebra via modular linear differential equations}, arXiv:2503.11817.
\bibitem{BO} S.~Bloch and A.~Okounkov, \emph{The character of the infinite wedge representation}, Adv. Math. \textbf{149} (2000), 1--60.
\bibitem{Bor01} R.~E.~Borcherds, \emph{Quantum vertex algebras}, in \emph{Taniguchi Conference on Mathematics Nara '98}, Adv. Stud. Pure Math. \textbf{31}, Math. Soc. Japan, 2001, 51--74.
\bibitem{BG} L.~A.~Borisov and P.~E.~Gunnells, \emph{Toric varieties and modular forms}, Invent. Math. \textbf{144} (2001), no.~2, 297--325.
\bibitem{BG2} L.~A.~Borisov and P.~E.~Gunnells, \emph{Toric modular forms and nonvanishing of $L$-functions}, J. Reine Angew. Math. \textbf{539} (2001), 149--165.
\bibitem{BG3} L.~A.~Borisov and P.~E.~Gunnells, \emph{Toric modular forms of higher weight}, J. Reine Angew. Math. \textbf{560} (2003), 43--64.
\bibitem{Branchereau} R.~Branchereau, \emph{Theta correspondence and the Borisov--Gunnells relations}, arXiv:2602.01473.
\bibitem{Brunault} F.~Brunault, \emph{On the Borisov--Gunnells relations for products of Eisenstein series}, Ramanujan J. \textbf{68} (2025), no.~4, doi:10.1007/s11139-025-01252-x.
\bibitem{Car19} S.~Carnahan, \emph{A self-dual integral form of the moonshine module}, SIGMA \textbf{15} (2019), 030.
\bibitem{Del75} P.~Deligne, \emph{Courbes elliptiques: formulaire (d'apr\`es J.~Tate)}, in \emph{Modular functions of one variable IV}, Lecture Notes in Math. \textbf{476}, Springer, 1975, 53--73.
\bibitem{DSK05} A.~De Sole and V.~G.~Kac, \emph{Freely generated vertex algebras and non-linear Lie conformal algebras}, Comm. Math. Phys. \textbf{254} (2005), no.~3, 659--694.
\bibitem{Don94} C.~Dong, \emph{Representations of the moonshine module vertex operator algebra}, in \emph{Mathematical aspects of conformal and topological field theories and
quantum groups}, Contemp. Math. \textbf{175}, Amer. Math. Soc., 1994, 27--36.
\bibitem{DG} C.~Dong and R.~L.~Griess, \emph{Integral forms in vertex operator algebras which are invariant under finite groups}, J. Algebra \textbf{365} (2012), 184--198.
\bibitem{DG17} C.~Dong and R.~L.~Griess, \emph{Lattice-integrality of certain group-invariant integral forms in vertex operator algebras}, J. Algebra \textbf{474} (2017), 505--516.
\bibitem{DLR} C.~Dong, C.~H.~Lam and L.~Ren, \emph{Clifford algebras, modular Virasoro vertex operator algebras and $\ZZ[\frac12]$-forms}, arXiv:1709.04167.
\bibitem{DLM00} C.~Dong, H.~Li and G.~Mason, \emph{Modular-invariance of trace functions in orbifold theory and generalized Moonshine}, Comm. Math. Phys. \textbf{214} (2000), no.~1,
1--56. Numbering as in arXiv:q-alg/9703016v2.
\bibitem{DMN} C.~Dong, G.~Mason and K.~Nagatomo, \emph{Quasi-modular forms and trace functions associated to free boson and
lattice vertex operator algebras}, Internat. Math. Res. Notices \textbf{2001}, no.~8, 409--427.
\bibitem{Fock} V.~Fock, \emph{Verallgemeinerung und L\"osung der Diracschen statistischen Gleichung}, Z. Phys. \textbf{49} (1928), 339--357.
\bibitem{FM23} C.~Franc and G.~Mason, \emph{$p$-adic vertex operator algebras}, Res. Number Theory \textbf{9} (2023), no.~2,
Paper No.~27.
\bibitem{FMinv} C.~Franc and G.~Mason, \emph{Invitation to $p$-adic vertex algebras}, to appear in \emph{Contemporary Mathematics}, AMS. arXiv:2410.14796.
\bibitem{FM25} C.~Franc and G.~Mason, \emph{On $p$-adic modularity in the $p$-adic Heisenberg algebra}, J. Number Theory
\textbf{279} (2026), 117--153.
\bibitem{FBZ} E.~Frenkel and D.~Ben-Zvi, \emph{Vertex algebras and algebraic curves}, 2nd ed., Math. Surveys Monogr. \textbf{88}, Amer. Math. Soc., 2004.
\bibitem{FHL} I.~B.~Frenkel, Y.-Z.~Huang and J.~Lepowsky, \emph{On axiomatic approaches to vertex operator algebras and modules}, Mem. Amer. Math. Soc. \textbf{104} (1993), no.~494.
\bibitem{Gar78} H.~Garland, \emph{The arithmetic theory of loop algebras}, J. Algebra \textbf{53} (1978), 480--551.

\bibitem{Gaudin} M.~Gaudin, \emph{Une d\'emonstration simplifi\'ee du th\'eor\`eme de Wick en m\'ecanique statistique}, Nuclear
Phys. \textbf{15} (1960), 89--91.
\bibitem{Gou88} F.~Q.~Gouv\^ea, \emph{Arithmetic of $p$-adic modular forms}, Lecture Notes in Math. \textbf{1304}, Springer, 1988.
\bibitem{Gri26a} C.~Griffin, \emph{Modular Zhu algebra theory and Virasoro vertex algebras}, arXiv:2607.05584.
\bibitem{Gri26b} C.~Griffin, \emph{Conformal blocks for modular vertex algebras}, arXiv:2609.38376.
\bibitem{Haz78} M.~Hazewinkel, \emph{Formal groups and applications}, Pure Appl. Math. \textbf{78}, Academic Press, New York, 1978.
\bibitem{Kac} V.~G.~Kac, \emph{Vertex algebras for beginners}, 2nd ed., Univ. Lecture Ser. \textbf{10}, Amer. Math. Soc., 1998.
\bibitem{Koblitz} N.~Koblitz, \emph{$p$-adic numbers, $p$-adic analysis, and zeta-functions}, 2nd ed., Grad. Texts in Math. \textbf{58}, Springer, 1984.
\bibitem{KL99} M.~Karel and H.-S.~Li, \emph{Certain generating subspaces for vertex operator algebras}, J. Algebra \textbf{217} (1999), no.~2, 393--421.
\bibitem{Katz350} N.~M.~Katz, \emph{$p$-adic properties of modular schemes and modular forms}, in \emph{Modular functions of one variable III}, Lecture Notes in Math. \textbf{350}, Springer, 1973, 69--190.
\bibitem{Katz75} N.~M.~Katz, \emph{Higher congruences between modular forms}, Ann. of Math. (2) \textbf{101} (1975), no.~2, 332--367.
\bibitem{Katz77} N.~M.~Katz, \emph{The Eisenstein measure and $p$-adic interpolation}, Amer. J. Math. \textbf{99} (1977), no.~2,
238--311.
\bibitem{KM85} N.~M.~Katz and B.~Mazur, \emph{Arithmetic moduli of elliptic curves}, Ann. of Math. Stud. \textbf{108}, Princeton Univ. Press, 1985.
\bibitem{KM} K.~Khuri-Makdisi, \emph{Moduli interpretation of Eisenstein series}, Int. J. Number Theory \textbf{8} (2012), no.~3, 715--748.
\bibitem{LL} J.~Lepowsky and H.~Li, \emph{Introduction to vertex operator algebras and their representations}, Progr. Math. \textbf{227}, Birkh\"auser, 2004.
\bibitem{Li94} H.-S.~Li, \emph{Symmetric invariant bilinear forms on vertex operator algebras}, J. Pure Appl. Algebra \textbf{96} (1994), no.~3, 279--297.
\bibitem{Li11} H.-S.~Li, \emph{Vertex $F$-algebras and their $\phi$-coordinated modules}, J. Pure Appl. Algebra \textbf{215} (2011), 1645--1662. arXiv:1006.4126.
\bibitem{LM18} H.~Li and Q.~Mu, \emph{Symmetric invariant bilinear forms on modular vertex algebras}, J. Algebra \textbf{513} (2018).
\bibitem{Macdonald} I.~G.~Macdonald, \emph{Symmetric functions and Hall polynomials}, 2nd ed., Oxford Math. Monogr., Oxford Univ. Press, 1995.
\bibitem{Mahler} K.~Mahler, \emph{An interpolation series for continuous functions of a $p$-adic variable}, J. Reine Angew. Math.
\textbf{199} (1958), 23--34.
\bibitem{Mas18five} G.~Mason, \emph{Five not-so-easy pieces: open problems about vertex rings}, arXiv:1812.06206.
\bibitem{Mason18} G.~Mason, \emph{Vertex rings and their Pierce bundles}, in \emph{Vertex algebras and geometry}, Contemp. Math. \textbf{711}, Amer. Math. Soc., 2018, 45--104.
\bibitem{Mit85} D.~Mitzman, \emph{Integral bases for affine Lie algebras and their universal enveloping algebras}, Contemp. Math. \textbf{40}, Amer. Math. Soc., 1985.

\bibitem{MT} G.~Mason and M.~Tuite, \emph{Vertex operators and modular forms}, in \emph{A window into zeta and modular physics},
Math. Sci. Res. Inst. Publ. \textbf{57}, Cambridge Univ. Press, 2010, 183--278.
\bibitem{McR14} R.~McRae, \emph{Integral forms for certain classes of vertex operator algebras and their modules}, Ph.D. thesis, Rutgers University, 2014.
\bibitem{McRae} R.~McRae, \emph{On integral forms for vertex algebras associated with affine Lie algebras and lattices}, J. Pure Appl. Algebra \textbf{219} (2015), 1236--1257.
\bibitem{Ono04} K.~Ono, \emph{The web of modularity: arithmetic of the coefficients of modular forms and $q$-series}, CBMS Regional Conf. Ser. in Math. \textbf{102}, Amer. Math. Soc., Providence, RI, 2004.
\bibitem{Polchinski} J.~Polchinski, \emph{String theory. Vol.~I}, Cambridge Univ. Press, 1998.
\bibitem{Pre92} S.~A.~Prevost, \emph{Vertex algebras and integral bases for the enveloping algebras of affine Lie algebras}, Mem. Amer. Math. Soc. \textbf{96} (1992), no.~466.
\bibitem{Reiner} I.~Reiner, \emph{Maximal orders}, London Math. Soc. Monogr. (N.S.) \textbf{28}, Oxford Univ. Press, 2003.

\bibitem{Robert} A.~M.~Robert, \emph{A course in $p$-adic analysis}, Grad. Texts in Math. \textbf{198}, Springer, 2000.
\bibitem{Roi04} M.~Roitman, \emph{Invariant bilinear forms on a vertex algebra}, J. Pure Appl. Algebra \textbf{194} (2004), 329--345.
\bibitem{ST01} P.~Schneider and J.~Teitelbaum, \emph{$p$-adic Fourier theory}, Doc. Math. \textbf{6} (2001), 447--481.
\bibitem{Serre73} J.-P.~Serre, \emph{Formes modulaires et fonctions z\^eta $p$-adiques}, in \emph{Modular functions of one
variable III}, Lecture Notes in Math. \textbf{350}, Springer, 1973, 191--268.
\bibitem{Silverman} J.~H.~Silverman, \emph{Advanced topics in the arithmetic of elliptic curves}, Grad. Texts in Math. \textbf{151}, Springer, 1994.
\bibitem{SilvermanAEC} J.~H.~Silverman, \emph{The arithmetic of elliptic curves}, 2nd ed., Grad. Texts in Math. \textbf{106}, Springer, 2009.
\bibitem{Sim16} G.~G.~Simon, \emph{Automorphism-invariant integral forms in Griess algebras}, Ph.D. thesis, University of Michigan, 2016.
\bibitem{Washington} L.~C.~Washington, \emph{Introduction to cyclotomic fields}, 2nd ed., Grad. Texts in Math. \textbf{83}, Springer, 1997.
\bibitem{Zagier91} D.~Zagier, \emph{Periods of modular forms and Jacobi theta functions}, Invent. Math. \textbf{104} (1991), 449--465.
\bibitem{Zhu} Y.~Zhu, \emph{Modular invariance of characters of vertex operator algebras}, J. Amer. Math. Soc. \textbf{9}
(1996), 237--302.
\end{thebibliography}
\end{document}